\documentclass[11pt,letterpaper]{article}

\usepackage[T1]{fontenc}
\usepackage{lmodern}
\usepackage[margin=1in]{geometry}
\usepackage[numbers]{natbib}
\usepackage{amsmath,amssymb,amsthm,mathtools}
\usepackage{xcolor,array,booktabs,tabularx}
\usepackage{pgfplots}
\pgfplotsset{compat=1.18}
\usetikzlibrary{arrows.meta,positioning,calc}
\usepackage{placeins,needspace}
\usepackage{algorithm}
\usepackage{algpseudocode}
\usepackage{enumitem}
\usepackage{microtype}
\usepackage{hyperref}
\usepackage{bookmark}
\hypersetup{
  colorlinks=true,citecolor=blue,linkcolor=blue,urlcolor=blue,hypertexnames=false,
  pdftitle={Semidefinite Programming Faster than n\string^3.5},
  pdfauthor={Zhao Song and Ruizhe Zhang}
}
\allowdisplaybreaks[2]
\setlist{topsep=5pt,itemsep=2pt,parsep=1pt}
\hypersetup{bookmarksdepth=3}

\newcommand{\paperTitle}{Semidefinite Programming Faster than \texorpdfstring{$n^{3.5}$}{n\^{}3.5}}
\newcommand{\paperAuthor}{Zhao Song\thanks{\texttt{magic.linuxkde@gmail.com}. Independent Researcher.} \and Ruizhe Zhang\thanks{\texttt{rzzhang@purdue.edu}. Purdue University.}}
\DeclareMathOperator{\rank}{rank}
\DeclareMathOperator{\tr}{tr}
\newcommand{\E}{\mathbb E}
\newcommand{\R}{\mathbb R}
\newcommand{\Tmat}{{\cal T}_{\mathrm{mat}}}
\renewcommand{\d}{\mathrm{d}}
\DeclareMathOperator{\diag}{diag}
\DeclareMathOperator{\sym}{sym}
\DeclareMathOperator{\ve}{vec}
\DeclareMathOperator{\range}{range}
\newcommand{\op}{\mathrm{op}}
\newcommand{\HS}{\mathrm{HS}}
\newcommand{\A}{\mathcal A}
\newcommand{\B}{\mathcal B}
\newcommand{\D}{\mathcal D}
\newcommand{\F}{\mathcal F}
\newcommand{\G}{\mathcal G}
\newcommand{\J}{\mathcal J}
\newcommand{\OPT}{\operatorname{OPT}}
\newcommand{\Sp}{S_{\mathrm p}}
\newcommand{\proc}[1]{\textnormal{\textsc{#1}}}
\newcommand{\costle}{\mathrel{\lesssim_{\scriptscriptstyle *}}}
\newcommand{\Dref}{\mathsf{D}_{\mathrm{ref}}}
\newcommand{\Dsamp}{\mathsf{D}_{\mathrm{samp}}}
\newcommand{\Dinv}{\mathsf{D}_{\mathrm{inv}}}
\newcommand{\Dmet}{\mathsf{D}_{\mathrm{met}}}
\newcommand{\Dhead}{\mathsf{D}_{\mathrm{head}}}
\newcommand{\Dest}{\mathsf{D}_{\mathrm{est}}}

\theoremstyle{plain}
\newtheorem{theorem}{Theorem}[section]
\newtheorem{lemma}[theorem]{Lemma}
\newtheorem{fact}[theorem]{Fact}
\newtheorem{definition}[theorem]{Definition}
\newtheorem{proposition}[theorem]{Proposition}
\newtheorem{corollary}[theorem]{Corollary}
\begin{document}

\date{October 23, 2026}
\title{\paperTitle}
\author{\paperAuthor}
\maketitle

\begin{abstract}
We give faster algorithms based on interior-point methods (IPMs) for semidefinite programs (SDPs) with $m$ constraint matrices of size $n\times n$. In the regime $m=\Theta(n)$, standard IPMs take $\widetilde O(\sqrt n)$ iterations, so spending even linear time in the $\Theta(n^3)$ input size per Newton update poses a natural $n^{3.5}$ barrier. This bound was achieved by Jiang, Kathuria, Lee, Padmanabhan, and Song (FOCS~2020) and Song and Zhang (2026). We break this long-standing barrier by designing a randomized algorithm that solves dense SDPs with $m=\Theta(n)$ constraints to $\epsilon$-accuracy in $n^{3.25+o(1)}$ time, up to polylogarithmic factors in $1/\epsilon$ and the problem conditioning. We achieve this result by developing numerical data structures that reduce the amortized cost of an IPM iteration to $n^{2.75+o(1)}$, strictly below the $\Theta(n^3)$ input size. More generally, our techniques improve the best-known running times for dense SDPs across nearly all regimes with $m>\sqrt n$, as well as for SDPs with sparse constraint matrices.
\end{abstract}

\newpage
{\hypersetup{linkcolor=black}\tableofcontents}
\clearpage
\section{Introduction}

Semidefinite programming (SDP) is a fundamental tool in mathematical optimization. It generalizes linear programming (LP) by replacing the nonnegative orthant with the cone of positive semidefinite matrices. We study the complexity of solving SDPs to high accuracy, focusing on the balanced regime of $m=\Theta(n)$ linear constraints on an $n\times n$ matrix.

Let $\mathbb S^n$ denote the space of real symmetric $n\times n$ matrices equipped with the trace inner product $\langle U,V\rangle:=\tr[U^\top V]$. Given $m$ constraint matrices $A_1,\ldots,A_m\in\mathbb S^n$, an objective matrix $C\in\mathbb S^n$, and $b\in\mathbb R^m$, we consider the primal SDP
\begin{equation}
\label{eq:primal_sdp}
 \max_{X\in\mathbb S^n}\ \langle C,X\rangle \quad\text{subject to}\quad \langle A_i,X\rangle=b_i\quad \forall i\in[m],\qquad X\succeq0,
\end{equation}
and its dual
\begin{equation}
\label{eq:intro_dual_sdp}
 \min_{y\in\mathbb R^m}\ b^\top y \quad\text{subject to}\quad S(y):=\sum_{i=1}^m y_iA_i-C\succeq0,
\end{equation}
where $S(y)$ is the dual slack and $X\succeq0$ denotes positive semidefiniteness. For any primal and dual feasible pair $(X,y)$, weak duality follows from $b^\top y-\langle C,X\rangle=\langle S(y),X\rangle\ge0$, and under primal and dual strict feasibility both optima are attained and coincide. We state our precise regularity assumptions and $\epsilon$-accuracy output guarantees in Section~\ref{sec:intro_results}.

The regime $m=\Theta(n)$ arises naturally across optimization and statistics, with constraint matrices spanning the full range of sparsity. 
\begin{itemize}
    \item \emph{Sparsest extreme:} the Goemans--Williamson relaxation for Max-Cut on an $n$-vertex graph~\cite{gw95} imposes $m=n$ diagonal constraints $X_{ii}=1$ for $i\in[n]$, so the constraint matrices have only $n$ nonzero entries in total even when the graph is dense.
    \item \emph{Intermediate sparsity:} the standard SDP in polynomial optimization for expressing a degree-$2d$ polynomial $f:\R^k\rightarrow \R$ as a sum of squares (SoS)~\cite{p13} searches for $X\succeq0$ such that $f(x)=v(x)^\top Xv(x)$, where $v(x)$ lists all monomials of degree at most $d$. For constant $k$, the matrix has dimension $n\times n$ with $n=\binom{d+k}{k}$, and matching coefficients yields $m=\binom{2d+k}{k}=\Theta(n)$ linear constraints. Because each entry of $X$ contributes to a single coefficient, the constraint matrices contain $n^2$ nonzero entries in total.
    \item \emph{Dense extreme:} low-rank matrix recovery produces fully dense instances. Let $X_*\in\mathbb S^n$ be an unknown positive semidefinite matrix of rank $r$. Given $m$ independent standard Gaussian measurement matrices $A_1,\ldots,A_m\in\mathbb S^n$ and measurements $b_i=\langle A_i,X_*\rangle$, one minimizes $\tr[X]$ over $X\succeq0$ subject to $\langle A_i,X\rangle=b_i$ for all $i\in[m]$. Since the nuclear norm on the positive semidefinite cone equals the trace, $m=\lceil cnr\rceil$ measurements suffice to recover $X_*$ with high probability for a universal constant $c>0$~\cite{crpw12}. For constant $r$, this yields $m=\Theta(n)$ dense constraints with $\Theta(n^3)$ nonzero entries.
\end{itemize}

High-accuracy SDP solvers, whose running times depend polylogarithmically on $1/\epsilon$, fall into two main families. Classical interior-point methods (IPMs) follow the central path of the logarithmic barrier $-\log\det S(y)$ in $\widetilde O(\sqrt n)$ iterations~\cite{nn92,vb96}. Forming and solving the $m\times m$ Newton system directly takes $O(m^2n^2+mn^{\omega+o(1)}+m^{\omega+o(1)})$ time per step, where $\omega=9/4$ is the exponent of square matrix multiplication~\cite{o26b,OAIb}, giving $\widetilde O(n^{9/2})$ total time when $m=\Theta(n)$. Cutting-plane methods instead query a separation oracle in the $m$-dimensional dual space. Lee, Sidford, and Wong~\cite{lsw15} and Jiang, Lee, Song, and Wong~\cite{jlsw20} showed that $\widetilde O(m)$ oracle calls suffice, for a total running time of $\widetilde O(m(mn^2+m^2+n^{\omega}))$. While faster for $m\ll\sqrt n$, this still requires $\widetilde O(n^4)$ time when $m=\Theta(n)$.

Recent work has accelerated IPMs for SDP in two ways. The first reduces the per-iteration cost via dynamic matrix maintenance. For dense bounded SDPs with linearly independent constraints, Jiang, Kathuria, Lee, Padmanabhan, and Song~\cite{jklps20} used amortized Hessian maintenance to achieve running time
\[
 \widetilde O(\sqrt n(mn^2+m^{\omega}+n^{\omega})).
\]
Subsequently, Huang, Jiang, Song, Tao, and Zhang~\cite{hjstrz22} developed a robust IPM framework that improves the running time when $m=\Theta(n^2)$ and also supports Anstreicher's hybrid volumetric--logarithmic barrier~\cite{ans00}, which takes $\widetilde O((mn)^{1/4})$ iterations for $m\le n$.

The second approach reduces the iteration count by designing barriers with smaller self-concordance parameters. Inspired by the Lee--Sidford barrier for LP~\cite{ls19}, our recent work~\cite{sz26} introduced a matrix Lee--Sidford barrier for SDP with self-concordance parameter $\widetilde O(m)$, reducing the iteration bound to $\widetilde O(\sqrt m)$. Under standard nondegeneracy and boundedness assumptions for $1\le m\le n$, the algorithm has total runtime
\[
 \widetilde O(n^{\omega}+n^2m^{3/2}).
\]
At $m=\sqrt n$, for instance, this lowers the exponent of~\cite{jklps20} from $3$ to $11/4$.

When $m=\Theta(n)$, however, all three self-concordant barriers give an iteration bound of $\widetilde O(\sqrt n)$, and the state-of-the-art algorithms in~\cite{jklps20} and~\cite{sz26} have the same $\widetilde O(n^{7/2+o(1)})$ total runtime. To see why $n^{7/2}$ is a natural barrier, consider just updating the slack $S(y)$ and evaluating the gradient trace vector $(\langle A_i,S(y)^{-1}\rangle)_{i\in[m]}$ in each logarithmic-barrier step. For dense SDPs, computing either quantity directly requires reading all $mn^2=\Theta(n^3)$ entries of the constraint matrices, so $\widetilde O(\sqrt n)$ such iterations already spend $\widetilde O(n^{7/2})$ time for these gradient evaluations alone. Going further requires an amortized per-iteration cost strictly below the $\Theta(n^3)$ input size, motivating our central question.

\begin{center}
\emph{Can dense SDPs with $m=\Theta(n)$ constraints be solved to high accuracy in $o(n^{7/2})$ time?}
\end{center}

\subsection{Our results}
\label{sec:intro_results}
We answer this question affirmatively by giving a randomized high-accuracy SDP solver that runs in $n^{13/4+o(1)}$ time in the balanced regime $m=\Theta(n)$. More generally, our framework yields solvers for all $m\ge 1$ that improve the best-known running times across nearly all dense regimes for $m>\sqrt n$, as well as faster algorithms for SDPs with sparse constraint matrices.

Throughout this paper, we count each exact real arithmetic operation, comparison, positive scalar square root, and independent standard Gaussian sample at unit cost. We do not bound bit complexity. We use the real fast matrix multiplication exponents in~\cite{o26b,u26,OAIb} (restated as Fact~\ref{fact:rectangular_thresholds}), which in particular give
\[
 \omega=\omega(1,1,1)= 9/4,\qquad \omega(1,1,1/2)=2,\qquad \omega(2,1,2/3)=3,\qquad \omega(2,1,1)\le 25/8,
\]
where $\omega(a,b,c)$ denotes the exponent (up to an additive $o(1)$ term) of the runtime of multiplying an $n^a\times n^b$ matrix with an $n^b\times n^c$ matrix.

All of our SDP solvers take the following standard dual-input assumptions for the original problem~\eqref{eq:intro_dual_sdp} (cf.~\cite{jklps20,hjstrz22,sz26}). We are given scalars $B\ge1$ and $\rho>0$ with the promise that there exist a dual optimum $y_*$ and a strictly feasible point $y_{\rm f}$ (neither of which is given to the algorithm) satisfying
\begin{equation}
\label{eq:intro_bounds}
 \|y_*\|_\infty,\ \|y_{\rm f}\|_\infty\le B, \qquad S(y_{\rm f})\succeq\rho I.
\end{equation}
Existence of $y_*$ and $y_{\rm f}$ guarantees that the dual is strictly feasible with finite optimal value $\OPT:=b^\top y_*$, so the optimal values of~\eqref{eq:primal_sdp} and~\eqref{eq:intro_dual_sdp} agree~\cite[Theorem~3.1]{vb96}. Importantly, unlike~\cite{jklps20,hjstrz22,sz26}, we allow linearly dependent constraint matrices $A_1,\ldots,A_m$ and a nontrivial common kernel $\bigcap_i\ker A_i$.

\subsubsection*{Dense SDPs with a linear number of constraints}
Our main result breaks the $n^{7/2}$ barrier for balanced dense SDPs by achieving an amortized cost of $n^{11/4+o(1)}$ per iteration, which is a factor of $n^{1/4}$ below the input size $mn^2=\Theta(n^3)$.

\begin{theorem}[Main theorem; informal version of Theorem~\ref{thm:dense_square_sdp}]
\label{thm:intro_square}
Suppose that $m=\Theta(n)$ and that~\eqref{eq:intro_bounds} holds, and let $\OPT$ be the common optimal value of~\eqref{eq:primal_sdp} and~\eqref{eq:intro_dual_sdp}. For every fixed $\zeta>0$ and accuracy $0<\epsilon\le1$, there is a randomized algorithm that, with high probability, outputs $y\in\R^m$ and an explicit $X\in\mathbb S^n$ satisfying
\begin{equation}
\label{eq:intro_outputs}
 \begin{aligned}
  S(y)&\succ0, & &0\le b^\top y-\OPT\le\epsilon,\\
  X&\succeq0, & &\langle C,X\rangle\ge\OPT-\epsilon,\qquad \sum_{i=1}^m|\langle A_i,X\rangle-b_i|\le\epsilon
 \end{aligned}
\end{equation}
in time $\widetilde O(n^{13/4+\zeta})$, including initialization and primal reconstruction.\footnote{Throughout this paper, we use $\widetilde O(\cdot)$ to hide polylogarithmic factors in $n$, $m$, $1/\epsilon$, $B$, $\rho$, $1/\rho$, the inverse of the failure probability, and the input magnitudes.}
\end{theorem}

We note that our main result can be extended to all $1\le m\le n^2$, as stated in the following theorem.

\begin{theorem}[Extension for $1\le m\le n^2$; informal version of Theorem~\ref{thm:rectangular_sdp}]
\label{thm:intro_rectangular}
Suppose that $1\le m\le n^2$ and~\eqref{eq:intro_bounds} holds. For every fixed $\zeta>0$ and accuracy $0<\epsilon\le1$, there is a randomized algorithm that, with high probability, outputs $y\in\R^m$ and an explicit $X\succeq0$ satisfying~\eqref{eq:intro_outputs} in time
\[
 \widetilde O(n^{11/4+\zeta}+n^{9/4+\zeta}m+n^{2+\zeta}m^{5/4}+ n^{1/2+\zeta}m^{9/4}).
\]
\end{theorem}

Theorem~\ref{thm:intro_square} is the $m=\Theta(n)$ specialization of Theorem~\ref{thm:intro_rectangular}. For $\sqrt n\le m\le n$, our algorithm's total runtime is $\widetilde{O}(n^{9/4+\zeta}m)$; for $n\le m\le n^{3/2}$, the total runtime is $\widetilde{O}(n^{2+\zeta}m^{5/4})$; and for $n^{3/2}\leq m\leq n^2$, the total runtime is $\widetilde{O}(n^{1/2+\zeta}\,m^{9/4})$.

\subsubsection*{Dense SDPs with many constraints}
For $m\geq n$, we give a second algorithm that evaluates the gradient exactly at every iteration.

\begin{theorem}[SDPs with many constraints, informal version of Theorem~\ref{thm:large_m_sdp}]
\label{thm:intro_large_m}
Suppose that $m\ge n$ and~\eqref{eq:intro_bounds} holds. For every fixed $\zeta>0$ and accuracy $0<\epsilon\le1$, there is an algorithm that, with high probability, outputs $y\in\R^m$ and an explicit $X\succeq0$ satisfying~\eqref{eq:intro_outputs} in time
\[
 \widetilde O(mn^2+\min\{m,n^2\}n^{5/2+\zeta}).
\]
\end{theorem}

For $n\le m\le n^2$, the total runtime is $\widetilde O(mn^{5/2+\zeta})$; and for $m\ge n^2$, the total runtime is  $\widetilde O(mn^2+n^{9/2+\zeta})$.
In particular, when $m= \omega(n^{8/5})$, this algorithm gives a smaller leading term than the bound in Theorem~\ref{thm:intro_rectangular}.

\subsubsection*{Comparison of running times}
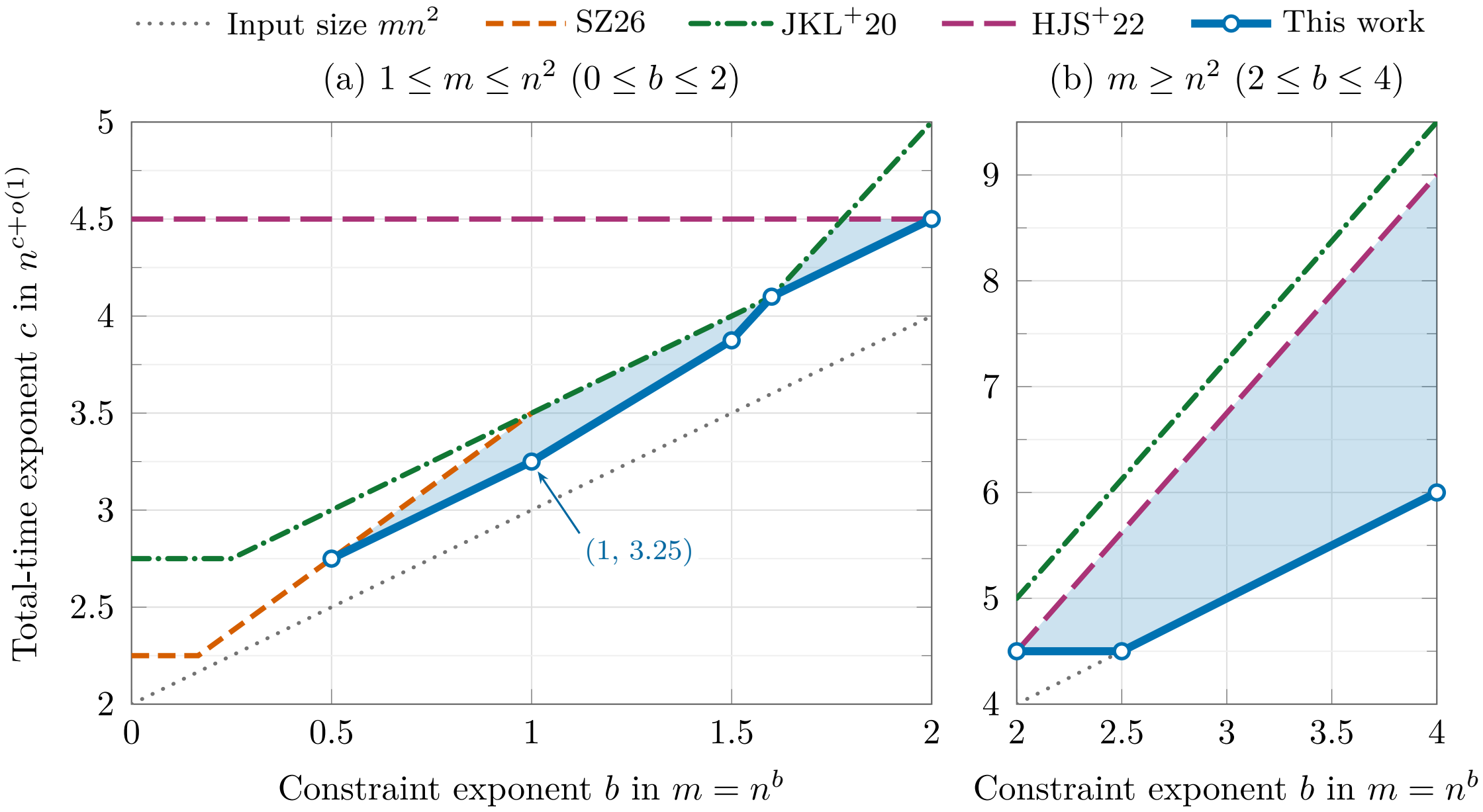
\begin{figure}[p]
\centering
\definecolor{cmpSZ}{HTML}{D55E00}
\definecolor{cmpGreen}{HTML}{117733}
\definecolor{cmpPurple}{HTML}{AA3377}
\definecolor{cmpOurs}{HTML}{0072B2}
\definecolor{cmpGray}{gray}{0.45}
\begin{tikzpicture}
\begin{axis}[
 name=panelA,
 width=0.58\linewidth,
 height=7.4cm,
 xmin=0, xmax=2,
 ymin=2, ymax=5,
 xtick={0,0.5,1,1.5,2},
 xticklabels={$0$,$0.5$,$1$,$1.5$,$2$},
 ytick={2,2.5,3,3.5,4,4.5,5},
 minor ytick={2.25,2.75,3.25,3.75,4.25,4.75},
 xlabel={Constraint exponent $b$ in $m=n^b$},
 ylabel={Total-time exponent $c$ in $n^{c+o(1)}$},
 title={(a) $1\le m\le n^2$ ($0\le b\le 2$)},
 title style={font=\small,yshift=-3pt},
 grid=both,
 major grid style={black!12},
 minor grid style={black!6},
 axis line style={black!60},
 tick style={black!60},
 tick label style={font=\small},
 xticklabel style={yshift=-1pt},
 yticklabel style={xshift=-1pt},
 label style={font=\small},
 legend to name=fig:sdp_runtime_legend,
 legend columns=5,
 legend style={font=\footnotesize,text=black,draw=none,fill=none,inner sep=1pt,
  /tikz/every even column/.append style={column sep=10pt}},
 legend cell align=left,
 legend image code/.code={\draw[mark repeat=2,mark phase=2,#1]
  plot coordinates {(0cm,0cm) (0.4cm,0cm) (0.8cm,0cm)};},
]
\addplot[draw=none,fill=cmpOurs,fill opacity=0.20,forget plot]
 coordinates {(0.5,2.75) (1,3.5) (1.6,4.1) (1.5,3.875) (1,3.25)} -- cycle;
\addplot[draw=none,fill=cmpOurs,fill opacity=0.20,forget plot]
 coordinates {(1.6,4.1) ({16/9},4.5) (2,4.5)} -- cycle;

\addplot[cmpGray,line width=1.1pt,line cap=round,dash pattern=on 0pt off 3.2pt]
 coordinates {(0,2) (2,4)};
\addlegendentry{Input size $mn^2$}

\addplot[cmpSZ,line width=1.5pt,dash pattern=on 5pt off 2.5pt]
 coordinates {(0,2.25) ({1/6},2.25) (1,3.5)};
\addlegendentry{SZ26}
\addplot[cmpGreen,line width=1.5pt,line cap=round,
 dash pattern=on 5pt off 2.6pt on 0pt off 2.6pt]
 coordinates {(0,2.75) (0.25,2.75) (1.6,4.1) (2,5)};
\addlegendentry{JKL$^{+}$20}
\addplot[cmpPurple,line width=1.5pt,dash pattern=on 9pt off 3pt]
 coordinates {(0,4.5) (2,4.5)};
\addlegendentry{HJS$^{+}$22}

\addplot[cmpOurs,line width=2.3pt,mark=*,mark size=2.1pt,
 mark options={solid,fill=white,line width=1pt}]
 coordinates {(0.5,2.75) (1,3.25) (1.5,3.875) (1.6,4.1) (2,4.5)};
\addlegendentry{This work}

\node[font=\scriptsize,color=cmpOurs!90!black,anchor=north west,fill=white,fill opacity=0.9,text opacity=1,inner sep=1.2pt]
 (n134) at (axis cs:1.12,2.88) {$(1,\,3.25)$};
\draw[->,>={Stealth[length=3.5pt]},color=cmpOurs!90!black,line width=0.6pt]
 (n134.north west) -- (axis cs:1.015,3.20);
\end{axis}

\begin{axis}[
 name=panelB,
 at={(panelA.south east)},anchor=south west,
 xshift=0.85cm,
 width=0.35\linewidth,
 height=7.4cm,
 xmin=2, xmax=4,
 ymin=4, ymax=9.5,
 xtick={2,2.5,3,3.5,4},
 xticklabels={$2$,$2.5$,$3$,$3.5$,$4$},
 ytick={4,5,6,7,8,9},
 minor ytick={4.5,5.5,6.5,7.5,8.5,9.5},
 xlabel={Constraint exponent $b$ in $m=n^b$},
 title={(b) $m\ge n^2$ ($2\le b\le 4$)},
 title style={font=\small,yshift=-3pt},
 grid=both,
 major grid style={black!12},
 minor grid style={black!6},
 axis line style={black!60},
 tick style={black!60},
 tick label style={font=\small},
 xticklabel style={yshift=-1pt},
 yticklabel style={xshift=-1pt},
 label style={font=\small},
]
\addplot[draw=none,fill=cmpOurs,fill opacity=0.20,forget plot]
 coordinates {(2,4.5) (4,9) (4,6) (2.5,4.5)} -- cycle;

\addplot[cmpGray,line width=1.1pt,line cap=round,dash pattern=on 0pt off 3.2pt]
 coordinates {(2,4) (4,6)};

\addplot[cmpGreen,line width=1.5pt,line cap=round,
 dash pattern=on 5pt off 2.6pt on 0pt off 2.6pt]
 coordinates {(2,5) (4,9.5)};
\addplot[cmpPurple,line width=1.5pt,dash pattern=on 9pt off 3pt]
 coordinates {(2,4.5) (4,9)};

\addplot[cmpOurs,line width=2.3pt,mark=*,mark size=2.1pt,
 mark options={solid,fill=white,line width=1pt}]
 coordinates {(2,4.5) (2.5,4.5) (4,6)};
\end{axis}

\node[anchor=south,yshift=0.58cm] at ($(panelA.north west)!0.5!(panelB.north east)$)
 {\ref*{fig:sdp_runtime_legend}};
\end{tikzpicture}
\caption{Total runtime exponents as in Table~\ref{tab:sdp_runtime_regimes}. Shaded areas show our improvements over the best previous bound or its continuation.}
\label{fig:sdp_runtime_exponents}
\end{figure}

Table~\ref{tab:sdp_runtime_history} gives the iteration counts and amortized costs, and Table~\ref{tab:sdp_runtime_regimes} and Figure~\ref{fig:sdp_runtime_exponents} compare total runtimes. The analyses in~\cite[Theorem~4.1]{jklps20} and~\cite[Theorem~9.1]{hjstrz22} assume linearly independent constraints. For $m>n(n+1)/2$, we show the continuation of their complexity formulas.

\begin{table}[p]
\centering\small
\setlength{\tabcolsep}{12pt}
\begin{tabular}{@{}lcc@{}}
\toprule
\textbf{Ref.}                                   & \textbf{Iterations} & \textbf{Amortized cost per iteration}     \\ \midrule
\cite{nn92}                                     & $\sqrt n$           & $m^2n^2+mn^\omega+m^\omega$               \\
\cite{lsw15}                                    & $m$                 & $mn^2+m^2+n^\omega$                       \\
\cite{jlsw20}                                   & $m$                 & $mn^2+m^2+n^\omega$                       \\
\cite{jklps20}                                  & $\sqrt n$           & $mn^2+m^\omega+n^\omega$                  \\
\cite{hjstrz22}                                 & $\sqrt n$           & $m^2+n^4+(m^\omega+n^{2\omega})/\sqrt n$  \\
\cite{sz26} ($m\leq n$)                         & $\sqrt m$           & $n^\omega/\sqrt m+mn^2$                   \\ \midrule
Theorem~\ref{thm:intro_rectangular} ($m\leq n^2$) & $\sqrt n$           & $n^{9/4}+mn^{7/4}+n^{3/2}m^{5/4}+m^{9/4}$ \\
Theorem~\ref{thm:intro_large_m} ($m\geq n$)       & $\sqrt n$           & $mn^{3/2}+\min\{m,n^2\}n^2$               \\ \bottomrule
\end{tabular}
\caption{Selected high-accuracy SDP bounds. We use Fact~\ref{fact:rectangular_thresholds} and suppress logarithmic factors and arbitrarily small exponent slack.}
\label{tab:sdp_runtime_history}
\end{table}

Combining Theorems~\ref{thm:intro_rectangular} and~\ref{thm:intro_large_m} with~\cite{sz26} for $m<\sqrt n$, Corollary~\ref{cor:dense_runtime_regimes} gives the best resulting running time for every $m\ge1$ under~\eqref{eq:intro_bounds}:
\begin{align*}
    \begin{cases}
 n^{9/4}+n^2m^{3/2} & 1\le m<\sqrt n,\\
 mn^{9/4} & \sqrt n\le m\le n,\\
 n^2m^{5/4} & n<m\le n^{3/2},\\
 \sqrt n\,m^{9/4} & n^{3/2}<m\le n^{8/5},\\
 mn^{5/2} & n^{8/5}<m<n^2,\\
 mn^2+n^{9/2} & m\ge n^2 .
 \end{cases}
\end{align*}

\begin{table}[p]
\centering\small
\newcommand{\besttime}[1]{{\color{red!85!black}{#1}}}
\setlength{\tabcolsep}{3pt}
\renewcommand{\arraystretch}{1.08}
\begin{tabular*}{\linewidth}{@{\extracolsep{\fill}}l*{8}{c}@{}}
\toprule
$b$ in $m=n^b$ & $1/6$ & $1/2$ & $1$ & $3/2$ & $8/5$ & $2$ & $5/2$ & $4$ \\
\midrule
\cite{nn92} & $35/12$ & $3.5$ & $4.5$ & $5.5$ & $5.7$ & $6.5$ & $7.5$ & $10.5$ \\
\cite{lsw15,jlsw20} & $29/12$ & $3$ & $4$ & $5$ & $5.2$ & $6$ & $7.5$ & $12$ \\
\cite{jklps20} & $2.75$ & $3$ & $3.5$ & $4$ & $\besttime{4.1}$ & $5^{\dagger}$ & $6.125^{\dagger}$ & $9.5^{\dagger}$ \\
\cite{hjstrz22} & $4.5$ & $4.5$ & $4.5$ & $4.5$ & $4.5$ & $4.5^{\dagger}$ & $5.625^{\dagger}$ & $9^{\dagger}$ \\
\cite{sz26} & $\besttime{2.25}$ & $\besttime{2.75}$ & $3.5$ & --- & --- & --- & --- & --- \\
\midrule
Theorem~\ref{thm:intro_rectangular} & $2.75$ & $\besttime{2.75}$ & $\besttime{3.25}$ & $\besttime{3.875}$ & $\besttime{4.1}$ & $5$ & --- & --- \\
Theorem~\ref{thm:intro_large_m} & --- & --- & $3.5$ & $4$ & $\besttime{4.1}$ & $\besttime{4.5}$ & $\besttime{4.5}$ & $\besttime{6}$ \\
\bottomrule
\end{tabular*}
\caption{Total runtime exponents $c$ in $n^{c+o(1)}$ for $m=n^b$. Red marks the smallest applicable exponent in each column. A dash indicates a value outside the stated range. A dagger denotes the continuation of a cost formula beyond the range of linearly independent constraints.}
\label{tab:sdp_runtime_regimes}
\end{table}

\subsubsection*{Sparse SDPs}
In Appendix~\ref{sec:input_sparsity}, we also obtain a faster solver for sparse SDPs with $m=\Theta(n)$ ($m\le n$) whose sparse constraint matrices are given as lists of nonzero entries.

\begin{theorem}[Sparse SDPs; informal version of Theorem~\ref{thm:sparse_sdp_solver}]
\label{thm:intro_sparse}
Suppose that $m=\Theta(n)$ with $m\le n$, that~\eqref{eq:intro_bounds} holds, and that $A_1,\ldots,A_m$ are given as lists of nonzero entries such that the total number of nonzeros is $\operatorname{nnz}({\cal A}):=\sum_{i=1}^m\operatorname{nnz}(A_i)$. For every fixed $\zeta>0$ and accuracy $0<\epsilon\le1$, there is a randomized algorithm that, with high probability, outputs $y\in\R^m$ and an explicit $X\in\mathbb S^n$ satisfying~\eqref{eq:intro_outputs} in time
\[
 \widetilde O(\min\{n^{151/52+\zeta}+n^{87/52+\zeta}\operatorname{nnz}({\cal A})^{8/13}+n^{21/26+\zeta}\operatorname{nnz}({\cal A}),\ n^{313/108+\zeta}+n^{97/108+\zeta}\operatorname{nnz}({\cal A})\}).
\]
\end{theorem}

For $\operatorname{nnz}({\cal A})\le n^2$, Theorem~\ref{thm:intro_sparse} gives a total runtime $\widetilde O(n^{313/108+\zeta})<n^{2.9}$. The leading exponent is $313/108<2.9$, compared with $3.25$ for dense SDPs (Theorem~\ref{thm:intro_square}).

\clearpage

\subsection{Technical overview}
\label{sec:intro_overview}
In this section, we give an overview of the techniques behind Theorem~\ref{thm:intro_square} for $m=\Theta(n)$. We first identify the bottlenecks in a Newton step and then show how the spectrum of the slack matrix allows us to reuse computations across iterations.

For now, suppose that we are given an initial point on the central path and that the Hessian is invertible. The short-step method for the logarithmic barrier takes $\widetilde O(\sqrt n)$ iterations. Each iteration increases the path parameter $t$ by a factor of $1+\Theta(n^{-1/2})$ and takes a Newton step for
\[
    f_t(y)=tb^\top y-\log\det S(y),\qquad S(y)=\sum_{i=1}^m y_iA_i-C.
\]
The constraint matrices enter the Newton step through the \emph{coefficient map} $\A$ and its adjoint $\A^*$, defined by
\[
    \A(h):=\sum_{i=1}^m h_i A_i,\qquad \A^*(Y):=(\langle A_i,Y\rangle)_{i\in[m]}.
\]
Thus $S(y)=\A(y)-C$. Writing $R=S(y)^{-1}$, we can express the gradient $g$ and Hessian $Q$ of $f_t$ as
\[
    g=tb-\A^*R,\qquad Q_{ij}=\tr[A_i R A_j R],\qquad h^\top Q h=\|R^{1/2}\A(h)R^{1/2}\|_F^2.
\]
We call $\R^m$ the \emph{coefficient space} and write $\|h\|_M:=(h^\top M h)^{1/2}$ for $M\succ0$. In particular, $\|h\|_Q$ is the \emph{local norm} of $h$.

\begin{algorithm}[!ht]
\caption{One iteration of a direct implementation with the logarithmic barrier}
\label{alg:overview_direct}
\begin{algorithmic}[1]
\State $S\gets\sum_{i\in[m]}y_iA_i-C$ \Comment{slack, $O(mn^2)=O(n^3)$}
\State $R\gets S^{-1}$ \Comment{inverse, $n^{9/4+o(1)}$}
\State $g\gets tb-\A^*R$ \Comment{trace vector $(\langle A_i,R\rangle)_i$, $O(mn^2)=O(n^3)$}
\State $Q_{ij}\gets\tr[A_iRA_jR]$ for all $i,j\in[m]$ \Comment{Hessian, $n^{25/8+o(1)}$}
\State $y\gets y-Q^{-1}g$ \Comment{Newton update, $n^{9/4+o(1)}$}
\end{algorithmic}
\end{algorithm}

In Algorithm~\ref{alg:overview_direct}, the most expensive step is forming the Hessian. Jiang et al.~\cite{jklps20} maintain an approximate Hessian via low-rank updates in $\widetilde O(n^3)$ amortized time per iteration. Even if we were given the Hessian for free, evaluating the slack $\A(y)-C$ and the trace vector $\A^*R$ directly in Lines~1 and~3 would each take $\Theta(mn^2)=\Theta(n^3)$ time. Over $\widetilde O(\sqrt n)$ iterations, these two evaluations alone account for the $\widetilde O(n^{7/2})$ total time bound at $m=n$.

Our idea is to group $H$ consecutive iterations into an \emph{epoch} and evaluate the slack and the trace vector exactly only at the start of each epoch. In between, we exploit the identity $S(y+h)-S(y)=\A(h)$. Evaluating one entry of $\A(h)$ costs only $O(m)$ time. This suggests estimating the slack update by sampling a small number of its entries. The amortized cost of exact recomputation is $O(n^3/H)$ per iteration. As $H$ increases, this cost decreases, but we use more samples to control the accumulated error. Section~\ref{sec:overview_inv} gives a bound of $\widetilde O(n^2H^3)$ per iteration for the sampled updates. Balancing the two costs gives $H=\Theta(n^{1/4})$. We show that all remaining operations fit within the same amortized bound, giving a total running time of
\begin{equation}\label{eq:overview_target}
    \underbrace{\widetilde O(\sqrt n)}_{\text{iterations}}\qquad \times
    \underbrace{\widetilde O(n^3/H)}_{\text{amortized cost per iteration}}
    =\qquad \widetilde O(n^{13/4}).
\end{equation}

It remains to estimate the gradient and Hessian from the sampled slack. Following the robust IPM analyses of~\cite{cls19,s19,lsz19,blss20,jklps20,hjstrz22,s26_lp_1,s26_lp_2,sz26}, it suffices to update $y\gets y-\frac25 P^{-1}\widehat g$, where an \emph{oracle} returns a \emph{proxy Hessian} $P$ and a \emph{gradient estimate} $\widehat g$ satisfying
\begin{equation}\label{eq:overview_oracle}
    \tfrac12 Q\preceq P\preceq 2Q,\qquad \|\widehat g-g\|_{Q^{-1}}\le 10^{-4}.
\end{equation}
Both derivatives involve products of the constraint matrices with $R$. As $R$ changes from one iteration to the next, which parts of these computations can we reuse?

\begin{figure}
\centering
\providecommand{\textls}[2][0]{#2}
\definecolor{figInk}{HTML}{253A48}
\definecolor{figLine}{HTML}{8A9EAC}
\definecolor{figBlue}{HTML}{155B88}
\definecolor{figTeal}{HTML}{126B64}
\begin{tikzpicture}[x=1pt,y=-1pt,font=\small\sffamily,text=figInk,inner sep=0pt,outer sep=0pt,
  >={Stealth[length=4.6pt,width=4.2pt]},
  panel/.style={rounded corners=5pt,fill=#1!4,draw=#1!20,line width=.5pt},
  head/.style={anchor=base west,font=\scriptsize\sffamily\bfseries,text=#1},
  box/.style={rounded corners=2.5pt,fill=white,draw=figLine,line width=.6pt},
  badge/.style={circle,minimum size=13pt,fill=figBlue,text=white,font=\scriptsize\sffamily\bfseries},
  dsname/.style={text=black},
  flow/.style={->,draw=figBlue,line width=.75pt},
  bus/.style={draw=figTeal,line width=.65pt},
  carry/.style={draw=figInk!60,line width=.65pt,dash pattern=on 2.6pt off 1.8pt}]
\draw[panel=figTeal] (0,0) rectangle (468,70);
\node[head=figTeal] at (10,13) {\textls[60]{AT THE START OF EACH EPOCH}};
\draw[box] (10,22) rectangle (222,60);
\draw[box] (246,22) rectangle (458,60);
\draw[->,draw=figTeal,line width=.75pt] (222.3,41) -- (245.7,41);
\node[anchor=base west] at (20,37.5) {Choose the coordinates};
\node[anchor=base west,font=\footnotesize\sffamily,text=figInk!80] at (20,51) {Exact starting slack and trace vector};
\node[anchor=base east,dsname] at (212,37.5) {$\Dref$ \textnormal{\footnotesize(Sec.~\ref{sec:overview_ref})}};
\node[anchor=base west] at (256,37.5) {Build the entry sampler};
\node[anchor=base west,font=\footnotesize\sffamily,text=figInk!80] at (256,51) {Fresh samples for each estimate};
\node[anchor=base east,dsname] at (448,37.5) {$\Dsamp$ \textnormal{\footnotesize(Sec.~\ref{sec:overview_samp})}};
\draw[panel=figBlue] (0,80) rectangle (468,311);
\node[head=figBlue] at (10,93) {\textls[60]{AT EACH ITERATION}};
\foreach \k/\y/\task/\target/\module in {
  1/125/Update and invert the sampled slack/inv/\Dinv,
  2/165/Form the correction $\D$ and the metric/metric/\Dmet,
  3/205/Reuse and update the head block/tree/\Dhead,
  4/245/Estimate the gradient and Hessian/est/\Dest}{
  \draw[box] (118,\y-13) rectangle (406,\y+13);
  \node[badge] at (118+15,\y) {\k};
  \node[anchor=west] at (118+29,\y) {\task};
  \node[anchor=east,dsname] at (406-9,\y) {$\module$ \textnormal{\footnotesize(Sec.~\ref{sec:overview_\target})}};
}
\foreach \a/\b in {125/165,165/205,205/245} \draw[flow] (262,\a+13) -- (262,\b-13);
\node[rounded corners=2.5pt,fill=white,draw=figBlue,line width=.75pt,outer sep=.375pt,minimum width=144pt,minimum height=26pt] (newton) at (262,285) {Take a Newton step $h$};
\draw[flow] (262,245+13) -- (newton.north);
\draw[bus] (425,70) -- (425,245-6);
\foreach \y in {125,165,205} {\fill[figTeal] (425,\y) circle (1.5pt); \draw[bus,->] (425,\y) -- (406+.3,\y);}
\draw[bus,->,rounded corners=4pt] (425,245-6) -- (425,245) -- (406+.3,245);
\node[anchor=base east,font=\footnotesize\sffamily,text=figTeal] at (425-7,93) {Shared by Steps 1--4};
\node[rounded corners=2.5pt,fill=white,draw=figInk!55,line width=.6pt,dash pattern=on 2.6pt off 1.8pt,
      minimum width=90pt,minimum height=38pt,align=center,font=\footnotesize\sffamily] (upd) at (55,125)
     {\textbf{Next slack update}\\[2pt]$\D(h)$ explicitly\\[.5pt]$+$ sampled residual};
\draw[carry,->] (upd.east) -- (118-.3,125);
\draw[carry,->] (118-.3,165) -- (76,165) -- (76,125+19.3);
\draw[carry,->] (newton.west) -- (34,285) -- (34,125+19.3);
\node[anchor=south,font=\footnotesize] at (97,165-3) {$\D$};
\node[anchor=south,font=\footnotesize] at (97,285-3) {$h$};
\end{tikzpicture}
\caption{One epoch of $H=\Theta(n^{1/4})$ Newton steps (Algorithms~\ref{alg:dense_sdp_solver} and~\ref{alg:derivative_oracle}). The first iteration starts from the exact slack. Each Newton step $h$ changes the slack by $\A(h)$. At the next iteration, we add $\D(h)$ explicitly and estimate the remaining change $\A(h)-\D(h)$ by sampling. Dashed arrows show what is carried to the next iteration.}
\label{fig:overview_modules}
\end{figure}
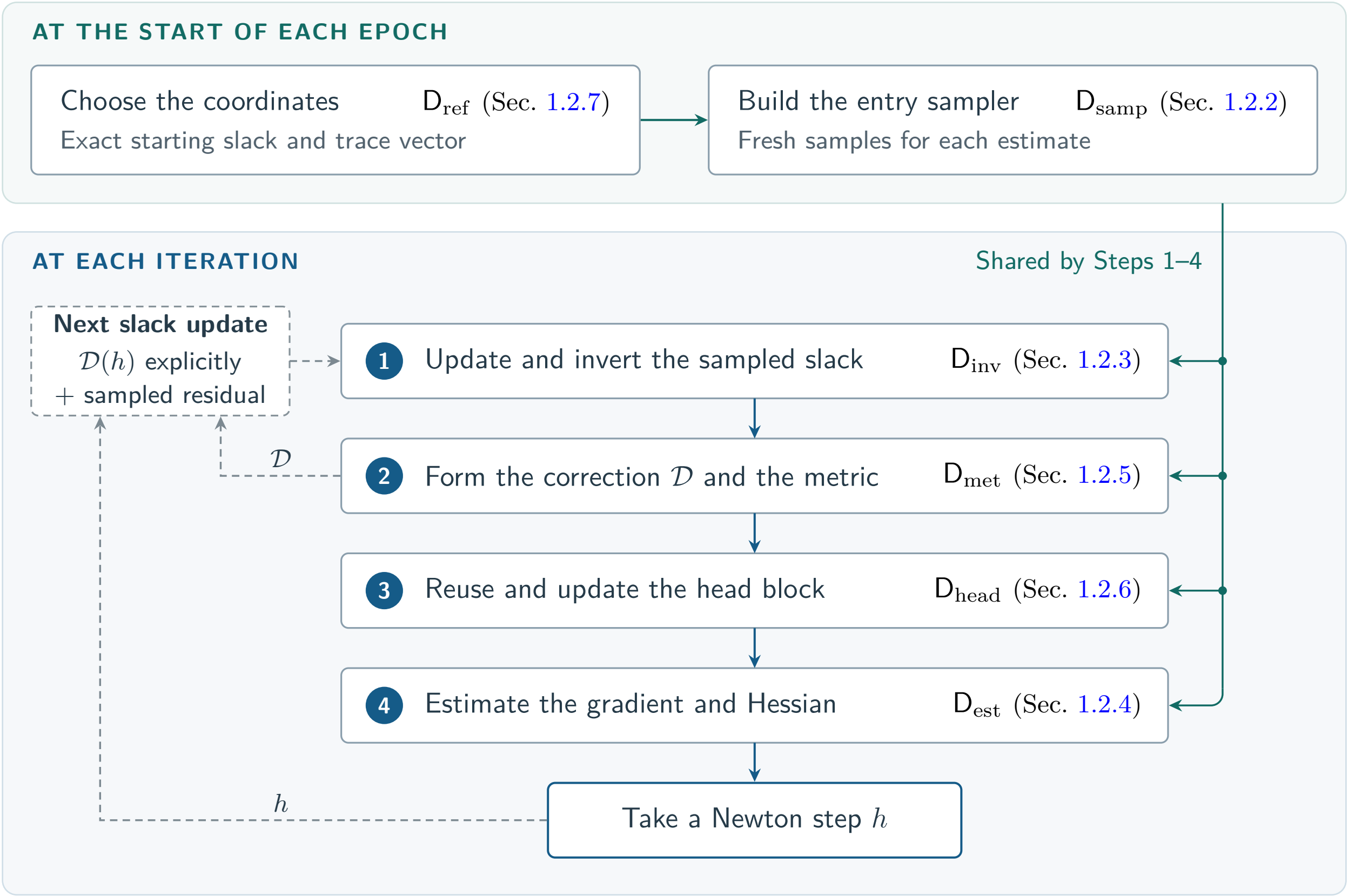

\subsubsection{Exploiting the spectrum of the slack matrix}
\label{sec:overview_direct}
At the start of each epoch, $\Dref$ chooses coordinates in which the starting slack $T$ is close to $I$ and computes $T$, $T^{-1}$ and $\A^*T^{-1}$ exactly (Section~\ref{sec:overview_ref}). For the gradient, we can then reuse $\A^*T^{-1}$ and estimate only the change $\A^*(R-T^{-1})$. The key observation is that the slack can change substantially in only a few directions at any one iteration. Indeed, the path parameter increases by a factor of $1+O(H/\sqrt n)$ over the epoch. By Lemma~\ref{lem:endpoint_comparison}, the eigenvalues $\lambda_1,\ldots,\lambda_n$ of the relative slack $T^{-1/2}ST^{-1/2}$ satisfy
\begin{equation}\label{eq:overview_slack_drift}
    E_T(S):=\sum_{j=1}^n\frac{(\lambda_j-1)^2}{\lambda_j}=O(H^2).
\end{equation}
Each $\lambda_j$ outside a fixed neighborhood of $1$ contributes $\Omega(1)$ to the sum. Since $T\approx I$, at most $O(H^2)=O(\sqrt n)$ eigenvalues of $S$ can be far from $1$. We call the corresponding eigendirections \emph{exceptional}.

The two ends of the spectrum cause different difficulties. Let $u_1,\ldots,u_n$ be an orthonormal eigenbasis of $S$ with eigenvalues $s_1,\ldots,s_n$. In this basis,
\[
    h^\top\A^*R=\sum_{j=1}^n\frac{u_j^\top\A(h)u_j}{s_j},\qquad
    \|h\|_Q^2=\sum_{j,k=1}^n\frac{(u_j^\top\A(h)u_k)^2}{s_js_k}.
\]
For a Newton step $h$, the second sum is $O(1)$ (Lemma~\ref{lem:short_step}). If all $s_j$ were close to $1$, this would give $\|\A(h)\|_F=O(1)$, which suffices to control the variance of our entry samples. To see what can go wrong, consider just the diagonal terms. The second sum gives $|u_j^\top\A(h)u_j|\le s_j\|h\|_Q$, so a large $s_j$ allows a large slack update along $u_j$. For small $s_j$, even a small error in this entry can have a large effect on the first sum.
\begin{center}
\small
\renewcommand{\arraystretch}{1.13}
\begin{tabularx}{\linewidth}{@{}l*{2}{>{\raggedright\arraybackslash}X}@{}}
\toprule
& Large eigenvalues of $S$ & Small eigenvalues of $S$\\
\midrule
Difficulty & A large $\|\A(h)\|_F$ can lead to high sampling variance. & The trace sum amplifies errors in $u_j^\top\A(h)u_j$ by a factor of $1/s_j$.\\
Approach & Compute a low-rank correction explicitly and sample the residual. & Estimate and reuse $u^\top A_i v$ for pairs of exceptional directions $u,v$.\\
Data structures & $\Dmet$, $\Dsamp$, $\Dinv$ & $\Dinv$, $\Dhead$, $\Dest$\\
\bottomrule
\end{tabularx}
\end{center}
To handle large eigenvalues, $\Dmet$ constructs a correction map $\D$ and a metric $M\succ0$ on the coefficient space such that $\|(\A-\D)(h)\|_F\le\|h\|_M\le O(1)\|h\|_Q$ for all $h$. We compute the low-rank correction $\D(h)$ explicitly and use $\Dsamp$ to sample entries of the residual $(\A-\D)(h)$. The data structure $\Dinv$ accumulates these updates in a single \emph{sampled slack} $\widehat S$ and uses its spectrum to identify the exceptional directions.

To see what we can reuse when $S$ has a small eigenvalue, suppose $T=I$ and $R=I+\alpha uu^\top$ for a unit vector $u$ and $\alpha>0$. Then $S$ has eigenvalue $1/(1+\alpha)$ along $u$. Writing $a(u):=(u^\top A_i u)_{i\in[m]}$, we have
\[
    \A^*(R-I)=\alpha a(u),\qquad
    h^\top Qh=\|\A(h)\|_F^2+2\alpha\|\A(h)u\|_2^2+\alpha^2(a(u)^\top h)^2.
\]
The same vector $a(u)$ determines the change in the trace vector and the term quadratic in $\alpha$ in the Hessian. Since $a(u)$ is independent of $\alpha$, we can reuse it as $\alpha$ changes. Even if $u$ varies within a subspace with orthonormal basis $E$, we can reuse the matrices $E^\top A_iE$, since $u^\top A_i u=(E^\top u)^\top(E^\top A_iE)(E^\top u)$. This suggests maintaining an estimate of the map $h\mapsto E^\top\A(h)E$, which we call the \emph{head block}. As new directions arise, we append columns to $E$ and estimate the corresponding rows and columns of the head block.

How long can we reuse the old estimate? In the example above, doubling $\alpha$ doubles the error in $\alpha a(u)$ for a fixed estimate of $a(u)$. Moreover, the gradient guarantee in~\eqref{eq:overview_oracle} is equivalent to $|h^\top(\widehat g-g)|\le 10^{-4}\|h\|_Q$ for every $h$. Thus, halving the local norm of $h$ halves the error we can tolerate in $h^\top\widehat g$. We address both issues by organizing the iterations into a segment tree. The length of an interval bounds how much the eigenvalues of $R$ can grow (Lemma~\ref{lem:endpoint_comparison}) and hence determines how accurately we estimate the head block. Here the metric $M$ serves a second purpose. We measure the estimation error relative to $\|h\|_M$ and compare the metrics at the two endpoints to identify the coefficient directions on which the estimate needs to be recomputed. By batching these recomputations, $\Dhead$ maintains the head block in $\widetilde O(n^3)$ time per epoch. Finally, $\Dest$ uses this estimate together with $\widehat S^{-1}$ to compute both $P$ and $\widehat g$. Figure~\ref{fig:overview_modules} shows how the six data structures work together in one Newton step (Section~\ref{sec:overview_complete}).

\subsubsection{Sampling entries under adaptive queries (\texorpdfstring{$\Dsamp$}{Dsamp})}
\label{sec:overview_samp}

Suppose an iteration takes a step $h\in\R^m$ from a slack $S\in\mathbb S^n$. Forming $\A(h)$ directly costs $\Theta(mn^2)=\Theta(n^3)$ operations, whereas evaluating a single entry costs only $O(m)=O(n)$. Can we approximate $\A(h)$ by sampling a small number of its entries? The difficulty is that the variance of an entry estimator can grow with $\|\A(h)\|_F^2$. A short step only guarantees that $\|h\|_Q=\|S^{-1/2}\A(h)S^{-1/2}\|_F=O(1)$ (Lemma~\ref{lem:short_step}), while $\|\A(h)\|_F$ can be much larger.

To control the variance, $\Dmet$ (Section~\ref{sec:overview_metric}) maintains a linear correction map $\D:\R^m\to\mathbb S^n$ whose residual $\B=\A-\D$ satisfies
\[
    \|\B(h)\|_F\le O(1)\|h\|_Q \qquad\forall h\in\R^m.
\]
We use the stored factors of the correction to compute $\D(h)$ explicitly and sample only the residual $X=\B(h)$. For a short step, this inequality gives a known constant $b_0>0$ such that $\|X\|_F^2\le b_0$.

\paragraph{Sampling without computing the normalizing constant.}
We use length-squared sampling~\cite{fkv04,am07} with a \emph{null outcome} $\varnothing$. For each ordered pair $e=(a,b)\in[n]^2$, let $X_e=X_{ab}$ and define
\[
    \Pr[e]=w_e:=\frac18(\frac{X_e^2}{b_0}+\frac1{n^2}),\qquad
    \Pr[\varnothing]=w_{\varnothing}:=1-\sum_{e\in[n]^2} w_e.
\]
The total probability mass of the pairs is at most $1/4$. A sample from this distribution gives the estimator
\[
    Y:=\begin{cases}
        \dfrac{X_e}{2w_e}(e_ae_b^\top+e_be_a^\top) & \text{if }e=(a,b)\text{ is drawn},\\
        0 & \text{if }\varnothing\text{ is drawn}.
    \end{cases}
\]
Since we sample ordered pairs, $\E[Y\mid\text{past}]=(X+X^\top)/2=X$. The length-squared term gives $X_e^2/w_e\le8b_0$. Applying the AM-GM inequality to both terms gives $|X_e|/w_e\le4n\sqrt{b_0}$.

We adapt the tree sampler and rejection step of~\cite[Algorithm~6 and Lemma~B.3]{bllsssw21} to the residual $X=\A(h)-\D(h)$. The stored sketches of $\A$ are shared by all queries in the epoch, whereas the correction $\D(h)$ can change with each query. We view $\A$ as an $n^2\times m$ matrix and place the ordered pairs at the leaves of a balanced binary tree of depth $L_d=O(\log n)$. Each node corresponds to a set $I\subseteq[n]^2$ of leaves with total mass
\[
    W_I:=\sum_{e\in I}w_e=\frac18(\frac{\|x_I\|_2^2}{b_0}+\frac{|I|}{n^2}),
\]
where $x_I$ is the restriction of $x=\ve(X)$ to $I$. At the start of the epoch, $\Dsamp$ draws a Gaussian matrix $G_I\in\R^{r\times |I|}$ with independent $\mathcal N(0,1/r)$ entries at each node and stores both $G_I$ and $G_I\A_I$, where $\A_I$ consists of the rows of $\A$ indexed by $I$. Given a query with $d=\ve(\D(h))$, we compute $G_Id_I$ once for each node, and then estimate $W_I$ by replacing $\|x_I\|_2^2$ with
\[
    \|G_Ix_I\|_2^2=\|(G_I\A_I)h-G_Id_I\|_2^2.
\]
To sample a leaf, we descend from the root, choosing between the two children of each visited node with probabilities proportional to their estimated masses. With exact masses, these probabilities telescope along the path to $e$, giving proposal probability $w_e/W_{\rm root}\ge4w_e$. This factor of four allows us to use approximate masses. Indeed, let $\delta=1/(100(L_d+1))$. For any fixed query, $r=\widetilde O(1)$ rows suffice to estimate every $W_I$ within a factor of $1\pm\delta$ with high probability. Whenever these estimates are accurate, the proposal probability satisfies
\[
    \pi_e^{\rm path}\ge(\frac{1-\delta}{1+\delta})^{L_d}\frac{w_e}{W_{\rm root}}\ge w_e.
\]

\paragraph{Handling adaptive queries.}
The proposal probabilities depend on the stored sketches. Returning a proposed leaf directly would give the wrong distribution and could make later queries depend on sketch errors. Instead, we keep the path and its probability hidden, compute $w_e$ exactly at the proposed leaf, and accept $e$ with probability $\min\{1,w_e/\pi_e^{\rm path}\}$. On rejection we return $\varnothing$ and keep the rejected leaf hidden.

For every fixed sketch family accurate for the current query, the probability of returning $e$ is exactly $\pi_e^{\rm path}(w_e/\pi_e^{\rm path})=w_e$. Hence the visible output has the prescribed distribution. To see why this suffices for adaptive queries, consider an ideal execution that draws directly from this distribution and never accesses the sketches. Its queries are independent of the sketches. Conditioning on the ideal execution therefore fixes all its queries without changing the law of the sketches. Lemma~\ref{lem:adaptive_entry_sampling} couples the two executions so that their visible histories agree until the first ideal query for which the sketches are inaccurate. Thus one union bound over queries suffices, regardless of the number of samples per query.

\paragraph{Running time and applications of the sampler.} Building the tree sketches costs $\widetilde O(mn^2)=\widetilde O(n^3)$ per epoch. For each query $d$, computing all $G_Id_I$ costs $\widetilde O(n^2)$. Each sample visits $O(\log n)$ nodes and costs $\widetilde O(n)$, including the exact evaluation at the proposed leaf.

We also use $\Dsamp$ to estimate matrix products and Gram matrices. In both applications, let $\B=\A-\D$ be the current residual, let $M\succ0$ satisfy $\B^*\B\preceq O(1)M$, and fix $0<\eta\le1$. We identify linear maps with their matrices in vectorized coordinates. Both guarantees below hold with high probability.
\begin{itemize}
    \item \emph{Randomized matrix multiplication~\cite{dkm06} (Lemma~\ref{lem:sampled_product}).} Let $\mathcal W$ be a fixed linear map on $n\times n$ matrices with polynomial output dimension. Suppose we can evaluate the columns of $\mathcal W$ and sample them in proportion to their squared norms. To estimate $\mathcal W\A$, we first estimate $\mathcal W\B$ via sampling, then add $\mathcal W\D$ exactly. The resulting estimate satisfies
    \[
        \|(\widehat{\mathcal W\A}-\mathcal W\A)(h)\|_F\le\eta\|h\|_M\qquad\forall h\in\R^m
    \]
    using
    \begin{equation}\label{eq:overview_product_samples}
        \widetilde O(\frac{m\max\{1,\|\mathcal W\|_{\op}^2\}+\|\mathcal W\|_F^2}{\eta^2})
    \end{equation}
    samples.
    \item \emph{Spectral approximation via row sampling~\cite{ss11,cllmps15} (Corollary~\ref{cor:sampled_gram_matrix}).} $\Dsamp$ computes a symmetric matrix $\widehat G$ satisfying
    \begin{align*}
        \B^*\B-\eta M \preceq \widehat G \preceq \B^*\B+\eta M
    \end{align*}
    using $\widetilde O(m/\eta^2)=\widetilde O(n/\eta^2)$ samples.
\end{itemize}

\subsubsection{Maintaining a single sampled slack and its inverse (\texorpdfstring{$\Dinv$}{Dinv})}
\label{sec:overview_inv}

At the start of each epoch, $\Dinv$ initializes the \emph{sampled slack} to $\widehat S_0=T$. Let $h_i$ be the Newton step from iteration $i$ to iteration $i+1$ within the same epoch. The exact slack changes by $\A(h_i)=\D_i(h_i)+\B_i(h_i)$. Using $\Dsamp$, we draw $s$ fresh copies $Y_{i,1},\ldots,Y_{i,s}$ of the entry estimator in Section~\ref{sec:overview_samp} for $X=\B_i(h_i)$ and update
\[
    \widehat S_{i+1}=\widehat S_i
    +\underbrace{\D_i(h_i)}_{\text{computed explicitly}}
    +\underbrace{\frac1s\sum_{j=1}^s Y_{i,j}}_{\text{sampled residual}}.
\]

Earlier SDP algorithms~\cite{jklps20,hjstrz22} compute the exact slack $S$ in each iteration and maintain a spectral approximation of $S$ via low-rank updates to accelerate Hessian maintenance. In our setting, however, even forming $S$ directly takes $O(mn^2)=O(n^3)$ time, exceeding our per-iteration budget of $\widetilde O(n^{11/4})$, whereas we can invert an explicit $n\times n$ matrix in $n^{9/4+o(1)}$ time. We therefore accumulate the updates in a single matrix $\widehat S$ and recompute $\widehat R=\widehat S^{-1}$ from scratch in each iteration. The main challenge is to determine how many samples $s$ suffice to ensure that $\widehat S$ spectrally approximates $S$ and that $\|\A^*(\widehat R-R)\|_{Q^{-1}}$ is sufficiently small for~\eqref{eq:overview_oracle}.

We first derive the drift bound~\eqref{eq:overview_slack_drift} using the slow movement of the slack along the central path, as exploited in~\cite{jklps20,hjstrz22}. Let $K:=H^2$. Writing the sum in~\eqref{eq:overview_slack_drift} in terms of traces gives
\[
    E_T(S)=\tr[T^{-1}S+S^{-1}T-2I].
\]
First suppose that $T$ and $S$ are the slacks at two exact centers $y_t$ and $y_{\theta t}$, respectively, for some $\theta\ge1$. By the stationarity conditions, $\A^*(S^{-1})=\theta\A^*(T^{-1})$. Taking the inner product with $y_{\theta t}-y_t$ and using $\A(y_{\theta t}-y_t)=S-T$, we obtain
\[
    n-\tr[S^{-1}T]=\theta(\tr[T^{-1}S]-n).
\]
Writing $a=\tr[T^{-1}S]$ and $d=\tr[S^{-1}T]$, we have $d=n+\theta(n-a)$. By Cauchy--Schwarz, $ad\ge n^2$, which implies $(n-a)(\theta a-n)\ge0$ and hence $n/\theta\le a\le n$. Consequently,
\[
    E_T(S)=a+d-2n=(\theta-1)(n-a)\le\frac{n(\theta-1)^2}{\theta}.
\]
Since each iteration increases the path parameter by a factor of $1+O(1/\sqrt n)$, over $H$ iterations we have $\theta-1=O(H/\sqrt n)$, giving $E_T(S)=O(H^2)$. Lemma~\ref{lem:endpoint_comparison} extends this bound to the case where both endpoints have small Newton decrements.

\paragraph{Controlling the gradient error.}
Let $\Xi:=\widehat S-S$ denote the accumulated sampling error. Since each sampled update is conditionally unbiased, $\Xi$ is a sum of martingale differences. A natural approach is to apply matrix concentration to bound $\|\Xi\|_{\op}$. However, even a small operator-norm error can result in a Frobenius-norm error larger by a factor of $\sqrt n$, which would be too large for the gradient guarantee in~\eqref{eq:overview_oracle}. The key observation is that the gradient error depends only on the projection of the normalized inverse error onto an $m$-dimensional subspace. Two additional difficulties arise because matrix inversion is nonlinear and the current slack $S$ depends adaptively on earlier samples. We address these difficulties in two steps (Lemma~\ref{lem:sampled_slack_inverse}).

\begin{enumerate}
    \item \emph{Concentration at fixed centers.} Conditioning on the history at the start of the epoch fixes the slack $S_*$ at the exact center  corresponding to each scheduled path parameter. Let $R_*=S_*^{-1}$ and let $Q_*$ denote the Hessian at this center. Define the linear map $\Phi:\mathbb S^n\to\R^m$ by
    \[
        \Phi(Y):=Q_*^{-1/2}\A^*(R_*^{1/2}YR_*^{1/2}).
    \]
    We use the exact centers and the maps $\Phi$ only in the analysis. By the definition of $Q_*$, the rows of $\Phi$ are orthonormal in the Frobenius inner product. Measuring the gradient error in the dual local norm at the exact center gives
    \begin{align}\label{eq:tech_ov_grad_error_to_phi}
        \|\A^*(\widehat R-R)\|_{Q_*^{-1}}=\|\Phi(S_*^{1/2}(\widehat R-R)S_*^{1/2})\|_2.
    \end{align}
    Hence, it suffices to control the projection of the normalized inverse error onto the row space of $\Phi$. To understand how the sampling error $\Xi$ affects this projection, consider first the relative sampling error $E_*:=R_*^{1/2}\Xi R_*^{1/2}$ at the exact center. A difficulty in applying matrix concentration directly to $E_*$ is that $\|R_*^{1/2}\|_{\op}$ can be as large as $O(\sqrt K)$. Recall, however, that at the start of the epoch, $T\approx I$, so $T^{-1/2}$ has bounded operator norm. Moreover, by Lemma~\ref{lem:square_root_comparison} and~\eqref{eq:overview_slack_drift}, the change in the inverse square root satisfies
    \[
        \|R_*^{1/2}-T^{-1/2}\|_F^2\le 2E_T(S_*)=O(K).
    \]
    This motivates decomposing the relative sampling error into the contribution from the starting inverse square root and the contribution from its subsequent change. Specifically, writing $D_*:=R_*^{1/2}-T^{-1/2}$, we have
    \[
        E_*=Z_*+J_*,\qquad Z_*:=T^{-1/2}\Xi T^{-1/2},\qquad
        J_*:=D_*\Xi R_*^{1/2}+T^{-1/2}\Xi D_*.
    \]
    The advantage of this decomposition is that we can exploit the bounded operator norm of $T^{-1/2}$ when analyzing $Z_*$ and the small Frobenius norm of $D_*$ when analyzing $J_*$. Indeed, for any fixed matrices $U,V$, the covariance bound in~\eqref{eq:sample_increment_bounds} implies
    \[
        \E[\|U\Xi V\|_F^2]\le O(\frac Hs\|U\|_F^2\|V\|_F^2).
    \]
    Since $\|T^{-1/2}\|_F^2,\|R_*^{1/2}\|_F^2=O(n)$ and $\|D_*\|_F^2=O(K)$, we obtain
    \[
        \E[\|Z_*\|_F^2]\le O(n^2H/s),\qquad
        \E[\|J_*\|_F^2]\le O(nKH/s).
    \]
    Thus, with $s=\widetilde O(nKH)$ samples per iteration, we can afford to control $J_*$ directly in Frobenius norm. For $Z_*$, we instead use the bounded operator norm of $T^{-1/2}$ and the fact that $\Phi$ has only $m$ orthonormal rows to control $\|Z_*\|_{\op}$ and $\|\Phi(Z_*)\|_2$, respectively. More precisely, for any small $\gamma>0$, taking $s=\widetilde O(nKH)$ and by the matrix and vector Freedman inequalities~\cite{tropp11}, with high probability, we have for every iteration of the epoch,
    \[
        \|Z_*\|_{\op}=O(\gamma/\sqrt K),\qquad
        \|J_*\|_F\le\gamma,\qquad
        \|\Phi(Z_*)\|_2\le\gamma.
    \]

    \item \emph{Transferring the bounds to the adaptive iterate.} Write the current slack as $S=S_*^{1/2}(I+X_0)S_*^{1/2}$, where centrality ensures $\|X_0\|_F\le1/18$. Let $W:=(I+X_0)^{-1}$ and $\widehat W:=(I+X_0+E_*)^{-1}$. Since $\|E_*\|_{\op}=O(\gamma)$, both matrices have bounded operator norm. The normalized inverse error in~\eqref{eq:tech_ov_grad_error_to_phi} is
    \[
        \Gamma:=S_*^{1/2}(\widehat R-R)S_*^{1/2}
        =\widehat W-W=-\widehat W E_*W.
    \]
    We show that $\Gamma$ is close to $-Z_*$ in Frobenius norm. Indeed, substituting $E_*=Z_*+J_*$ gives
    \[
        \Gamma+Z_*=(I-\widehat W)Z_*+\widehat W Z_*(I-W)-\widehat W J_*W.
    \]
    Using $I-\widehat W=\widehat W(X_0+E_*)$, $I-W=X_0W$, and $\|E_*\|_F\le\sqrt n\,\|Z_*\|_{\op}+\|J_*\|_F$, we have
    \begin{align*}
        \|\Gamma+Z_*\|_F \le &~ O((\|X_0\|_F+\|E_*\|_F)\|Z_*\|_{\op}+ \|Z_*\|_{\op}\|X_0\|_F+\|J_*\|_F)\\
        =&~ O(\gamma+\gamma^2\sqrt n/K)=O(\gamma),
    \end{align*}
    where the last equality follows from $K=H^2\asymp\sqrt n$. Crucially, this bound holds uniformly over all $\|X_0\|_F\le1/18$, and hence applies to the adaptively chosen iterate. Since $Q$ is close to $Q_*$ by centrality, we conclude that
    \begin{align*}
        \|\A^*(\widehat R-R)\|_{Q^{-1}}\le O(\|\Phi(\Gamma)\|_2)\le O(\|\Phi(Z_*)\|_2+\|\Gamma+Z_*\|_F)
        =O(\gamma).
    \end{align*}
\end{enumerate}

\paragraph{A low-rank approximation to the inverse square root.}
For the subsequent gradient and Hessian estimation, we also need a structured approximation to the inverse square root of the slack. Recall from~\eqref{eq:overview_slack_drift} that only $O(K)$ eigenvalues of $S$ can deviate substantially from $1$. Accordingly, $\Dinv$ computes the spectral decomposition of $\widehat S$ and applies the inverse square root to the eigenvalues that deviate substantially from $1$, setting the remaining eigenvalues of the local factor to $1$. This gives a symmetric positive definite \emph{local factor}
\[
    L=I+UV^\top=I+VU^\top,\qquad (1-a)R\preceq L^2\preceq(1+a)R,
\]
where $a>0$ is a small fixed constant, $U$ has orthonormal columns, and $\range(V)\subseteq\range(U)$. Moreover, Lemma~\ref{lem:local_coordinate_change} gives
\[
    \rank (U)+\|V\|_F^2=O(K).
\]
The low-rank structure of $L-I$ will allow us to reduce the subsequent gradient and Hessian estimation to computations involving much smaller matrices.

\paragraph{Running time.}
Each iteration uses $s=\widetilde O(nKH)$ samples at $\widetilde O(n)$ time per sample from $\Dsamp$. Thus, updating the sampled slack takes $\widetilde O(n^2KH)=\widetilde O(n^2H^3)$ time, dominating the cost of inversion and diagonalization. Balancing this cost against the amortized cost of exact recomputation gives
\[
    \underbrace{n^3/H}_{\text{exact recomputation per iteration}}
    \asymp
    \underbrace{n^2H^3}_{\text{sampled update per iteration}}
    \asymp \qquad n^{11/4}
\]
for $H\asymp n^{1/4}$. This explains our choice of the epoch length in~\eqref{eq:overview_target}.

\subsubsection{Estimating the gradient and Hessian from one head block (\texorpdfstring{$\Dest$}{Dest})}
\label{sec:overview_est}

Even with $\widehat R$ and the local factor $L$ in hand, computing $\A^*\widehat R$ directly takes $\Theta(n^3)$ operations, and forming the Hessian $Q$ takes $O(n^{25/8})$ operations. Recall that $L=I+UV^\top=I+VU^\top$, where $U,V\in\R^{n\times r}$ and $r+\|V\|_F^2=O(K)$. Our key observation is that we can estimate both quantities using the same matrix product
\[
    \J(h):=V^\top\A(h)V.
\]
The Hessian estimate uses the map $\J$, and the gradient estimate uses its adjoint $\J^*$.

In~\cite[Section~10]{sz26}, we used the same sketched factors to estimate the gradient and a proxy Hessian. Here the rank-one example in Section~\ref{sec:overview_direct} suggests separating the current weights $V$ from the quantity we reuse. Choose $E\in\R^{n\times d}$ with orthonormal columns such that $\range(U)\subseteq\range(E)$. We write
\[
    \mathcal F_E(h):=E^\top\A(h)E=\sum_{i=1}^m h_i E^\top A_iE\in\mathbb S^d
\]
for the \emph{head block}. Since $\range(V)\subseteq\range(U)\subseteq\range(E)$, we have $EE^\top V=V$. Thus,
\[
    \J(h)=(E^\top V)^\top\mathcal F_E(h)(E^\top V).
\]
For fixed $E$, the head block is independent of $V$. Using the estimate $\widehat{\F}_E$ maintained by $\Dhead$, we compute $\widehat\J(e_j):=(E^\top V)^\top\widehat{\F}_E(e_j)(E^\top V)$ for each $j\in[m]$. The same $m$ matrices determine both the map and its adjoint,
\[
    \underbrace{\widehat\J(h)=\sum\nolimits_{j=1}^m h_j\,\widehat\J(e_j)}_{\text{proxy Hessian}},
    \qquad
    \underbrace{\widehat\J^*(Z)=(\langle\widehat\J(e_j),Z\rangle)_{j\in[m]}\vphantom{\sum\nolimits_{j=1}^m}}_{\text{gradient estimate}}.
\]
In particular, applying the adjoint requires no further samples.

\paragraph{Proxy Hessian.}
Let $\mathcal L(h):=L\A(h)L$. Applying $(1-a)R\preceq L^2\preceq(1+a)R$ to both factors of $R$ in the Hessian quadratic form gives
\[
    (1-a)^2\|h\|_Q^2\le\|\mathcal L(h)\|_F^2\le(1+a)^2\|h\|_Q^2.
\]
Thus it suffices to approximate the Gram matrix $\mathcal L^*\mathcal L$ of the linear map $\mathcal L:\R^m\to\mathbb S^n$. Expanding $L$ on both sides of $\A(h)$ gives
\begin{equation}\label{eq:overview_feature}
    \mathcal L(h)=\A(h)+U\mathcal V(h)+\mathcal V(h)^\top U^\top+U\J(h)U^\top,
\end{equation}
where $\mathcal V(h):=V^\top\A(h)\in\R^{r\times n}$.

To estimate $\mathcal V$, we apply randomized matrix multiplication~\eqref{eq:overview_product_samples} with $\mathcal W(X)=V^\top X$, so $\mathcal V=\mathcal W\A$. The residual $\B$ and metric $M$ supplied by $\Dmet$ satisfy $\B^*\B\preceq M\preceq O(1)Q$. Since $\mathcal W$ applies $V^\top$ separately to each of the $n$ columns of $X$, we have
\[
    \|\mathcal W\|_{\op}^2=\|V\|_{\op}^2=O(K),\qquad
    \|\mathcal W\|_F^2=n\|V\|_F^2=O(nK).
\]
Thus, for any sufficiently small constant $\eta>0$, $\widetilde O(nK)$ samples suffice to obtain an estimate $\widehat{\mathcal V}$ satisfying, with high probability,
\[
    \|(\widehat{\mathcal V}-\mathcal V)(h)\|_F
    \le\eta\|h\|_M\le O(\eta)\|h\|_Q
    \qquad\forall h\in\R^m.
\]

By Lemma~\ref{lem:weighted_block_error}, we can choose the accuracy of $\Dhead$ so that its symmetric estimate $\widehat\J$ satisfies, for a sufficiently small fixed $\eta_0>0$,
\begin{align}\label{eq:overview_head_nuclear_error}
    \|(\widehat\J-\J)(h)\|_*\le\eta_0\|h\|_Q\qquad \forall h\in\R^m,
\end{align}
where $\|\cdot\|_*$ denotes the nuclear norm, the sum of the singular values. We obtain $\widehat{\mathcal L}$ by substituting $\widehat{\mathcal V}$ and $\widehat\J$ into~\eqref{eq:overview_feature}. Since $U$ has orthonormal columns and $\|\cdot\|_F\le\|\cdot\|_*$,
\[
    \|(\widehat{\mathcal L}-\mathcal L)(h)\|_F
    \le 2\|(\widehat{\mathcal V}-\mathcal V)(h)\|_F+\|(\widehat\J-\J)(h)\|_*.
\]
Choosing the accuracies sufficiently small gives $0.98\|h\|_Q\le\|\widehat{\mathcal L}(h)\|_F\le1.02\|h\|_Q$. Moreover,
\[
    \widehat{\mathcal L}(h)-\A(h)=UZ(h)^\top+Z(h)U^\top,\qquad
    Z(h):=\widehat{\mathcal V}(h)^\top+\tfrac12 U\widehat\J(h).
\]
Thus $\A-\widehat{\mathcal L}$ serves as a temporary correction of rank at most $2r$ for each $h$. Let $P^-$ denote the proxy Hessian computed at the previous iteration. Since each Newton step changes the Hessian by only a small multiplicative factor, the approximation guarantee at the previous iteration implies $Q/3\preceq P^-\preceq3Q$ at the current iteration. Thus, we have $\widehat{\mathcal L}^*\widehat{\mathcal L}\preceq(1.02)^2Q\preceq4P^-$. By Corollary~\ref{cor:sampled_gram_matrix}, $\widetilde O(n)$ fresh samples suffice to estimate this Gram matrix to additive error $\pm P^-/20$. The resulting proxy $P$ satisfies
\[
    (0.98)^2Q-\tfrac1{20}P^-\preceq P\preceq(1.02)^2Q+\tfrac1{20}P^-.
\]
In particular, $Q/2\preceq P\preceq2Q$, so the approximation factors do not accumulate across iterations.

\paragraph{Gradient estimate.}
We computed $\A^*T^{-1}$ exactly at the start of the epoch. Following the idea of variance reduction~\cite{jz13}, we only estimate the change $\A^*(\widehat R-T^{-1})$. However, the increment $\widehat R-T^{-1}$ may have large operator norm. To overcome this difficulty, we normalize it on both sides by $(I+L)^{-1}$ and define
\[
    Z_{\rm c}:=(I+L)^{-1}(\widehat R-T^{-1})(I+L)^{-1}.
\]
The key property of this normalization is that $\|Z_{\rm c}\|_{\op}=O(1)$ and $\|Z_{\rm c}\|_F^2=O(K)$ (Lemma~\ref{lem:bounded_test_matrix}). Substituting $I+L=2I+VU^\top=2I+UV^\top$ into $(I+L)Z_{\rm c}(I+L)$ gives
\[
    \widehat R-T^{-1}=Y+VZ_UV^\top,\qquad Y:=4Z_{\rm c}+2((L-I)Z_{\rm c}+Z_{\rm c}(L-I)),\qquad Z_U := U^\top Z_{\rm c} U.
\]
Since $\langle A_i,VZ_UV^\top\rangle=\langle V^\top A_iV,Z_U\rangle$ for every $i\in[m]$, we get that
\[
    \A^*\widehat R=\A^*T^{-1}+\A^*Y+\J^*(Z_U).
\]

To estimate $\A^*Y$, we again use randomized matrix multiplication~\eqref{eq:overview_product_samples}, this time with $\mathcal W(X)=\langle Y,X\rangle$. Then $\mathcal W\A=(\A^*Y)^\top$. Since $\mathcal W$ is a single row in vectorized coordinates,
\[
    \|\mathcal W\|_{\op}^2=\|\mathcal W\|_F^2=\|Y\|_F^2=O(K),
\]
where the last bound follows from the bounds on $Z_{\rm c}$ and $\|L-I\|_F^2=\|V\|_F^2=O(K)$. Thus, for any sufficiently small constant $\eta>0$, $\widetilde O(nK)$ fresh samples suffice to obtain an estimate $\widehat v$ of $\A^*Y$ satisfying, with high probability,
\[
    \|\widehat v-\A^*Y\|_{Q^{-1}}
    \le O(1)\|\widehat v-\A^*Y\|_{M^{-1}}
    \le O(\eta).
\]

It remains to estimate $\J^*(Z_U)$. Recall that we have already computed an estimate $\widehat\J$ of $\J$ when constructing the proxy Hessian. A natural idea is to reuse this estimate and approximate $\J^*(Z_U)$ by $\widehat\J^*(Z_U)$. The corresponding error satisfies
\[
    \|(\widehat\J-\J)^*(Z_U)\|_{Q^{-1}}
    =\sup_{\|h\|_Q\le1}|\langle(\widehat\J-\J)(h),Z_U\rangle|.
\]
Here, a Frobenius-norm error guarantee for $\widehat\J$ alone would incur a factor of $\|Z_U\|_F$, which can be as large as $O(\sqrt K)$. However, since $U$ has orthonormal columns, we have $\|Z_U\|_{\op}\le\|Z_{\rm c}\|_{\op}=O(1)$. This is precisely why we require a nuclear-norm error guarantee for $\widehat\J$ in~\eqref{eq:overview_head_nuclear_error}. Indeed, by duality between the nuclear and operator norms,
\[
    |\langle(\widehat\J-\J)(h),Z_U\rangle|
    \le\|(\widehat\J-\J)(h)\|_*\,\|Z_U\|_{\op}
    \le O(\eta_0)\|h\|_Q.
\]
Thus, $\|(\widehat\J-\J)^*(Z_U)\|_{Q^{-1}}\le O(\eta_0)$. Importantly, this bound holds simultaneously for all $Z_U$ of bounded operator norm, even when $Z_U$ depends adaptively on the samples used to construct $\widehat\J$.

Putting everything together, we return the gradient estimate
\[
    \widehat g:=tb-\A^*T^{-1}-\widehat v-\widehat\J^*(Z_U).
\]
Since $g=tb-\A^*R$, the triangle inequality gives
\[
    \|\widehat g-g\|_{Q^{-1}}
    \le\|\A^*(\widehat R-R)\|_{Q^{-1}}
    +\|\widehat v-\A^*Y\|_{Q^{-1}}
    +\|(\widehat\J-\J)^*(Z_U)\|_{Q^{-1}}.
\]
The first term is controlled by Lemma~\ref{lem:sampled_slack_inverse}, and the last two terms are bounded by $O(\eta)$ and $O(\eta_0)$. Choosing the estimation accuracies sufficiently small gives the gradient guarantee in~\eqref{eq:overview_oracle}.

\paragraph{Running time.}
Given $\widehat\J$, computing $\widehat{\mathcal V}$, $P$, and $\widehat v$ takes $\widetilde O(n^2K^{3/2})=\widetilde O(n^{11/4})$ time per iteration (Section~\ref{sec:costs_outside_tree}), matching our target running time in~\eqref{eq:overview_target}. The remaining bottleneck is computing $\widehat\J$. To see the difficulty, consider estimating the head block $\mathcal F_E$ from scratch at every iteration using~\eqref{eq:overview_product_samples}. Writing $\Delta:=\widehat{\mathcal F}_E-\mathcal F_E$, we have
\[
    \|(\widehat\J-\J)(h)\|_*
    =\|(E^\top V)^\top\Delta(h)(E^\top V)\|_*
    \le\|E^\top V\|_F^2\|\Delta(h)\|_{\op}
    \le\|V\|_F^2\|\Delta(h)\|_F.
\]
Since $\|V\|_F^2=O(K)$ and $M\preceq O(1)Q$, to obtain the desired nuclear-norm guarantee for $\widehat\J$, it suffices to ensure
\[
    \|\Delta(h)\|_F\le\frac{c\eta_0}{K}\|h\|_M
    \qquad\forall h\in\R^m,
\]
for a sufficiently small absolute constant $c>0$. Since $E$ has orthonormal columns, the matrix of $\mathcal W(X)=E^\top X E$ has $d^2$ orthonormal rows. Thus, $\|\mathcal W\|_{\op}\le1$ and $\|\mathcal W\|_F^2=d^2$. Even if we take $E=U$ so that $d=r=O(K)$, \eqref{eq:overview_product_samples} gives a bound of $\widetilde O((m+d^2)K^2)=\widetilde O(n^2)$ samples. Since each sampled coefficient row has $m=\Theta(n)$ entries, this gives a running time bound of $\widetilde O(n^3)$ per iteration merely for reading the sampled rows, exceeding our target of $\widetilde O(n^{11/4})$.

To overcome this bottleneck, we reuse the estimates of the head block across iterations and recompute only those parts whose errors may have become too large. The next two subsections explain how $\Dmet$ identifies the coefficient directions that require recomputation and how $\Dhead$ amortizes the cost of these recomputations using a segment tree.

\subsubsection{Maintaining a bounded residual and a decreasing metric (\texorpdfstring{$\Dmet$}{Dmet})}
\label{sec:overview_metric}

At iteration $i$, $\Dmet$ supplies a correction $\D_i$ and a metric $M_i$ such that the residual $\B_i:=\A-\D_i$ satisfies
\[
    \|\B_i(h)\|_F\le\|h\|_{M_i}\le O(1)\|h\|_{Q_i}\qquad\forall h\in\R^m.
\]
While this guarantee suffices for sampling at a single iteration, reusing head block estimates across iterations requires an additional property. More specifically, suppose an estimate computed at iteration $i$ has error at most $\eta\|h\|_{M_i}$ for all $h\in\R^m$. At a later iteration $j>i$, this error may be too large along those $h$ for which $\|h\|_{M_j}\ll \|h\|_{M_i}$. How can we bound the number of such directions?

Our key idea is to construct an \emph{ideal metric} $M_i^\circ$ that decreases monotonically in the positive semidefinite order throughout the epoch, i.e., $M_{i+1}^\circ\preceq M_i^\circ$. Although the computed approximations $M_i$ need not satisfy this monotonicity property, we can use the decrease in $\log\det M_i^\circ$ to bound the number of coefficient directions that require recomputation.

\paragraph{Constructing a decreasing metric.}
Recall that large eigenvalues of $S_i$ can make $\|\A(h)\|_F$ much larger than $\|h\|_{Q_i}$. To obtain a bounded residual, we project out the corresponding eigendirections on both sides of $\A(h)$. To ensure monotonicity, once we project out a direction, we continue to project it out for the remainder of the epoch.

Initially, we set $W_0$ to be empty and $\Pi_0=I$, since $\widehat S_0=T\approx I$. At each iteration $i>0$, we diagonalize $\Pi_{i-1}\widehat S_i\Pi_{i-1}$ and let $W_{\rm new}$ consist of the orthonormal eigenvectors with eigenvalues greater than $2$. We then update
\[
    W_i:=\begin{pmatrix}W_{i-1}&W_{\rm new}\end{pmatrix},
    \qquad \Pi_i:=I-W_iW_i^\top.
\]
Thus, $W_i$ contains all directions projected out since the beginning of the epoch, while $\Pi_i$ projects onto the remaining subspace. By our choice of the eigenvalue threshold and the accuracy of $\widehat S_i$, we have
\[
    w^\top S_iw>1.8\qquad\text{for every column }w\text{ of }W_{\rm new},
    \qquad \Pi_i S_i\Pi_i\preceq3\Pi_i.
\]

We define the \emph{ideal residual} $\G_i(h):=\Pi_i\A(h)\Pi_i$. This residual has two useful properties.
\begin{itemize}
    \item \emph{Boundedness.} Since $\Pi_i S_i\Pi_i\preceq3\Pi_i$, we have
    \begin{align}\label{eq:overview_ideal_residual_bound}
        \|\G_i(h)\|_F
        \le\|\Pi_i S_i^{1/2}\|_{\op}^2\|S_i^{-1/2}\A(h)S_i^{-1/2}\|_F
        \le3\|h\|_{Q_i}.
    \end{align}
    \item \emph{Monotonicity.} Since we only project out additional directions as the algorithm proceeds, $\Pi_{i+1}\Pi_i=\Pi_{i+1}$. Thus,
    \[
        \|\G_{i+1}(h)\|_F
        =\|\Pi_{i+1}\G_i(h)\Pi_{i+1}\|_F
        \le\|\G_i(h)\|_F.
    \]
\end{itemize}
Thus, the Gram matrices satisfy $\G_i^*\G_i\preceq 9Q_i$ and decrease monotonically in the L\"owner order. To ensure positive \emph{definiteness}, we add the same regularization at every iteration and define
\[
    M_i^\circ:=\G_i^*\G_i+K^{-2}P_0,
\]
where $P_0\asymp Q_0$ is the proxy Hessian at the start of the epoch. This choice preserves monotonicity and ensures
\[
    K^{-2}P_0\preceq M_i^\circ\preceq O(1)P_0,
    \qquad M_i^\circ\preceq O(1)Q_i.
\]

\paragraph{Bounding the number of projected directions.}
Although we never remove a column from $W_i$, the total number of columns remains $O(K)$ throughout the epoch (Lemma~\ref{lem:selected_directions}). To see why, let $h_{k-1}$ denote the Newton step from iteration $k-1$ to iteration $k$, so that $S_k-S_{k-1}=\A(h_{k-1})$. Consider the sum of the projected slack increments
\[
    Z_i:=\sum_{k=1}^i\Pi_{k-1}(S_k-S_{k-1})\Pi_{k-1}
    =\sum_{k=1}^i\G_{k-1}(h_{k-1}).
\]
By~\eqref{eq:overview_ideal_residual_bound} and the short-step guarantee, each summand has Frobenius norm at most $3\|h_{k-1}\|_{Q_{k-1}}=O(1)$. Thus, $\|Z_i\|_F=O(H)$. Now consider any unit vector $w$ selected at iteration $j\le i$. By construction, $\Pi_{k-1}w=w$ for $k\le j$ and $\Pi_{k-1}w=0$ for $k>j$. Therefore,
\[
    w^\top Z_iw=\sum_{k=1}^j w^\top(S_k-S_{k-1})w
    =w^\top(S_j-T)w>0.7,
\]
where the last inequality follows from $w^\top S_jw>1.8$ and $T\preceq1.1I$. Since the columns of $W_i$ are orthonormal, we conclude that
\[
    0.7^2\rank(W_i)\le\|W_i^\top Z_iW_i\|_F^2
    \le\|Z_i\|_F^2=O(H^2)=O(K).
\]
\paragraph{Computing the correction and the metric by iterative refinement.}
Let $\D_i^\circ:=\A-\G_i$ denote the ideal correction. Computing $\D_i^\circ$ and $M_i^\circ$ exactly is too expensive. We instead compute approximations $\D_i$ and $M_i$ satisfying
\begin{equation}\label{eq:overview_metric_guarantees}
    \B_i^*\B_i\preceq M_i\preceq O(1)Q_i,\qquad M_i^\circ\preceq M_i\preceq(1+\delta)M_i^\circ,
\end{equation}
where $\B_i:=\A-\D_i$ and $\delta=\Theta(1/\log n)$.

Fix an iteration $i$ and write $W=W_i$ and $\Pi=\Pi_i$. Our first observation is that computing the ideal correction reduces to computing the one-sided product $W^\top\A$. Indeed, since $\Pi=I-WW^\top$, we have
\[
    \D_i^\circ(h)=WW^\top\A(h)+\Pi\A(h)WW^\top.
\]
Thus, given an estimate $Y$ of $W^\top\A$, we can approximate the ideal correction by
\begin{align}\label{eq:overview_correction_update}
    \D'(h):=\sym(WY(h)+\Pi Y(h)^\top W^\top),\qquad \sym(A):=\frac{1}{2}(A+A^\top).
\end{align}
In particular, $\rank(\D'(h))\le2\rank(W)=O(K)$.

There is an apparent circularity here. To estimate $W^\top\A$ efficiently using randomized matrix multiplication, we need a metric bounding the residual. On the other hand, to compute a good metric, we need an accurate estimate of $W^\top\A$ to construct the correction. We resolve this difficulty by \emph{iterative refinement} (Lemma~\ref{lem:residual_refinement}). Starting with a coarse upper bound on the residual Gram matrix, we alternate between improving the correction and tightening the upper bound.

Specifically, we initialize $\D=0$ and $\overline M=8P_0$. Throughout the refinement, we maintain
\[
    M_i^\circ\preceq(\A-\D)^*(\A-\D)+K^{-2}P_0\preceq\overline M.
\]
Let $\tau:=\delta/100$. Algorithm~\ref{alg:overview_refine} gives one round of refinement. Both estimates use the \emph{same} metric $\overline M$, but the second uses the \emph{new} residual $\A-\D'$.

\begin{algorithm}[!htb]
\caption{One round of iterative refinement for $\Dmet$}
\label{alg:overview_refine}
\begin{algorithmic}[1]
\State Estimate $W^\top(\A-\D)$ to error $\sqrt{\tau/2}$ in $\overline M$ and add $W^\top\D$ exactly. Call the result $Y$.
\State $\D'(h)\gets\sym(WY(h)+\Pi Y(h)^\top W^\top)$ \Comment{new correction, \eqref{eq:overview_correction_update}}
\State With fresh probes and samples, estimate $G':=(\A-\D')^*(\A-\D')$ by $\widehat G'$ to error $\pm\tau\overline M$.
\State $\overline M'\gets\widehat G'+\tau\overline M+K^{-2}P_0$ \Comment{new metric}
\end{algorithmic}
\end{algorithm}

Why can we still use $\overline M$ in Line~3? Fix $h$ and write $\Delta:=Y(h)-W^\top\A(h)$. By Line~2 and the definition of $\D_i^\circ$,
\[
    (\D'-\D_i^\circ)(h)=\sym(W\Delta+\Pi\Delta^\top W^\top).
\]
Since $W^\top\Pi=0$, the two summands are Frobenius-orthogonal. Symmetrization cannot increase the Frobenius norm, so
\[
    \|(\D'-\D_i^\circ)(h)\|_F^2
    \le\|\Delta\|_F^2+\|\Delta\Pi\|_F^2\le 2\|\Delta\|_F^2\le\tau\|h\|_{\overline M}^2.
\]
The correction error is also orthogonal to $\G_i(h)=\Pi\A(h)\Pi$. Thus, for the Gram matrix $G'$ in Line~3, we have
\[
    h^\top G'h=\|\G_i(h)\|_F^2+\|(\D'-\D_i^\circ)(h)\|_F^2,\qquad
    G'\preceq\G_i^*\G_i+\tau\overline M\preceq(1+\tau)\overline M.
\]
Thus, Corollary~\ref{cor:sampled_gram_matrix} applies to the new residual $\A-\D'$ in the old metric $\overline M$. The term $\tau\overline M$ in Line~4 compensates for a possible underestimate of $G'$. Combining the two error bounds gives
\[
    M_i^\circ\preceq G'+K^{-2}P_0\preceq\overline M'\preceq M_i^\circ+3\tau\overline M.
\]
We replace $(\D,\overline M)$ by $(\D',\overline M')$ and proceed to the next round.

Why does this refinement converge quickly? Suppose the current upper bound satisfies $\overline M\preceq(1+\alpha)M_i^\circ$ for some $\alpha\ge\delta$. After one round, we have
\[
    \overline M'\preceq(1+3\tau(1+\alpha))M_i^\circ
    \preceq(1+\alpha/2)M_i^\circ,
\]
where the last inequality follows from $\tau=\delta/100$. Thus, each round reduces the relative error by at least a factor of two. Initially, $\overline M=8P_0\preceq8K^2M_i^\circ$. Hence, after $O(\log(K/\delta))=O(\log n)$ rounds, we take $\D_i=\D$ and $M_i=\overline M$, which satisfy~\eqref{eq:overview_metric_guarantees}.

\paragraph{Comparing two iterations.}
Having computed the correction $\D_i$ and the metric $M_i$ at each iteration, we now explain how to use them to reuse head block estimates across iterations.

Suppose that at iteration $u$, we use the residual $\B_u=\A-\D_u$ and metric $M_u$ to compute an estimate $\widehat{\mathcal F}_E$ of the head block $\mathcal F_E(h)=E^\top\A(h)E$ satisfying
\[
    \|(\widehat{\mathcal F}_E-\mathcal F_E)(h)\|_F
    \le\eta\|h\|_{M_u}\qquad\forall h\in\R^m.
\]
At a later iteration $v>u$ in the same epoch, the head block $\mathcal F_E$ itself remains unchanged for a fixed $E$, but we now need to measure the estimation error with respect to $M_v$. Our idea is to reuse the original estimate $\widehat{\mathcal F}_E$ along directions $h$ for which $\|h\|_{M_u}\le(1+O(\delta))\|h\|_{M_v}$ and recompute an estimate along the remaining directions.

In~\cite[Lemma~12.4]{sz26}, we used spectral clipping to transport a gradient estimate between successive metrics. Here we need to compare the metrics at the endpoints of any interval and identify the coefficient directions on which to recompute the head block. To do so, we simultaneously diagonalize $M_u$ and $M_v$ by first transforming $M_u$ into the identity matrix and then diagonalizing $M_v$ in the resulting coordinates. More precisely, we compute a basis $f_1,\ldots,f_m$ of $\R^m$ such that, for $h=\sum_{j=1}^m x_jf_j$, we have
\[
    \|h\|_{M_u}^2=\sum_{j=1}^m x_j^2,\qquad
    \|h\|_{M_v}^2=\sum_{j=1}^m\lambda_j x_j^2,
\]
where $\lambda_1,\ldots,\lambda_m$ are the generalized eigenvalues of $(M_v,M_u)$. Thus, each $\lambda_j$ measures how much the squared norm of $f_j$ has changed from iteration $u$ to iteration $v$. We split $h$ into two parts according to whether $\lambda_j$ is at least $1-8\delta$:
\begin{align}\label{eq:tech_ov_h_decomposition}
    h=\underbrace{\sum_{j:\lambda_j\ge1-8\delta}x_jf_j}_{T_{uv}h}
    +\underbrace{\sum_{j:\lambda_j<1-8\delta}x_jf_j}_{D_{uv}h}.
\end{align}
On the first part, we reuse the estimate computed at iteration $u$. Suppose the original head block estimate satisfies $\|(\widehat{\mathcal F}_E-\mathcal F_E)(h)\|_F\le\eta\|h\|_{M_u}$ for all $h\in\R^m$. Then, we have
\[
    \|(\widehat{\mathcal F}_E-\mathcal F_E)(T_{uv}h)\|_F
    \le\eta\|T_{uv}h\|_{M_u}
    \le(1+O(\delta))\eta\|h\|_{M_v}.
\]
Hence, reusing $\widehat{\mathcal F}_E$ on these directions only increases the error by a factor of $1+O(\delta)$. On the second part, we recompute the estimate using the current metric $M_v$. Since $\|D_{uv}h\|_{M_v}\le\|h\|_{M_v}$, an estimation error of $\eta$ in $M_v$ suffices.

How many directions do we need to recompute? Let $r_{uv}:=\rank(D_{uv})$ be the number of generalized eigenvalues below $1-8\delta$. By construction, every nonzero $h\in\range(D_{uv})$ is a linear combination of generalized eigenvectors with eigenvalues below $1-8\delta$. Thus,
\[
    h^\top M_vh\le(1-8\delta)h^\top M_uh.
\]
Applying the metric approximation guarantee~\eqref{eq:overview_metric_guarantees} at both iterations, we obtain
\[
    h^\top M_v^\circ h
    \le h^\top M_vh
    \le(1-8\delta)h^\top M_uh
    \le(1-8\delta)(1+\delta)h^\top M_u^\circ h
    \le(1-4\delta)h^\top M_u^\circ h.
\]
Let $\mu_1\le\cdots\le\mu_m$ denote the generalized eigenvalues of $(M_v^\circ,M_u^\circ)$. Since the preceding inequality holds on the entire $r_{uv}$-dimensional subspace $\range(D_{uv})$, the Courant--Fischer min--max principle implies
\[
    \mu_1\le\cdots\le\mu_{r_{uv}}\le1-4\delta.
\]
This is where we exploit the monotonicity of the ideal metrics. Since $M_v^\circ\preceq M_u^\circ$, all remaining generalized eigenvalues are at most $1$. Therefore,
\[
    \frac{\det M_v^\circ}{\det M_u^\circ}
    =\prod_{j=1}^m\mu_j
    \le(1-4\delta)^{r_{uv}}
    \le\exp(-4\delta r_{uv}),\qquad r_{uv}\le\frac{1}{4\delta}\log\frac{\det M_u^\circ}{\det M_v^\circ}.
\]

The preceding argument bounds the number of directions requiring recomputation for a single pair of iterations. We now show that even when comparing many pairs of iterations, the total number of such directions remains small. Consider any family $\mathcal I$ of disjoint intervals $(u,v]$ within an epoch. Naively, since $r_{uv}\le m$, we have $\sum_{(u,v]\in\mathcal I}r_{uv}\le m|\mathcal I|$. However, since $\log\det M_i^\circ$ decreases monotonically, the sum of its decreases over disjoint intervals is at most its total decrease throughout the epoch. Thus,
\[
    \sum_{(u,v]\in\mathcal I}r_{uv}
    \le\frac{1}{4\delta}\sum_{(u,v]\in\mathcal I}
    \log\frac{\det M_u^\circ}{\det M_v^\circ}
    \le\frac{m}{4\delta}O(\log(K^2))
    =\widetilde O(n),
\]
where the second inequality follows from $K^{-2}P_0\preceq M_i^\circ\preceq O(1)P_0$. Importantly, this bound is independent of the number of intervals in $\mathcal I$.

\paragraph{Running time.}
Updating $W_i$ requires one eigendecomposition and takes $n^{\omega+o(1)}$ time. In Line~1 of Algorithm~\ref{alg:overview_refine}, we apply~\eqref{eq:overview_product_samples} with $\mathcal W(X)=W^\top X$. Since $\|\mathcal W\|_{\op}\le1$ and $\|\mathcal W\|_F^2=n\rank(W)=O(nK)$, this takes $\widetilde O(nK)$ samples. Line~3 uses $\widetilde O(n)$ fresh samples by Corollary~\ref{cor:sampled_gram_matrix}. Each round takes $\widetilde O(n^2K^{3/2})$ time (Section~\ref{sec:costs_outside_tree}). Since there are only $O(\log n)$ refinement rounds, computing the correction $\D_i$ and metric $M_i$ takes $\widetilde O(n^2K^{3/2})=\widetilde O(n^{11/4})$ time per iteration. Given two metrics $M_u$ and $M_v$, computing the projections $T_{uv}$ and $D_{uv}$ via simultaneous diagonalization takes $m^{\omega+o(1)}$ time.

\subsubsection{Amortizing the head block using a segment tree (\texorpdfstring{$\Dhead$}{Dhead})}
\label{sec:overview_tree}

We have seen how $\Dmet$ identifies the coefficient directions on which we need to recompute a head block estimate. It remains to decide when to update the estimate and how to do so efficiently. Why not simply pass the estimate from each iteration to the next? The comparison intervals $(u,u+1]$ are disjoint, so the total number of coefficient directions that require recomputation is only $\widetilde O(n)$. However, each comparison may increase the error bound by a factor of $1+O(\delta)$. Over $H-1$ consecutive comparisons, the resulting bound can be much larger than a constant.

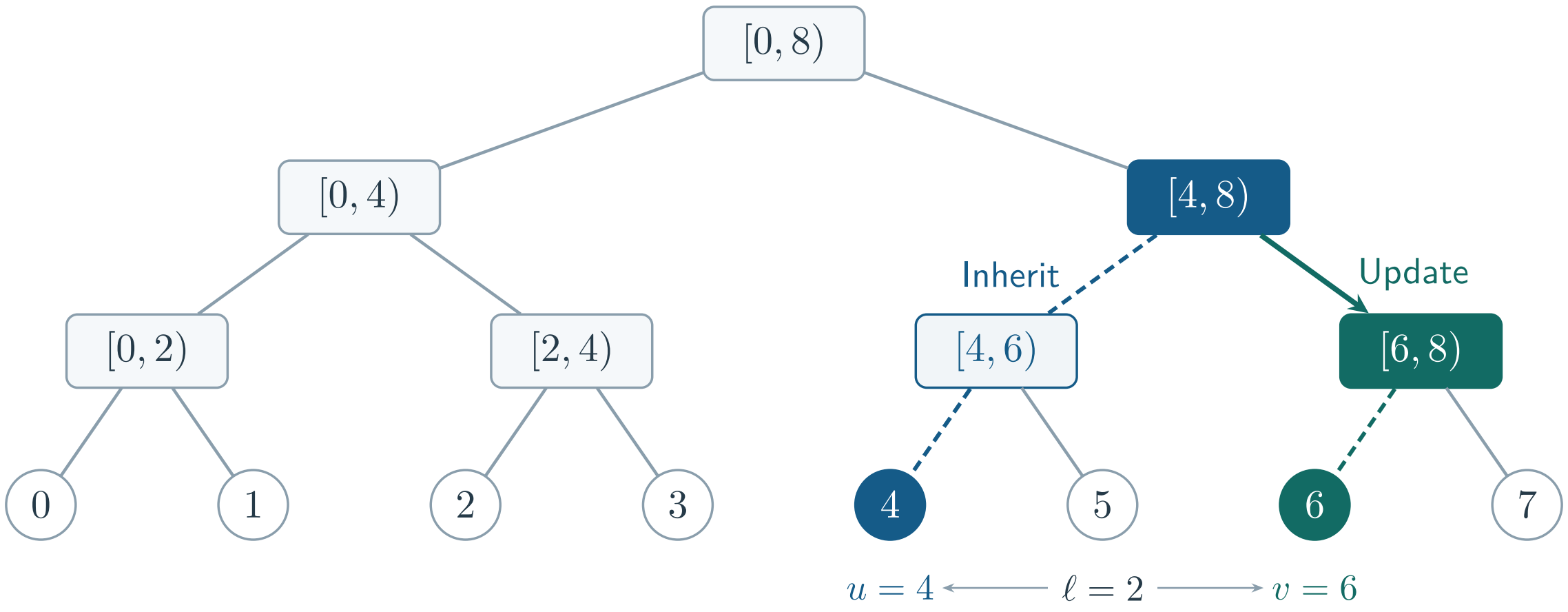
\begin{figure}[!htb]
\centering
\begin{tikzpicture}[x=58pt,y=42pt,font=\normalsize,
    interval/.style={rounded corners=3pt,minimum width=44pt,minimum height=20pt,inner sep=1pt,draw=treeLine,fill=treePale,text=treeInk,line width=.65pt},
    leaf/.style={circle,minimum size=19pt,inner sep=0pt,draw=treeLine,fill=white,text=treeInk,line width=.65pt},
    branch/.style={draw=treeLine,line width=.85pt,shorten <=-.35pt,shorten >=-.35pt},
    inherit/.style={draw=treeBlue,line width=1.1pt,dash pattern=on 3pt off 1.8pt},
    update/.style={draw=treeTeal,line width=1.45pt,-{Stealth[length=5.5pt,width=5pt]}},
    note/.style={font=\small\sffamily,inner sep=2pt}]
\definecolor{treeInk}{HTML}{253A48}
\definecolor{treeLine}{HTML}{8A9EAC}
\definecolor{treePale}{HTML}{F5F8FA}
\definecolor{treeBlue}{HTML}{155B88}
\definecolor{treeTeal}{HTML}{126B64}
\node[interval] (root) at (3.5,3) {$[0,8)$};
\node[interval] (a) at (1.5,2) {$[0,4)$};
\node[interval,fill=treeBlue,draw=treeBlue,text=white] (b) at (5.5,2) {$[4,8)$};
\node[interval] (c) at (.5,1) {$[0,2)$};
\node[interval] (d) at (2.5,1) {$[2,4)$};
\node[interval,fill=treeBlue!6,draw=treeBlue,text=treeBlue] (e) at (4.5,1) {$[4,6)$};
\node[interval,fill=treeTeal,draw=treeTeal,text=white] (f) at (6.5,1) {$[6,8)$};
\foreach \i in {0,1,2,3,5,7}
    \node[leaf] (t\i) at (\i,0) {$\i$};
\node[leaf,draw=treeBlue,fill=treeBlue,text=white] (t4) at (4,0) {$4$};
\node[leaf,draw=treeTeal,fill=treeTeal,text=white] (t6) at (6,0) {$6$};
\foreach \p/\q in {root/a,root/b,a/c,a/d,c/t0,c/t1,d/t2,d/t3,e/t5,f/t7}
    \draw[branch] (\p) -- (\q);
\draw[inherit] (b) -- (e) node[midway,left=9pt,note,text=treeBlue] {Inherit};
\draw[update] (b) -- (f) node[midway,right=9pt,note,text=treeTeal] {Update};
\draw[inherit] (e) -- (t4);
\draw[inherit,draw=treeTeal] (f) -- (t6);
\node[note,text=treeBlue] (u) at (4,-.54) {$u=4$};
\node[note,text=treeTeal] (v) at (6,-.54) {$v=6$};
\draw[treeLine,line width=.5pt,{Stealth[length=3.3pt]}-{Stealth[length=3.3pt]}] (u) -- (v) node[midway,fill=white,text=treeInk,font=\small] {$\ell=2$};
\end{tikzpicture}
\caption{A segment tree for $H=8$. The dashed edges show where a child inherits its parent's estimate. The solid arrow marks the update at $v=6$, which compares $M_4$ and $M_6$.}
\label{fig:overview_segment_tree}
\end{figure}

We construct a segment tree over $[0,H)$, where each node represents an interval of consecutive iterations and each leaf represents a single iteration (Figure~\ref{fig:overview_segment_tree}). We visit the leaves in chronological order. Recall that at iteration $u$, $\Dinv$ computes a local factor $L_u=I+U_uV_u^\top$ satisfying $L_u^2\approx S_u^{-1}$, where $U_u$ has $O(K)$ orthonormal columns and $\range(V_u)\subseteq\range(U_u)$. Each node in the segment tree representing an interval $[u,u+\ell)$ stores the metric $M_u$, a matrix $E$ with orthonormal columns satisfying $\range(U_u)\subseteq\range(E)$, and an estimate $\widehat{\mathcal F}_E$ of the head block $\mathcal F_E(h)=E^\top\A(h)E$. At the root, since $S_0=T\approx I$, we can take $L_0=I$ with $U_0$, $V_0$, and $E$ all empty.

We can construct the estimate at each node from the top down. Consider an internal node representing $[u,u+2\ell)$ and its two children.
\begin{itemize}
    \item \emph{Left child $[u,u+\ell)$.} Since the left child starts at the same iteration as its parent, it inherits the parent's metric $M_u$, matrix $E$, and estimate $\widehat{\mathcal F}_E$ without any modification.
    \item \emph{Right child $[u+\ell,u+2\ell)$.} At iteration $u+\ell$, we retrieve the information stored at the parent at iteration $u$ and update the head block estimate using the current metric $M_{u+\ell}$ and local factor $L_{u+\ell}$.
\end{itemize}
Therefore, along any path from the root to a leaf, an estimate passes through at most $\log_2 H$ comparisons. Since $\delta=\Theta(1/\log n)$, the cumulative error amplification is $(1+O(\delta))^{O(\log H)}=O(1)$. Moreover, at each fixed level of the tree, the comparison intervals $(u,v]$ are disjoint. Thus, by the preceding subsection, the total number of coefficient directions that require recomputation at each level is $\sum_{u,v} r_{uv}=\widetilde{O}(n)$.

It remains to explain how to perform these updates within our target running time of $\widetilde O(n^{11/4})$ per iteration. The main difficulty is that, even after restricting recomputation to the $r_{uv}$ coefficient directions identified by $\Dmet$, directly applying our randomized matrix multiplication primitive remains too expensive. Our key observation is that different parts of the head block tolerate different estimation errors, allowing us to substantially reduce sample complexity.

\paragraph{Updating the head block.}
Consider a right child representing the interval $[v,v+\ell)$, whose parent starts at iteration $u=v-\ell$. Given the parent's matrix $E$ and head block estimate $\widehat{\mathcal F}_E$, our goal is to construct a matrix $E_+$ satisfying $\range(U_v)\subseteq\range(E_+)$ and an estimate of the expanded head block $\mathcal F_{E_+}(h)=E_+^\top\A(h)E_+$. 

There are two reasons why the parent's estimate needs to be updated.
\begin{itemize}
    \item \emph{Change in the local factor.} Since $U_v$ may contain directions outside $\range(E)$, we need to append new columns to $E$ and estimate the corresponding new rows and columns of the head block.
    \item \emph{Change in the metric.} Since the metric changes from $M_u$ to $M_v$, the parent's estimate may no longer be sufficiently accurate on certain coefficient directions. We therefore recompute the old head block on the $r_{uv}$ directions identified by $D_{uv}$.
\end{itemize}

To account for the change in the local factor, we first project the columns of $U_v$ onto $\range(E)^\perp$ and compute an orthonormal basis $E'$ for the resulting subspace $\range((I-EE^\top)U_v)$. We then expand $E$ by taking $E_+:=\begin{pmatrix}E & E'\end{pmatrix}$. By construction, $E_+$ has orthonormal columns and satisfies $\range(U_v)\subseteq\range(E_+)$. Since we append at most $\rank(U_v)=O(K)$ columns at each level of the segment tree, the total number of columns of $E_+$ is $O(K\log H)=\widetilde O(K)$. To account for the change in the metric, we use the decomposition $h=T_{uv}h+D_{uv}h$~\eqref{eq:tech_ov_h_decomposition} supplied by $\Dmet$. Combining the two updates gives
\[
    \mathcal F_{E_+}(h)=
    \begin{pmatrix}
        \mathcal F_E(T_{uv}h)+\mathcal F_E(D_{uv}h) & E^\top\A(h)E'\\
        {E'}^\top\A(h)E & {E'}^\top\A(h)E'
    \end{pmatrix}.
\]
For the upper-left block, we reuse the parent's estimate $\widehat{\mathcal F}_E(T_{uv}h)$ for the first term and only need to estimate the second term $\mathcal F_E(D_{uv}h)$. For the remaining three blocks, by symmetry, it suffices to estimate the rightmost block column $E_+^\top\A(h)E'$.

Thus, updating the head block reduces to estimating two matrix-valued maps:
\[
    \underbrace{E_+^\top\A(h)E'}_{\text{new block column}}
    \qquad\text{and}\qquad
    \underbrace{E^\top\A(D_{uv}h)E}_{\text{old block on the discarded directions}}.
\]
For the new block column, we apply~\eqref{eq:overview_product_samples} with $\mathcal W(X)=E_+^\top X E'$, residual $\B_v$, and metric $M_v$. For the old block, we only recompute the estimate on $\range(D_{uv})$. Since $\rank(D_{uv})=r_{uv}$ and $\Dmet$ guarantees
\[
    \|\B_v(D_{uv}h)\|_F\le\|D_{uv}h\|_{M_v}\le O(1)\|h\|_{M_v}\qquad\forall h\in\R^m,
\]
Lemma~\ref{lem:sampled_product} allows us to replace $m$ by $r_{uv}$ in~\eqref{eq:overview_product_samples} when estimating $h\mapsto\mathcal W(\A(D_{uv}h))$ (see~\eqref{eq:low_rank_source}). If $r_{uv}=0$, we reuse the entire old block.

\paragraph{Choosing the estimation accuracy.}
We have determined which products to estimate. It remains to determine how accurately we need to estimate them. Recall that our ultimate goal is to estimate the weighted head block $\J_t(h)=V_t^\top\A(h)V_t$ at each iteration $t$. Letting $E_t$ denote the matrix stored at the corresponding leaf, we compute
\[
    \widehat\J_t(h)=(E_t^\top V_t)^\top\widehat{\mathcal F}_{E_t}(h)(E_t^\top V_t).
\]
Thus, the accuracy we need depends on the magnitude of the weights $E_t^\top V_t$.

The difficulty is that an estimate computed at iteration $v$ may be reused at any subsequent iteration $t\in[v,v+\ell)$, while the future weights $V_t$ are unknown at iteration $v$. In particular, since $E_t$ contains all columns of $E_+=\begin{pmatrix}E & E'\end{pmatrix}$, the weights corresponding to the old and new columns are
\[
    X_t:=E^\top V_t,\qquad X'_t:={E'}^\top V_t,
\]
respectively. We need to bound the estimation error after multiplication by these weights throughout the interval $[v,v+\ell)$.

Recall that in~\eqref{eq:overview_head_nuclear_error}, we require $\|(\widehat\J_t-\J_t)(h)\|_*\le O(\eta_0)\|h\|_{Q_t}$ for all $h\in\R^m$. Since each estimate undergoes at most $O(\log H)$ updates and the cumulative error amplification is bounded by a constant, we allocate an error of $\eta:=\eta_0/\log_2(2n)$ to each level. Specifically, we require the new estimates computed at iteration $v$ to contribute at most $O(\eta)\|h\|_{M_v}$ to the nuclear norm of the weighted error.

To see how the weights determine the required accuracy, consider an estimation error $\Delta(h)$ with left and right weights $X$ and $Y$, respectively. We have
\[
    \|X^\top\Delta(h)Y\|_*
    \le\|X\|_F\|\Delta(h)\|_F\|Y\|_{\op}.
\]
Since $\|X_t\|_F,\|X'_t\|_F\le\|V_t\|_F=O(\sqrt K)$, a natural approach is to estimate both products to Frobenius error $(\eta/K)\|h\|_{M_v}$.

The difficulty is that restricting the recomputation to $r_{uv}$ coefficient directions only reduces the first term in~\eqref{eq:overview_product_samples}. For $\mathcal W(X)=E^\top X E$, the second term still depends on $\|\mathcal W\|_F^2=d^2$, where $d$ is the number of columns of $E$. Thus, estimating the old block to accuracy $\eta/K$ gives a sample bound of
\[
    \widetilde O((r_{uv}+d^2)K^2).
\]
When $d=\Theta(K)$, the second term alone is $K^4=\Theta(n^2)$. Summing this bound over the $H/2$ right children at the leaf level gives a running time bound of $\widetilde O(n^3)$ per iteration merely for reading the sampled coefficient rows, exceeding our target of $\widetilde O(n^{11/4})$.

To overcome this barrier, notice that the preceding nuclear-norm inequality only requires an operator norm bound on the right weight $Y$. Thus, if $\|Y\|_{\op}=O(b)$ for some $b\le\sqrt K$, it suffices to estimate the corresponding product to Frobenius error
\[
    \frac{\eta}{\sqrt K\,b}\|h\|_{M_v}.
\]
Our key observation is that the slow movement of the slack along the central path allows us to obtain much smaller bounds on the operator norms of certain weights. Specifically, for any $t\in[v,v+\ell)$ and $s\in\{u,v\}$, we have $t-s<2\ell$. By the endpoint drift bound (Lemma~\ref{lem:endpoint_comparison}) and $L_t^2\asymp R_t$, we obtain $L_t^2\preceq O(\ell^2)L_s^2$. Since $V_tV_t^\top=(L_t-I)^2$, it follows that
\[
    V_tV_t^\top\preceq O(\ell^2)(I+V_sV_s^\top).
\]
We exploit this bound with $s=u$ to estimate the new block column and with $s=v$ to estimate the old block on the discarded coefficient directions.

We first consider the new block column $E_+^\top\A(h)E'$. Since $\range(V_u)\subseteq\range(E)$ and ${E'}^\top E=0$, the new columns have zero weight at iteration $u$, i.e., $(E')^\top V_u=0$. Taking $s=u$ in the preceding drift bound gives
\[
    X'_t(X'_t)^\top\preceq O(\ell^2){E'}^\top(I+V_uV_u^\top)E'=O(\ell^2)I.
\]
Thus, $\|X'_t\|_{\op}=O(\ell)$ throughout the interval. Taking $b=O(\ell)$, it suffices to estimate the new block column to Frobenius error $(\eta/(\sqrt K\,\ell))\|h\|_{M_v}$.

We next consider the old block $\mathcal F_E(D_{uv}h)$. Unlike the new columns, the old columns may already have large weights at iteration $v$. However, taking $s=v$ in the drift bound gives
\[
    X_tX_t^\top\preceq O(\ell^2)(I+X_vX_v^\top).
\]
Note that $\tr[X_vX_v^\top]=\|X_v\|_F^2=O(K)$, so only a small number of eigenvalues of $X_vX_v^\top$ can be large. This motivates us to estimate different columns of $\mathcal F_E(D_{uv}h)$ with different accuracies. Specifically, let $\lambda_1,\ldots,\lambda_d$ be the eigenvalues of $X_vX_v^\top$, and let $Q_{\rm h}$ and $Q_{\rm l}$ consist of the orthonormal eigenvectors corresponding to $\lambda_j>\sqrt K/\ell$ and $\lambda_j\le\sqrt K/\ell$, respectively. We estimate the two parts of $\mathcal F_E(D_{uv}h)$ as follows.
\begin{itemize}
    \item \emph{Large eigenvalues.} Since $\sum_j \lambda_j=O(K)$, $Q_{\rm h}$ has only $O(\sqrt K\,\ell)$ columns. For these columns, we use the original bound $\|Q_{\rm h}^\top X_t\|_{\op}=O(\sqrt K)$ and estimate $\mathcal F_E(D_{uv}h)Q_{\rm h}$ to Frobenius error $(\eta/K)\|h\|_{M_v}$.
    \item \emph{Small eigenvalues.} To normalize the future weights, we use the diagonal scaling matrix $\Lambda_{\rm l}:=\nobreak\ell\,\diag(\sqrt{1+\lambda_j})_{\lambda_j\le\sqrt K/\ell}$. The drift bound implies $\|\Lambda_{\rm l}^{-1}Q_{\rm l}^\top X_t\|_{\op}=O(1)$. Since
    \[
        \mathcal F_E(D_{uv}h)Q_{\rm l}Q_{\rm l}^\top X_t
        =(\mathcal F_E(D_{uv}h)Q_{\rm l}\Lambda_{\rm l})(\Lambda_{\rm l}^{-1}Q_{\rm l}^\top X_t),
    \]
    we can take $b=O(1)$ and estimate the rescaled product $\mathcal F_E(D_{uv}h)Q_{\rm l}\Lambda_{\rm l}$ to Frobenius error $(\eta/\sqrt K)\|h\|_{M_v}$.
\end{itemize}

Thus, among the three products, only $\mathcal F_E(D_{uv}h)Q_{\rm h}$ requires the highest accuracy $\eta/K$, and this product has only $O(\sqrt K\,\ell)$ columns. Moreover, our weight bounds hold throughout the interval, even when $V_t$ depends adaptively on the samples drawn at iteration $v$. By construction, each level introduces an additive error of $O(\eta)$ in the weighted estimate. Since the cumulative error amplification is bounded by a constant, summing over the $O(\log H)$ levels gives the desired guarantee~\eqref{eq:overview_head_nuclear_error}:
\[
    \|(\widehat\J_t-\J_t)(h)\|_*
    \le O(\eta\log H)\|h\|_{Q_t}
    =O(\eta_0)\|h\|_{Q_t}
    \qquad\forall h\in\R^m.
\]

\paragraph{Running time.}
To apply~\eqref{eq:overview_product_samples} to the three products, we need the two norms of the map $\mathcal W(X)=E_1^\top X E_2$. In vectorized coordinates, its matrix is $E_2^\top\otimes E_1^\top$. Thus,
\[
    \|\mathcal W\|_{\op}=\|E_1\|_{\op}\|E_2\|_{\op},\qquad
    \|\mathcal W\|_F=\|E_1\|_F\|E_2\|_F.
\]
For the rescaled product, the eigenvalue threshold and the trace bound give
\[
    \|\Lambda_{\rm l}\|_{\op}^2\le\ell^2(1+\sqrt K/\ell)=O(\sqrt K\,\ell),
    \qquad
    \|\Lambda_{\rm l}\|_F^2\le\ell^2(d+\tr[X_vX_v^\top])=\widetilde O(K\ell^2).
\]
Substituting these bounds into~\eqref{eq:overview_product_samples} and replacing $m$ by $r_{uv}$ for the two products involving the old block gives the following sample complexities.

\[
\renewcommand{\arraystretch}{1.3}
\begin{array}{lccc}
    \toprule
    \text{Product} & \text{Error in }M_v & \text{Samples per right child} & \text{Samples per iteration}\\
    \midrule
    E_+^\top\A(h)E' & \eta/(\sqrt K\,\ell) & nK\ell^2 & n^{3/2}\ell\\
    \mathcal F_E(D_{uv}h)Q_{\rm h} & \eta/K & r_{uv}K^2+K^{7/2}\ell & n^{7/4}\\
    \mathcal F_E(D_{uv}h)Q_{\rm l}\Lambda_{\rm l} & \eta/\sqrt K & r_{uv}K^{3/2}\ell+K^3\ell^2 & n^{3/2}\ell\\
    \bottomrule
\end{array}
\]

To obtain the last column, recall that at each fixed level of the segment tree, there are at most $H/\ell$ right children and $\sum r_{uv}=\widetilde O(n)$. Thus, we sum the sample complexities over all right children at this level and divide by the epoch length $H$. For example, for $\mathcal F_E(D_{uv}h)Q_{\rm h}$, the amortized number of samples per iteration is
\[
    \widetilde O(\frac{1}{H}(nK^2+\frac{H}{\ell}K^{7/2}\ell))
    =\widetilde O(n^{7/4}).
\]

It remains to show that we can process these samples within our target running time of $\widetilde O(n^{11/4})$ per iteration. In particular, we can afford only $\widetilde O(n)$ time per sample for $\mathcal F_E(D_{uv}h)Q_{\rm h}$ and $\widetilde O(n\sqrt K/\ell)$ time per sample for the other two products. How can we achieve these costs?

Our key idea is to process the samples in \emph{batches} using rectangular matrix multiplication. Consider $E_1^\top\A(x)E_2$, where $x=h$ for the new block column and $x=D_{uv}h$ for the old block. By symmetry, we may assume that $E_1$ has at most as many columns as $E_2$. If we transpose the product, we reverse each sampled pair and keep its original sampling weight. Let $q$ denote the number of columns of $E_1$.

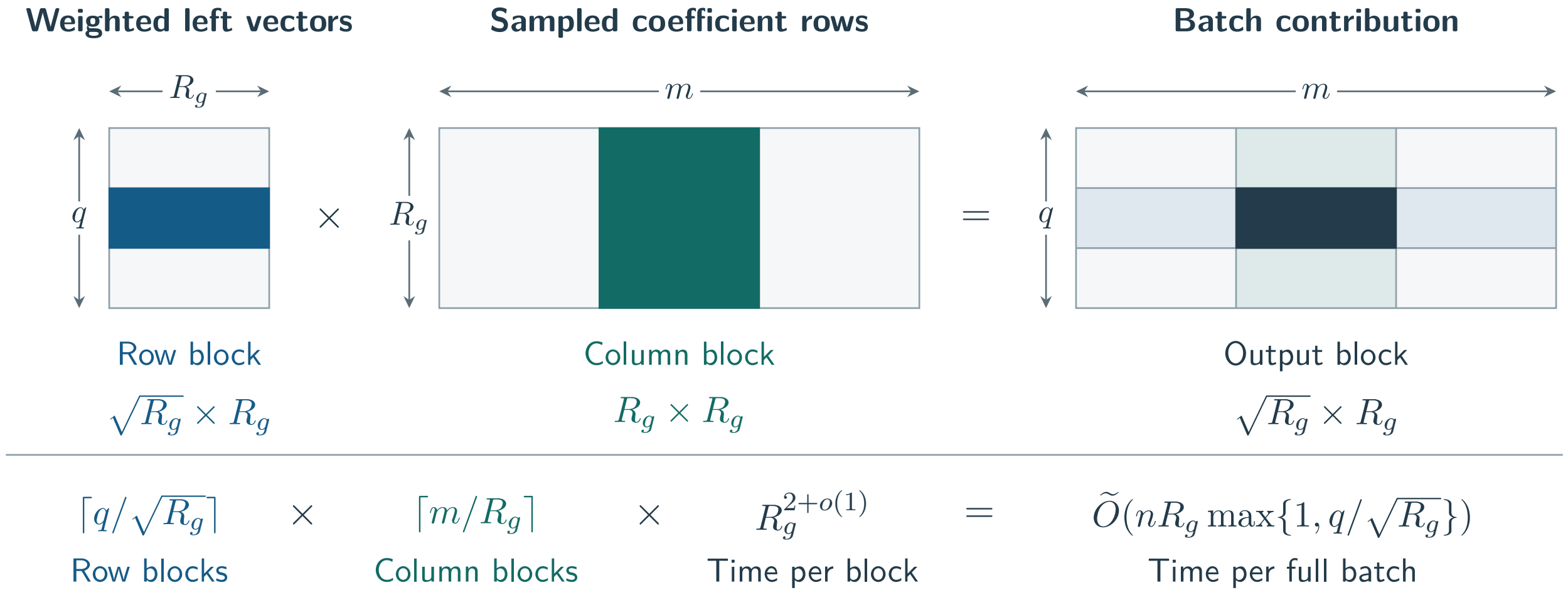
\begin{figure}
\centering
\begin{tikzpicture}[x=1pt,y=-1pt,inner sep=0pt,outer sep=0pt,
    heading/.style={anchor=base,font=\small\sffamily\bfseries,text=batchInk},
    gridline/.style={draw=batchRule,line width=.5pt},
    span/.style={draw=batchInk!75,line width=.5pt,{Stealth[length=3.6pt,width=3.4pt]}-{Stealth[length=3.6pt,width=3.4pt]}},
    dim/.style={font=\small,text=batchInk,fill=white,inner sep=1.8pt},
    operator/.style={font=\large,text=batchInk},
    note/.style={anchor=base,font=\small\sffamily}]
\definecolor{batchInk}{HTML}{233B4A}
\definecolor{batchRule}{HTML}{8D9FA9}
\definecolor{batchBlue}{HTML}{155B88}
\definecolor{batchTeal}{HTML}{126B64}
\node[heading] at (55,0) {Weighted left vectors};
\node[heading] at (202,0) {Sampled coefficient rows};
\node[heading] at (393,0) {Batch contribution};
\foreach \leftedge/\rightedge/\widthlabel/\heightlabel in {31/79/R_g/q,130/274/m/R_g,321/465/m/q}{
    \draw[span] (\leftedge,18) -- (\rightedge,18) node[midway,dim] {$\widthlabel$};
    \draw[span] (\leftedge-9,29) -- (\leftedge-9,83) node[midway,dim] {$\heightlabel$};
    \fill[batchRule!8] (\leftedge,29) rectangle (\rightedge,83);
}
\node[operator] at (97,56) {$\times$};
\node[operator] at (291,56) {$=$};
\fill[batchBlue!14] (321,47) rectangle (465,65);
\fill[batchTeal!14] (369,29) rectangle (417,83);
\draw[gridline] (31,29) rectangle (79,83);
\draw[gridline] (130,29) rectangle (274,83);
\draw[gridline] (321,29) rectangle (465,83);
\foreach \x in {369,417} \draw[gridline] (\x,29) -- (\x,83);
\foreach \y in {47,65} \draw[gridline] (321,\y) -- (465,\y);
\filldraw[batchBlue] (31,47) rectangle (79,65);
\filldraw[batchTeal] (178,29) rectangle (226,83);
\filldraw[batchInk] (369,47) rectangle (417,65);
\node[note,batchBlue] at (55,100) {Row block};
\node[note,batchTeal] at (202,100) {Column block};
\node[note,batchInk] at (393,100) {Output block};
\node[batchBlue] at (55,115) {$\sqrt{R_g}\times R_g$};
\node[batchTeal] at (202,115) {$R_g\times R_g$};
\node[batchInk] at (393,115) {$\sqrt{R_g}\times R_g$};
\draw[gridline] (0,127) -- (467,127);
\node[batchBlue] at (43,145) {$\lceil q/\sqrt{R_g}\rceil$};
\node[operator] at (89,145) {$\times$};
\node[batchTeal] at (141,145) {$\lceil m/R_g\rceil$};
\node[operator] at (193,145) {$\times$};
\node[batchInk] at (242,145) {$R_g^{2+o(1)}$};
\node[operator] at (292,145) {$=$};
\node[batchInk] at (383,145) {$\widetilde O(nR_g\max\{1,q/\sqrt{R_g}\})$};
\node[note,batchBlue] at (43,165) {Row blocks};
\node[note,batchTeal] at (141,165) {Column blocks};
\node[note,batchInk] at (242,165) {Time per block};
\node[note,batchInk] at (383,165) {Time per full batch};
\end{tikzpicture}
\caption{Processing a full batch of $R_g$ samples with the same second index $b$. The arrows give the full matrix dimensions, and the labels below each matrix give the block dimensions after zero padding. Multiplying the highlighted row and column blocks gives one output block.}
\label{fig:overview_batch}
\end{figure}

Each sampled pair $(a,b)\in[n]^2$ selects the row $((A_1)_{ab},\ldots,(A_m)_{ab})$ of the coefficient array of $\A$. We group the samples by $b$ and divide each group into batches of size at most $R_g$. Since all samples in a group share the same right factor $e_b^\top E_2$, we first combine the sampled rows with the left factors $E_1^\top e_a$. For a full batch, we multiply the $q\times R_g$ matrix of weighted left factors by the $R_g\times m$ matrix of sampled rows (Figure~\ref{fig:overview_batch}). Partitioning the output into blocks of at most $\sqrt{R_g}$ rows and $R_g$ columns, we compute each block in $R_g^{2+o(1)}$ time by $\omega(1/2,1,1)=2$. Thus, the total running time is
\[
    \widetilde O(nR_g\max\{1,\frac{q}{\sqrt{R_g}}\})~~\text{per batch}, \qquad \widetilde O(n\max\{1,\frac{q}{\sqrt{R_g}}\})~~\text{per sample}.
\]
So a larger batch size $R_g$ reduces the cost per sample. However, each of the $n$ groups may leave behind a partially filled batch that we still need to process. Since $q=\widetilde O(K)$, for $R_g\le K^2$, the total cost of processing these partially filled batches is at most
\[
    \widetilde O(n\cdot nR_g\cdot\frac{K}{\sqrt{R_g}})
    =\widetilde O(n^2K\sqrt{R_g})
\]
per right child. Amortizing this cost over $\ell$ iterations and matching our target running time gives
\[
    \frac{n^2K\sqrt{R_g}}{\ell}=n^2K^{3/2},
    \qquad R_g=K\ell^2.
\]

\begin{table}
\centering
\small
\setlength{\tabcolsep}{3pt}
\renewcommand{\arraystretch}{1.3}
\begin{tabular*}{\linewidth}{@{\extracolsep{\fill}}lcccc@{}}
\toprule
Product & Row blocks & Samples per iteration & Time per sample & Time per iteration\\
\midrule
$F(h)Q_{\rm h}$ & $O(1)$ & $\widetilde O(n^{7/4})$ & $\widetilde O(n)$ & $\widetilde O(n^{11/4})$\\
$F(h)Q_{\rm l}\Lambda_{\rm l},\ E_+^\top\A(h)E'$ & $\widetilde O(\sqrt K/\ell)$ & $\widetilde O(n^{3/2}\ell)$ & $\widetilde O(n\sqrt K/\ell)$ & $\widetilde O(n^{11/4})$\\
\bottomrule
\end{tabular*}
\caption{Amortized costs of processing full batches at a fixed level of the segment tree for $R_g=K\ell^2$ and $F(h):=\mathcal F_E(D_{uv}h)$. The bounds in the second row apply to each of the two products.}
\label{tab:overview_batch}
\end{table}

The choice $R_g=K\ell^2$ also explains the eigenvalue threshold $\sqrt K/\ell$. Since $\tr[X_vX_v^\top]=O(K)$, the matrix $Q_{\rm h}$ has only $O(\sqrt K\,\ell)=O(\sqrt{R_g})$ columns. Thus, after transposing $\mathcal F_E(D_{uv}h)Q_{\rm h}$, we have only $O(1)$ row blocks in Figure~\ref{fig:overview_batch}, giving $\widetilde O(n)$ time per sample. For the other two products, $q=\widetilde O(K)$ gives $\widetilde O(\sqrt K/\ell)$ row blocks and hence $\widetilde O(n\sqrt K/\ell)$ time per sample. As shown in Table~\ref{tab:overview_batch}, the factor of $\ell$ in the number of samples cancels the factor of $1/\ell$ in the time per sample. Thus, at each level of the segment tree, processing the full batches for all three products takes $\widetilde O(n^{11/4})$ amortized time per iteration.

Lemma~\ref{lem:sampled_product_cost} shows that incorporating the correction $\D_v$, multiplying by the right factor $E_2$, and multiplying the resulting coefficient array by $D_{uv}$ for the old block all fit within the same runtime bound. Summing over the $O(\log H)$ levels of the segment tree gives $\widetilde O(n^3)$ time per epoch, or $\widetilde O(n^{11/4})$ amortized time per iteration (Lemma~\ref{lem:segment_tree_cost}).

\subsubsection{Restoring epoch coordinates and exact recomputation (\texorpdfstring{$\Dref$}{Dref})}
\label{sec:overview_ref}

So far, we have assumed that the starting slack $T$ of each epoch satisfies $\|T-I\|_{\op}\le b$ for a small constant $b>0$. How do we restore this guarantee at the start of the next epoch? Let $S$ be the exact slack at the end of the current epoch. We choose an invertible matrix $J$ to change the coordinates:
\[
    T':=JSJ^\top,\qquad A_i\gets JA_iJ^\top\quad\forall i\in[m],
\]
where $T'$ is the next starting slack. This adds only a constant to the log barrier, leaving the gradient and Hessian unchanged. A na\"ive approach is simply to choose $J=S^{-1/2}$ so that $T'=I$. However, applying a dense $J$ to all $m$ coefficient matrices costs $\widetilde O(n^{25/8})$ time, exceeding our target of $\widetilde O(n^3)$ per epoch. So we need to amortize this cost.

To ensure $\|T'-I\|_{\op}\le b$, it suffices to set the eigenvalues of $S$ outside $[1-b,1+b]$ to $1$ while leaving all other eigenvalues unchanged. Specifically, for each eigenvector $u_j$ of $S$ with eigenvalue $\lambda_j$ outside this interval, we set $Ju_j=\lambda_j^{-1/2}u_j$, so that $JSJ^\top u_j=u_j$. 
How many eigenvalues do we need to change? Even a small change in the slack can move many eigenvalues just outside $[1-b,1+b]$. Following the potential argument of~\cite{jklps20} for low-rank slack updates, we charge each change of coordinates to a decrease in potential. Here we measure the drift from the identity by
\[
    \Psi(S):=E_I(S)=\tr[S+S^{-1}-2I]=\sum_{j=1}^n\frac{(\lambda_j-1)^2}{\lambda_j}.
\]
We choose a threshold $D_\Psi\ge H$ and ensure that the potential is at most $D_\Psi^2$ at the start of each epoch. $\Dref$ proceeds as follows.
\begin{itemize}
    \item \emph{Full change.} If $\Psi(S)>D_\Psi^2$, we choose $J$ so that $T'=I$. This decreases the potential by more than $D_\Psi^2$.
    \item \emph{Low-rank change.} Otherwise, we let $\mathcal I:=\{j:|\lambda_j-1|>b/2\}$ and set
    \[
        J:=I+\sum_{j\in\mathcal I}(\lambda_j^{-1/2}-1)u_ju_j^\top.
    \]
    Since the selected eigenvectors are orthonormal, $\rank(J-I)=|\mathcal I|$. Each selected eigenvalue becomes $1$, so its contribution to the potential drops from $\Omega(1)$ to zero. Thus, the potential decreases by $\Omega(|\mathcal I|)$.
\end{itemize}
By the drift bound~\eqref{eq:overview_slack_drift}, $\Psi$ increases by at most $O(D_\Psi H)$ during each epoch of $H$ iterations (Lemma~\ref{lem:epoch_restart_rank}). Since $\Psi$ is initially at most $1$ and remains nonnegative, the total decrease due to changes of coordinates over $q$ iterations is at most $O(qD_\Psi)$. Comparing this bound with the decrease in each of the two cases gives
\[
    \#\{\text{full changes}\}=O(q/D_\Psi),\qquad
    \sum_{\text{low-rank changes}}|\mathcal I|=O(qD_\Psi).
\]

\paragraph{Running time.}
By Lemma~\ref{lem:tensor_products}, a full change takes $\widetilde O(n^{25/8})$ time and a change of rank $|\mathcal I|$ takes $\widetilde O(n^3+|\mathcal I|n^{7/3})$ time. Since we change coordinates at most once per epoch, the preceding bounds give the following amortized running time per iteration for $D_\Psi:=n^{3/8}$~\eqref{eq:coordinate_change_cost}:
\[
    \widetilde O(
        \underbrace{\frac{n^{25/8}}{D_\Psi}}_{\text{full changes}}
        +\underbrace{\frac{n^3}{H}+n^{7/3}D_\Psi}_{\text{low-rank changes}}
    )=\widetilde O(n^{11/4}).
\]

We keep the current iterate and use the last proxy Hessian $P^-$ as $P_0$ for the new epoch. In the new coordinates, $\Dref$ computes $T'$, $(T')^{-1}$, and $\A^*((T')^{-1})$ exactly. We set $\widehat S=T'$, discard the old correction and head block estimates, and build fresh sketches for $\Dsamp$. This takes $\widetilde O(n^3)$ time per epoch, giving the $n^3/H$ term in~\eqref{eq:overview_target}.

\subsubsection{Putting the pieces together}
\label{sec:overview_complete}

\paragraph{One iteration.}
Figure~\ref{fig:overview_modules} and Algorithm~\ref{alg:derivative_oracle} show how the six data structures interact. Recall that $\Dinv$ needs a correction to update the sampled slack, while $\Dmet$ needs the sampled slack to compute the correction. Which one do we compute first?

At the start of each epoch, $\Dref$ computes the exact slack $T$, $\Dsamp$ builds fresh sketches, and $\Dinv$ sets $\widehat S_0=T$. At iteration $i>0$, we use the correction $\D_{i-1}$ computed at the \emph{previous} iteration. Indeed, recall that the residual $\B_i=\A - \D_i$. For the Newton step $h$ just taken, the guarantee of $\Dmet$ and the short-step guarantee give
\[
    \|\B_{i-1}(h)\|_F\le\|h\|_{M_{i-1}}\le O(1) \|h\|_{Q_{i-1}}=O(1).
\]
Thus, $\Dinv$ can update $\widehat S_{i-1}$ by adding $\D_{i-1}(h)$ exactly and estimating $\B_{i-1}(h)$ using $\Dsamp$.

Once $\widehat S_i$ is available, $\Dinv$ computes its inverse and the local factor $L_i$. Then $\Dmet$ computes $\D_i$ and $M_i$, which $\Dhead$ uses to update the head block estimate. Finally, $\Dest$ uses $\widehat\J_i$ to construct the proxy Hessian and $\widehat\J_i^*(Z_U)$ to estimate the gradient. The nuclear-norm guarantee~\eqref{eq:overview_head_nuclear_error} allows us to reuse $\widehat\J_i$ even when $Z_U$ depends on the samples used to compute it.

Proposition~\ref{prop:oracle_correctness} bounds the probability of a first failure in the ideal process. By the coupling of Lemma~\ref{lem:adaptive_entry_sampling}, the oracle therefore satisfies~\eqref{eq:overview_oracle} simultaneously at all iterations with high probability. Proposition~\ref{prop:oracle_prefix_cost} gives an amortized running time of $\widetilde O(n^{11/4+o(1)})$ per iteration.

\paragraph{Initialization and primal reconstruction.}
How do we find an initial point on the central path and ensure that the Hessian is invertible even when $A_1,\ldots,A_m$ are linearly dependent? Following~\cite[Section~15]{sz26}, we introduce a scalar variable $z$ and minimize $b^\top y+\mu z$ subject to
\[
    \Sp(y,z):=\diag(
        \underbrace{S(y)+(z-\xi)I_n}_{n\times n},\,
        \underbrace{\diag(L^++y)}_{m\times m},\,
        \underbrace{\diag(L^--y)}_{m\times m},\,
        \underbrace{z}_{1\times 1},\,
        \underbrace{2Z-z}_{1\times 1}
    )\succeq0.
\]
Here $\mu>0$ is the penalty on $z$, $\xi>0$ is a small margin, and $L^+,L^-\in\R^m$ have positive entries. The last four blocks impose $-L_i^+\le y_i\le L_i^-$ for all $i\in[m]$ and $0\le z\le2Z$. The augmented slack has order $N=n+2m+2$ in $p=m+1$ variables. The box constraints ensure that the Hessian is positive definite even when $A_1,\ldots,A_m$ are linearly dependent. In~\cite[Section~15]{sz26}, an auxiliary path-following procedure finds a near-central point for the matrix Lee--Sidford barrier. For the logarithmic barrier, we can start directly on the central path. Specifically, we choose $t_0$ and the asymmetric box widths $L_i^\pm$ so that $u_0=(0,Z)$ is an exact center for the objective $b^\top y+\mu z$. Lemma~\ref{lem:exact_initialization} shows how to compute these parameters and a diagonal proxy Hessian $P_{\rm init}$ in $O(n^3)$ time.

Primal recovery also simplifies. The algorithm in~\cite[Section~16]{sz26} uses a modified Newton iteration. Here, it suffices to form the exact Hessian once and solve one linear system (Lemma~\ref{lem:primal_dual_recovery}). This takes $n^{25/8+o(1)}$ time, within our total running time of $n^{13/4+o(1)}$.

\FloatBarrier
\Needspace{15\baselineskip}
\subsection{Organization}
Section~\ref{sec:mathematical_preliminaries} gives the preliminaries. Section~\ref{sec:main_algorithm} presents our algorithm for $m=\Theta(n)$ and reduces its analysis to the guarantees of the six data structures in Figure~\ref{fig:overview_modules}. Section~\ref{sec:path_following} proves the path-following, initialization, and recovery lemmas. Sections~\ref{sec:reference_maintenance} and~\ref{sec:adaptive_entry_sampler} describe how we choose the coordinates and prepare the entry sampler at the start of each epoch. Section~\ref{sec:inverse_maintenance} maintains the sampled slack and its inverse. Section~\ref{sec:metric_maintenance} constructs the correction and the metric, which Section~\ref{sec:head_block_maintenance} uses to maintain the head block on a segment tree. Section~\ref{sec:derivative_estimation} uses the same head block estimate to construct the proxy Hessian and estimate the gradient. It also proves that the oracle satisfies~\eqref{eq:overview_oracle} at every iteration with high probability. Section~\ref{sec:oracle_running_time} bounds the running time of the oracle.

Appendix~\ref{sec:rectangular_sdp} extends the main algorithm to $1\le m\le n^2$. Appendix~\ref{sec:large_m} gives a second algorithm that evaluates the gradient exactly for $m\ge n$ and compares the running times of the dense SDP solvers. Appendix~\ref{sec:input_sparsity} gives our algorithm for sparse SDPs.
\section{Preliminaries}
\label{sec:mathematical_preliminaries}

\subsection{Notation}
For every positive integer $m$, we define $[m]:=\{1,\ldots,m\}$. For a vector $x\in\mathbb R^d$, we define its Euclidean norm by $\|x\|_2:=(\sum_{i=1}^d x_i^2)^{1/2}$. For a real matrix $A\in\mathbb R^{a\times b}$, we define its operator norm and Frobenius norm by
\[
 \|A\|_{\mathrm{op}}:=\sup_{\|x\|_2=1}\|Ax\|_2, \qquad \|A\|_F:=\sqrt{\tr[A^\top A]} =(\sum_{i=1}^a\sum_{j=1}^b A_{ij}^2)^{1/2}.
\]
For matrices of the same dimensions, we define the Frobenius inner product by $\langle A,B\rangle_F:=\tr[A^\top B]$. We omit the subscript when the meaning is clear. Let $\mathbb S^n$ denote the real symmetric $n\times n$ matrices. For $A,B\in\mathbb S^n$, we write $A\succeq B$ when $A-B$ is positive semidefinite and $A\succ B$ when $A-B$ is positive definite. We write $I$ for the identity matrix of the dimension determined by context.

For $M\succ0$, we write $\|h\|_M^2=h^\top Mh$. The dual norm is $\|g\|_{M^{-1}}=\sup_{\|h\|_M\le1} g^\top h$. We write $\sym X=(X+X^\top)/2$. We use the nuclear norm $\|X\|_*$ through the inequalities
\[
 |\langle X,Y\rangle|\le\|X\|_*\|Y\|_{\op},\qquad \|AB\|_*\le\|A\|_F\|B\|_F,\qquad \|X\|_F\le\|X\|_*.
\]
The first is duality of the operator and nuclear norms. The second follows by this duality and Cauchy--Schwarz in the Frobenius inner product.

\paragraph{Matrix-valued linear maps.}
We identify $\A:\R^p\to\R^{a\times b}$ with the $ab\times p$ array whose $j$th column is $\ve(\A(e_j))$. Here $e_j$ denotes a standard basis vector. Rows of the array are indexed by \emph{ordered} pairs, even when its columns represent symmetric matrices. The adjoint $\A^*$ takes $X$ to $(\langle\A(e_j),X\rangle)_j$. We write $\|\A\|_{\HS}^2=\sum_j\|\A(e_j)\|_F^2$ for the squared Hilbert--Schmidt norm of the map. Its operator norm uses the Euclidean norm in the domain and the Frobenius norm in the range.

For $M\succ0$, take any factor $F_M$ satisfying $F_M F_M^\top=M^{-1}$. An error map $\Delta$ has \emph{error at most $\eta$ in $M$} if
\begin{equation}\label{eq:map_error}
 \|\Delta(h)\|_F\le\eta\|h\|_M\quad\text{for all }h, \quad\text{equivalently}\quad \|\Delta F_M\|_{\op}\le\eta.
\end{equation}
Here and below $\Delta F_M$ denotes composition on the right. A relative-$\eta$ approximation $P$ to a positive definite $Q$ satisfies $(1-\eta)Q\preceq P\preceq(1+\eta)Q$. The symbol $A\asymp B$ for positive matrices means two-sided comparison in this order up to positive absolute constants. We use the same convention for scalars.

\subsection{Fast matrix multiplication}
\label{sec:rectangular_matrix_multiplication}
We define $\Tmat(a,b,c)$ to be the arithmetic time to multiply an $a\times b$ matrix by a $b\times c$ matrix. For nonnegative real numbers $a,b,c$, we define $\omega(a,b,c)$ to be the infimum of the exponents $\tau$ for which matrices of dimensions $\lceil L^a\rceil\times\lceil L^b\rceil$ and $\lceil L^b\rceil\times\lceil L^c\rceil$ can be multiplied by arithmetic circuits of size $O(L^\tau)$ as $L\to\infty$. We write $\omega=\omega(1,1,1)$. An upper bound stated with $\omega$ in the exponent is understood with the exponent slack specified below.

\paragraph{Transposition.}
We count input and output access in $\Tmat$ and use bilinear algorithms. The transposition principle~\cite{hm73} gives
\[
 \Tmat(a,b,c)=O(\Tmat(a,c,b)),
\]
and similarly for every permutation of the three dimensions, with universal constant overhead. A proof in the present cost model is given in~\cite[Lemma~7.1]{sz26}. These comparisons concern literal arithmetic costs.

\paragraph{Tensor composition.}
Tensor products of matrix-multiplication algorithms imply $\omega(u+v)\leq\omega(u)+\omega(v)$ for nonnegative dimension-exponent triples $u,v$. Rescaling the base dimension gives $\omega(cu)=c\omega(u)$ for $c\geq0$. These two properties yield $\omega(\theta u+(1-\theta)v)\leq\theta\omega(u)+(1-\theta)\omega(v)$ for $\theta\in[0,1]$, by tensor powers and padding. See~\cite{lr83} and~\cite[Lemma~3.6]{jklps20} for the one-parameter case.

The following fact summarizes the square and rectangular matrix multiplication bounds used throughout this paper.

\begin{fact}[Matrix multiplication]
\label{fact:rectangular_thresholds}
Over every field, the exponent of square matrix multiplication is $\omega=\omega(1,1,1)=9/4$~\cite{o26b,OAIb}. Over fields of characteristic zero, Uzna\'nski~\cite[Theorem~1.1]{u26} showed that for $a\geq b\geq c\geq0$,
\[
 \omega(a,b,c)\leq
 \begin{cases}
 a+b, & c\leq ab/(a+b),\\[2pt]
 \dfrac{a+b+c}{2}+\dfrac14(\dfrac{ab}{c}+\dfrac{ac}{b}+\dfrac{bc}{a}), & c>ab/(a+b),
 \end{cases}
\]
where we interpret $ab/(a+b)$ as zero if $a=b=0$. In particular,
\[
 \omega(1,1,1/2)=2,\qquad \omega(2,1,2/3)=3,\qquad \omega(2,1,1)\leq25/8.
\]
\end{fact}

The transposition principle extends Fact~\ref{fact:rectangular_thresholds} to every ordering of the three dimensions. Matrix-multiplication flattenings give $\omega(a,b,c)\geq\max\{a+b,a+c,b+c\}$, so the first case holds with equality. In particular $\omega(1,1,1/2)=2$. Consequently, for each fixed $\epsilon>0$, $\Tmat(n,n,\lceil\sqrt n\rceil)=O_\epsilon(n^{2+\epsilon})$. All costs written with $o(1)$ exponent slack below have this meaning. 

\paragraph{Other linear algebra operations.}
Block elimination gives the same exponent as square multiplication for positive definite inversion, Cholesky factorization, and triangular solves with a square right-hand side. For example, we factor the leading half, solve for the off-diagonal block, form the Schur complement, and recurse. Both recursive dimensions are at most $\lceil n/2\rceil$. We use Cholesky to compute $F_M$ in~\eqref{eq:map_error}.

An exactly orthonormal basis for the span of a list of at most $n$ vectors in $\R^n$ can also be computed in $n^{\omega+o(1)}$ time. We bisect the list, find a basis of its first half, project this basis out of the second half, and recurse on the projected list. We drop a zero singleton and normalize a nonzero singleton. For a sublist of width $w$, projection costs $O(nw^{\omega-1+o(1)})$ by blocking the $n$ rows. We sum over the $O(\log n)$ levels. Recording the index of each nonzero singleton selects a basis from the original vectors. Indeed, at each bisection, the selected vectors in the second half are independent modulo the span of the first half and span the quotient. Applying the construction to the columns of a complementary projection gives an exactly orthonormal basis for its range.

\paragraph{Spectral computations.}
Matrix square roots in the analysis denote positive square roots. For simplicity, Section~\ref{sec:intro_overview} describes the spectral computations using exact eigendecompositions. The algorithm uses only scalar square roots, Cholesky factorizations, and the following approximate diagonalization. The computed eigenvectors are exactly orthonormal, so we can use them as a basis without any further change of metric.

\begin{lemma}[Approximate diagonalization]\label{lem:approximate_diagonalization}
Given $A\in\mathbb S^n$ with $\|A\|_{\op}\le B$ and $0<e<B$, one can deterministically compute an orthogonal matrix $U$ and a diagonal matrix $D$ satisfying
\[
 D_{ii}=u_i^\top A u_i,\qquad \|A-UDU^\top\|_F\le e
\]
in $n^{\omega+o(1)}\log^{O(1)}(2nB/e)$ operations. Here $u_i$ is column $i$ of $U$.
\end{lemma}
\begin{proof}
This is the rescaled form of~\cite[Lemma~7.4]{sz26}. We give the orthogonalization argument. We apply~\cite[Proposition~1.1 and Corollary~C.2]{s25} to the real symmetric matrix $A/B$, with $\epsilon_0=e/(32nB)$. In the stated arithmetic model we obtain a real matrix $V$ and a diagonal matrix $D_0$ such that
\[
 \|A/B-VD_0V^\top\|_{\op}\le\epsilon_0,\qquad \|V^\top V-I\|_{\op}\le\epsilon_0/n^2 .
\]
In particular $\|V\|_{\op}\le2$ and $\|D_0\|_{\op}\le2$, the latter by multiplying the first approximation by $V^{-1}$ and $V^{-\top}$.

We write $G=V^\top V=R^\top R$ with $R$ upper triangular and positive on the diagonal. Then $U=VR^{-1}$ is exactly orthogonal. To bound the change, observe that
\[
 \|U-V\|_F^2=\|R-I\|_F^2 \le\tr[G]-n-\log\det G \le\|G-I\|_F^2\le\epsilon_0^2 .
\]
For the first inequality, we expand the trace as $\|R\|_F^2$ and use $\log r\le r-1$ on the diagonal. For the second, we apply $x-1-\log x\le(x-1)^2$ to the eigenvalues of $G$ in $[1/2,3/2]$. Thus replacing $V$ by $U$ costs at most $6\epsilon_0$ in Frobenius norm in the scaled reconstruction. It follows that
\[
 \|A-BUD_0U^\top\|_F\le B(\sqrt n+6)\epsilon_0\le e.
\]
Taking the diagonal of $U^\top A U$ minimizes this Frobenius error over diagonal choices, so it gives the asserted $D$. The additional work consists of a constant number of square products, one Cholesky factorization and a triangular solve.
\end{proof}

\subsection{Concentration inequalities}
\label{sec:concentration_inequalities}
We use the matrix Freedman inequality to control the accumulation of estimation errors under adaptive updates and Gaussian norm estimates to analyze the sketches and probes in Section~\ref{sec:adaptive_entry_sampler}.

\begin{fact}[Matrix Freedman inequality~{\cite[Theorem~1.2 and Corollary~1.3]{tropp11}}]\label{fact:matrix_freedman}
Let $X_j$ be $a\times b$ real matrices adapted to a filtration, with $\E_{j-1}X_j=0$ and $\|X_j\|_{\op}\le L$, where $\E_{j-1}$ conditions on the preceding sigma-field. Suppose that at every prefix
\[
 \max\{ \|\sum_{j\le k}\E_{j-1}[X_jX_j^\top]\|_{\op}, \|\sum_{j\le k}\E_{j-1}[X_j^\top X_j]\|_{\op} \}\le v .
\]
Except with probability at most $\alpha$, simultaneously at all prefixes,
\[
 \|\sum_{j\le k}X_j\|_{\op} \le C(\sqrt{v\log((a+b)/\alpha)}+L\log((a+b)/\alpha))
\]
for an absolute constant $C$.
\end{fact}
For a column vector the conditional expected squared length bounds both variances. For independent samples this gives the matrix Bernstein bound. In either case, stopping before a violated predictable condition amounts to replacing subsequent increments by zero.

\begin{fact}[Gaussian norm estimates]\label{fact:gaussian_norms}
Let $G$ have $s$ rows of independent $\mathcal N(0,1/s)$ entries. For every fixed $x$ and $0<\eta<1$,
\[
 \Pr[\,|\|Gx\|_2^2-\|x\|_2^2|>\eta\|x\|_2^2\,] \le 2\exp(-s\eta^2/8).
\]
If $g$ is a standard Gaussian vector and $\|D\|_{\HS}^2\le\sigma$ with $\sigma>0$, then $\E[\exp(\|Dg\|_2^2/(4\sigma))]\le e^{1/2}$.
\end{fact}
\begin{proof}
For $x\ne0$, $s\|Gx\|_2^2/\|x\|_2^2$ has the chi-square law with $s$ degrees of freedom. Applying the exponential moment bound with moment generating function $(1-2t)^{-s/2}$ gives the first claim. For the second, let $\lambda_i$ be the squared singular values of $D$. The logarithm of the moment is $-\frac12\sum_i\log(1-\lambda_i/(2\sigma))\le\sum_i\lambda_i/(2\sigma)$.
\end{proof}

\section{Main algorithm and data structures}
\label{sec:main_algorithm}
This section states the main result for $m=\Theta(n)$, the algorithm, and the guarantees of its data structures. The algorithm is a short-step interior-point method for the logarithmic barrier of a single augmented SDP of order $N=n+2m+2$ in $p=m+1$ variables. We choose the scalar blocks of this SDP so that a point that we know is an exact center for the objective that we want to optimize. From this point on, the algorithm increases the path parameter at a fixed rate and performs one iteration at each new value. An iteration needs only a constant-factor approximation of the Hessian and an estimate of the gradient, and six data structures provide them in amortized time $n^{11/4+o(1)}$.

\begin{theorem}[Dense SDP with a comparable number of constraints]
\label{thm:dense_square_sdp}
Fix positive constants $c_-,c_+$ and suppose $c_-n\le m\le c_+n$. Let $A_1,\ldots,A_m,C\in\mathbb S^n$ and $b\in\mathbb R^m$. Define $\mathcal M(X)_i:=\tr[A_iX]$, $S(y):=\sum_{i=1}^m y_iA_i-C$, and $\mathrm{OPT}:=\min\{b^\top y:S(y)\succeq0\}$. Suppose that $B\ge1$ and $\rho>0$ are given and that there exist an optimum $y_*$ and a strictly feasible point $y_{\rm f}$ satisfying
\[
 \|y_*\|_\infty,\|y_{\rm f}\|_\infty\le B, \qquad S(y_{\rm f})\succeq\rho I.
\]
For $0<\epsilon\le1$ and $0<\beta<1/2$, define
\[
 a:=(\sum_{i=1}^m\|A_i\|_F^2)^{1/2},\qquad \kappa:=2+n+m+B+a+\|C\|_F+\|b\|_1+ \rho+\rho^{-1}+\epsilon^{-1}.
\]
There is a randomized algorithm that, with probability at least $1-\beta$, returns $y$ and an explicit $X\succeq0$ such that
\[
 S(y)\succ0,\qquad 0\le b^\top y-\mathrm{OPT}\le\epsilon,
\]
\[
 \|\mathcal M(X)-b\|_1\le\epsilon, \qquad \tr[CX]\ge\mathrm{OPT}-\epsilon.
\]
It uses $O(\sqrt n\log\kappa)$ iterations, with amortized cost $n^{11/4+o(1)}\log^{O(1)}(\kappa/\beta)$ per iteration and total cost, including initialization and recovery, of
\[
 n^{13/4+o(1)}\log^{O(1)}(\kappa/\beta).
\]
The model counts arithmetic operations, comparisons, positive scalar square roots, and independent standard Gaussian samples as unit-cost operations. The matrix multiplication bounds are those of \cite[Theorem 1.1]{u26}.
\end{theorem}

Throughout the paper, it suffices to prove the guarantees for $0<\epsilon<1/2$. For $1/2\le\epsilon\le1$, we can run the algorithm with accuracy $1/4$, which changes $\kappa$ by at most a constant factor.

The following corollary bounds the running time of any prefix of the algorithm, including all preprocessing performed so far.

\begin{corollary}[Cost of a prefix]\label{cor:dense_prefix_cost}
For every prefix of $q$ iterations the arithmetic cost, including all preparations made in this prefix, is at most
\[
 (n^{3+o(1)}+q n^{11/4+o(1)}) \log^{O(1)}(2n(q+1)/\beta).
\]
\end{corollary}

The additive term is of the order of the input size $\Theta(mn^2)$, up to logarithms and exponent slack. In particular, initialization avoids forming the coefficient Gram matrix. For that product, the bound given by Fact~\ref{fact:rectangular_thresholds} is $n^{25/8+o(1)}$.

This section is organized as follows. Section~\ref{sec:path_following_oracle} gives the path-following algorithm and the interface between its iterations and the oracle that estimates the two derivatives. Section~\ref{sec:hub_structures} gives the oracle as a sequence of calls to six data structures, and Section~\ref{sec:hub_interfaces} states one theorem for each data structure. Section~\ref{sec:main_theorem_proof} proves Theorem~\ref{thm:dense_square_sdp} using the oracle's guarantee. Table~\ref{tab:main_theorem_roadmap} lists where each statement is proved.

\begin{table}[!htb]
\centering\small
\begin{tabularx}{\linewidth}{@{}llXl@{}}
\toprule
Section & Component & Task & Main statements\\
\midrule
\ref{sec:path_following} & Path following & Short step, movement of the slack, initialization and recovery & Lemmas~\ref{lem:short_step}--\ref{lem:primal_dual_recovery}\\
\ref{sec:reference_maintenance} & $\Dref$ & Coordinates and exact recomputation at the start of an epoch & Theorem~\ref{thm:ref_interface}\\
\ref{sec:adaptive_entry_sampler} & $\Dsamp$ & Adaptive entry sampling, matrix products, and Gram matrices & Theorem~\ref{thm:samp_interface}\\
\ref{sec:inverse_maintenance} & $\Dinv$ & One sampled slack and its inverse & Theorem~\ref{thm:inv_interface}\\
\ref{sec:metric_maintenance} & $\Dmet$ & Correction, metric, and comparison of two iterations & Theorem~\ref{thm:met_interface}\\
\ref{sec:head_block_maintenance} & $\Dhead$ & Reuse of the head block on a segment tree & Theorem~\ref{thm:head_interface}\\
\ref{sec:derivative_estimation} & $\Dest$ & Both derivative estimates and simultaneous success of the oracle & Theorem~\ref{thm:est_interface}, Proposition~\ref{prop:oracle_correctness}\\
\ref{sec:oracle_running_time} & All & Running time of the oracle & Proposition~\ref{prop:oracle_prefix_cost}\\
\bottomrule
\end{tabularx}
\caption{The guarantees used in the proof of Theorem~\ref{thm:dense_square_sdp} and the sections in which we prove them.}
\label{tab:main_theorem_roadmap}
\end{table}

\subsection{Path following and the oracle}
\label{sec:path_following_oracle}
Consider an affine pencil $\mathcal S(u)=\A(u)-C_0$ of order $N$ in $p$ variables. Its linear part $\A$ is injective, and the set $\{u:\mathcal S(u)\succ0\}$ is nonempty and bounded. For an objective $c\in\R^p$ and a parameter $t>0$, we define
\begin{equation}\label{eq:barrier_derivatives}
 \begin{aligned}
 f_t(u)&=t c^\top u-\log\det\mathcal S(u),& R(u)&=\mathcal S(u)^{-1},\\
 g_t(u)&=\nabla f_t(u)=tc-\A^*R(u),& Q(u)&=\nabla^2 f_t(u).
 \end{aligned}
\end{equation}
Differentiating the inverse gives, with $R=R(u)$,
\[
 Q(u)h=\A^*(R\A(h)R),\qquad \|h\|_{Q(u)}=\|R^{1/2}\A(h)R^{1/2}\|_F.
\]
In particular $Q(u)\succ0$. Let $x_t$ be the unique minimizer of $f_t$, called the \emph{exact center}. It exists by boundedness and blowup of the barrier at the boundary of the domain. We define the Newton decrement $\lambda_t(u)=\|g_t(u)\|_{Q(u)^{-1}}$.

\paragraph{The oracle condition.}
At a query $(u,t)$, the algorithm needs a symmetric matrix $P$ and a vector $\widehat g$ satisfying
\begin{equation}\label{eq:oracle_guarantee}
 \tfrac12 Q(u)\preceq P\preceq 2Q(u),\qquad \|\widehat g-g_t(u)\|_{Q(u)^{-1}}\le10^{-4}.
\end{equation}
We call $P$ a \emph{proxy Hessian}, and we call the procedure that returns $P$ and $\widehat g$ the \emph{oracle}. The gradient error is measured at the actual query, even though $u$ depends on the earlier outputs of the oracle. The next iterate is always $u-\frac25P^{-1}\widehat g$. Algorithm~\ref{alg:dense_sdp_solver} is the complete solver.

\begin{algorithm}[!htb]
\caption{High-accuracy SDP solver for $m=\Theta(n)$}
\label{alg:dense_sdp_solver}
\begin{algorithmic}[1]
\Procedure{DenseSDP}{$A_1,\ldots,A_m,C,b,B,\rho,\epsilon,\beta$}
 \State Form $\Sp,c,u_0,t_0,P_{\rm init}$ by Lemma~\ref{lem:exact_initialization}.
 \State $N\gets n+2m+2$, \quad $p\gets m+1$, \quad $j\gets0$, \quad $P^-\gets P_{\rm init}$.
 \State $\Dref.\proc{Init}(\Sp,u_0,P_{\rm init})$ \Comment{scaled pencil and first reference}
 \While{$t_j<200N/\epsilon$}
   \State $t_{j+1}\gets(1+1/(2000\sqrt N))\,t_j$.
   \State $(P_j^{\rm out},\widehat g_j)\gets\Call{Oracle}{u_j,t_{j+1},j}$ \Comment{Algorithm~\ref{alg:derivative_oracle}}
   \State $u_{j+1}\gets u_j-\frac25 (P_j^{\rm out})^{-1}\widehat g_j$.
   \State $j\gets j+1$.
 \EndWhile
 \State Compute $R,Q,g$ at $(u_j,t_j)$ in the original coordinates of the augmented pencil.
 \State $h\gets Q^{-1}g$, \quad $X_{\rm p}\gets (R+R\A(h)R)/t_j$.
 \State \Return the $y$ component of $u_j$ and the first $n\times n$ block of $X_{\rm p}$.
\EndProcedure
\end{algorithmic}
\end{algorithm}

\paragraph{Iterations and epochs.}
An \emph{iteration} is one round of the loop of Algorithm~\ref{alg:dense_sdp_solver}: it increases the parameter, calls the oracle once, and updates the point. The iterate $u_j$ has completed $j$ iterations. Iteration $j$ uses the slack at $u_j$ and the parameter $t_{j+1}$. When we analyze this iteration, we compare its slack to the slack at $x_{t_j}$, the center for the parameter \emph{before} the increase. The entire sequence of these centers is fixed by the input. An \emph{epoch} consists of $H$ successive iterations, where $H$ is the largest power of two at most $N^{1/4}$. The last epoch can end early. The \emph{start} of an epoch is its first iteration.

\begin{definition}[Valid prefix]\label{def:valid_prefix}
A prefix of the run that reaches iteration $j$ is \emph{valid} if it starts as in Algorithm~\ref{alg:dense_sdp_solver}, uses the stated parameter changes and updates, and every earlier output of the oracle satisfies~\eqref{eq:oracle_guarantee}.
\end{definition}

The deterministic bounds of Section~\ref{sec:path_following} hold on every valid prefix: the Newton decrement stays at most $1/100$, every update is short (Lemma~\ref{lem:short_step}), and the slack moves slowly (Lemma~\ref{lem:endpoint_comparison}).

It therefore suffices to guarantee~\eqref{eq:oracle_guarantee} along the path generated by Algorithm~\ref{alg:dense_sdp_solver}, where each query may depend on the preceding outputs of the oracle.

\begin{theorem}[Guarantee of the oracle]\label{thm:oracle_guarantee}
For the queries of Algorithm~\ref{alg:dense_sdp_solver}, there is an implementation of \proc{Oracle} that satisfies~\eqref{eq:oracle_guarantee} at every iteration with probability at least $1-\beta$. Its cost through any $q$ iterations, including preprocessing, is at most
\[
 (N^{3+o(1)}+qN^{11/4+o(1)}) \log^{O(1)}(2N(q+1)/\beta).
\]
The cost bound holds also on histories on which the algorithm reports failure.
\end{theorem}

We prove the probability assertion jointly for the outputs and for the internal estimates used to produce them. This distinction matters because a correct output by itself need not certify the accuracy of the stored state.

\subsection{The oracle and its six data structures}
\label{sec:hub_structures}
The oracle works with the augmented pencil~\eqref{eq:augmented_pencil} of order $N=n+2m+2$ in $p=m+1$ variables. In particular, $p=O(N)$ and $N=\Theta(n)$. We write $S$ for the current slack, $R$ for its inverse, and $\A$ for the linear part of the pencil in the current coordinates. The $N^2\times p$ array whose $j$th column is $\ve(\A(e_j))$ is the \emph{coefficient tensor}. The analysis of Sections~\ref{sec:inverse_maintenance}--\ref{sec:derivative_estimation} uses an \emph{ideal process} in which every sampled entry has a prescribed law. Theorem~\ref{thm:samp_interface}(a) couples the implementation with this process.

Algorithm~\ref{alg:derivative_oracle} implements the oracle in the order shown in Figure~\ref{fig:overview_modules}. Let $P^-$ be the proxy Hessian returned at the previous iteration, with $P^-=P_{\rm init}$ before the first iteration. At the start of an epoch, we keep the current iterate and let $P_0=P^-$. We recompute the slack exactly, build fresh sketches, and reset the correction, the selected directions, and the head block. At each subsequent iteration $i$, we use the previous correction $\D_{i-1}$ to update the sampled slack. Only then do we compute $\D_i$ and $M_i$, which we use to update the head block estimate. Finally, $\Dest$ uses the same estimate for both derivatives.

Algorithms~\ref{alg:structures_a}--\ref{alg:structures_c} give the parameters, members, invariants, and procedures of the six data structures. Tables~\ref{tab:oracle_procedures} and~\ref{tab:oracle_parameters} give the costs of the procedures and the parameter values, respectively.

\begin{table}[!htb]
\centering\small
\renewcommand{\arraystretch}{1.1}
\begin{tabularx}{\linewidth}{@{}lllX@{}}
\toprule
Procedure & Called & Amortized cost per iteration & Proved in\\
\midrule
$\Dref.\proc{StartEpoch}$ & once per epoch & $N^3/H+N^{25/8}/D_\Psi+N^{7/3}D_\Psi$ & Lemma~\ref{lem:tensor_products}, \eqref{eq:coordinate_change_cost}\\
$\Dsamp.\proc{Prepare}$ & once per epoch & $N^3/H$ & Lemma~\ref{lem:adaptive_entry_sampling}\\
$\Dinv.\proc{Update}$ & $i>0$ & $N^2KH$ & Section~\ref{sec:costs_outside_tree}\\
$\Dinv.\proc{Inverse}$ & every iteration & $N^{9/4}$ & Section~\ref{sec:costs_outside_tree}\\
$\Dmet.\proc{Update}$ & every iteration & $N^2K^{3/2}$ & Section~\ref{sec:costs_outside_tree}\\
$\Dmet.\proc{Compare}$ & by $\Dhead.\proc{Advance}$ & $N^{9/4}$ & Lemma~\ref{lem:reused_discarded_directions}\\
$\Dhead.\proc{Advance}$ & $i>0$ & $N^3/H$ & Lemma~\ref{lem:segment_tree_cost}\\
$\Dhead.\proc{Contract}$ & every iteration & $pK^3$ & Lemma~\ref{lem:sampled_product_cost}\\
$\Dest.\proc{Query}$ & every iteration & $N^2K^{3/2}+N^{9/4}$ & Section~\ref{sec:costs_outside_tree}\\
\bottomrule
\end{tabularx}
\caption{Procedures called by Algorithm~\ref{alg:derivative_oracle} and their amortized costs per iteration, up to the factors suppressed by $\costle$ in Section~\ref{sec:oracle_running_time}. Here $i$ is the iteration index within an epoch, starting at $0$. With $H\asymp N^{1/4}$, $K\asymp\sqrt N$, and $D_\Psi=N^{3/8}$, each cost is $O(N^{11/4})$. The procedures of $\Dsamp$ other than $\proc{Prepare}$ are charged to their callers.}
\label{tab:oracle_procedures}
\end{table}

\begin{algorithm}[!tb]
\caption{The oracle of one iteration}
\label{alg:derivative_oracle}
\small
\begin{algorithmic}[1]
\Procedure{Oracle}{$u,t,j$}
 \State $i\gets j\bmod H$ \Comment{local index of the iteration in its epoch}
 \If{$i=0$} \Comment{start of an epoch}
  \State $\Dref.\proc{StartEpoch}(u,P^-)$ \Comment{exact recomputation; for $j>0$, new coordinates}
  \State $\Dsamp.\proc{Prepare}(\A)$, \quad $\Dinv.\proc{Start}(T)$, \quad $\Dmet.\proc{Reset}()$
 \Else
  \State $h\gets u-u_{\rm prev}$ \Comment{Newton step taken at the preceding iteration}
  \State $\Dinv.\proc{Update}(h,\D_{i-1})$ \Comment{sampled slack update~\eqref{eq:slack_update}}
 \EndIf
 \State $(\widehat R,U,V)\gets\Dinv.\proc{Inverse}()$ \Comment{$\widehat R=\widehat S^{-1}$ and $L=I+UV^\top$}
 \State $(\D_i,M_i)\gets\Dmet.\proc{Update}(\widehat S)$ \Comment{selected directions $W_i$, correction, and metric}
 \If{$i=0$}
  \State $\Dhead.\proc{Reset}(M_0)$ \Comment{empty root block}
 \Else
  \State $\Dhead.\proc{Advance}(i,U,V,M_i,\D_i)$ \Comment{right child that starts at $i$}
 \EndIf
 \State $\widehat{\J}\gets\Dhead.\proc{Contract}(V)$ \Comment{estimate of $\J_i(h)=V^\top\A(h)V$}
 \State $(P,\widehat g)\gets\Dest.\proc{Query}(t)$ \Comment{uses $\widehat R,U,V,\D_i,M_i,\widehat{\J}$, $P^-$, and $\A^*T^{-1}$}
 \State $P^-\gets P$, \quad $u_{\rm prev}\gets u$ \Comment{store the proxy Hessian and the current iterate}
 \State \Return $(P,\widehat g)$
\EndProcedure
\end{algorithmic}
\end{algorithm}

\begin{algorithm}[!tbp]
\caption{The data structures of the oracle (I): $\Dref$ and $\Dsamp$}
\label{alg:structures_a}
\begin{algorithmic}[1]
\State \textbf{data structure} $\Dref$ \Comment{Theorem~\ref{thm:ref_interface}, Section~\ref{sec:reference_maintenance}}
\State \hspace{1.5em}\textbf{parameters}
\State \hspace{3em}$H$, $D_\Psi=N^{3/8}$ \Comment{epoch length; threshold for a full change of coordinates}
\State \hspace{3em}$b$ \Comment{width of the starting band}
\State \hspace{1.5em}\textbf{members}
\State \hspace{3em}$\A\in\R^{N^2\times p}$, $C_0\in\mathbb S^N$ \Comment{coefficient tensor and constant term, current coordinates}
\State \hspace{3em}$T$, $T^{-1}\in\mathbb S^N$ \Comment{reference slack: the slack at the start of the epoch}
\State \hspace{3em}$\A^*T^{-1}\in\R^p$ \Comment{reference trace vector}
\State \hspace{3em}$P_0\in\mathbb S^p$ \Comment{starting proxy Hessian of the epoch}
\State \hspace{1.5em}\textbf{invariant} $\|T-I\|_{\op}\le b$ and $P_0\asymp Q_0\asymp\A^*\A$
\State \hspace{1.5em}\textbf{procedures}
\State \hspace{3em}$\proc{Init}(\Sp,u_0,P_{\rm init})$ \Comment{diagonal scaling of Lemma~\ref{lem:exact_initialization}}
\State \hspace{3em}$\proc{StartEpoch}(u,P^-)$ \Comment{new coordinates; $T$, $T^{-1}$, $\A^*T^{-1}$ exactly; $P_0\gets P^-$}
\Statex
\State \textbf{data structure} $\Dsamp$ \Comment{Theorem~\ref{thm:samp_interface}, Section~\ref{sec:adaptive_entry_sampler}}
\State \hspace{1.5em}\textbf{parameters}
\State \hspace{3em}$q_0$, $\alpha$ \Comment{cap on the number of queries; failure probability}
\State \hspace{1.5em}\textbf{members}
\State \hspace{3em}balanced binary tree on $[N]^2$ \Comment{one leaf for each ordered pair}
\State \hspace{3em}$G_I$ and $G_IA_I$ at every node $I$ \Comment{hidden Gaussian sketch of the rows $A_I$}
\State \hspace{1.5em}\textbf{invariant} for accurate sketches, every draw has exactly the law~\eqref{eq:entry_sampling_weights}
\State \hspace{1.5em}\textbf{procedures}
\State \hspace{3em}$\proc{Prepare}(\A)$ \Comment{fresh sketches for the tensor of this epoch}
\State \hspace{3em}$\proc{Query}(h,d,b_0)$ \Comment{open $x=Ah-d$ with $b_0>0$ and $\|x\|_2^2\le b_0$}
\State \hspace{3em}$\proc{Draw}()$ \Comment{return an index $e$ or $\varnothing$ (Algorithm~\ref{alg:entry_sampling})}
\State \hspace{3em}$\proc{Mass}(e)$ \Comment{return the exact mass $w_e$ of the open query}
\State \hspace{3em}$\proc{Product}(\mathcal W;\D,D_0,M,\eta)$ \Comment{estimate $\mathcal W\A D_0$ with error $\eta$ in $M$}
\State \hspace{3em}$\proc{Gram}(\D,M,\eta)$ \Comment{estimate $(\A-\D)^*(\A-\D)$ within $\pm\eta M$}
\end{algorithmic}
\end{algorithm}

\begin{algorithm}[!tb]
\caption{The data structures of the oracle (II): $\Dinv$ and $\Dmet$}
\label{alg:structures_b}
\begin{algorithmic}[1]
\State \textbf{data structure} $\Dinv$ \Comment{Theorem~\ref{thm:inv_interface}, Sections~\ref{sec:local_coordinate_change} and~\ref{sec:inverse_maintenance}}
\State \hspace{1.5em}\textbf{parameters}
\State \hspace{3em}$s=\Theta(NKH\log(2N/\alpha))$ \Comment{draws per update, \eqref{eq:slack_sample_count}}
\State \hspace{3em}$\nu$, $a$ \Comment{accuracy of the sampled slack and of the factor $L$}
\State \hspace{1.5em}\textbf{members}
\State \hspace{3em}$\widehat S\in\mathbb S^N$ \Comment{sampled slack}
\State \hspace{1.5em}\textbf{invariant} $(1-\nu)S\preceq\widehat S\preceq(1+\nu)S$
\State \hspace{1.5em}\textbf{procedures}
\State \hspace{3em}$\proc{Start}(T)$ \Comment{$\widehat S\gets T$}
\State \hspace{3em}$\proc{Update}(h,\D)$ \Comment{add $\D(h)$ and an estimate of $(\A-\D)(h)$ from $s$ draws}
\State \hspace{3em}$\proc{Inverse}()$ \Comment{return $\widehat R=\widehat S^{-1}$ and $U,V$ with $L=I+UV^\top$}
\Statex
\State \textbf{data structure} $\Dmet$ \Comment{Theorem~\ref{thm:met_interface}, Section~\ref{sec:metric_maintenance}}
\State \hspace{1.5em}\textbf{parameters}
\State \hspace{3em}$\delta=1/(1000d_0)$, $\tau=\delta/100$ \Comment{loss per comparison; accuracy of a round}
\State \hspace{3em}$\rho_0=K^{-2}$ \Comment{weight of the regularization $\rho_0P_0$}
\State \hspace{1.5em}\textbf{members}
\State \hspace{3em}$W\in\R^{N\times O(K)}$ \Comment{orthonormal basis for the selected slack directions}
\State \hspace{3em}$Z(e_j)\in\R^{N\times O(K)}$, $j\in[p]$ \Comment{correction $\D(h)=WZ(h)^\top+Z(h)W^\top$}
\State \hspace{3em}$M\in\mathbb S^p$ \Comment{metric of the current iteration}
\State \hspace{1.5em}\textbf{invariant} $(\A-\D)^*(\A-\D)\preceq M$ and $M^\circ\preceq M\preceq(1+\delta)M^\circ$, see~\eqref{eq:residual_metric_bounds}
\State \hspace{1.5em}\textbf{procedures}
\State \hspace{3em}$\proc{Reset}()$ \Comment{start with an empty $W$}
\State \hspace{3em}$\proc{Update}(\widehat S)$ \Comment{extend $W$; refine $\D$ and $M$ (Algorithm~\ref{alg:metric_refinement})}
\State \hspace{3em}$\proc{Compare}(M_u,M_v)$ \Comment{projections $T_{uv}$ (reuse) and $D_{uv}$ (recompute)}
\end{algorithmic}
\end{algorithm}

\begin{algorithm}[!tb]
\caption{The data structures of the oracle (III): $\Dhead$ and $\Dest$}
\label{alg:structures_c}
\begin{algorithmic}[1]
\State \textbf{data structure} $\Dhead$ \Comment{Theorem~\ref{thm:head_interface}, Section~\ref{sec:head_block_maintenance}}
\State \hspace{1.5em}\textbf{parameters}
\State \hspace{3em}$\eta=\eta_0/d_0$ \Comment{accuracy of one level of the tree}
\State \hspace{3em}$R_g=K\ell^2$ \Comment{batch size for an interval of length $\ell$}
\State \hspace{1.5em}\textbf{members}
\State \hspace{3em}segment tree on $[0,H)$ \Comment{one leaf per iteration}
\State \hspace{3em}$M_u$, $E$, $\widehat{\F}_E$ at the nodes of the current path \Comment{metric, basis, head block estimate}
\State \hspace{1.5em}\textbf{invariant} $\range(U_u)\subseteq\range(E)$ at a node that starts at $u$, and~\eqref{eq:block_error_induction}
\State \hspace{1.5em}\textbf{procedures}
\State \hspace{3em}$\proc{Reset}(M_0)$ \Comment{empty $E$ and exact empty block at the root}
\State \hspace{3em}$\proc{Advance}(i,U,V,M_i,\D_i)$ \Comment{form the right child at $i$ (Algorithm~\ref{alg:head_block_update})}
\State \hspace{3em}$\proc{Contract}(V)$ \Comment{return $\widehat{\J}(h)=(E^\top V)^\top\widehat{\F}_E(h)(E^\top V)$}
\Statex
\State \textbf{data structure} $\Dest$ \Comment{Theorem~\ref{thm:est_interface}, Section~\ref{sec:derivative_estimation}}
\State \hspace{1.5em}\textbf{members}
\State \hspace{3em}$P^-\in\mathbb S^p$ \Comment{proxy Hessian returned at the preceding iteration}
\State \hspace{1.5em}\textbf{procedures}
\State \hspace{3em}$\proc{Query}(t)$ \Comment{return $P$ and $\widehat g$ satisfying~\eqref{eq:oracle_guarantee}}
\end{algorithmic}
\end{algorithm}

\subsection{Guarantees of the data structures}
\label{sec:hub_interfaces}
We state one theorem for each data structure. Each theorem collects the statements of the corresponding section in the form in which the oracle uses them. The parameters are those of Table~\ref{tab:oracle_parameters}. Constants in $O(\cdot)$ may depend on the fixed accuracy requirements in~\eqref{eq:oracle_guarantee}, and $\widetilde O$ suppresses polylogarithmic factors in the dimensions, the inverse local accuracies, and the inverse allocated failure probabilities. We write $S_i$, $R_i$, $Q_i$ for the slack, its inverse, and the Hessian at local iteration $i$ of the current epoch, and $T=S_0$.

\begin{table}[!htbp]
\centering\small
\renewcommand{\arraystretch}{1.1}
\begin{tabularx}{\linewidth}{@{}llX@{}}
\toprule
Parameter & Value & Role\\
\midrule
$H$ & $2^{\lfloor(\log_2 N)/4\rfloor}$ & length of an epoch, \eqref{eq:epoch_parameters}\\
$K$ & $\lceil\sqrt N\rceil\asymp H^2$ & bound for the divergence in an epoch and for the widths of $U$, $V$, $W$\\
$D_\Psi$ & $N^{3/8}$ & a full change of coordinates is made when $\Psi>D_\Psi^2$\\
$a$, $b$, $\nu$ & $10^{-3}$, $a/100$, at most $a/200$ & accuracy of $L$, starting band, accuracy of $\widehat S$\\
$s$ & $\Theta(NKH\log(2N/\alpha))$ & draws of one slack update, \eqref{eq:slack_sample_count}\\
$\rho_0$ & $K^{-2}$ & regularization of the metric, \eqref{eq:compressed_gram_matrix}\\
$d_0$, $\delta$, $\tau$ & $1+\lceil\log_2(2N)\rceil$, $1/(1000d_0)$, $\delta/100$ & depth bound, loss of one comparison, accuracy of one refinement round, \eqref{eq:refinement_tolerance}\\
$\eta$ & $\eta_0/d_0$ & accuracy of the head-block estimates at one level\\
$R_g$ & $K\ell^2$ & batch size at a right child of length $\ell$, \eqref{eq:batch_size}\\
\bottomrule
\end{tabularx}
\caption{Parameters of the oracle. The constants $\eta_0$, $\gamma$, and $a_g$ are fixed small numbers that Section~\ref{sec:simultaneous_success} chooses.}
\label{tab:oracle_parameters}
\end{table}

\Needspace{5\baselineskip}
\begin{theorem}[Reference maintenance $\Dref$]\label{thm:ref_interface}
Consider a valid prefix of $q\ge1$ iterations.
\begin{enumerate}[label=(\alph*)]
\item \emph{Starting band.} At the start of every epoch, the reference slack satisfies $\|T-I\|_{\op}\le b$. At every iteration $i$ of the epoch, the proxy Hessian $P^-$ returned at the preceding iteration, with $P^-=P_0$ for $i=0$, satisfies $\frac13Q_i\preceq P^-\preceq3Q_i$. In particular $P_0\asymp Q_0\asymp\A^*\A$.
\item \emph{Slack in an epoch.} At each iterate of the prefix, $E_T(S_i)=O(K)$ and $(CK)^{-1}I\preceq S_i\preceq CKI$. This includes the endpoint of the epoch when its last oracle output satisfies~\eqref{eq:oracle_guarantee}.
\item \emph{Changes of coordinates.} The number of full changes is $O(q/D_\Psi)$, and the ranks $r$ of the other changes satisfy $\sum r=O(D_\Psi q)$.
\item \emph{Cost.} The exact recomputation of $T$, $T^{-1}$, and $\A^*T^{-1}$ costs $O(N^3)$ operations. A full change costs $N^{25/8+o(1)}$, and a change of rank $r$ costs $N^{3+o(1)}(1+r/N^{2/3})$. Over the prefix, all changes of coordinates after the initial diagonal scaling cost at most $qN^{11/4+o(1)}$.
\end{enumerate}
\end{theorem}

\begin{theorem}[Adaptive entry sampler $\Dsamp$]\label{thm:samp_interface}
Let $A$ be the explicit $N^2\times p$ array of $\A$. Fix $q_0\ge1$ and $0<\alpha<1/2$. In parts (b) and (c), let $0<\eta\le1$ and fix the inputs before making the fresh probes and draws in the ideal process. The caller supplies the failure allowance for each estimate. For $\proc{Product}$ it also supplies the bounds $c,\sigma$ in~\eqref{eq:normalized_source_bounds} and $b_{\mathcal W}$ below, and for $\proc{Gram}$ it supplies the constant $c$ in part (c). We omit these parameters in the pseudocode.
\begin{enumerate}[label=(\alph*)]
\item \emph{Draws.} Allow at most $q_0$ queries and a capped number of draws per query. The caller may choose queries $h\in\R^p$, $d\in\R^{N^2}$, $b_0>0$ with $\|Ah-d\|_2^2\le b_0$ and request draws adaptively as in Lemma~\ref{lem:adaptive_entry_sampling}. Except with probability at most $\alpha$, the visible histories of the implementation and the ideal process with law~\eqref{eq:entry_sampling_weights} agree under the coupling of that lemma.
\item \emph{Products.} Suppose~\eqref{eq:normalized_source_bounds} holds with $\sigma\ge1$. Let $\mathcal W$ be a linear map with output dimension at most polynomial in $N$ and let $b_{\mathcal W}\ge\max\{1,\|\mathcal W\|_{\op}^2\}$. Write $V_{\mathcal W}$ for the sum of the squared column norms of $\mathcal W$. Assume we can evaluate each column $w'_e$ of $\mathcal W$ and, when $V_{\mathcal W}>0$, sample $e$ with probability $\|w'_e\|_2^2/V_{\mathcal W}$. Using $\mathcal W\D$ exactly and $\widetilde O(1+\eta^{-2}(\sigma b_{\mathcal W}+V_{\mathcal W}))$ draws, $\proc{Product}$ estimates $\mathcal W\A D_0$ to error at most $\eta$ in $M$ in the sense of~\eqref{eq:map_error}, except with probability at most $\alpha$ (Lemma~\ref{lem:sampled_product}).
\item \emph{Gram matrices.} Suppose $\B=\A-\D$ satisfies $\B^*\B\preceq cM$ for $M\succ0$ and an absolute constant $c$. Then $\proc{Gram}$ returns $\widehat G$ with $-\eta M\preceq\widehat G-\B^*\B\preceq\eta M$, using $\widetilde O(N/\eta^2)$ draws, except with probability at most $\alpha$ (Corollary~\ref{cor:sampled_gram_matrix}).
\item \emph{Cost.} $\proc{Prepare}$ costs $\widetilde O(N^3)$, $\proc{Query}$ costs $\widetilde O(N^2)$ beyond providing $d$, and each call of $\proc{Draw}$ or $\proc{Mass}$ costs $\widetilde O(N)$. Here the suppressed logarithms are in $2Nq_0/\alpha$.
\end{enumerate}
\end{theorem}

\Needspace{5\baselineskip}
\begin{theorem}[Inverse maintenance $\Dinv$]\label{thm:inv_interface}
Consider the ideal process in an epoch, up to the first violation of the short-step, centrality, or preceding-residual assumption~\eqref{eq:previous_residual_bound}. Fix $0<\alpha<1/2$, $0<\nu<1$ and $a_g>0$. We use~\eqref{eq:slack_sample_count} with $\nu'=\min\{\nu,a/200\}$ in place of $\nu$. For a sufficiently large sample multiplier, the following hold simultaneously at all such iterations $i$, except with probability at most $\alpha$.
\begin{enumerate}[label=(\alph*)]
\item \emph{Sampled slack.} $(1-\nu)S_i\preceq\widehat S_i\preceq(1+\nu)S_i$.
\item \emph{Inverse.} The matrix $\widehat R_i=\widehat S_i^{-1}$ satisfies $\|\A^*(\widehat R_i-R_i)\|_{Q_i^{-1}}\le a_g$ and $\|S_i^{1/2}(\widehat R_i-R_i)S_i^{1/2}\|_F^2=O(N/K)$.
\item \emph{Factor.} On a valid prefix, $\proc{Inverse}$ returns $U_i$ with orthonormal columns and $V_i$ such that $L_i=I+U_iV_i^\top=I+V_iU_i^\top\succ0$,
\[
 (1-a)R_i\preceq L_i^2\preceq(1+a)R_i,\qquad \|V_i\|_F^2+\rank U_i=O(K).
\]
\item \emph{Cost.} $\proc{Update}$ uses $s$ draws and $\widetilde O(N^2KH)$ operations, and $\proc{Inverse}$ costs $\widetilde O(N^{\omega+o(1)})$.
\end{enumerate}
\end{theorem}

\begin{theorem}[Metric maintenance $\Dmet$]\label{thm:met_interface}
Consider iteration $i$ of a valid prefix in the ideal process. Suppose~\eqref{eq:relative_slack_error} holds through iteration $i$ of this epoch with $\nu\le a/200$.
\begin{enumerate}[label=(\alph*)]
\item \emph{Selected directions.} The columns of $W_i$ are orthonormal. With $\Pi_i=I-W_iW_i^\top$, we have $\Pi_iS_i\Pi_i\preceq3\Pi_i$ and $\rank W_i=O(K)$.
\item \emph{Decreasing metric.} The matrices in~\eqref{eq:compressed_gram_matrix} satisfy $M_i^\circ\preceq M_{i-1}^\circ$ for $i>0$, $\rho_0P_0\preceq M_i^\circ\preceq CP_0$, and $M_i^\circ\preceq CQ_i$.
\item \emph{Correction and metric.} Fix the history through the construction of $W_i$. With fresh probes and draws, $\proc{Update}$ returns $\D_i$ and $M_i$ such that $\B_i=\A-\D_i$ satisfies
\[
 \B_i^*\B_i\preceq M_i,\qquad M_i^\circ\preceq M_i\preceq(1+\delta)M_i^\circ .
\]
Conditional on this history, the failure probability is at most the sum of the allowances for these estimates in Section~\ref{sec:simultaneous_success}. The procedure uses $O(\log N)$ rounds, each with $\widetilde O(NK)$ draws for the one-sided product $W_i^\top\A$ and $\widetilde O(N)$ draws for a Gram matrix.
\item \emph{Comparison.} Let $0\le u<v\le i$ be in the same epoch. Suppose~\eqref{eq:residual_metric_bounds} holds at both $u$ and $v$. Then $\proc{Compare}$ returns complementary projections $T_{uv}$ and $D_{uv}=I-T_{uv}$ on $\R^p$ with
\[
 T_{uv}^\top M_uT_{uv}\preceq(1+20\delta)M_v,\qquad D_{uv}^\top M_vD_{uv}\preceq2M_v,\qquad r_{uv}:=\rank D_{uv}\le\frac1{4\delta} \log\frac{\det M_u^\circ}{\det M_v^\circ}.
\]
For every family of disjoint intervals $(u,v]$ in this prefix of the epoch with~\eqref{eq:residual_metric_bounds} at all endpoints, $\sum r_{uv}=\widetilde O(N)$.
\item \emph{Cost.} $\proc{Update}$ costs $N^2K^{3/2}$ and $\proc{Compare}$ costs $N^{\omega+o(1)}$, up to the factors suppressed by $\costle$ in Section~\ref{sec:oracle_running_time}.
\end{enumerate}
\end{theorem}

\begin{theorem}[Head-block maintenance $\Dhead$]\label{thm:head_interface}
Consider iteration $i$ of an epoch on a valid prefix. Suppose that~\eqref{eq:local_factor_bounds},~\eqref{eq:subspace_compression},~\eqref{eq:exact_metric_bounds} and~\eqref{eq:residual_metric_bounds} hold through this iteration of the epoch, and that all product estimates of $\proc{Advance}$ made so far in the epoch are accurate. Then the map $\widehat{\J}_i$ returned by $\proc{Contract}$ satisfies, for an absolute constant $C$, simultaneously for all $h$ and all matrices $Y$ of the appropriate dimensions,
\[
 \|(\widehat{\J}_i-\J_i)(h)\|_*\le C\eta_0\|h\|_{Q_i},\qquad \|(\widehat{\J}_i-\J_i)^*Y\|_{Q_i^{-1}}\le C\eta_0\|Y\|_{\op}.
\]
Here $\J_i(h)=V_i^\top\A(h)V_i$, and $\|\cdot\|_*$ is the nuclear norm. The product estimates use the numbers of draws in Table~\ref{tab:right_child_products}, and all calls of $\proc{Advance}$ in one epoch cost $N^3$ up to the factors suppressed by $\costle$, also when the epoch ends early.
\end{theorem}

\begin{theorem}[Gradient/Hessian estimation $\Dest$]\label{thm:est_interface}
Consider the history just before $\Dest.\proc{Query}$ at an iteration of a valid prefix in the ideal process. Suppose the bounds of Theorem~\ref{thm:ref_interface}, the sampled slack, inverse, and factor bounds of Theorem~\ref{thm:inv_interface}(a)--(c), and the error bounds of Theorem~\ref{thm:head_interface} hold at this iteration, with sufficiently small fixed $a_g$ and $\eta_0$. Suppose also that~\eqref{eq:exact_metric_bounds} and~\eqref{eq:residual_metric_bounds} hold. Then $\proc{Query}$ returns $P$ and $\widehat g$ satisfying~\eqref{eq:oracle_guarantee}. Conditional on this history, the failure probability is at most the sum of the allowances for its three estimates in Section~\ref{sec:simultaneous_success}. It uses $\widetilde O(NK)$ draws for the one-sided product $V_i^\top\A$, $\widetilde O(N)$ draws for a Gram matrix, and $\widetilde O(NK)$ draws for the gradient, and it costs $N^2K^{3/2}+N^{9/4}$ up to the factors suppressed by $\costle$.
\end{theorem}

Theorem~\ref{thm:oracle_guarantee} follows from these six theorems. Proposition~\ref{prop:oracle_correctness} combines their guarantees by an induction over the iterations of an epoch and bounds the total failure probability. Proposition~\ref{prop:oracle_prefix_cost} adds the costs of Table~\ref{tab:oracle_procedures} over any prefix.

\subsection{Proof of the main theorem}
\label{sec:main_theorem_proof}
\begin{proof}[Proof of Theorem~\ref{thm:dense_square_sdp} and Corollary~\ref{cor:dense_prefix_cost}]
By Lemma~\ref{lem:exact_initialization}, $u_0$ is an exact center, and $\kappa^{-O(1)}\le t_0\le1$. In particular the number $q_{\rm end}$ of iterations is deterministic and satisfies
\[
 \sqrt N\le q_{\rm end} =\lceil \frac{\log(200N/(\epsilon t_0))} {\log(1+1/(2000\sqrt N))} \rceil=O(\sqrt N\log\kappa).
\]
The loop implements this count by comparisons without first computing $q_{\rm end}$. On the event of Theorem~\ref{thm:oracle_guarantee}, Lemma~\ref{lem:short_step} gives $\lambda_{t_j}(u_j)\le1/100$ and $\Sp(u_j)\succ0$ by induction. Lemma~\ref{lem:primal_dual_recovery} with zero solve residual gives all the output guarantees.

Initialization uses $O(n^3)$ operations. Each iteration uses $N^{\omega+o(1)}$ operations outside the oracle. The terminal Hessian and primal matrix cost $N^{25/8+o(1)}$ by Lemma~\ref{lem:tensor_products}. This cost is incurred only when $q=q_{\rm end}\ge\sqrt N$. In particular $N^{25/8}\le q N^{11/4}$ at that time. Substituting $N=\Theta(n)$ in the cost of the oracle proves the prefix bound. Taking $q=q_{\rm end}$ proves the total and amortized bounds.
\end{proof}
\FloatBarrier
\section{Path following, initialization, and recovery}
\label{sec:path_following}
We first analyze one short step, that is, the update of one iteration, for the pencil~\eqref{eq:barrier_derivatives}. We then prove an endpoint bound for the movement of the slack. The short-step proof needs only an interior point and independent coefficients. The endpoint bound also uses the existence of the exact centers, ensured here by boundedness. In the last two subsections we construct such a pencil for the original SDP and recover the primal and dual solutions. We allow an inexact linear solve at recovery so that Appendix~\ref{sec:input_sparsity} can use the same construction.

\subsection{One update for each parameter value}
\label{sec:short_step}
We fix a feasible point $u$ in the open domain. We write $S=\mathcal S(u)$, $R=S^{-1}$, $g=g_t(u)$, and $Q=Q(u)$. For a displacement $h$ let $r=\|h\|_Q$. The eigenvalues of $R^{1/2}\A(h)R^{1/2}$ have absolute value at most $r$. In particular, if $r<1$, then $\mathcal S(u+h)\succ0$ and for $0\le s\le1$,
\begin{equation}\label{eq:short_step_hessian}
 (1+sr)^{-2}Q\preceq Q(u+sh)\preceq(1-sr)^{-2}Q.
\end{equation}
Indeed $(1-sr)S\preceq\mathcal S(u+sh)\preceq(1+sr)S$. We invert these inequalities and apply the resulting comparisons to the two factors in the Hessian quadratic form. Integrating the upper bound on the deviation from $Q$ gives
\begin{equation}\label{eq:gradient_remainder}
 \|g_t(u+h)-g-Qh\|_{Q^{-1}} \le r\int_0^1((1-sr)^{-2}-1)\,\d s =\frac{r^2}{1-r}.
\end{equation}
Also $\|\A^*R\|_{Q^{-1}}\le\sqrt N$ by testing against $h$ and using Cauchy--Schwarz with the identity matrix.

After increasing the path parameter, we can restore the bound on the Newton decrement using either approximate derivatives or an approximate solution to the Newton system.

\begin{lemma}[Short step]\label{lem:short_step}
Suppose $\lambda_t(u)\le1/100$ and let $t_+=(1+1/(2000\sqrt N))t$. Let $g_+=g_{t_+}(u)$ and $\lambda_+=\|g_+\|_{Q^{-1}}$. Either of the following updates gives $\|h\|_Q<0.012$, $\mathcal S(u+h)\succ0$, and $\lambda_{t_+}(u+h)\le1/100$.
\begin{enumerate}[label=(\alph*)]
\item Let $h=-\tfrac25P^{-1}\widehat g$ with $P,\widehat g$ satisfying~\eqref{eq:oracle_guarantee} at $(u,t_+)$.
\item Let $h$ be any vector with $\|g_++Qh\|_{Q^{-1}}\le\lambda_+/10$.
\end{enumerate}
\end{lemma}
\begin{proof}
Since $tc=g_t(u)+\A^*R$,
\[
 \lambda_+\le 0.01+\frac{0.01+\sqrt N}{2000\sqrt N} \le0.010505.
\]
For (a), the eigenvalues of $\tfrac25Q^{1/2}P^{-1}Q^{1/2}$ lie in $[1/5,4/5]$. Both this matrix and its difference from $I$ have operator norm at most $4/5$. Thus
\[
 r,\ \|g_++Qh\|_{Q^{-1}}\le\tfrac45(\lambda_++10^{-4})<0.0085 .
\]
For (b), $r\le1.1\lambda_+<0.012$ and the residual norm is at most $\lambda_+/10<0.0085$. In either case the new slack is positive definite. By~\eqref{eq:short_step_hessian} and~\eqref{eq:gradient_remainder},
\[
 \lambda_{t_+}(u+h) \le (1+r)(\|g_++Qh\|_{Q^{-1}}+\frac{r^2}{1-r}) \le 1.012(0.0085+\frac{0.012^2}{1-0.012})<0.01 .
\]
\end{proof}

\paragraph{Distance to the exact center.}
Let $h=x_t-u$ and $r=\|h\|_Q$. The lower bound in~\eqref{eq:short_step_hessian} holds on the entire feasible segment even when $r\ge1$, since it uses only $\mathcal S(u+sh)\preceq(1+sr)S$. Integrating and using $g_t(x_t)=0$, we obtain
\[
 \lambda_t(u)r\ge -g_t(u)^\top h =\int_0^1 h^\top Q(u+sh)h\,\d s \ge\frac{r^2}{1+r}.
\]
Thus $r\le\lambda_t(u)/(1-\lambda_t(u))$ if $\lambda_t(u)<1$. Measuring the difference from the other endpoint, for $\lambda_t(u)\le1/20$ we get
\begin{equation}\label{eq:center_distance}
 \|\mathcal S(x_t)^{-1/2}(\mathcal S(u)-\mathcal S(x_t)) \mathcal S(x_t)^{-1/2}\|_F \le\frac{r}{1-r} \le\frac{\lambda_t(u)}{1-2\lambda_t(u)}\le\frac1{18}.
\end{equation}

\subsection{Movement of the slack from two endpoint equations}
For $S,T\succ0$ of order $N$, we define
\begin{equation}\label{eq:slack_energy}
 E_T(S):=\tr[T^{-1}S+S^{-1}T-2I] =\|T^{-1/2}(S-T)S^{-1/2}\|_F^2 .
\end{equation}
This quantity is invariant under simultaneous invertible congruence. If $x_i$ are the eigenvalues of $T^{-1/2}ST^{-1/2}$, it equals $\sum_i\phi(x_i)$, where $\phi(x)=x+x^{-1}-2=(x-1)^2/x$. In particular, each of $x_i$ and $x_i^{-1}$ is at most $E_T(S)+2$.

We can bound the movement of the slack over an interval using only the path parameters and Newton decrements at its endpoints.

\begin{lemma}[Endpoint comparison]\label{lem:endpoint_comparison}
Let $T,S$ be slacks at parameters $t,v$, where $v/t=(1+1/(2000\sqrt N))^d$, $0\le d\le\sqrt N$. At either endpoint we may take the exact center or any point of decrement at most $1/20$ for its parameter. Then
\begin{equation}\label{eq:endpoint_energy_bound}
 E_T(S)\le4(1+d^2).
\end{equation}
Consequently $S^{\pm1}\preceq (6+4d^2)T^{\pm1}$.
\end{lemma}
\begin{proof}
Let $T=\mathcal S(u)$, $S=\mathcal S(u')$, $h=u'-u$, and $\theta=v/t$. Write $E=E_T(S)$. Since $\A(h)=S-T$ and $v=\theta t$, the objective terms cancel in
\[
    \delta:=h^\top(g_v(u')-\theta g_t(u))
    =\langle\theta T^{-1}-S^{-1},S-T\rangle.
\]
Expanding the two traces in~\eqref{eq:slack_energy} gives
\begin{equation}\label{eq:endpoint_energy_identity}
    E_T(S)+E_T(\theta S)=\frac{N(\theta-1)^2}{\theta}+(1+\theta^{-1})\delta.
\end{equation}
At exact centers $\delta=0$. Since $E_T(\theta S)\ge0$, we obtain
\begin{equation}\label{eq:exact_center_energy}
    E_T(S)\le\frac{N(\theta-1)^2}{\theta}\le\frac{d^2}{10^6},
\end{equation}
where $\theta\le\exp(d/(2000\sqrt N))\le 1+d/(1000\sqrt N)$.

For general endpoints, let $x_i$ be the eigenvalues of $T^{-1/2}ST^{-1/2}$. By the Hessian formula and $x_i,x_i^{-1}\le E+2$,
\[
    \|h\|_{Q(u)}^2=\sum_i x_i\phi(x_i)\le(E+2)E,\qquad
    \|h\|_{Q(u')}^2=\sum_i x_i^{-1}\phi(x_i)\le(E+2)E.
\]
The two decrement bounds therefore give $|\delta|\le(1+\theta)\sqrt{E(E+2)}/20$. Using $1\le\theta\le2$ and $\sqrt{E(E+2)}\le E+1$ in~\eqref{eq:endpoint_energy_identity}, we get
\[
    E\le\frac{d^2}{10^6}+\frac{(1+\theta)^2}{20\theta}(E+1)
    \le\frac{d^2}{10^6}+\frac{E+1}{4}.
\]
Rearranging gives $E\le 1+d^2$, which implies~\eqref{eq:endpoint_energy_bound}. The comparison of $S^{\pm1}$ with $T^{\pm1}$ follows from $x_i,x_i^{-1}\le E+2$.
\end{proof}

We use the endpoint comparison for the dense solver and the reference Hessians of Appendix~\ref{sec:input_sparsity}. When the starting slack is close to $I$, the same divergence controls the changes in both the square root and the inverse square root of the slack.

\begin{lemma}[Square roots in the starting coordinates]\label{lem:square_root_comparison}
Let $\lambda_i,u_i$ and $\mu_j,v_j$ be the eigenvalues and orthonormal eigenvectors of $S$ and $T$, respectively. With $a_{ij}=(u_i^\top v_j)^2$,
\begin{equation}\label{eq:scalar_energy_decomposition}
 E_T(S)=\sum_{i,j}a_{ij}\phi(\lambda_i/\mu_j).
\end{equation}
If $I/2\preceq T\preceq2I$, then
\begin{equation}\label{eq:square_root_change}
 \|S^{1/2}-T^{1/2}\|_F^2+\|S^{-1/2}-T^{-1/2}\|_F^2\le 2E_T(S).
\end{equation}
\end{lemma}
\begin{proof}
The row and column sums of $(a_{ij})$ are one. Expanding the two traces in~\eqref{eq:slack_energy} gives~\eqref{eq:scalar_energy_decomposition}. For any real function $f$ on the two spectra,
\[
 \|f(S)-f(T)\|_F^2 =\sum_{i,j}a_{ij}(f(\lambda_i)-f(\mu_j))^2 ,
\]
as one sees by writing the difference with left basis $(u_i)$ and right basis $(v_j)$. For $x=\lambda_i/\mu_j$, the two squared differences in~\eqref{eq:square_root_change} add to
\[
 \mu_j(\sqrt x-1)^2+\mu_j^{-1}(1/\sqrt x-1)^2 \le2(\sqrt x-1/\sqrt x)^2=2\phi(x).
\]
We sum with the weights $a_{ij}$. The two matrices need not commute.
\end{proof}

We will apply~\eqref{eq:square_root_change} twice. At the start of an epoch it bounds the increase of the potential used for changing coordinates. Within an epoch it separates a fixed, bounded part of the inverse square root from a difference of small Frobenius norm.

\subsection{An exact starting center}
\label{sec:exact_initialization}
We return to the original slack $S(y)=\sum_i y_i A_i-C$. We add a scalar $z$ so that a large known value of $z$ gives a strictly feasible point, and penalize $z$ in the objective. We also bound each coordinate of $y$ by two scalar constraints. The difference between the reciprocal widths of these two constraints lets us prescribe the corresponding component of the initial barrier gradient. This is the reason for using separate upper and lower widths.

The following construction works for $0<\epsilon\le1$. Recall that $a=(\sum_i\|A_i\|_F^2)^{1/2}$. Let $c_0=2\cdot10^5$ and define
\begin{equation}\label{eq:penalty_parameters}
 \begin{gathered}
 D=1+B\|b\|_1,\qquad \xi=\frac{\epsilon\rho}{200D},\qquad \mu=1+\frac{100D}{\xi},\\
 Z=c_0(1+\|C\|_F+\xi+Bn(1+\sqrt m\,a+\|b\|_1)).
 \end{gathered}
\end{equation}
Let $u=(y,z)$, $c=(b,\mu)$, $u_0=(0,Z)$, and define
\begin{equation}\label{eq:initial_box_widths}
 \begin{gathered}
 R_{\rm top}=((Z-\xi)I-C)^{-1},\qquad t_0=\tr[R_{\rm top}]/\mu,\\
 d_i=t_0 b_i-\langle A_i,R_{\rm top}\rangle,\qquad L_i^\pm=(\frac1{2B}\pm\frac{d_i}{2})^{-1}.
 \end{gathered}
\end{equation}
Our augmented pencil, of order $N=n+2m+2$ in $p=m+1$ variables, is
\begin{equation}\label{eq:augmented_pencil}
 \Sp(y,z)=\diag(S(y)-\xi I+zI,\ L^++y,\ L^--y,\ z,\ 2Z-z).
\end{equation}
Vector arguments of $\diag$ give diagonal blocks. In the rest of this section $\A$ denotes the linear part of~\eqref{eq:augmented_pencil}. The unscaled slack and the inverse of its first block are distinguished by the notation $\Sp(u_0)$ and $R_{\rm top}$, respectively.

With these parameters, $u_0$ is an exact center and a diagonal matrix suffices to approximate the initial Hessian.

\begin{lemma}[Initialization]\label{lem:exact_initialization}
The pencil~\eqref{eq:augmented_pencil} has independent coefficients and bounded open domain. We have $B\|d\|_1\le1/2$, $4B/3\le L_i^\pm\le4B$, $\Sp(u_0)\succeq I$, and $u_0=x_{t_0}$ for the objective $c$, with $\kappa^{-O(1)}\le t_0\le1$. The diagonal matrix
\begin{equation}\label{eq:initial_hessian_approximation}
 P_{\rm init}=\diag( ((L_i^+)^{-2}+(L_i^-)^{-2})_{i\le m}, \ \tr[R_{\rm top}^2]+2/Z^2)
\end{equation}
satisfies $0.99P_{\rm init}\preceq Q(u_0)\preceq1.01P_{\rm init}$. A diagonal congruence brings the starting slack within $2/c_0$ of $I$ in Frobenius norm. For $m=O(n)$ all these data, including the scaled coefficient matrices, can be formed in $O(n^3)$ operations.
\end{lemma}
\begin{proof}
The spectrum of $(Z-\xi)I-C$ is in $[Z/2,2Z]$. Since $\sum_i\|A_i\|_F\le\sqrt m\,a$ and $\|R_{\rm top}\|_F\le2n/Z$,
\[
 \frac{n}{2Z\mu}\le t_0\le\frac{2n}{Z}\le1,\qquad \|d\|_1\le\frac{2n}{Z}(\|b\|_1+\sqrt m\,a)\le\frac1{2B}.
\]
Both $Z$ and $\mu$ are polynomially bounded in $\kappa$. The bound on $\|d\|_1$ gives the width bounds here and will control all the residuals together in Appendix~\ref{sec:large_m}. The scalar constraints ensure boundedness and independence, even for dependent $A_i$. At $u_0$ the two scalar $z$ derivatives cancel, and
\[
 \A^*\Sp(u_0)^{-1} =((\langle A_i,R_{\rm top}\rangle+(L_i^+)^{-1}-(L_i^-)^{-1})_{i\le m}, \tr[R_{\rm top}])=t_0c.
\]
This proves exact centrality.

For a displacement $(h,w)$, we omit the contribution of $\sum_i h_i A_i$ to the normalized first block and keep the contribution $wR_{\rm top}$. The squared norm of the resulting feature is exactly $\|(h,w)\|_{P_{\rm init}}^2$. The omitted term has Frobenius norm at most $(2a/Z)\|h\|_2$. Since the sum of the reciprocal widths is $1/B$, $\|(h,w)\|_{P_{\rm init}}\ge\|h\|_2/(\sqrt2 B)$. The omitted norm is therefore at most $(2\sqrt2/c_0)\|(h,w)\|_{P_{\rm init}}$. The triangle inequality and squaring give the stated comparison.

Finally, we scale the first block by the congruence factor $(Z-\xi)^{-1/2}I$ and each scalar by the inverse square root of its starting value. The only deviation from $I$ is now $-C/(Z-\xi)$ in the first block. Ordinary arithmetic suffices for the inverse, all trace inner products and this diagonal scaling.
\end{proof}

\subsection{Recovery from a single comparison point}
\label{sec:primal_dual_recovery}
We give two estimates in the original variables. They apply to both~\eqref{eq:augmented_pencil} and the pencil of Appendix~\ref{sec:large_m}. First, for $\theta=2\xi/\rho$ we let $\bar y=(1-\theta)y_*+\theta y_{\rm f}$. By~\eqref{eq:intro_bounds},
\begin{subequations}
\begin{equation}\label{eq:comparison_point}
 \|\bar y\|_\infty\le B,\qquad S(\bar y)\succeq2\xi I,\qquad b^\top\bar y\le\OPT+2\theta B\|b\|_1\le\OPT+\epsilon/50 .
\end{equation}
Second, whenever $z\ge0$ and $S(y)\succeq-zI$, the point $(\rho y+zy_{\rm f})/(\rho+z)$ is dual feasible. Optimality and $b^\top y_{\rm f}-\OPT\le2D$ give
\begin{equation}\label{eq:penalty_lower_bound}
 f:=b^\top y+\mu z\ge\OPT+(\mu-\frac{2D}{\rho})z \ge\OPT+\frac{\epsilon}{\xi}z ,
\end{equation}
\end{subequations}
since $2D\xi/\rho=\epsilon/100$ and $\mu\xi=\xi+100D$. Thus $f<\OPT+\epsilon$ forces $z<\xi$, which makes the original slack positive definite whenever $S(y)+(z-\xi)I\succeq0$.

We now use these two estimates to recover both primal and dual solutions from the final iterate, allowing an inexact solve of the last Newton system.

\begin{lemma}[Primal and dual recovery]\label{lem:primal_dual_recovery}
Suppose $\Sp(u)\succ0$, $t\ge200N/\epsilon$, and $\lambda=\lambda_t(u)\le1/100$. Let $R=\Sp(u)^{-1}$, $g=g_t(u)$, and $Q=Q(u)$. Let $h$ satisfy
\begin{equation}\label{eq:terminal_linear_solve}
 \|Qh-g\|_{Q^{-1}}\le\lambda,\qquad e=(Qh-g)/t,\qquad \|e\|_1\le\frac{\epsilon}{1000(5B+2Z+1)} .
\end{equation}
Let $X$ be the first $n\times n$ block of
\begin{equation}\label{eq:terminal_primal_matrix}
 X_{\rm p}=t^{-1}(R+R\A(h)R).
\end{equation}
Then $y,X$ satisfy all the output guarantees of Theorem~\ref{thm:dense_square_sdp}. In particular $h=Q^{-1}g$ suffices.
\end{lemma}
\begin{proof}
The sign in~\eqref{eq:terminal_primal_matrix} makes the equality residual exactly $e$. Indeed $\A^*R=tc-g$ and $\A^*(R\A(h)R)=Qh$. Moreover $\|R^{1/2}\A(h)R^{1/2}\|_F=\|h\|_Q\le2\lambda<1$. It follows that $X_{\rm p}\succ0$ and
\[
 q:=\langle\Sp(u),X_{\rm p}\rangle \le\frac{N+2\sqrt N\lambda}{t}\le\frac{\epsilon}{100}.
\]

By~\eqref{eq:comparison_point}, at $(\bar y,0)$ the first block of~\eqref{eq:augmented_pencil} is at least $\xi I$ and the $y$ boxes are at least $B/3$. We denote by $x^+,x^-$ the corresponding box diagonals of $X_{\rm p}$ and let $U_0=\|x^+\|_1+\|x^-\|_1$. We obtain
\begin{align}
 0\le \xi\tr[X]+(B/3)U_0 &\le\langle\Sp(\bar y,0),X_{\rm p}\rangle \notag\\
 &=q+b^\top\bar y-f+(\bar y-y,-z)^\top e\notag\\
 &\le\OPT+31\epsilon/1000-f .\label{eq:comparison_gap_bound}
\end{align}
Here $\|y\|_\infty\le4B$, $0<z<2Z$, so the last inner product has absolute value at most $\epsilon/1000$ by~\eqref{eq:terminal_linear_solve}.

Combining~\eqref{eq:comparison_gap_bound} and~\eqref{eq:penalty_lower_bound} gives $z\le31\xi/1000<\xi$, $\xi\tr[X]\le31\epsilon/1000$ and $U_0\le93\epsilon/(1000B)$. Thus $S(y)\succ0$ and $\OPT\le b^\top y\le f\le\OPT+31\epsilon/1000$. The first $m$ equations of $\A^*X_{\rm p}=c+e$ show that the original equality residual in $\ell_1$ is at most $U_0+\|e\|_1\le\epsilon$. Finally, with $x_{\rm up}$ the last diagonal entry of $X_{\rm p}$,
\[
 q=f+u^\top e-\langle C,X\rangle-\xi\tr[X] +\langle L^+,x^+\rangle+\langle L^-,x^-\rangle+2Z x_{\rm up}.
\]
The last three terms are nonnegative. Hence $\langle C,X\rangle\ge f-\epsilon/1000-q-\xi\tr[X]\ge\OPT-\epsilon$.
\end{proof}
\section{Reference maintenance: coordinates and exact recomputation}
\label{sec:reference_maintenance}
This section implements the data structure $\Dref$ and proves Theorem~\ref{thm:ref_interface}. Its procedure $\proc{StartEpoch}$ chooses the coordinates of an epoch (Section~\ref{sec:restoring_starting_band}) and recomputes the reference slack exactly (Section~\ref{sec:epoch_recomputation}). Section~\ref{sec:local_coordinate_change} constructs the local factor that $\Dinv$ uses inside an epoch, since its proof uses the same comparison of eigenvalues.

\paragraph{Changes of coordinates.}
A change of coordinates always acts on the matrix space. For an invertible $J$ it replaces $S$ by $JSJ^\top$ and $\A(h)$ by $J\A(h)J^\top$. It leaves the variables, the gradient, and the Hessian unchanged, since the two barrier functions differ by a constant.

We suppress polylogarithmic factors in the dimensions, the inverse local accuracies, and the inverse allocated failure probabilities by $\widetilde O$. Section~\ref{sec:oracle_running_time} restores their dependence on the length of a prefix. Constants in $O(\cdot)$ may depend on the fixed accuracy requirements in~\eqref{eq:oracle_guarantee}.

\subsection{The exact recomputation at the start of an epoch}
\label{sec:epoch_recomputation}
Let
\begin{equation}\label{eq:epoch_parameters}
 H=2^{\lfloor(\log_2 N)/4\rfloor},\qquad K=\lceil\sqrt N\rceil, \qquad D_\Psi=N^{3/8}.
\end{equation}
In Section~\ref{sec:intro_overview} we wrote $K=H^2$. Rounding $H$ down to a power of two gives $H^2\asymp K$ and a complete segment tree. The number $D_\Psi$ will control the frequency of a dense change of coordinates. Iterations in the current epoch have local indices $0,\ldots,H-1$. We write $S_i$ for the slack before the update of local iteration $i$, $Q_i$ for the Hessian there, and $T=S_0$. We store the $p$ coefficient matrices of $\A$ explicitly. At the start of each epoch we also compute $T$, $T^{-1}$, and $\A^*T^{-1}$ exactly. For a displacement $h$ from the first point, the slack is $T+\A(h)$. Throughout the epoch the tensor stays fixed and
\begin{equation}\label{eq:starting_band}
 \|T-I\|_{\op}\le b
\end{equation}
for a small absolute constant $b>0$.

The starting proxy $P_0$ for this epoch is $P_{\rm init}$ at the first epoch and the last returned proxy of the preceding epoch otherwise. For clarity we denote the proxy \emph{returned} at local iteration $i$ by $P_i^{\rm out}$. By~\eqref{eq:short_step_hessian} and the short step, the preceding proxy $P^-$, taken to be $P_0$ at $i=0$, satisfies
\begin{equation}\label{eq:previous_proxy_bound}
 \tfrac13 Q_i\preceq P^-\preceq 3Q_i,\qquad P_0\asymp Q_0\asymp\A^*\A .
\end{equation}
Thus the iterate and $P_0=P^-$ pass to the new epoch. We reset the sampled slack to $T$, replace the sketches and discard the old correction and block estimates. By Lemma~\ref{lem:endpoint_comparison}, at each iterate reached by a valid prefix, including the endpoint of an epoch after a successful last update,
\begin{equation}\label{eq:epoch_energy_bound}
 E_T(S_i)=O(K),\qquad (C K)^{-1}I\preceq S_i\preceq C K I .
\end{equation}
These bounds also hold at the scheduled exact centers of the epoch. Here and below $C$ in an inequality denotes an absolute constant.

\paragraph{Two spaces.}
Throughout the construction, rows of a slack matrix are indexed by $[N]$ and coordinates of a displacement by $[p]$. In particular a subspace of slack eigenvectors and a subspace of coefficient vectors are used for different purposes. Table~\ref{tab:epoch_notation} collects the notation for the two spaces. The exact quantities $S_i,R_i,Q_i$ and $M_i^\circ$ are used in the analysis and need not be formed at an interior iteration.

\begin{table}[!htb]
\centering\small
\renewcommand{\arraystretch}{1.14}
\begin{tabularx}{\linewidth}{@{}llXl@{}}
\toprule
Symbol & Dimensions & Meaning & Definition\\
\midrule
$S_i,R_i$ & $N\times N$ & Current slack and its inverse & \eqref{eq:barrier_derivatives}\\
$\widehat S_i,\widehat R_i$ & $N\times N$ & Sampled slack and its inverse & \eqref{eq:slack_update}\\
$L_i=I+U_iV_i^\top$ & $N\times N$ & Local factor with $L_i^2\approx R_i$ & \eqref{eq:local_factor_bounds}\\
$W_i$ & $N\times O(K)$ & Nested basis for large slack directions & \eqref{eq:subspace_compression}\\
$E$ & $N\times\widetilde O(K)$ & Orthonormal basis at a node of the segment tree & Section~\ref{sec:segment_tree}\\
\midrule
$Q_i,P_i^{\rm out}$ & $p\times p$ & Hessian and proxy Hessian & \eqref{eq:oracle_guarantee}\\
$P_0,P^-$ & $p\times p$ & Starting and previous proxy Hessians & \eqref{eq:previous_proxy_bound}\\
$M_i^\circ,M_i$ & $p\times p$ & Decreasing ideal metric and its estimate & \eqref{eq:compressed_gram_matrix}, \eqref{eq:residual_metric_bounds}\\
$T_{uv},D_{uv}$ & $p\times p$ & Projections for reusing and recomputing estimates & \eqref{eq:endpoint_transport}\\
\midrule
$\A,\D_i,\B_i$ & $N^2\times p$ & Coefficient map, correction and residual & \eqref{eq:residual_metric_bounds}\\
$\F_E,\J_i$ & $\widetilde O(K^2)\times p$ & Head block and its weighted version at iteration $i$ & \eqref{eq:child_block_decomposition}, \eqref{eq:head_block}\\
\bottomrule
\end{tabularx}
\caption{Notation within an epoch. The first two groups act in the matrix and coefficient spaces, respectively. The last group consists of maps from coefficient vectors to matrices, listed after vectorization.}
\label{tab:epoch_notation}
\end{table}

\subsection{A low-rank change at an individual iteration}
\label{sec:local_coordinate_change}
The starting band~\eqref{eq:starting_band} is narrow. To approximate the inverse in the middle of the epoch we allow a wider band. This gives a rank bound for each individual approximation.

\begin{lemma}[Local change of coordinates]\label{lem:local_coordinate_change}
Fix $0<a<1/10$. For sufficiently small $b>0$ and $\nu>0$ depending only on $a$, suppose~\eqref{eq:starting_band} and~\eqref{eq:epoch_energy_bound} hold for $T,S$ and $(1-\nu)S\preceq\widehat S\preceq(1+\nu)S$. From $\widehat S$ one can compute $U$ with orthonormal columns and a diagonal matrix $C_U$ such that
\begin{align}
 L=I+U C_U U^\top&\succ0,\qquad \|LSL-I\|_{\op}\le a,\label{eq:local_preconditioner}\\
 \rank U+\|C_U\|_F^2&=O(K).\label{eq:local_rank_bound}
\end{align}
The cost is $\widetilde O(N^{\omega+o(1)})$. At the first iteration one can use $L=I$ and the empty $U$.
\end{lemma}
\begin{proof}
We use the notation of Lemma~\ref{lem:square_root_comparison} for $S,T$. In particular all $\mu_j$ lie in $[1-b,1+b]$. We take $\alpha=a/100$ and $\nu\le\alpha/2$. We apply Lemma~\ref{lem:approximate_diagonalization} to $\widehat S$ with error $\alpha/(2CK)$, where $C$ is the constant in~\eqref{eq:epoch_energy_bound}. Since $S\succeq I/(CK)$, the resulting matrix $\widetilde S$ satisfies $(1-\alpha)S\preceq\widetilde S\preceq(1+\alpha)S$. Let $d_i$ be its eigenvalues, in the same sorted order as the $\lambda_i$. By min--max, $(1-\alpha)\lambda_i\le d_i\le(1+\alpha)\lambda_i$. We select the indices with $|d_i-1|>a/4$. For $b\le a/100$, each selected $i$ and every $j$, the ratio $x_{ij}=\lambda_i/\mu_j$ satisfies $|x_{ij}-1|\ge a/8$ and $d_i/x_{ij}\in[1/2,2]$. Hence
\[
 1+\phi(d_i)\le C_a\phi(x_{ij}),
\]
since $\phi(x_{ij})$ is bounded below by a positive constant depending only on $a$ and $d_i+d_i^{-1}\le2(x_{ij}+x_{ij}^{-1})$. We average in $j$ with the weights $a_{ij}$, then sum over the selected $i$. By~\eqref{eq:scalar_energy_decomposition}, the number selected and the sum of their $\phi(d_i)$ are both $O(K)$.

Let $U$ consist of the selected eigenvectors of $\widetilde S$. We use the multiplier $d_i^{-1/2}$ there and the multiplier one elsewhere. Then $\|L\widetilde S L-I\|_{\op}\le a/4$, which implies~\eqref{eq:local_preconditioner} by the relative comparison. Finally $(d_i^{-1/2}-1)^2\le\phi(d_i)$, proving~\eqref{eq:local_rank_bound}.
\end{proof}

We use $a=10^{-3}$ and $b=a/100$. Thus the initial error $2/c_0$ in Lemma~\ref{lem:exact_initialization} is at most $b$. We take $\nu\le a/200$. Let $V=UC_U$. Since $LSL$ and $S^{1/2}L^2S^{1/2}$ have the same eigenvalues, the conclusions we use are
\begin{equation}\label{eq:local_factor_bounds}
 L-I=VU^\top=UV^\top,\qquad (1-a)R\preceq L^2\preceq(1+a)R,\qquad \|V\|_F^2+\rank U=O(K).
\end{equation}
This $L$ is used in estimates at the current iteration. Applying it to all $p$ matrices explicitly would be too expensive.

\subsection{Restoring the starting band}
\label{sec:restoring_starting_band}
At the start of each new epoch we need to restore the same band $1\pm b$ in~\eqref{eq:starting_band}. The argument of Lemma~\ref{lem:local_coordinate_change} alone would require a narrower starting band at the start of every previous epoch. For example, many eigenvalues just below $1+b$ can cross $1+b$ at small total cost in $E_T(S)$. Instead we bound the number of directions corrected over all epochs by charging their scalar divergences to a potential.

We write $\Psi(S)=E_I(S)$. The first epoch uses the diagonal scaling of Lemma~\ref{lem:exact_initialization}. At the start of each later epoch we form the current slack $S$ exactly in the old coordinates and compute $\Psi(S)$ from the traces of $S$ and $S^{-1}$.
\begin{enumerate}[label=(\roman*)]
\item If $\Psi(S)>D_\Psi^2$, we take $J$ from a Cholesky factorization so that $JSJ^\top=I$. We call this a full change.
\item Otherwise, we apply Lemma~\ref{lem:approximate_diagonalization} to $S$ with error $b/(100CK)$, using $C$ in~\eqref{eq:epoch_energy_bound}. Let $u_i$ be the resulting orthonormal basis, $d_i=u_i^\top S u_i$ and $\widetilde S=\sum_i d_i u_i u_i^\top$. In this basis we use the multiplier $d_i^{-1/2}$ if $|d_i-1|>b/2$ and the multiplier one otherwise. Let $J$ be the resulting symmetric matrix and $r$ the number of selected indices.
\end{enumerate}
In both cases we replace the coefficient matrices and the constant term by their congruences under $J$. The new starting slack is $T'=JSJ^\top$. In case (i) we let $r=0$ for the rank count below.

\begin{lemma}[Total rank at the starts of epochs]\label{lem:epoch_restart_rank}
On every valid prefix of $q\ge1$ iterations the starting slacks satisfy~\eqref{eq:starting_band} and
\begin{equation}\label{eq:epoch_restart_rank}
 \#\{\text{full changes}\}=O(q/D_\Psi),\qquad \sum_{\text{epoch starts}} r=O(D_\Psi q).
\end{equation}
\end{lemma}
\begin{proof}
We bound the growth of $\sqrt{\Psi}$ during an epoch and the drop in $\Psi$ at its end.

\emph{Growth.} Let $T$ be the starting slack and $S$ the slack at the start of the next epoch in the same coordinates. We have $I/2\preceq T\preceq2I$. By the triangle inequality and Lemma~\ref{lem:square_root_comparison},
\begin{align*}
 \sqrt{\Psi(S)} &=\|S^{1/2}-S^{-1/2}\|_F\\
 &\le\sqrt{\Psi(T)}+\|S^{1/2}-T^{1/2}\|_F+\|S^{-1/2}-T^{-1/2}\|_F\\
 &\le\sqrt{\Psi(T)}+2\sqrt{E_T(S)} \le\sqrt{\Psi(T)}+O(H).
\end{align*}
The last step uses Lemma~\ref{lem:endpoint_comparison}.

\emph{Drop.} A full change sets the potential to zero. Consider case (ii). Here $d_i\ge1/(CK)$, so $\|J\|_{\op}^2\le CK$ and
\[
 \|JSJ-I\|_{\op} \le \|J\widetilde S J-I\|_{\op}+\|J\|_{\op}^2\|S-\widetilde S\|_{\op} \le b/2+b/100<b.
\]
This proves the starting band by induction. To compute the change of potential we let $q_i=u_i^\top S^{-1}u_i$. Since $(1-b/100)\widetilde S\preceq S\preceq(1+b/100)\widetilde S$, we have $|d_iq_i-1|\le b/50$. In the basis $u_i$ the two traces of $S$ and $S^{-1}$ have contributions $d_i,q_i$. After the change these become $1,d_iq_i$ at a selected index and are unchanged elsewhere. Thus each selected index contributes
\[
 d_i+q_i-1-d_iq_i =\frac{d_i-1}{d_i}((d_i-1)-(d_iq_i-1)) \ge \tfrac12\phi(d_i)\ge c_b
\]
to the decrease, since $|d_i-1|>b/2$. Here $c_b>0$ depends only on $b$. The calculation uses the Rayleigh quotients of the true slack, so it holds even if the computed basis does not diagonalize $S$. In both cases,
\begin{equation}\label{eq:potential_drop}
 \Psi(T')+c_b r\le\Psi(S).
\end{equation}

\emph{Summation.} The first starting slack has $\Psi(T)\le1$ by its Frobenius bound. Every subsequent start has $\Psi(T')\le D_\Psi^2$. A full change is made only when $\sqrt{\Psi(S)}>D_\Psi$, and the square root can increase by at most $O(H)$ per epoch. Thus after initialization or a full change it takes $\Omega(D_\Psi)$ iterations to trigger the next full change. Squaring the growth bound and using~\eqref{eq:potential_drop} gives
\[
 c_b r\le\Psi(T)-\Psi(T')+O(D_\Psi H+H^2).
\]
There are at most $q/H$ tests at epoch starts. The potentials telescope, $H\le D_\Psi$, and the first potential is at most one. This proves both bounds in~\eqref{eq:epoch_restart_rank}.
\end{proof}

\subsection{Products involving the full tensor}
We next bound the cost of applying a change of coordinates to all $p$ coefficient matrices and of forming the exact Hessian for primal recovery.

\begin{lemma}\label{lem:tensor_products}
A full change and the formation of an exact Hessian each cost $N^{25/8+o(1)}$ operations. A change in case (ii) of rank $r$ costs $N^{3+o(1)}(1+r/N^{2/3})$ operations, including the access to all entries of the tensor and their update, apart from the diagonalization. The exact primal recovery in Algorithm~\ref{alg:dense_sdp_solver} costs $N^{25/8+o(1)}$.
\end{lemma}
\begin{proof}
We stack the $p$ coefficient matrices vertically. Multiplication on the right by $J^\top$ has dimensions $(O(N^2),N,N)$. We transpose each block and repeat for the other side. A full Gram matrix is a product of shape $(p,N^2,p)$. For the Hessian, we first perform the congruence that takes the slack to the identity, and then we form this Gram matrix. The cost follows from Fact~\ref{fact:rectangular_thresholds}. One can use the input data to form the final slack and Hessian in the original coordinates of the augmented pencil. The remaining solves and contractions in recovery use only square products and a constant number of operations per input entry.

In case (ii) we write $J=I+U C_U U^\top$ with $C_U$ diagonal. Computing the product with $U$, scaling columns and multiplying back by $U^\top$ uses shapes bounded by $(N^2,N,r)$ up to permutations and constant factors. We partition $r$ into pieces of width at most $\lceil N^{2/3}\rceil$ and add their contributions. Each costs $N^{3+o(1)}$ by $\omega(2,1,2/3)=3$. We apply the other side in exactly the same way to the updated matrices.
\end{proof}

In particular we never use a rank bound on the \emph{change of the coefficient Gram matrix}. A rank-one change on the matrix space can affect the Gram matrix in all coefficient directions. Our cost argument uses the dimensions of the products implementing the congruence.

\subsection{Proof of \texorpdfstring{Theorem~\ref{thm:ref_interface}}{the guarantee of reference maintenance}}
\label{sec:ref_proof}
\begin{proof}
We prove the four parts in order.

\emph{Part (a).} The starting band is the first assertion of Lemma~\ref{lem:epoch_restart_rank}. The bounds for $P^-$ and $P_0$ are~\eqref{eq:previous_proxy_bound}, which follows from~\eqref{eq:oracle_guarantee} at the preceding iteration, \eqref{eq:short_step_hessian}, and the short step.

\emph{Part (b).} This is~\eqref{eq:epoch_energy_bound}, which follows from Lemma~\ref{lem:endpoint_comparison} and part (a).

\emph{Part (c).} This is~\eqref{eq:epoch_restart_rank}.

\emph{Part (d).} We form $T=\A(u)-C_0$ in the current coordinates and compute $\A^*T^{-1}$ by taking $p$ inner products of $N\times N$ matrices. Together with the inversion of $T$, the exact recomputation costs $O(pN^2+N^{\omega+o(1)})=O(N^3)$ operations. Lemma~\ref{lem:tensor_products} gives the cost of one change of coordinates, and the diagonalization in case (ii) costs $\widetilde O(N^{\omega+o(1)})$ by Lemma~\ref{lem:approximate_diagonalization}. We sum these costs over a prefix in~\eqref{eq:coordinate_change_cost}, using part (c).
\end{proof}
\section{The adaptive entry sampler}
\label{sec:adaptive_entry_sampler}
This section implements the data structure $\Dsamp$ and proves Theorem~\ref{thm:samp_interface}. As shown in Figure~\ref{fig:overview_modules}, $\Dinv$, $\Dmet$, $\Dhead$, and $\Dest$ share the same sampler throughout each epoch.

A single entry of $\A(h)$ costs $O(N)$ to compute from the tensor, whereas forming all its entries takes $O(N^3)$ by the direct method. We will need to sample entries of $\A(h)-D$ for many different vectors $h$ and explicit matrices $D$. These queries depend on the previous samples.

The useful feature of our sampling problem is that an estimator may return zero with positive probability. We can therefore specify the mass of each useful outcome without calculating the squared norm of the entire query. This observation also lets us keep the sketches that generate candidate entries hidden from the adaptive part of the algorithm.

Section~\ref{sec:adaptive_queries} gives the procedures $\proc{Prepare}$, $\proc{Query}$, $\proc{Draw}$, and $\proc{Mass}$. Sections~\ref{sec:gaussian_row_probes} and~\ref{sec:product_estimator} give the two estimators $\proc{Product}$ and $\proc{Gram}$, which are built from these four procedures.

\subsection{A sampler for adaptive queries}
\label{sec:adaptive_queries}
The following lemma shows that we can reuse the same sketches for adaptive queries and still match the entire sequence of ideal samples with high probability.

\begin{lemma}[Adaptive entry sampling]\label{lem:adaptive_entry_sampling}
Let $A$ be the explicit $N^2\times p$ array of $\A$, with $p=O(N)$. We fix an upper bound $q_0\ge1$ on the number of queries and a failure probability $0<\alpha<1/2$. A query specifies $h\in\R^p$, $d\in\R^{N^2}$, and $b_0>0$ with $\|x\|_2^2\le b_0$ for $x=Ah-d$. The ideal sampling law on $[N]^2\cup\{\varnothing\}$ is
\begin{equation}\label{eq:entry_sampling_weights}
 w_e=\tfrac18(x_e^2/b_0+N^{-2}),\qquad w_{\varnothing}=1-\sum_{e\in[N]^2}w_e.
\end{equation}
In the ideal process, each draw, conditional on all prior draws and the current query, has law~\eqref{eq:entry_sampling_weights}. A caller may choose a new query or request another draw as a function of the symbols already seen and its own independent randomness. For any such caller making at most $q_0$ queries and any capped number of draws per query, there is a coupling of the implementation and the ideal process in which their entire visible histories agree except with probability at most $\alpha$. Only the symbols and the exact masses of specified nonnull indices are visible.

Preprocessing costs $\widetilde O(N^3)$, query preparation costs $\widetilde O(N^2)$ beyond providing $d$, and a draw or an evaluation of $w_e$ for a specified $e\in[N]^2$ costs $\widetilde O(N)$. The suppressed logarithms are in $2Nq_0/\alpha$.
\end{lemma}

\begin{proof}
We first describe the proposal for a fixed query. We then verify that the same preprocessing can be used for all the adaptive queries.

\emph{Preprocessing.} We take a balanced binary tree on $[N]^2$ of depth $L_d$. For each node with index set $I$, we draw a Gaussian matrix $G_I$ with $|I|$ columns and $s$ rows, normalized as in Fact~\ref{fact:gaussian_norms}, and store $G_I$ and $G_IA_I$. Here $A_I$ contains the rows indexed by $I$. We take
\[
 \eta=\frac1{100(L_d+1)},\qquad s=\lceil C\eta^{-2}\log(2Nq_0/\alpha)\rceil
\]
with a sufficiently large constant $C$. For a fixed query, let
\[
 a_I=\frac{\|x_I\|_2^2}{b_0}+\frac{|I|}{N^2},\qquad \widehat a_I=\frac{\|(G_IA_I)h-G_Id_I\|_2^2}{b_0}+\frac{|I|}{N^2}.
\]
Only the second number is used at internal nodes. By Fact~\ref{fact:gaussian_norms} and a union bound over all nodes, with probability at least $1-\alpha/q_0$ every $\widehat a_I$ lies in $(1\pm\eta)a_I$.

\emph{One proposal.} We descend from the root, using child probabilities proportional to the two estimated masses. For a reached leaf $e$, let $\pi_e^{\rm path}$ be the product of the probabilities along its path. On the preceding event,
\[
 \pi_e^{\rm path}\ge (\frac{1-\eta}{1+\eta})^{L_d} \frac{a_{\{e\}}}{a_{\rm root}}\ge w_e,
\]
since the true masses add at each split and $a_{\rm root}\le2$. We compute $x_e$ exactly and accept the leaf with probability $\min\{1,w_e/\pi_e^{\rm path}\}$. We return $\varnothing$ on rejection. There is only one proposal. Thus, on accurate sketches, for \emph{each fixed choice of the sketches}, the output law is exactly~\eqref{eq:entry_sampling_weights}. The importance weights use $w_e$. The caller never sees the proposal mass, the path, a rejected index, the sketches or their intermediate values. No evaluation of $w_{\varnothing}$ is needed.

\emph{Adaptive queries.} It remains to show that the same sketches serve all queries, although a later query can depend on the earlier draws, and hence on the sketches. We write $\mathcal G=(G_I)_I$ for the family of sketches. For a query $x=Ah-d$ with $\|x\|_2^2\le b_0$, we say that $\mathcal G$ is \emph{accurate for $x$} if every $\widehat a_I$ lies in $(1\pm\eta)a_I$. The first two steps of the proof show the following.
\begin{enumerate}[label=(\roman*)]
\item For every fixed query $x$, the sketches are accurate for $x$ except with probability $\alpha/q_0$.
\item If $\mathcal G$ is accurate for $x$, then, conditionally on $\mathcal G$, a draw returns each $e\in[N]^2$ with probability exactly $w_e$. Indeed, the proposal reaches $e$ with probability $\pi_e^{\rm path}\ge w_e$ and is then accepted with probability $w_e/\pi_e^{\rm path}$.
\end{enumerate}
We construct the two executions on one probability space in three steps.

\emph{Step 1: the ideal execution.} We run the caller with its own randomness and answer each request for a draw by a fresh sample from~\eqref{eq:entry_sampling_weights}. This execution never accesses the sketches, so it is independent of $\mathcal G$. Let $x^{(1)},\ldots,x^{(q')}$ with $q'\le q_0$ be its queries, and let
\[
 \mathcal E_{\rm sk}=\{\mathcal G\text{ is not accurate for some } x^{(k)},\ k\le q'\}.
\]
We condition on the ideal execution. Then its queries are fixed, and $\mathcal G$ still has its original law. A union bound over the at most $q_0$ queries and (i) give $\Pr[\mathcal E_{\rm sk}]\le q_0\cdot\alpha/q_0=\alpha$.

\emph{Step 2: the implementation.} We run the implementation with the sketches $\mathcal G$ and with the same randomness of the caller, and we define its draws one at a time. Suppose that the two visible histories agree so far. Then the caller has made the same decisions in both executions. Hence the current query $x$ is the same, and so are the masses that the caller has evaluated. There are two cases.
\begin{itemize}
\item If $\mathcal G$ is accurate for $x$, then by (ii) the next symbol of the implementation has the law~\eqref{eq:entry_sampling_weights}, conditionally on $\mathcal G$ and the past. The next symbol of the ideal execution has the same conditional law, by the independence in Step 1. We let the implementation return the symbol of the ideal execution, and we sample its hidden choices, namely the path and the acceptance, from their conditional law given this symbol.
\item If $\mathcal G$ is not accurate for $x$, we let the two executions continue with independent randomness from this draw on.
\end{itemize}

\emph{Step 3: conclusion.} By construction, every draw of the implementation has, conditionally on $\mathcal G$ and its past, the law prescribed by Algorithm~\ref{alg:entry_sampling}, and the ideal execution is unchanged. Thus both executions have the correct laws. The visible histories can differ only after a draw for a query $x$ for which $\mathcal G$ is not accurate and which was opened while the histories agreed. Such a query is one of the queries $x^{(k)}$ of the ideal execution. Therefore the histories agree outside $\mathcal E_{\rm sk}$, that is, except with probability at most $\alpha$.

The bound does not grow with the number of draws, because accuracy is a property of the sketches and the query alone. If a query violates the promise $\|x\|_2^2\le b_0$, we stop the comparison before drawing from this query.

\emph{Cost.} At each depth the node sizes sum to at most $N^2$. Computing all $G_IA_I$ by ordinary multiplication costs $\widetilde O(N^3)$. We compute all $G_Id_I$ once per query in $\widetilde O(N^2)$ time. At each level only the two child products with $h$ are needed in a draw. These products and the final exact row evaluation cost $\widetilde O(N)$ in total.
\end{proof}

\begin{algorithm}[!htb]
\caption{The procedure $\Dsamp.\proc{Draw}$: one draw for the open query $(h,d,b_0)$}
\label{alg:entry_sampling}
\begin{algorithmic}[1]
\Procedure{Draw}{}
 \State $I\gets[N]^2$, \quad $\pi\gets1$.
 \While{$I$ is not a leaf}
   \State Let $I_1,I_2$ be its children and compute $\widehat a_{I_1},\widehat a_{I_2}$.
   \State Choose $j\in\{1,2\}$ with probabilities $q_j=\widehat a_{I_j}/(\widehat a_{I_1}+\widehat a_{I_2})$.
   \State $I\gets I_j$, \quad $\pi\gets \pi q_j$.
 \EndWhile
 \State Write $I=\{e\}$, compute $x_e=A_{e,:}h-d_e$ and $w_e$ by~\eqref{eq:entry_sampling_weights}.
 \State With probability $\min\{1,w_e/\pi\}$ return $e$. Otherwise return $\varnothing$.
\EndProcedure
\end{algorithmic}
\end{algorithm}

The rest of the analysis uses the ideal sampling process. Section~\ref{sec:derivative_estimation} transfers its guarantees to the implementation by Lemma~\ref{lem:adaptive_entry_sampling}.

\subsection{Row probabilities from Gaussian probes}
\label{sec:gaussian_row_probes}
Let $\B=\A-\D$ where the correction $\D$ can be applied to a vector. We use a coefficient map $D_0\in\R^{p\times p}$ and a metric $M\succ0$, and write
\begin{equation}\label{eq:normalized_source_bounds}
 C_*=\B D_0 F_M,\qquad \|C_*\|_{\op}^2\le c,\qquad \|C_*\|_{\HS}^2\le\sigma .
\end{equation}
Here $F_M\in\R^{p\times p}$ satisfies $F_M F_M^\top=M^{-1}$, $c$ is an absolute constant, and $\sigma\ge1$. The rows of $C_*$ are denoted by $c_e^\top$. Only upper bounds are needed. In particular, when $D_0$ has rank $r$, we can use $\sigma=\max\{1,cr\}$. The point of using a correction is that~\eqref{eq:normalized_source_bounds} may hold for $\B$ even when it fails badly for $\A$.

\Needspace{8\baselineskip}
We use Gaussian probes to assign each row of $C_*$ a sampling probability that upper bounds its squared norm up to a common factor.

\begin{lemma}[Probing the current source]\label{lem:gaussian_row_probes}
Fix $0<\alpha<1/2$. Conditional on the chosen data in~\eqref{eq:normalized_source_bounds}, using $O(\log(2N/\alpha))$ affine queries we can specify a law $\pi^{(1)}$ such that, except with probability at most $\alpha$, all the queries satisfy their norm bounds and
\begin{equation}\label{eq:row_probability_bound}
 \|c_e\|_2^2\le\Lambda \pi^{(1)}_e \quad(e\in[N]^2), \qquad \Lambda=O(\sigma\log(2N/\alpha)).
\end{equation}
After preparing the queries, each draw or useful mass evaluation costs $\widetilde O(N)$.
\end{lemma}
\begin{proof}
We draw $s=\lceil C\log(2N/\alpha)\rceil$ independent standard Gaussian vectors $g_j\in\R^p$. For each $j$ we use
\[
 h_j=D_0 F_Mg_j,\qquad d_j=\ve(\D(h_j)),\qquad b_0=C'\sigma\log(2Ns/\alpha).
\]
The query is $C_*g_j$. By the exponential moment in Fact~\ref{fact:gaussian_norms} all squared norms are at most $b_0$ except with probability $\alpha/2$. By the first part of the same fact and a union bound, except with probability $\alpha/2$,
\[
 \frac1s\sum_{j=1}^s(c_e^\top g_j)^2\ge\tfrac12\|c_e\|_2^2 \quad\text{for every }e.
\]
We keep the $s$ queries open, all using the same tree sketches. We take the uniform mixture of the $s$ laws~\eqref{eq:entry_sampling_weights}. This gives~\eqref{eq:row_probability_bound} with $\Lambda=16b_0$. To draw, we choose a uniform probe and use Algorithm~\ref{alg:entry_sampling}. To evaluate the useful mass, we average the exact masses of all probes.
\end{proof}

\subsection{A common product estimator}
\label{sec:product_estimator}
We will apply the next lemma to one-sided and two-sided matrix products and to scalar inner products. The bound in~\eqref{eq:overview_product_samples} is the special case $D_0=I_p$, $\sigma=O(p)$, $b_{\mathcal W}=\max\{1,\|\mathcal W\|_{\op}^2\}$, and $V_{\mathcal W}=\|\mathcal W\|_F^2$. The estimator uses randomized matrix multiplication~\cite{dkm06}. The distinction between the operator norm and the sum of squared column norms of the left factor will determine our sample counts.

\begin{lemma}[Sampled product]\label{lem:sampled_product}
Fix $0<\alpha<1/2$ and suppose~\eqref{eq:normalized_source_bounds} holds. Let $\mathcal W$ be a fixed linear map on vectorized matrices with columns $w'_e$ and output dimension at most polynomial in $N$. Suppose
\[
 \|\mathcal W\|_{\op}^2\le b_{\mathcal W},\qquad V_{\mathcal W}=\sum_e\|w'_e\|_2^2,\qquad b_{\mathcal W}\ge1.
\]
Assume we can evaluate each column $w'_e$ and, when $V_{\mathcal W}>0$, sample $e$ with probability $\|w'_e\|_2^2/V_{\mathcal W}$. For $0<\eta\le1$, there is an estimate of $\mathcal W\A D_0$ of error at most $\eta$ in $M$, using the exact product $\mathcal W\D$ and
\begin{equation}\label{eq:product_sample_count}
 \widetilde O(1+\eta^{-2}(\sigma b_{\mathcal W}+V_{\mathcal W}))
\end{equation}
draws, with failure probability at most $\alpha$. A known zero product may be skipped.
\end{lemma}
\begin{proof}
We give half the failure probability to Lemma~\ref{lem:gaussian_row_probes}. We condition on the probes and assume~\eqref{eq:row_probability_bound}. For $V_{\mathcal W}>0$ we mix the law of that lemma equally with the law of the squared column norms,
\[
 \pi_e=\tfrac12\pi^{(1)}_e+\frac{\|w'_e\|_2^2}{2V_{\mathcal W}}, \qquad \pi_\varnothing=\tfrac12\pi^{(1)}_\varnothing.
\]
A fresh draw gives the normalized matrix $X=w'_e c_e^\top/\pi_e$, or zero for the null outcome. Its conditional expectation is $\mathcal W C_*$. Moreover,
\[
 \E[XX^\top]\preceq2\Lambda\mathcal W\mathcal W^\top,\qquad \E[X^\top X]\preceq2V_{\mathcal W} C_*^\top C_* .
\]
For the first inequality, we bound $\|c_e\|_2^2/\pi_e$ by $2\Lambda$. For the second, we bound $\|w'_e\|_2^2/\pi_e$ by $2V_{\mathcal W}$. The arithmetic--geometric mean inequality gives $\|X\|_{\op}\le\sqrt{\Lambda V_{\mathcal W}}$. Centering decreases the second moments and at most doubles the jump. By Fact~\ref{fact:matrix_freedman}, it suffices to average
\[
 O(\log(2N/\alpha)( \frac{\Lambda b_{\mathcal W}+cV_{\mathcal W}}{\eta^2} +\frac{\sqrt{\Lambda V_{\mathcal W}}}{\eta}))
\]
draws, rounded up. Since $0<\eta\le1$ and $b_{\mathcal W}\ge1$, we have
\[
 2\eta\sqrt{\Lambda V_{\mathcal W}}\le\Lambda+V_{\mathcal W}\le\Lambda b_{\mathcal W}+V_{\mathcal W}.
\]
Thus the jump term is covered by~\eqref{eq:product_sample_count}.

For the actual computation, we write $\B_{e,:}$ for a raw coefficient row of $\B$. If $q$ draws give the symbols $e_1,\ldots,e_q$, the returned array is
\begin{equation}\label{eq:sampled_product_estimator}
 (\mathcal W\D+ \frac1q\sum_{j:e_j\ne\varnothing} \frac{w'_{e_j}\B_{e_j,:}}{\pi_{e_j}})D_0 .
\end{equation}
After right multiplication by $F_M$, the centered error of this array is precisely the centered average analyzed above. This proves the claim by~\eqref{eq:map_error}. In particular the algorithm applies $D_0$ once to the assembled array. It uses $F_M$ only for the probes.
\end{proof}

For $\mathcal W(Z)=E^\top ZF$, the column at $(a,b)$ is the vectorization of $(E^\top e_a)(e_b^\top F)$. Thus
\begin{equation}\label{eq:two_factor_norms}
 \|\mathcal W\|_{\op}^2=\|E\|_{\op}^2\|F\|_{\op}^2,\qquad V_{\mathcal W}=\|E\|_F^2\|F\|_F^2 .
\end{equation}
Its column law is a product of two squared row norm laws. For $\mathcal W(Z)=\langle Y,Z\rangle$ both quantities equal $\|Y\|_F^2$, and the law uses the squared entries of $Y$. A cumulative probability array gives logarithmic sampling time after a preprocessing that is linear in the size of each explicit factor.

To estimate the Gram matrix $\B^*\B$, it suffices to sample rows of $\B$ using the distribution from Lemma~\ref{lem:gaussian_row_probes}.

\begin{corollary}[Sampled Gram matrix]\label{cor:sampled_gram_matrix}
Fix $0<\alpha<1/2$. Let $\B=\A-\D$ be fixed and suppose $\B^*\B\preceq cM$ for $M\succ0$ and an absolute constant $c$. For $0<\eta\le1$, one can estimate $\B^*\B$ by $\widehat G$ satisfying
\begin{equation}\label{eq:sampled_gram_error}
 -\eta M\preceq\widehat G-\B^*\B\preceq\eta M
\end{equation}
using $\widetilde O(N/\eta^2)$ draws, with failure probability at most $\alpha$.
\end{corollary}
\begin{proof}
We use Lemma~\ref{lem:gaussian_row_probes} with $D_0=I$ and $\sigma=\max\{1,cp\}$. We average the raw outer products $\B_{e,:}^\top\B_{e,:}/\pi^{(1)}_e$ with zero for a null draw. After congruence by $F_M$ the atom is $c_ec_e^\top/\pi^{(1)}_e$. It has norm at most $\Lambda$ and second moment at most $c\Lambda I$. Fact~\ref{fact:matrix_freedman} proves the claim, dividing the failure allowance between the probes and the draws.
\end{proof}

In both estimates, if the correction has just changed, the probes must use the \emph{new} correction. The metric may be an older one if the upper bound~\eqref{eq:normalized_source_bounds} still holds. We use exactly this combination in Section~\ref{sec:metric_maintenance}.

\subsection{Proof of \texorpdfstring{Theorem~\ref{thm:samp_interface}}{the guarantee of the sampler}}
\label{sec:samp_proof}
\begin{proof}
The procedure $\proc{Prepare}$ is the preprocessing of Lemma~\ref{lem:adaptive_entry_sampling}, $\proc{Query}$ computes the vectors $G_Id_I$, $\proc{Draw}$ is Algorithm~\ref{alg:entry_sampling}, and $\proc{Mass}$ evaluates~\eqref{eq:entry_sampling_weights}. Thus parts (a) and (d) are Lemma~\ref{lem:adaptive_entry_sampling}. The procedure $\proc{Product}$ makes the probes of Lemma~\ref{lem:gaussian_row_probes} and returns the array~\eqref{eq:sampled_product_estimator}, so part (b) is Lemma~\ref{lem:sampled_product}. The procedure $\proc{Gram}$ averages the outer products in the proof of Corollary~\ref{cor:sampled_gram_matrix}, so part (c) is that corollary.
\end{proof}
\section{Inverse maintenance: one sampled slack}
\label{sec:inverse_maintenance}
This section implements the data structure $\Dinv$ and proves Theorem~\ref{thm:inv_interface}. The structure maintains a single matrix $\widehat S$, and all the approximate inverses of an epoch are computed from it.

The gradient contains the trace vector $\A^*R$, where $R=S^{-1}$. A small relative operator error in the slack controls the Hessian quadratic form. By itself it does not give a sufficiently accurate trace vector. For example, a relative error $\nu I$ in normalized coordinates can have Frobenius norm $\nu\sqrt N$. We will use concentration only for the linear part of the inverse error. A deterministic estimate will control the remaining terms.

\subsection{Updating the slack}
\label{sec:slack_update}
The procedure $\proc{Start}$ lets $\widehat S_0=T$ at the start of the epoch, and $\proc{Update}$ works as follows. Suppose that at iteration $i-1$ we have stored a correction $\D_{i-1}$ for which the residual $\B_{i-1}=\A-\D_{i-1}$ obeys
\begin{equation}\label{eq:previous_residual_bound}
 \B_{i-1}^*\B_{i-1}\preceq C Q_{i-1}.
\end{equation}
Section~\ref{sec:metric_maintenance} constructs this correction. For the update $h$ just taken, $x=\B_{i-1}(h)$ has $\|x\|_F^2\le b_0$ for an absolute constant $b_0>0$ by Lemma~\ref{lem:short_step}. We choose the same sample count $s$ for all updates of this epoch. We draw $s$ fresh symbols by Lemma~\ref{lem:adaptive_entry_sampling}, using the affine query with vector $h$ and offset $\ve(\D_{i-1}(h))$. Let
\begin{equation}\label{eq:slack_update}
 \widehat S_i=\widehat S_{i-1}+\D_{i-1}(h) +\frac1s\sum_{j=1}^s Y_j,\qquad Y_j=
 \begin{cases}
 x_{ab}\sym(e_ae_b^\top)/w_{ab} &\text{if the symbol is }(a,b),\\
 0 &\text{if the symbol is }\varnothing.
 \end{cases}
\end{equation}
The correction and residual are symmetric. The use of ordered pairs gives $\E[Y_j\mid\text{past}]=x$ in the ideal process, including on the diagonal. No sampled update extends from one epoch into the next.

The following lemma shows that the sampled updates keep both the slack and the trace vector computed from its inverse accurate throughout the epoch.

\begin{lemma}[Inverse of the sampled slack]\label{lem:sampled_slack_inverse}
Consider the ideal process in an epoch, up to the first violation of the short-step, centrality, or preceding residual assumptions. For any fixed $0<\nu<1$ and $a_g>0$, with a sufficiently large constant in
\begin{equation}\label{eq:slack_sample_count}
 s=\lceil C_{\nu,a_g}\,N K H\log(2N/\alpha)\rceil ,
\end{equation}
the following hold simultaneously at all such iterations, except with probability at most $\alpha$.
\begin{align}
 (1-\nu)S_i&\preceq\widehat S_i\preceq(1+\nu)S_i,\label{eq:relative_slack_error}\\
 \|\A^*(\widehat R_i-R_i)\|_{Q_i^{-1}}&\le a_g,\qquad \|S_i^{1/2}(\widehat R_i-R_i)S_i^{1/2}\|_F^2=O(N/K), \label{eq:projected_inverse_error}
\end{align}
where $\widehat R_i=\widehat S_i^{-1}$.
\end{lemma}

\subsection{Concentration at fixed centers}
\begin{proof}[Proof of Lemma~\ref{lem:sampled_slack_inverse}]
We condition on the history at the start of the epoch, after choosing its coordinates. To distinguish the objects in the proof, the letters $S,R,Q$ will refer to a realized query and $S_*,R_*,Q_*$ to the corresponding exact center as specified in Section~\ref{sec:path_following_oracle}. The latter objects are fixed under this conditioning. We prove concentration for every scheduled center and every prefix of the noise process. We then transfer the estimate to the realized point in a deterministic way.

\paragraph{The increments.}
Let $\Xi_i=\widehat S_i-S_i$. At the level of an individual sample, the increment is $X=(Y_j-x)/s$. Conditional on the history revealing the full update and its correction, each such $X$ has mean zero and
\begin{equation}\label{eq:sample_increment_bounds}
 \E_{\rm past}[\ve(X)\ve(X)^\top]\preceq (C/s^2)I,\qquad \|X\|_F\le C N/s.
\end{equation}
Indeed $x_{ab}^2/w_{ab}\le8b_0$ and $|x_{ab}|/w_{ab}\le4N\sqrt{b_0}$ by~\eqref{eq:entry_sampling_weights}. The uncentered second moment before symmetrization is diagonal. Symmetrization is an orthogonal projection and centering only decreases the covariance bound. There are at most $Hs$ increments. We replace increments by zero starting just before a violated predictable input condition, so~\eqref{eq:sample_increment_bounds} applies to the stopped process. We write $\Xi$ for its current sum.

\paragraph{Separating the starting inverse.}
The norm of $R_*^{1/2}$ can grow with $K$. Its difference from the inverse square root at the start has a useful Frobenius bound. Indeed, let $B_*=T^{-1/2}$ and $D_*=R_*^{1/2}-B_*$. Then
\[
 \|B_*\|_{\op}\le\sqrt2,\qquad \|D_*\|_F^2\le2E_T(S_*)=O(K)
\]
by Lemma~\ref{lem:square_root_comparison} and~\eqref{eq:epoch_energy_bound}. We separate the part of the noise multiplied by $B_*$ on both sides.
\begin{equation}\label{eq:noise_decomposition}
 E_*=R_*^{1/2}\Xi R_*^{1/2}=Z_*+J_*, \qquad Z_*=B_*\Xi B_*, \qquad J_*=D_*\Xi R_*^{1/2}+B_*\Xi D_* .
\end{equation}
All three expressions are fixed linear maps of $\Xi$ for this center. The algorithm need not compute them.

\paragraph{Projection onto the coefficient space.}
The $p$ matrices
\[
 F_j=R_*^{1/2}\A(Q_*^{-1/2}e_j)R_*^{1/2}
\]
are orthonormal in the Frobenius inner product by the definition of $Q_*$. Let $\Phi(Y)=(\langle F_j,Y\rangle)_j$. Thus $\Phi$ is a contraction to $\R^p$, and for every symmetric $D$,
\begin{equation}\label{eq:projection_identity}
 \|\A^*D\|_{Q_*^{-1}}=\|\Phi(S_*^{1/2}D S_*^{1/2})\|_2 .
\end{equation}
We will bound $\Phi(Z_*)$ directly. Bounding it by $\|Z_*\|_F$ would lose a factor of order $\sqrt{N/K}$.

\paragraph{Three applications of Freedman's inequality.}
For any sufficiently small fixed $\gamma>0$, we claim that
\begin{equation}\label{eq:slack_noise_bounds}
 \|\Xi\|_{\op}\le\gamma/\sqrt K,\qquad \|J_*\|_F\le\gamma,\qquad \|\Phi(Z_*)\|_2\le\gamma
\end{equation}
simultaneously at all prefixes and all the fixed centers. The variance and jump bounds for Fact~\ref{fact:matrix_freedman} are as follows, up to absolute constants.
\begin{center}
\begin{tabular}{@{}lccc@{}}
\toprule
Process & Total predictable variance & Maximum jump & Required bound\\
\midrule
$\Xi$ & $NH/s$ & $N/s$ & $\gamma/\sqrt K$\\
$\ve(J_*)$ & $(NK+K^2)H/s$ & $KN/s$ & $\gamma$\\
$\Phi(Z_*)$ & $NH/s$ & $N/s$ & $\gamma$\\
\bottomrule
\end{tabular}
\end{center}
For $\Xi$, we test $\E_{\rm past}[X^\top X]$ on a unit vector, summing over the $N$ output coordinates in~\eqref{eq:sample_increment_bounds}. For a fixed linear map $\mathcal U$ applied to $\ve(X)$, the expected squared length is at most $C\|\mathcal U\|_{\HS}^2/s^2$. The squared Hilbert--Schmidt norm of $X\mapsto A X B$ is $\|A\|_F^2\|B\|_F^2$. Each term in $J_*$ contains $D_*$ and $\tr[R_*]=O(N+K)$. This gives the second row, using $\|R_*\|_{\op}=O(K)$ for the jump. The last map is a bounded congruence followed by projection onto $p=O(N)$ orthonormal directions. Its squared Hilbert--Schmidt norm is $O(N)$ and its operator norm is $O(1)$.

There are at most $H$ scheduled centers. We substitute~\eqref{eq:slack_sample_count} into the three rows and take a union bound over the centers. Since $K\le N$, Fact~\ref{fact:matrix_freedman} gives~\eqref{eq:slack_noise_bounds} with failure probability at most $\alpha$ upon increasing the constant in~\eqref{eq:slack_sample_count}.

\paragraph{From the fixed center to the actual iterate.}
We work on the event~\eqref{eq:slack_noise_bounds}. Let $z=\|Z_*\|_{\op}$. Since $Z_*=B_*\Xi B_*$ and $\|B_*\|_{\op}=O(1)$, we have $z=O(\gamma/\sqrt K)$ and $\|E_*\|_{\op}\le z+\|J_*\|_F=O(\gamma)$. We will use only $z=O(\gamma N^{-1/4})$ for the gradient bound.

Write $S=S_*^{1/2}(I+X_0)S_*^{1/2}$, where $\|X_0\|_F\le1/18$ by~\eqref{eq:center_distance}. Until the stopping time, $\widehat S=S+\Xi$. Let
\[
    W=(I+X_0)^{-1},\qquad \widehat W=(I+X_0+E_*)^{-1}.
\]
For sufficiently small $\gamma$, both matrices have bounded operator norm. By the inverse difference identity,
\[
    \Gamma:=S_*^{1/2}(\widehat R-R)S_*^{1/2}
    =\widehat W-W=-\widehat W(Z_*+J_*)W.
\]
We compare $\Gamma$ directly with $-Z_*$, whose projection we have already bounded. We have
\[
    \Gamma+Z_*=(I-\widehat W)Z_*+\widehat W Z_*(I-W)-\widehat W J_*W.
\]
Using $I-\widehat W=\widehat W(X_0+E_*)$, $I-W=X_0W$, and $\|E_*\|_F\le\sqrt N\,z+\gamma$, we obtain
\begin{equation}\label{eq:nonlinear_inverse_error}
    \|\Gamma+Z_*\|_F
    \le C((\|X_0\|_F+\|E_*\|_F)z+\|J_*\|_F)
    =O(\gamma+\sqrt N\,z^2)=O(\gamma).
\end{equation}
This bound holds for every $\|X_0\|_F\le1/18$, including the adaptively chosen iterate. Since $Q\asymp Q_*$ by~\eqref{eq:short_step_hessian}, we obtain from~\eqref{eq:projection_identity} that
\[
    \|\A^*(\widehat R-R)\|_{Q^{-1}}
    \le C\|\Phi(\Gamma)\|_2
    \le C(\|\Phi(Z_*)\|_2+\|\Gamma+Z_*\|_F)=O(\gamma).
\]
Also, $\|\Gamma\|_F\le\sqrt N\,z+O(\gamma)=O(\gamma\sqrt{N/K})$. Since $S\asymp S_*$, replacing $S_*^{1/2}$ on both sides of $\widehat R-R$ by $S^{1/2}$ changes this bound by at most a constant factor. Finally, $\|E_*\|_{\op}=O(\gamma)$ gives $-C\gamma S_*\preceq\Xi\preceq C\gamma S_*$. Since $S\asymp S_*$, choosing $\gamma$ sufficiently small in terms of $\nu$ and $a_g$ proves~\eqref{eq:relative_slack_error} and~\eqref{eq:projected_inverse_error}.
\end{proof}

\subsection{The inverse and the local factor}
\label{sec:inverse_local_factor}
At $i=0$, $\proc{Inverse}$ returns the exact inverse $T^{-1}$ and takes $L_0=I$ with empty $U_0,V_0$, as allowed by Lemma~\ref{lem:local_coordinate_change}. At $i>0$, it applies the same lemma to $\widehat S_i$ to obtain $U_i,V_i$ in~\eqref{eq:local_factor_bounds} and computes $\widehat R_i=\widehat S_i^{-1}$ by Cholesky factorization. The estimate $\widehat R_i$ need not be an unbiased inverse. In the proof above, conditional centering is required only for the increments of the sampled slack.

\subsection{Proof of \texorpdfstring{Theorem~\ref{thm:inv_interface}}{the guarantee of inverse maintenance}}
\label{sec:inv_proof}
\begin{proof}
Apply Lemma~\ref{lem:sampled_slack_inverse} with $\nu'=\min\{\nu,a/200\}$ and $a_g$. Since $\nu'\le\nu$,~\eqref{eq:relative_slack_error} gives part (a), and~\eqref{eq:projected_inverse_error} gives part (b) on the same event.

\emph{Part (c).} On a valid prefix, the starting band~\eqref{eq:starting_band} and the bounds~\eqref{eq:epoch_energy_bound} hold by Theorem~\ref{thm:ref_interface}. The bound~\eqref{eq:relative_slack_error} with $\nu'\le a/200$ gives the remaining hypothesis of Lemma~\ref{lem:local_coordinate_change}. The lemma and the choice $V=UC_U$ give~\eqref{eq:local_factor_bounds}, which is the assertion.

\emph{Part (d).} The procedure $\proc{Update}$ opens one query, uses $s$ draws with their masses, and evaluates $\D_{i-1}(h)$. By Theorem~\ref{thm:samp_interface}(d) and~\eqref{eq:slack_sample_count}, the draws cost $\widetilde O(Ns)=\widetilde O(N^2KH)$ operations, and the correction costs $O(N^2K)$ by its form~\eqref{eq:correction_factorization}. The procedure $\proc{Inverse}$ uses one Cholesky inversion and the diagonalization of Lemma~\ref{lem:local_coordinate_change}, which cost $\widetilde O(N^{\omega+o(1)})$.
\end{proof}
\section{Metric maintenance: a decreasing Gram matrix}
\label{sec:metric_maintenance}
This section implements the data structure $\Dmet$ and proves Theorem~\ref{thm:met_interface}. Its procedure $\proc{Update}$ extends the orthonormal basis $W$ (Section~\ref{sec:nested_subspace}) and then computes the correction and the metric (Section~\ref{sec:metric_refinement}). Its procedure $\proc{Compare}$ is Lemma~\ref{lem:reused_discarded_directions}.

At a single iteration we need a residual map whose squared norm is bounded by the Hessian, as in~\eqref{eq:previous_residual_bound}. To reuse an estimate across iterations we need more. An error that is small in $Q_i$ can be large in $Q_{i+1}$ on directions where the Hessian decreases. We construct an \emph{ideal metric} $M_i^\circ$ satisfying $M_i^\circ\preceq CQ_i$ and $M_{i+1}^\circ\preceq M_i^\circ$. The computed metrics $M_i$ need not decrease. We use the decrease in $\log\det M_i^\circ$ to bound the number of coefficient directions on which we recompute the head block.

\subsection{A nested subspace in the matrix coordinates}
\label{sec:nested_subspace}
Large eigenvalues of $S_i$ can make $\|\A(h)\|_F$ much larger than $\|h\|_{Q_i}$. As in Section~\ref{sec:overview_metric}, once we project out a direction, we continue to project it out throughout the epoch.

We start with an empty orthonormal basis $W_{-1}$. At iteration $i$, we take an orthonormal basis of $\range(W_{i-1})^\perp$ and compress $\widehat S_i$ to this basis. We apply Lemma~\ref{lem:approximate_diagonalization} with operator error $1/50$. We append to $W_{i-1}$ the lifted eigenvectors whose reported eigenvalues exceed two, without changing the old columns. We denote the new basis by $W_i$ and let $\Pi_i=I-W_iW_i^\top$. A zero-dimensional complement needs no action.

The following lemma shows that we project out only $O(K)$ directions over the entire epoch while keeping the compressed slack bounded in operator norm.

\begin{lemma}[Number of selected directions]\label{lem:selected_directions}
Consider iteration $i$ of a valid prefix. Suppose~\eqref{eq:relative_slack_error} holds at iterations $0,\ldots,i$ of this epoch with $\nu\le a/200$. Then
\begin{equation}\label{eq:subspace_compression}
 \Pi_i S_i\Pi_i\preceq3\Pi_i,\qquad \rank W_i=O(H^2)=O(K).
\end{equation}
\end{lemma}
\begin{proof}
By~\eqref{eq:relative_slack_error} and the accuracy of the approximate diagonalization, every newly selected unit vector $w$ satisfies $w^\top S_iw>1.8$, while $\Pi_i S_i\Pi_i\preceq3\Pi_i$. Consequently, for every $X\in\mathbb S^N$,
\begin{equation}\label{eq:compressed_map_norm}
    \|\Pi_i X\Pi_i\|_F
    \le\|\Pi_i S_i^{1/2}\|_{\op}^2\|S_i^{-1/2}XS_i^{-1/2}\|_F
    \le3\|S_i^{-1/2}XS_i^{-1/2}\|_F.
\end{equation}

To bound $\rank W_i$, consider the sum of the projected slack increments
\[
    Z_i:=\sum_{k=1}^i\Pi_{k-1}(S_k-S_{k-1})\Pi_{k-1}.
\]
By~\eqref{eq:compressed_map_norm} and Lemma~\ref{lem:short_step}, each summand has Frobenius norm at most $3\cdot0.012$. Thus $\|Z_i\|_F=O(H)$.

Consider any column $w$ of $W_i$ selected at iteration $j$. By construction, $\Pi_{k-1}w=w$ for $k\le j$ and $\Pi_{k-1}w=0$ for $k>j$. Therefore,
\[
    w^\top Z_iw=\sum_{k=1}^j w^\top(S_k-S_{k-1})w
    =w^\top(S_j-T)w>0.7,
\]
where the last inequality follows from $w^\top S_jw>1.8$ and $T\preceq1.1I$ by~\eqref{eq:starting_band}. Since $W_i$ has orthonormal columns,
\[
    0.7^2\rank W_i\le\|W_i^\top Z_iW_i\|_F^2
    \le\|Z_i\|_F^2=O(H^2)=O(K).
\]
\end{proof}

\subsection{Computing the correction and approximating the ideal metric}
\label{sec:metric_refinement}
Let
\begin{equation}\label{eq:compressed_gram_matrix}
 \G_i(h)=\Pi_i\A(h)\Pi_i,\qquad G_i=\G_i^*\G_i,\qquad M_i^\circ=G_i+\rho_0 P_0,\quad \rho_0=K^{-2}.
\end{equation}
The regularization $\rho_0 P_0$ keeps the ideal metric positive definite even when $G_i$ is singular. Further compression contracts the Frobenius norm, so $M_{i+1}^\circ\preceq M_i^\circ$. Also,
\begin{equation}\label{eq:exact_metric_bounds}
 \rho_0P_0\preceq M_i^\circ\preceq C P_0,\qquad M_i^\circ\preceq C Q_i .
\end{equation}
Indeed, $G_i\preceq\A^*\A\preceq CP_0$ by~\eqref{eq:previous_proxy_bound}. Applying~\eqref{eq:compressed_map_norm} with $X=\A(h)$ gives $\|\G_i(h)\|_F\le3\|h\|_{Q_i}$, so $G_i\preceq9Q_i$. Moreover, $S_i\preceq CKT$ by~\eqref{eq:epoch_energy_bound}, which implies $Q_i\succeq(CK)^{-2}Q_0\succeq cK^{-2}P_0$. This proves~\eqref{eq:exact_metric_bounds}.

For the rest of the dense algorithm we let
\begin{equation}\label{eq:refinement_tolerance}
 d_0=1+\lceil\log_2(2N)\rceil,\qquad \delta=\frac1{1000d_0}.
\end{equation}
The choice of $\delta$ allows a loss of $1+O(\delta)$ at each level of the segment tree in Section~\ref{sec:segment_tree}. Our goal is to compute $M_i$ and a correction $\D_i$ such that
\begin{equation}\label{eq:residual_metric_bounds}
 \B_i=\A-\D_i,\qquad \B_i^*\B_i\preceq M_i,\qquad M_i^\circ\preceq M_i\preceq(1+\delta)M_i^\circ.
\end{equation}
We store $\D_i$ in the form
\begin{equation}\label{eq:correction_factorization}
 \D_i(h)=W_i Z(h)^\top+Z(h)W_i^\top
\end{equation}
by storing the matrices $Z(e_j)$, $j\in[p]$. Thus the number of stored entries is $O(pNK)$. The representation permits both $\D_i(h)$ and $\D_i^*Y$ to be evaluated directly. We refine the correction and the metric together by alternately estimating $W_i^\top\A$ and the Gram matrix of the resulting residual.

\begin{lemma}[Refining the residual]\label{lem:residual_refinement}
Fix the history in the ideal process through the construction of $W_i$ under the hypotheses of Lemma~\ref{lem:selected_directions}. Conditional on this history, $O(\log N)$ rounds suffice to compute~\eqref{eq:residual_metric_bounds} except with the sum of the failure probabilities allocated to the estimates in these rounds. Each round uses $\widetilde O(NK)$ draws for the one-sided product $W_i^\top\A$ and $\widetilde O(N)$ draws for a Gram estimate.
\end{lemma}
\begin{proof}
We omit the subscript $i$ throughout the proof. If $W$ is empty, we skip the estimation of $W^\top\A$ and still perform the Gram estimate. At each iteration we start with the trial correction $\mathcal D^{(0)}=0$ and $\overline M_0=C_0 P_0$ for $C_0=8$. Indeed $\A^*\A\preceq(1+b)^2 Q_0\preceq3(1+b)^2 P_0$ by~\eqref{eq:starting_band} and~\eqref{eq:previous_proxy_bound}, so $\overline M_0\succeq\A^*\A+\rho_0P_0$. In one round suppose that
\[
 \overline M\succeq(\A-\mathcal D)^*(\A-\mathcal D)+\rho_0P_0
\]
for the trial correction $\mathcal D$. All trial corrections have the form~\eqref{eq:correction_factorization}, so $\Pi\mathcal D(h)\Pi=0$. Consequently $\G(h)=\Pi(\A-\mathcal D)(h)\Pi$ and $G\preceq \overline M$. Let $\tau=\delta/100$.

\emph{Updating the correction.} We use Lemma~\ref{lem:sampled_product} to estimate $W^\top\A(\cdot)$ by $Y$, with error at most $\sqrt{\tau/2}$ in $\overline M$. The source is $\A-\mathcal D$ and the exact mean term is $W^\top\mathcal D$. By~\eqref{eq:two_factor_norms} we may use $b_{\mathcal W}=1$, $V_{\mathcal W}=N\rank W=O(NK)$ and $\sigma=O(N)$. As in~\eqref{eq:overview_correction_update}, suppressing the argument $h$, we set
\begin{equation}\label{eq:lifted_correction}
 \mathcal D'=\sym(WY+\Pi Y^\top W^\top)=WY+Y^\top W^\top-W\sym(YW)W^\top .
\end{equation}
When $Y=W^\top\A$ this equals $\A-\G$. Let $\Delta_Y=Y(h)-W^\top\A(h)$. The squared Frobenius norm of the correction error is
\[
 \|\sym(\Delta_YW)\|_F^2+2\|\Delta_Y\Pi\|_F^2\le2\|\Delta_Y\|_F^2,
\]
as one sees in the orthogonal decomposition into $\range(W)$ and its complement. The correction error is Frobenius-orthogonal to the ideal residual $\G(h)$. Consequently the new residual Gram $G'=(\A-\mathcal D')^* (\A-\mathcal D')$ satisfies
\begin{equation}\label{eq:gram_refinement_step}
 G\preceq G'\preceq G+\tau \overline M\preceq(1+\tau)\overline M .
\end{equation}

\emph{Improving the metric.} Now $\mathcal D'$ is fixed. We make fresh probes of $\A-\mathcal D'$ in the \emph{old} metric $\overline M$, justified by~\eqref{eq:gram_refinement_step}. Corollary~\ref{cor:sampled_gram_matrix} with fresh draws gives $-\tau \overline M\preceq\widehat G'-G'\preceq\tau \overline M$. Let $\overline M'=\widehat G'+\rho_0P_0+\tau \overline M$. Then
\begin{equation}\label{eq:metric_refinement_step}
 G'+\rho_0P_0\preceq \overline M'\preceq M^\circ+3\tau \overline M .
\end{equation}
The lower bound is the induction hypothesis for the next round. The upper bound after $j$ rounds is at most
\[
 \frac{1}{1-3\tau}M^\circ+(3\tau)^j \overline M_0 .
\]
We choose $j$ large enough that $(3\tau)^j C_0\le(\delta/2)\rho_0$, which requires only $O(\log N)$ rounds. Using~\eqref{eq:exact_metric_bounds}, the last $\overline M'$ satisfies \eqref{eq:residual_metric_bounds}. We store the last correction with $Z=Y^\top-W\sym(YW)/2$. The stated sample counts follow from Lemma~\ref{lem:sampled_product} and Corollary~\ref{cor:sampled_gram_matrix}.

Suppose all earlier estimates in this refinement are accurate. For the estimate of $W^\top\A$ the source bound follows from the initial bound on $\overline M_0$ or the lower bound in~\eqref{eq:metric_refinement_step}. For a Gram estimate it follows from~\eqref{eq:gram_refinement_step}. Conditional on the history just before the fresh probes, the failure probability of the next estimate is therefore at most its allowance. Summing over the possible first failures proves the claim. Algorithm~\ref{alg:metric_refinement} summarizes the procedure.
\end{proof}

\paragraph{The need for fresh probes.}
The exact Gram matrices $G_i$ decrease in the positive semidefinite order as we append columns to $W_i$. Within a refinement,~\eqref{eq:gram_refinement_step} bounds the error $G'-G$ in each round but gives no ordering between successive trial Grams. Even when the total Gram decreases, an individual row contribution can increase. We therefore make fresh probes of the new residual. To see this, consider one coefficient $A=e_1e_1^\top$ in dimension $N\ge2$ with scalar metric $\overline M=2$. We remove $w=(e_1-e_2)/\sqrt2$ using $Y=w^\top A$ in~\eqref{eq:lifted_correction}. The residual becomes
\[
 (I-ww^\top)A(I-ww^\top) =\tfrac14(e_1+e_2)(e_1+e_2)^\top .
\]
Its squared Frobenius norm has decreased from $1$ to $1/4$. Nevertheless the row $(2,2)$, previously zero, now contributes $1/16$ to the Gram. The old probes assign it only the uniform mass $1/(8N^2)$ in~\eqref{eq:entry_sampling_weights}. In fact the same holds for $(1,2)$ and $(2,1)$. With $\widetilde O(N)$ draws the probability of seeing any of these three rows is $o(1)$ for fixed failure probability. The expected contribution of $(1,1)$ to the sample average is just $1/16$. By Markov's inequality the estimated Gram is at most $1/8$ with probability at least $1/2-o(1)$. Thus a comparison of the two Grams alone cannot justify reusing the sampling law. Equation~\eqref{eq:gram_refinement_step} lets us keep $\overline M$ while probing the changed residual.

\paragraph{From refinement to reuse.}
The approximation in~\eqref{eq:residual_metric_bounds} has a second purpose. An error bounded in $M_u$ may be too large in $M_v$ at a later iteration $v$. As in~\cite[Lemma~12.4]{sz26}, we keep the estimate on a subspace and recompute it on the remaining directions. Here the exact matrices $M_i^\circ$ decrease. We can therefore compare the two endpoints directly, regardless of the interval length. The computed $M_i$ themselves may increase.

\begin{algorithm}[!htb]
\caption{The procedure \proc{Refine}, called by $\Dmet.\proc{Update}$: correction and metric at iteration $i$}
\label{alg:metric_refinement}
\begin{algorithmic}[1]
\Procedure{Refine}{$W_i,P_0,\A$}
 \State $W\gets W_i$, \quad $\mathcal D\gets0$, \quad $\overline M\gets8P_0$, \quad $\tau\gets\delta/100$.
 \State Let $j$ be the least positive integer with $8(3\tau)^j\le\delta\rho_0/2$.
 \For{$k=1,\ldots,j$}
  \State Estimate $W^\top(\A-\D)$ to error $\sqrt{\tau/2}$ in $\overline M$ and add $W^\top\D$ exactly to obtain $Y$.
  \State $Z\gets Y^\top-\tfrac12 W\sym(YW)$. Store $\D'$ using the factors $W,Z$ as in~\eqref{eq:correction_factorization}.
  \State With fresh probes and draws, estimate $(\A-\D')^*(\A-\D')$ by $\widehat G'$ to error $\pm\tau\overline M$.
  \State $\mathcal D\gets\mathcal D'$, \quad $\overline M\gets\widehat G'+\rho_0P_0+\tau \overline M$.
 \EndFor
 \State \Return $\D_i=\mathcal D$, $M_i=\overline M$.
\EndProcedure
\end{algorithmic}
\end{algorithm}
\FloatBarrier

\subsection{Comparing only the endpoints of an interval}
\label{sec:endpoint_comparison}
We compare $M_u$ and $M_v$ to identify the coefficient directions on which we can reuse the head block estimate from iteration $u$ and to bound the number of remaining directions.

\begin{lemma}[Reused and discarded directions]\label{lem:reused_discarded_directions}
For $0\le u<v<H$ in the same epoch, from $M_u,M_v$ satisfying \eqref{eq:residual_metric_bounds} we can compute complementary projections $T_{uv}$ and $D_{uv}=I-T_{uv}$ on $\R^p$ such that
\begin{align}
 T_{uv}^\top M_u T_{uv}&\preceq(1+20\delta)M_v,\qquad D_{uv}^\top M_v D_{uv}\preceq2M_v,\label{eq:endpoint_transport}\\
 r_{uv}:=\rank D_{uv} &\le\frac{1}{4\delta}\log\frac{\det M_u^\circ}{\det M_v^\circ}. \label{eq:discarded_rank_bound}
\end{align}
The cost is $\widetilde O(N^{\omega+o(1)})$. In particular, for any disjoint family $\mathcal I$ of intervals $(u,v]$ in one epoch with~\eqref{eq:residual_metric_bounds} at every endpoint,
\begin{equation}\label{eq:total_discarded_rank}
 \sum_{(u,v]\in\mathcal I}r_{uv} \le (4\delta)^{-1}p\log(C/\rho_0)=\widetilde O(N).
\end{equation}
\end{lemma}
\begin{proof}
We take $F_u F_u^\top=M_u^{-1}$. In these coordinates $M_u$ becomes $I$ and $M_v$ becomes $B_{uv}=F_u^\top M_v F_u$, with spectrum in $[c\rho_0,1+\delta]$ by~\eqref{eq:exact_metric_bounds} and~\eqref{eq:residual_metric_bounds}. By Lemma~\ref{lem:approximate_diagonalization} with error $c\delta\rho_0$ we can diagonalize a matrix $(1-\delta)B_{uv}\preceq\widetilde B_{uv}\preceq(1+\delta)B_{uv}$. Let $P_{uv}$ project orthogonally onto the eigenspaces of $\widetilde B_{uv}$ with eigenvalues at least $1-8\delta$. Let $T_{uv}=F_u P_{uv} F_u^{-1}$. Since $P_{uv}$ and $I-P_{uv}$ commute with $\widetilde B_{uv}$,
\[
 P_{uv}\preceq\frac{\widetilde B_{uv}}{1-8\delta} \preceq\frac{1+\delta}{1-8\delta}B_{uv},\qquad (I-P_{uv})B_{uv}(I-P_{uv})\preceq\frac{1+\delta}{1-\delta}B_{uv}.
\]
Returning to the original coordinates gives~\eqref{eq:endpoint_transport}.

For every nonzero $x$ in the discarded range,
\[
 \frac{x^\top M_v^\circ x}{x^\top M_u^\circ x} \le(1+\delta)\frac{x^\top M_v x}{x^\top M_u x} \le\frac{(1+\delta)(1-8\delta)}{1-\delta}\le1-4\delta.
\]
By min--max at least $r_{uv}$ generalized eigenvalues of $(M_v^\circ,M_u^\circ)$ are at most $1-4\delta$. The rest are at most one by monotonicity. Taking the product and using $-\log(1-4\delta)\ge4\delta$ proves~\eqref{eq:discarded_rank_bound}. For disjoint intervals, the sum of the log-determinant drops is at most the total drop, bounded by $p\log(C/\rho_0)$ by~\eqref{eq:exact_metric_bounds}. This gives~\eqref{eq:total_discarded_rank}. Only the proof uses $M_i^\circ$ and its determinant.
\end{proof}

\subsection{Proof of \texorpdfstring{Theorem~\ref{thm:met_interface}}{the guarantee of metric maintenance}}
\label{sec:met_proof}
\begin{proof}
Part (a) is Lemma~\ref{lem:selected_directions}. Part (b) follows from $\range(W_{i-1})\subseteq\range(W_i)$ and~\eqref{eq:exact_metric_bounds}. Once $W_i$ is fixed, Lemma~\ref{lem:residual_refinement} gives part (c). For part (d), the two endpoint bounds~\eqref{eq:residual_metric_bounds} are precisely the hypotheses on $M_u$ and $M_v$ in Lemma~\ref{lem:reused_discarded_directions}.

\emph{Part (e).} Extending $W_{i-1}$ to $W_i$ uses one diagonalization and costs $\widetilde O(N^{\omega+o(1)})$. Each of the $O(\log N)$ rounds of Algorithm~\ref{alg:metric_refinement} estimates $W_i^\top\A$ with $\widetilde O(NK)$ draws and the residual Gram matrix with $\widetilde O(N)$ draws. Section~\ref{sec:costs_outside_tree} shows that such a round costs $N^2K^{3/2}$ up to the factors suppressed by $\costle$. The cost of $\proc{Compare}$ is stated in Lemma~\ref{lem:reused_discarded_directions}.
\end{proof}
\FloatBarrier
\Needspace{15\baselineskip}
\section{Reusing the head block on a segment tree}
\label{sec:head_block_maintenance}
This section implements the data structure $\Dhead$ and proves Theorem~\ref{thm:head_interface}.

The local factor in~\eqref{eq:local_factor_bounds} has the form $L_i=I+U_iV_i^\top$. Expanding $L_i\A(h)L_i$ gives the one-sided product $V_i^\top\A(h)$ and a two-sided product
\begin{equation}\label{eq:head_block}
 \J_i(h)=V_i^\top\A(h)V_i .
\end{equation}
Estimating $\J_i$ directly can be too expensive. For $\mathcal W(X)=V_i^\top X V_i$, the squared operator norm of $\mathcal W$ can be of order $K^2$. With $\sigma=O(N)$, Lemma~\ref{lem:sampled_product} gives a bound of $\widetilde O(NK^2)=\widetilde O(N^2)$ draws for constant error in $M_i$. Reading the corresponding coefficient rows alone gives only a $\widetilde O(N^3)$ time bound.

As in Section~\ref{sec:overview_tree}, we maintain an estimate of the \emph{head block} $\F_E(h)=E^\top\A(h)E$, where $E$ has orthonormal columns and $\range(U_i)\subseteq\range(E)$. Since $\range(V_i)\subseteq\range(U_i)$, we obtain $\J_i(h)$ by multiplying $\F_E(h)$ on the left by $(E^\top V_i)^\top$ and on the right by $E^\top V_i$. New directions in $U_i$ require adding rows and columns to the head block. A decrease in the metric along certain coefficient directions may require recomputing the old block on those directions.

\subsection{The segment tree}
\label{sec:segment_tree}
We construct a segment tree on $[0,H)$ as in Figure~\ref{fig:overview_segment_tree}. Each leaf represents one iteration, and the two children of each internal node split its interval into equal halves. We visit the leaves in chronological order and stop after the last iteration of the epoch. Each node starting at $u$ stores
\[
 M_u,\qquad E\text{ with }E^\top E=I\text{ and }\range(U_u)\subseteq\range(E),\qquad \widehat{\F}_E\text{ estimating }\F_E.
\]
Since $U_0$ is empty, $\proc{Reset}$ initializes the root with an empty $E$ and an exact empty head block. A left child inherits its parent's state. For a right child $[v,v+\ell)$ with parent $[u,u+2\ell)$, where $u=v-\ell$, we use the state saved at $u$. We discard the columns added within the left subtree when we finish visiting it. Figure~\ref{fig:overview_segment_tree} shows the comparison interval $(u,v]$ and the interval $[v,v+\ell)$ on which the new estimates will be used.

Each iteration $v>0$ starts exactly one right child, whose length $\ell$ is the largest power of two dividing $v$. The procedure $\proc{Advance}$ constructs its state (Algorithm~\ref{alg:head_block_update}). We compute an orthonormal basis $E'$ of $\range((I-EE^\top)U_v)$ and let $E_+=[E,E']$. Then $E_+$ has orthonormal columns and $\range(U_v)\subseteq\range(E_+)$. By~\eqref{eq:local_factor_bounds}, we append at most $O(K)$ columns at each level, so $E_+$ has at most $O(Kd_0)$ columns. From this right child we reach the leaf $v$ by following only left edges.

For a right child, we write $r=r_{uv}$ for the rank of $D_{uv}$ in Lemma~\ref{lem:reused_discarded_directions}. We fill the new block by the identity
\begin{equation}\label{eq:child_block_decomposition}
 \F_{E_+}(h)=
 \begin{pmatrix}
  \F_E(T_{uv}h)+\F_E(D_{uv}h) & E^\top\A(h)E'\\
  (E')^\top\A(h)E & (E')^\top\A(h)E'
 \end{pmatrix}.
\end{equation}
We use the parent's estimate for the first summand. We estimate the last block column together, and use two estimates for $\F_E(D_{uv}h)$. We take $\eta=\eta_0/d_0$ for a sufficiently small fixed $\eta_0>0$. All new product estimates at $v$ use the \emph{current} source $\B_v=\A-\D_v$ in $M_v$, with its exact correction as in~\eqref{eq:sampled_product_estimator}.

\subsection{The new block column}
\label{sec:new_block_column}
For a later iteration $t$ in the child $[v,v+\ell)$, including $v$, let
\[
 X_t=E^\top V_t,\qquad X'_t=(E')^\top V_t .
\]
Here $t$ is a local iteration index. Both matrices have Frobenius norm $O(\sqrt K)$. The important additional bound is
\begin{equation}\label{eq:new_column_norm}
 \|X'_t\|_{\op}^2=O(\ell^2).
\end{equation}
Indeed $V_tV_t^\top=(L_t-I)^2\preceq2(I+L_t^2)$, and
\[
 L_t^2\preceq C\ell^2 L_u^2
\]
by~\eqref{eq:local_factor_bounds} and Lemma~\ref{lem:endpoint_comparison}, since $t-u<2\ell$. Since $\range(U_u)\subseteq\range(E)$ and $E^\top E'=0$, we have $L_u E'=E'$. Compressing the comparison to $E'$ proves~\eqref{eq:new_column_norm}. Notice that we compare $V_t$ with the factors at the parent start, where the new directions are orthogonal to all the selected columns.

We use Lemma~\ref{lem:sampled_product} to estimate $E_+^\top\A(\cdot)E'$ with error $\eta/(\sqrt K\,\ell)$ in $M_v$. Here $D_0=I$, $\sigma=O(N)$ by~\eqref{eq:residual_metric_bounds}, $b_{\mathcal W}=1$, and $V_{\mathcal W}=\widetilde O(K^2)$ by~\eqref{eq:two_factor_norms}. Thus $\widetilde O(NK\ell^2)$ draws suffice. We fill the lower-left block by transposition and symmetrize the new diagonal block. We skip this operation if $E'$ is empty.

\subsection{The old block on discarded coefficient directions}
\label{sec:discarded_directions}
If $E$ is empty or $r=0$, the second summand of the upper-left block of~\eqref{eq:child_block_decomposition} vanishes. Otherwise~\eqref{eq:endpoint_transport} and~\eqref{eq:residual_metric_bounds} imply
\begin{equation}\label{eq:low_rank_source}
 \|\B_v D_{uv} F_{M_v}\|_{\op}^2\le2,\qquad \|\B_v D_{uv} F_{M_v}\|_{\HS}^2\le2r.
\end{equation}
Indeed, the normalized map has rank at most $r=\rank D_{uv}$, so its squared Hilbert--Schmidt norm is at most $r$ times its squared operator norm. This rank bound reduces the number of samples needed in Lemma~\ref{lem:sampled_product}. We also need to control the cost of assembling the sampled rows. If all columns of the old block were estimated at the accuracy needed for the largest weights, the resulting products could be too wide on short intervals.

\paragraph{Two bounds for future weights.}
Let $\Sigma_v=X_vX_v^\top=E^\top V_v V_v^\top E$. The estimates below hold for every $t\in[v,v+\ell)$, even though the algorithm only knows $V_v$ at the time of sampling.
\begin{equation}\label{eq:future_weight_bounds}
 X_t X_t^\top\preceq C K I,\qquad X_t X_t^\top\preceq C\ell^2(I+\Sigma_v).
\end{equation}
The first follows from $\|V_t\|_F^2=O(K)$. For the second, we compare $L_t^2$ to $L_v^2$ as in~\eqref{eq:new_column_norm}, and use $L_v^2\preceq2(I+V_vV_v^\top)$.

\paragraph{Splitting the right factor.}
We use Lemma~\ref{lem:approximate_diagonalization} on $\Sigma_v$ with error $1/4$. In place of the exact eigenvalues in Section~\ref{sec:overview_tree}, we use the reported Rayleigh quotients $d_j\ge0$, which sum to $\tr\Sigma_v$. Let $Q_{\rm h}$ contain the columns with $d_j>\sqrt K/\ell$ and $Q_{\rm l}$ the others. We define the diagonal scaling matrix
\[
 \Lambda_{\rm l}=\ell\,\diag(\sqrt{1+d_j})_{d_j\le\sqrt K/\ell}.
\]
Thus $Q_{\rm h}$ and $Q_{\rm l}$ split the columns according to the large and small reported eigenvalues of $\Sigma_v$. The projection $D_{uv}$ acts on the input $h$ in coefficient space. Since $\tr \Sigma_v\le\|V_v\|_F^2=O(K)$, we obtain
\begin{equation}\label{eq:high_subspace_dimension}
 d_{\rm h}:=\rank Q_{\rm h} \le \tr[\Sigma_v]\ell/\sqrt K=O(\sqrt K\,\ell).
\end{equation}
The scaling matrix and the corresponding weights satisfy
\begin{align}
 \|\Lambda_{\rm l}\|_{\op}^2&=O(\sqrt K\,\ell),\qquad  \|\Lambda_{\rm l}\|_F^2=\widetilde O(K\ell^2),\label{eq:low_subspace_scaling}\\
 \|Q_{\rm h}^\top X_t\|_{\op}&=O(\sqrt K),\qquad  \|\Lambda_{\rm l}^{-1}Q_{\rm l}^\top X_t\|_{\op}=O(1). \label{eq:projected_weight_bounds}
\end{align}
For~\eqref{eq:low_subspace_scaling}, we use $\ell\le H\le\sqrt K$ for the largest entry and $\|\Lambda_{\rm l}\|_F^2\le\ell^2(\rank E+\tr \Sigma_v)$ for the sum. For the second inequality in~\eqref{eq:projected_weight_bounds}, we compress the second bound of~\eqref{eq:future_weight_bounds} to $Q_{\rm l}$ and divide on both sides by $\Lambda_{\rm l}$. The additive diagonalization error is absorbed by $I$.

\paragraph{The two estimates.}
We apply Lemma~\ref{lem:sampled_product} with $D_0=D_{uv}$ and~\eqref{eq:low_rank_source}. We estimate the two maps
\[
 \F_E(D_{uv}\,\cdot)Q_{\rm h},\qquad \F_E(D_{uv}\,\cdot)Q_{\rm l}\Lambda_{\rm l}
\]
by $Y_{\rm h}$ and $Y_{\rm l}$ to errors $\eta/K$ and $\eta/\sqrt K$, respectively, in $M_v$. For the product with $Q_{\rm h}$ we have $b_{\mathcal W}=1$ and $V_{\mathcal W}=\widetilde O(Kd_{\rm h})$. For the product with $Q_{\rm l}\Lambda_{\rm l}$ we can take $b_{\mathcal W}=\max\{1,\|\Lambda_{\rm l}\|_{\op}^2\}=O(\sqrt K\,\ell)$ and $V_{\mathcal W}=\widetilde O(K^2\ell^2)$. Substituting in \eqref{eq:product_sample_count} gives Table~\ref{tab:right_child_products}. Our estimate of the entire old block is
\begin{equation}\label{eq:old_block_estimate}
 \widehat{\F}_E(T_{uv}h)+ \sym(Y_{\rm h}(h)Q_{\rm h}^\top+ Y_{\rm l}(h)\Lambda_{\rm l}^{-1}Q_{\rm l}^\top).
\end{equation}
Indeed $Q_{\rm h}Q_{\rm h}^\top+Q_{\rm l}Q_{\rm l}^\top=I$ and $T_{uv}+D_{uv}=I$. An empty summand is omitted.

\begin{table}[!htb]
\centering\small
\renewcommand{\arraystretch}{1.32}
\begin{tabular*}{\linewidth}{@{\extracolsep{\fill}}llcc@{}}
\toprule
Part & Product & Error in $M_v$ & Draws up to logarithms\\
\midrule
New & $E_+^\top\A(\cdot)E'$ & $\eta/(\sqrt K\,\ell)$ & $NK\ell^2$\\
Old, large eigenvalues & $\F_E(D_{uv}\,\cdot)Q_{\rm h}$ & $\eta/K$ & $rK^2+K^{7/2}\ell$\\
Old, small eigenvalues & $\F_E(D_{uv}\,\cdot)Q_{\rm l}\Lambda_{\rm l}$ & $\eta/\sqrt K$ & $rK^{3/2}\ell+K^3\ell^2$\\
\bottomrule
\end{tabular*}
\caption{Products estimated at a right child of length $\ell$. Here $r=\rank D_{uv}$. These are the draw counts before the amortization over children of the same length.}
\label{tab:right_child_products}
\end{table}
\begin{algorithm}[!htb]
\caption{The procedure $\Dhead.\proc{Advance}$: the head block at the right child that starts at $v$}
\label{alg:head_block_update}
\begin{algorithmic}[1]
\Procedure{Advance}{$v,U_v,V_v,M_v,\D_v$}
 \State Let $\ell$ be the largest power of two dividing $v$, and $u\gets v-\ell$.
 \State Load the parent state $(M_u,E,\widehat{\F}_E)$ saved at $u$.
 \State Let $E'$ be an orthonormal basis of $\range((I-EE^\top)U_v)$ and set $E_+=[E,E']$.
 \State $(T_{uv},D_{uv})\gets\Dmet.\proc{Compare}(M_u,M_v)$ \Comment{Lemma~\ref{lem:reused_discarded_directions}}
 \State Estimate the new block column as in Section~\ref{sec:new_block_column}.
 \If{$E$ is empty or $\rank D_{uv}=0$}
  \State Keep the old block.
 \Else
  \State Split the right factor using $E^\top V_vV_v^\top E$ and threshold $\sqrt K/\ell$.
  \State Estimate the two products for the old block in Table~\ref{tab:right_child_products} and apply~\eqref{eq:old_block_estimate}.
 \EndIf
 \State Fill the transpose block and symmetrize the new diagonal block.
 \State Store the child state $(M_v,E_+,\widehat{\F}_{E_+})$.
\EndProcedure
\end{algorithmic}
\end{algorithm}

\subsection{One error bound for the two derivatives}
\label{sec:joint_derivative_error}
It remains to show that the errors do not accumulate too quickly, and that the same stored map works for the gradient. The procedure $\proc{Contract}$ returns the map $\widehat{\J}_i$ of the next lemma. At a leaf, the Hessian calculation needs an error bound in Frobenius norm, while the gradient will pair the error with a matrix known to have bounded \emph{operator} norm. We will therefore prove the stronger bound in nuclear norm.

\begin{lemma}[Weighted block error]\label{lem:weighted_block_error}
Suppose the geometric comparisons and the product estimates through an iteration $i$ are valid. At its leaf, we contract the stored map on the two sides with $E^\top V_i$, obtaining
\[
 \widehat{\J}_i(h)=(E^\top V_i)^\top\widehat{\F}_E(h)(E^\top V_i).
\]
Then for some absolute constant $C$, simultaneously for all $h$ and all matrices $Y$ of the appropriate dimensions,
\begin{align}
 \|(\widehat{\J}_i-\J_i)(h)\|_*&\le C\eta_0\|h\|_{Q_i}, \label{eq:head_nuclear_error}\\
 \|(\widehat{\J}_i-\J_i)^*Y\|_{Q_i^{-1}}&\le C\eta_0\|Y\|_{\op}. \label{eq:head_adjoint_error}
\end{align}
\end{lemma}
\begin{proof}
For a node at depth $j$ starting at $u$, let $\Delta_E=\widehat{\F}_E-\F_E$. We prove by induction that for every actual iteration $t$ in this node satisfying the geometric bounds,
\begin{equation}\label{eq:block_error_induction}
 \|(E^\top V_t)^\top\Delta_E(h)(E^\top V_t)\|_* \le e_j\|h\|_{M_u},\qquad e_j=C_1\eta\sum_{k=0}^{j-1}(1+20\delta)^{k/2}.
\end{equation}
All comparisons with $V_t$ use the deterministic bounds~\eqref{eq:new_column_norm} and~\eqref{eq:projected_weight_bounds}. The random matrix $V_t$ may depend on the samples used in the stored map.

The root error is zero and a left child inherits its parent's bound. Consider a right child starting at $v$. Let $X_t=E^\top V_t$ and $X'_t=(E')^\top V_t$. The error of the child has three sources, and we bound them in turn.

\emph{The parent's error.} The contribution of the parent's error applied to $T_{uv}h$ is at most
\[
 e_j\|T_{uv}h\|_{M_u} \le e_j\sqrt{1+20\delta}\,\|h\|_{M_v}
\]
by~\eqref{eq:endpoint_transport}.

\emph{The old block on the discarded directions.} For the fresh error terms, we use $\|AB\|_*\le\|A\|_F\|B\|_F$. If $\Delta_{\rm h}(h)$ denotes the error in $Y_{\rm h}(h)$, then
\begin{align*}
 \|X_t^\top \Delta_{\rm h}(h)Q_{\rm h}^\top X_t\|_* &\le \|X_t\|_F\,\|\Delta_{\rm h}(h)\|_F\,\|Q_{\rm h}^\top X_t\|_{\op}\\
 &\le C\sqrt K\,(\eta/K)\sqrt K\,\|h\|_{M_v}.
\end{align*}
The first step also uses $\|BC\|_F\le\|B\|_F\|C\|_{\op}$, and the second step uses $\|X_t\|_F=O(\sqrt K)$, the accuracy $\eta/K$ of $Y_{\rm h}$, and~\eqref{eq:projected_weight_bounds}. For $Y_{\rm l}$, replacing the three factors by the corresponding bounds gives $C\sqrt K\,(\eta/\sqrt K)\|h\|_{M_v}$ by~\eqref{eq:projected_weight_bounds}. Symmetrization preserves these estimates by convexity and invariance of the nuclear norm under transpose.

\emph{The new block column.} Let $\Delta_{\rm new}(h)$ be the error of the estimate of $E_+^\top\A(h)E'$. Let $\Delta_1(h)$ and $\Delta_2(h)$ be its blocks of rows that belong to $E$ and to $E'$, respectively. By the accuracy in Table~\ref{tab:right_child_products},
\[
 \|\Delta_1(h)\|_F^2+\|\Delta_2(h)\|_F^2=\|\Delta_{\rm new}(h)\|_F^2 \le\frac{\eta^2}{K\ell^2}\|h\|_{M_v}^2 .
\]
The algorithm fills the lower-left block of~\eqref{eq:child_block_decomposition} by transposition and symmetrizes the new diagonal block. The exact diagonal block is symmetric. Hence the error of the new part of the stored map is
\[
 \begin{pmatrix}
  0&\Delta_1(h)\\ \Delta_1(h)^\top&\sym(\Delta_2(h))
 \end{pmatrix}.
\]
We contract this matrix on both sides with $E_+^\top V_t$, whose two blocks of rows are $X_t$ and $X'_t$. The result is
\[
 X_t^\top\Delta_1(h)X'_t+(X'_t)^\top\Delta_1(h)^\top X_t +(X'_t)^\top\sym(\Delta_2(h))X'_t .
\]
The second term is the transpose of the first, so it has the same nuclear norm. We bound the other two terms as follows.
\begin{align*}
 \|X_t^\top\Delta_1(h)X'_t\|_* &\le\|X_t\|_F\,\|\Delta_1(h)\|_F\,\|X'_t\|_{\op} \le C\sqrt K\cdot\frac{\eta}{\sqrt K\,\ell}\|h\|_{M_v}\cdot\ell,\\
 \|(X'_t)^\top\sym(\Delta_2(h))X'_t\|_* &\le\|X'_t\|_F\,\|\Delta_2(h)\|_F\,\|X'_t\|_{\op} \le C\sqrt K\cdot\frac{\eta}{\sqrt K\,\ell}\|h\|_{M_v}\cdot\ell .
\end{align*}
In both lines, the first step uses $\|AB\|_*\le\|A\|_F\|B\|_F$ and $\|BC\|_F\le\|B\|_F\|C\|_{\op}$; the second line also uses $\|\sym(\Delta_2)\|_F\le\|\Delta_2\|_F$. The second step uses $\|X_t\|_F,\|X'_t\|_F\le\|V_t\|_F=O(\sqrt K)$, the accuracy of the estimate, and $\|X'_t\|_{\op}=O(\ell)$ from~\eqref{eq:new_column_norm}. In every term the factor $X'_t$ of small operator norm stands next to the error, and this is what compensates the factor $1/\ell$ in the accuracy. The three terms contribute at most $3C\eta\|h\|_{M_v}$.

\emph{Conclusion of the induction.} The errors from $Y_{\rm h}$, $Y_{\rm l}$, and the new block column sum to at most $C_1\eta\|h\|_{M_v}$. This proves~\eqref{eq:block_error_induction} since $e_{j+1}=\sqrt{1+20\delta}\,e_j+C_1\eta$.

The depth is at most $d_0$. By~\eqref{eq:refinement_tolerance} and the choice of $\eta$, $e_j=O(\eta_0)$ throughout. At the leaf $i$, we have $\range(V_i)\subseteq\range(E)$, so $(E^\top V_i)^\top\F_E(h)(E^\top V_i)=\J_i(h)$. Equations~\eqref{eq:exact_metric_bounds} and~\eqref{eq:residual_metric_bounds} give $M_i\preceq C Q_i$, proving~\eqref{eq:head_nuclear_error}. To obtain \eqref{eq:head_adjoint_error}, we take the inner product with $Y$ and the supremum over $\|h\|_{Q_i}\le1$.
\end{proof}

The second guarantee holds for the matrix used by the gradient estimator even if that matrix is chosen after all the data in this tree are available. Using only a Frobenius error bound in this step would introduce $\|Y\|_F$ in place of $\|Y\|_{\op}$.

\subsection{Proof of \texorpdfstring{Theorem~\ref{thm:head_interface}}{the guarantee of head-block maintenance}}
\label{sec:head_proof}
\begin{proof}
On a valid prefix, Lemma~\ref{lem:endpoint_comparison} and~\eqref{eq:local_factor_bounds} give the comparisons of $L_t^2$ with $L_u^2$ and $L_v^2$. Since~\eqref{eq:residual_metric_bounds} holds at both endpoints of each comparison, Lemma~\ref{lem:reused_discarded_directions} gives~\eqref{eq:endpoint_transport}. Together with~\eqref{eq:exact_metric_bounds} and the accuracy of the product estimates, these are the hypotheses used in Lemma~\ref{lem:weighted_block_error}. The two error bounds are~\eqref{eq:head_nuclear_error} and~\eqref{eq:head_adjoint_error}. The draw counts are derived in Sections~\ref{sec:new_block_column} and~\ref{sec:discarded_directions}, and the cost of all calls of $\proc{Advance}$ in an epoch is Lemma~\ref{lem:segment_tree_cost}.
\end{proof}
\FloatBarrier
\section{Derivative estimates and simultaneous success of the oracle}
\label{sec:derivative_estimation}
This section implements $\Dest$ and proves Theorem~\ref{thm:est_interface}. As in Section~\ref{sec:overview_est}, we use the same head block estimate for both derivatives. Section~\ref{sec:proxy_hessian} constructs the proxy Hessian using $\widehat{\J}$, and Section~\ref{sec:gradient_estimation} estimates the gradient using its adjoint $\widehat{\J}^{\,*}$. Section~\ref{sec:oracle_query_order} gives the procedure $\proc{Query}$. Finally, Section~\ref{sec:simultaneous_success} combines the guarantees of all six data structures to prove that~\eqref{eq:oracle_guarantee} holds simultaneously at all iterations with high probability.

\subsection{The proxy Hessian}
\label{sec:proxy_hessian}
We suppress the local iteration index. Recall that $Q$ is the true Hessian, $P^-$ is the proxy Hessian from the previous iteration, with $P^-=P_0$ at the start of an epoch, and $M$ is the current metric in~\eqref{eq:residual_metric_bounds}. These three matrices play different roles. The first defines the desired error, the second normalizes the final Gram estimate, and the third normalizes samples of the residual $\B=\A-\D$.

By~\eqref{eq:local_factor_bounds},
\[
 \mathcal L(h):=L\A(h)L =\A(h)+U\mathcal V(h)+\mathcal V(h)^\top U^\top+U\J(h)U^\top, \qquad \mathcal V(h)=V^\top\A(h).
\]
The Frobenius norm of $\mathcal L(h)$ lies between $(1-a)\|h\|_Q$ and $(1+a)\|h\|_Q$ for $a=10^{-3}$. In fact, applying the comparison $(1-a)R\preceq L^2\preceq(1+a)R$ to each factor in the Gram form bounds the squared norm by $(1\pm a)^2\|h\|_Q^2$.

To estimate $\mathcal V$, we apply Lemma~\ref{lem:sampled_product} with $\mathcal W(X)=V^\top X$, $D_0=I_p$, residual $\B$, and metric $M$. We have
\[
 b_{\mathcal W}=\max\{1,\|V\|_{\op}^2\}=O(K),\qquad V_{\mathcal W}=N\|V\|_F^2=O(NK), \qquad \sigma=O(N)
\]
by~\eqref{eq:local_factor_bounds},~\eqref{eq:two_factor_norms}, and~\eqref{eq:residual_metric_bounds}. Thus $\widetilde O(NK)$ draws suffice for any fixed small error in $M$, and hence in $Q$ by~\eqref{eq:exact_metric_bounds} and~\eqref{eq:residual_metric_bounds}. We add $V^\top\D$ exactly as in~\eqref{eq:sampled_product_estimator}. With the estimate of Lemma~\ref{lem:weighted_block_error} we let
\begin{equation}\label{eq:estimated_feature}
 \widehat{\mathcal L}(h)=\A(h)+U\widehat{\mathcal V}(h) +\widehat{\mathcal V}(h)^\top U^\top+U\widehat{\J}(h)U^\top .
\end{equation}
The Frobenius error in the last block is bounded by the nuclear error in~\eqref{eq:head_nuclear_error}. We choose the accuracy of $\widehat{\mathcal V}$ and $\eta_0$ so that the sum of the three error bounds is at most $0.01\|h\|_Q$. The triangle inequality gives
\begin{equation}\label{eq:feature_norm_bounds}
 0.98\|h\|_Q\le\|\widehat{\mathcal L}(h)\|_F\le1.02\|h\|_Q .
\end{equation}

To estimate the Gram matrix of this map, we regard its offset from $\A$ as the negative of a new correction. It has the representation
\begin{equation}\label{eq:feature_correction}
 \widehat{\mathcal L}(h)-\A(h)=U Z(h)^\top+Z(h)U^\top,\qquad Z(h)=\widehat{\mathcal V}(h)^\top+\tfrac12 U\widehat{\J}(h),
\end{equation}
since $\widehat{\J}(h)$ is symmetric. This is a temporary correction used only for the Gram estimate. It leaves the stored $\D$ unchanged. By~\eqref{eq:previous_proxy_bound} and~\eqref{eq:feature_norm_bounds}, $\widehat{\mathcal L}^*\widehat{\mathcal L}\preceq4P^-$. We apply Corollary~\ref{cor:sampled_gram_matrix} with fresh probes of $\widehat{\mathcal L}$ in $P^-$ and error $1/20$. On success the resulting proxy $P$ satisfies
\[
 (0.98)^2 Q-\tfrac1{20}P^-\preceq P \preceq(1.02)^2 Q+\tfrac1{20}P^- .
\]
By~\eqref{eq:previous_proxy_bound}, $Q/2\preceq P\preceq2Q$. This comparison is with the true Hessian at the current point. The approximation factors from successive iterations are never multiplied.

\subsection{The gradient}
\label{sec:gradient_estimation}
At the start of the epoch we computed the trace vector $\A^*T^{-1}$ exactly. We need only estimate the change $\A^*(\widehat R-T^{-1})$. Lemma~\ref{lem:sampled_slack_inverse} already bounds the difference between $\A^*\widehat R$ and $\A^*R$. To apply~\eqref{eq:head_adjoint_error} to the gradient, we normalize $\widehat R-T^{-1}$ so that the matrix paired with the head block error has bounded operator norm.

\begin{lemma}[A bounded test matrix]\label{lem:bounded_test_matrix}
Let $B_c=(I+L)^{-1}$ and $Z_{\rm c}=B_c(\widehat R-T^{-1})B_c$. Then
\begin{equation}\label{eq:test_matrix_bounds}
 \|Z_{\rm c}\|_{\op}=O(1),\qquad \|Z_{\rm c}\|_F^2=O(K+N/K)=O(K).
\end{equation}
\end{lemma}
\begin{proof}
Since $L\succ0$, we have $\|B_c\|_{\op},\|B_cL\|_{\op}\le1$. By~\eqref{eq:relative_slack_error}, $\widehat R\preceq(1-\nu)^{-1}R$. Thus, by~\eqref{eq:local_factor_bounds},
\[
 B_c\widehat R B_c\preceq\frac{1}{1-\nu}B_c R B_c\preceq\frac{1}{(1-\nu)(1-a)}B_cL^2B_c\preceq O(1)I.
\]
Since $T\asymp I$, we also have $B_cT^{-1}B_c\preceq O(1)I$, proving the first assertion.

For the second assertion, we split the displacement at $R$. The preceding bounds give $\|B_cR^{1/2}\|_{\op}^2=\|B_cRB_c\|_{\op}=O(1)$. For the inverse error, we use the factorization
\[
 B_c(\widehat R-R)B_c =B_c R^{1/2}[S^{1/2}(\widehat R-R)S^{1/2}]R^{1/2} B_c .
\]
The middle factor has squared Frobenius norm $O(N/K)$ by \eqref{eq:projected_inverse_error}. For the exact displacement, we expand the square to obtain
\[
 \|T^{1/2}(R-T^{-1})R^{-1/2}\|_F^2 =\tr[TR+T^{-1}S-2I]=E_T(S)=O(K).
\]
Multiplication on the left by $B_cT^{-1/2}$ and on the right by $R^{1/2}B_c$ costs only constant factors. This proves~\eqref{eq:test_matrix_bounds}.
\end{proof}

Since $I+L=2I+VU^\top=2I+UV^\top$, expanding $(I+L)Z_{\rm c}(I+L)$ gives the exact identity
\begin{align}
 \A^*\widehat R &=\A^*T^{-1}+\A^*Y+\J^*(U^\top Z_{\rm c}U),\label{eq:gradient_decomposition}\\
 Y&=4Z_{\rm c}+2((L-I)Z_{\rm c}+Z_{\rm c}(L-I)).\notag
\end{align}
In particular, $\|Y\|_F^2=O(K)$ by~\eqref{eq:test_matrix_bounds} and $\|L-I\|_F^2=O(K)$. Equation~\eqref{eq:gradient_decomposition} separates a term that can be sampled cheaply from the potentially large two-sided term.

For $\A^*Y$, we apply Lemma~\ref{lem:sampled_product} to the scalar map $X\mapsto\langle Y,X\rangle$, with source $\B$ in $M$ and $D_0=I$. It suffices to use $\sigma=O(N)$, $b_{\mathcal W}=\max\{1,\|Y\|_F^2\}=O(K)$ and $V_{\mathcal W}=\|Y\|_F^2=O(K)$. Thus $\widetilde O(NK)$ fresh draws after $Y$ is fixed, together with the exact $\D^*Y$, give an estimate $\widehat v$ of $\A^*Y$ to any fixed small error in the $Q^{-1}$ norm. For the last term of~\eqref{eq:gradient_decomposition}, we use the stored estimate $\widehat{\J}$ of $\Dhead$. Since $\|U^\top Z_{\rm c}U\|_{\op}=O(1)$ by Lemma~\ref{lem:bounded_test_matrix}, the error in the same norm is $O(\eta_0)$ by~\eqref{eq:head_adjoint_error}, even though $U^\top Z_{\rm c}U$ and the estimate can be dependent. We return
\begin{equation}\label{eq:gradient_estimate}
 \widehat g=tc-\A^*T^{-1}-\widehat v -\widehat{\J}^{\,*}(U^\top Z_{\rm c}U).
\end{equation}
Taking each of the two estimation errors and $a_g$ in Lemma~\ref{lem:sampled_slack_inverse} at most $10^{-4}/4$ proves the gradient part of~\eqref{eq:oracle_guarantee}. Only the proxy Hessian uses $\widehat{\mathcal V}$. The gradient uses $\widehat{\J}^{\,*}$, for which~\eqref{eq:head_adjoint_error} holds uniformly over all matrices of bounded operator norm.

\subsection{The procedure \proc{Query} and the order of operations}
\label{sec:oracle_query_order}
Algorithm~\ref{alg:derivative_query} collects the two constructions. It uses fresh samples to estimate $\mathcal V$, the Gram matrix of $\widehat{\mathcal L}$, and the trace correction $\A^*Y$.

\begin{algorithm}[!htb]
\caption{The procedure $\Dest.\proc{Query}$: proxy Hessian and gradient estimate of one iteration}
\label{alg:derivative_query}
\begin{algorithmic}[1]
\Procedure{Query}{$t$} \Comment{uses $\widehat R$, $U$, $V$, $\D$, $M$, $\widehat{\J}$, $P^-$, $T^{-1}$, and $\A^*T^{-1}$}
 \State $\widehat{\mathcal V}\gets\Dsamp.\proc{Product}(X\mapsto V^\top X;\ \D,I,M,\eta_{\rm s})$ \Comment{$\mathcal V(h)=V^\top\A(h)$}
 \State Compute $Z$ by~\eqref{eq:feature_correction} and use the factors $U,-Z$ for the temporary correction $\A-\widehat{\mathcal L}$.
 \State $P\gets\Dsamp.\proc{Gram}(\A-\widehat{\mathcal L},\ P^-,\ 1/20)$ \Comment{Gram matrix of $\widehat{\mathcal L}$}
 \State $B_c\gets(I+L)^{-1}$, \quad $Z_{\rm c}\gets B_c(\widehat R-T^{-1})B_c$, \quad form $Y$ by~\eqref{eq:gradient_decomposition}.
 \State $\widehat v\gets\Dsamp.\proc{Product}(X\mapsto\langle Y,X\rangle;\ \D,I,M,\eta_{\rm g})$ \Comment{estimate of $\A^*Y$}
 \State $\widehat g\gets tc-\A^*T^{-1}-\widehat v-\widehat{\J}^{\,*}(U^\top Z_{\rm c}U)$ \Comment{\eqref{eq:gradient_estimate}}
 \State \Return $(P,\widehat g)$
\EndProcedure
\end{algorithmic}
\end{algorithm}

Here $\eta_{\rm s}$ and $\eta_{\rm g}$ are the accuracies for $\mathcal V$ and the trace correction chosen in Sections~\ref{sec:proxy_hessian} and~\ref{sec:gradient_estimation}.

\paragraph{Order of operations in the oracle.}
At the start of each epoch, Algorithm~\ref{alg:derivative_oracle} uses the exact slack and empty factors $U,V$. The head block is empty, but the Gram matrix of the feature is still needed. For $i>0$ the algorithm knows the displacement since the last iteration. It uses $\D_{i-1}$ for the slack update before computing $\D_i$ and $M_i$.

\paragraph{Sources and metrics for the probes.}
Table~\ref{tab:probe_sources} lists the product and Gram estimates of one iteration with their sources and metrics. In each row the map $C_*$ of~\eqref{eq:normalized_source_bounds} is the indicated source multiplied on the right by $F_M$ for the listed metric $M$. We use separate probes and draws for the two products involving $Q_{\rm h}$ and $Q_{\rm l}$. The slack update uses~\eqref{eq:entry_sampling_weights} directly for the preceding residual applied to the known update. It needs no probes.

\begin{table}[!htb]
\centering\small
\begin{tabular*}{0.95\linewidth}{@{\extracolsep{\fill}}llll@{}}
\toprule
Quantity estimated & Procedure & Source before normalization & Metric\\
\midrule
$W^\top\A$ in Algorithm~\ref{alg:metric_refinement} & $\Dmet.\proc{Update}$ & $\A-\D$ & $\overline M$\\
Residual Gram matrix in the same round & $\Dmet.\proc{Update}$ & $\A-\D'$ & $\overline M$\\
New block column in Algorithm~\ref{alg:head_block_update} & $\Dhead.\proc{Advance}$ & $\B_i$ & $M_i$\\
Old block, both products & $\Dhead.\proc{Advance}$ & $\B_iD_{uv}$ & $M_i$\\
$\mathcal V=V^\top\A$ & $\Dest.\proc{Query}$ & $\B_i$ & $M_i$\\
Gram matrix of the estimated feature & $\Dest.\proc{Query}$ & $\widehat{\mathcal L}$ & $P^-$\\
Trace correction $\A^*Y$ & $\Dest.\proc{Query}$ & $\B_i$ & $M_i$\\
\bottomrule
\end{tabular*}
\caption{Sources and metrics for the probes in the product and Gram estimates. Only iterations with $i>0$ require fresh head block estimates.}
\label{tab:probe_sources}
\end{table}

\subsection{Proof of \texorpdfstring{Theorem~\ref{thm:est_interface}}{the guarantee of gradient/Hessian estimation}}
\label{sec:est_proof}
\begin{proof}
We use the hypotheses as follows. Theorem~\ref{thm:ref_interface} gives~\eqref{eq:starting_band}, \eqref{eq:previous_proxy_bound}, and~\eqref{eq:epoch_energy_bound}. Theorem~\ref{thm:inv_interface}(a)--(c) gives~\eqref{eq:relative_slack_error}, \eqref{eq:projected_inverse_error}, and~\eqref{eq:local_factor_bounds}. We use~\eqref{eq:exact_metric_bounds} and~\eqref{eq:residual_metric_bounds} for the source bounds, and~\eqref{eq:head_nuclear_error} and~\eqref{eq:head_adjoint_error} for the stored block.

\emph{Hessian.} Section~\ref{sec:proxy_hessian} shows that $Q/2\preceq P\preceq2Q$ whenever the estimate of $\mathcal V$ and the Gram estimate of Algorithm~\ref{alg:derivative_query} are accurate.

\emph{Gradient.} By~\eqref{eq:gradient_decomposition} and~\eqref{eq:gradient_estimate}, since $g_t(u)=tc-\A^*R$,
\begin{align*}
 \widehat g-g_t(u) &=\A^*R-\A^*T^{-1}-\widehat v-\widehat{\J}^{\,*}(U^\top Z_{\rm c}U)\\
 &=\A^*(R-\widehat R)+(\A^*Y-\widehat v) +(\J-\widehat{\J})^*(U^\top Z_{\rm c}U).
\end{align*}
The second step substitutes~\eqref{eq:gradient_decomposition} for $\A^*T^{-1}$. Section~\ref{sec:gradient_estimation} bounds the three terms in the $Q^{-1}$ norm: the first by $a_g$ through~\eqref{eq:projected_inverse_error}, the second by the error of the scalar product estimate, and the third by $O(\eta_0)$ through~\eqref{eq:head_adjoint_error} and Lemma~\ref{lem:bounded_test_matrix}. With each of the three at most $10^{-4}/4$, the gradient part of~\eqref{eq:oracle_guarantee} holds.

\emph{Draws and cost.} The draw counts are derived in Sections~\ref{sec:proxy_hessian} and~\ref{sec:gradient_estimation}, and Corollary~\ref{cor:sampled_gram_matrix} with error $1/20$ uses $\widetilde O(N)$ draws. The estimate $\widehat{\mathcal V}$ is fixed before the fresh probes of $\widehat{\mathcal L}$, and $Y$ is fixed before the probes for the gradient. Conditional on the history at entry, the probability of a first failure is therefore at most the sum of the three allowances. Section~\ref{sec:costs_outside_tree} bounds the cost of the estimates and the square operations.
\end{proof}

\subsection{Simultaneous success}
\label{sec:simultaneous_success}
Each estimate assumes that certain earlier estimates are accurate, so we bound the probability of a first failure over the entire path.

\begin{proposition}\label{prop:oracle_correctness}
With probability at least $1-\beta$, every iteration of Algorithm~\ref{alg:derivative_oracle} on the path of Algorithm~\ref{alg:dense_sdp_solver} satisfies~\eqref{eq:oracle_guarantee}. The same event supplies the bounds on the stored corrections, metrics, and block estimates used in the cost analysis.
\end{proposition}
\begin{proof}
We allocate $\beta_k=\beta/(k(k+1))$ to epoch $k\ge1$, in equal thirds for the coupling, the accumulated slack noise, and all product and Gram estimates. The proof has three steps. We first work in the ideal process and show, by a deterministic induction, that accurate estimates imply the oracle condition and the hypotheses of the next estimates. We then bound the probability that some estimate is inaccurate. Finally we pass to the implementation.

\paragraph{Step 1: induction within an epoch.}
Suppose the preceding epochs are accurate. Initialization or Lemma~\ref{lem:epoch_restart_rank} and the last short step give~\eqref{eq:previous_proxy_bound} and~\eqref{eq:starting_band}. We condition on the history at this point. The path parameters and all the corresponding exact centers in these coordinates are fixed.

We assume that all previous outputs satisfy~\eqref{eq:oracle_guarantee} and that all bounds on the stored data hold through the preceding iteration. At initialization the decrement is zero. Subsequently, by Lemma~\ref{lem:short_step}, the previous update is short and the decrement is at most $1/100$. Lemma~\ref{lem:endpoint_comparison} gives all the needed slack comparisons. At $i=0$ the initial slack is exact. Otherwise the previously stored~\eqref{eq:residual_metric_bounds} together with~\eqref{eq:exact_metric_bounds} implies~\eqref{eq:previous_residual_bound}. Thus the next noise increments have the conditional bounds in~\eqref{eq:sample_increment_bounds}. Lemma~\ref{lem:sampled_slack_inverse} covers a first violation of the inverse estimates at \emph{any} such prefix by a single event.

Given the slack bounds through iteration $i$, the spectral routines give~\eqref{eq:local_factor_bounds} and~\eqref{eq:subspace_compression}. If the estimates in the refinement are accurate, Lemma~\ref{lem:residual_refinement} gives~\eqref{eq:residual_metric_bounds} at $i$. By induction it also holds at each stored left endpoint. Hence every call of $\proc{Compare}$ has the two accurate metrics required by Lemma~\ref{lem:reused_discarded_directions}. The estimates of Table~\ref{tab:right_child_products} now supply the new block, and Lemma~\ref{lem:weighted_block_error} applies without assumptions on future samples. The three estimates in Algorithm~\ref{alg:derivative_query} give~\eqref{eq:oracle_guarantee} by Theorem~\ref{thm:est_interface}. This completes the induction.

\paragraph{Step 2: the probability of a first failure.}
Number the product and Gram estimates of epoch $k$ in order of execution. By Table~\ref{tab:probe_sources}, each iteration uses $O(\log N)$ estimates in Algorithm~\ref{alg:metric_refinement}, at most three in Algorithm~\ref{alg:head_block_update}, and three in Algorithm~\ref{alg:derivative_query}. We fix a deterministic upper bound $J_{\max}=\lceil CH(1+\log N)\rceil$ on their number and give each estimate the allowance $\alpha_j=\beta_k/(3J_{\max})$.

For $1\le j\le J_{\max}$ let $\mathcal F_j^-$ denote the history just before the fresh randomness of estimate $j$. For an unused index we take the terminal history and set $A_j=F_j=\varnothing$. Otherwise we use the following two events.
\begin{itemize}
\item $A_j$ is the event that the estimate is reached and its inputs satisfy the hypotheses of Lemma~\ref{lem:sampled_product} or Corollary~\ref{cor:sampled_gram_matrix}, as appropriate. It is determined by $\mathcal F_j^-$.
\item $F_j$ is the event that a probe violates its query bound,~\eqref{eq:row_probability_bound} fails, or the estimate misses its stated accuracy. We stop the ideal comparison before drawing from a query that violates its bound.
\end{itemize}
On $A_j$, conditional on $\mathcal F_j^-$, the probability that a query bound or~\eqref{eq:row_probability_bound} fails is at most $\alpha_j/2$ by Lemma~\ref{lem:gaussian_row_probes}. Given probes satisfying both bounds, the fresh draws fail with probability at most $\alpha_j/2$ by the proofs of Lemma~\ref{lem:sampled_product} and Corollary~\ref{cor:sampled_gram_matrix}. Thus
\[
 \Pr[A_j\cap F_j]=\E[{\bf 1}_{A_j}\Pr[F_j\mid\mathcal F_j^-]]\le\alpha_j .
\]
This argument allows the source, metric and left map to depend on all earlier draws.

Let $F_{\rm noise}$ be the event that the stopped process in Lemma~\ref{lem:sampled_slack_inverse} violates~\eqref{eq:slack_noise_bounds} at some prefix and some scheduled center. The lemma gives $\Pr[F_{\rm noise}]\le\beta_k/3$. Consider the first violation of~\eqref{eq:slack_noise_bounds} or occurrence of an event $F_j$ in the epoch, whichever comes first.
\begin{itemize}
\item If it occurs at estimate $j$, Step 1 gives the hypotheses for this estimate from the earlier estimates and the slack bounds through the current update. Thus $A_j\cap F_j$ occurs.
\item If it occurs in a slack update, Step 1 gives the short-step, centrality and preceding-residual conditions before the update. The stopped process therefore agrees with the actual noise through this failure, so $F_{\rm noise}$ occurs.
\end{itemize}
Conditional on the starting history fixed in Step 1, the probability of a failure in the ideal process in this epoch is at most
\[
 \Pr[F_{\rm noise}]+\sum_{j=1}^{J_{\max}}\Pr[A_j\cap F_j]
 \le\beta_k/3+J_{\max}\cdot\frac{\beta_k}{3J_{\max}}=2\beta_k/3 .
\]

\paragraph{Step 3: passage to the implementation.}
Each estimate opens $O(\log(2N/\alpha_j))$ affine queries, and each slack update opens one query for all its draws. Thus $q_0=\lceil C' H(1+\log N)\log(2Nk/\beta)\rceil$ suffices in Lemma~\ref{lem:adaptive_entry_sampling}. The sample counts give the draw caps. We use fresh independent sketches after fixing the tensor for this epoch.

Every probe violating its query bound is already counted in $F_j$. For a slack update, Lemma~\ref{lem:short_step} and~\eqref{eq:previous_residual_bound} give the query bound before the first failure. Lemma~\ref{lem:adaptive_entry_sampling} therefore couples the visible histories up to that failure except with probability at most $\beta_k/3$. The stopping at an invalid query is only for the analysis. Given any successful history up to the start of epoch $k$, the probability of a first failure of the implementation in this epoch is at most $2\beta_k/3+\beta_k/3=\beta_k$. Averaging over these histories and summing $\sum_{k\ge1}\beta_k=\beta$ proves the proposition.
\end{proof}

\paragraph{Constants and stopping rules.}
We fix $a,b,c_0$ as in Sections~\ref{sec:path_following}--\ref{sec:reference_maintenance} and $\nu$ small enough for Lemmas~\ref{lem:local_coordinate_change} and~\ref{lem:selected_directions}. This fixes the rank and residual bounds. Next we choose the estimation errors, including $a_g$, to meet~\eqref{eq:oracle_guarantee}. Finally, we choose $\gamma$ in~\eqref{eq:slack_noise_bounds} and the sample multipliers. These constants are independent of the path length.

We report failure on a failed positive factorization or an exceeded dimension, draw or work bound. Before using Lemma~\ref{lem:approximate_diagonalization} with the proved bound $B$ of that lemma for a matrix $A$ of order $d$, we check $\|A\|_F\le\sqrt d B$ and supply $\sqrt d B$ to the routine. This check costs $O(d^2)$ operations and adds only a logarithmic factor to the spectral cost. Section~\ref{sec:oracle_running_time} specifies the cumulative counts to check before expensive products, allowing a whole epoch of work for an incomplete tree. We charge each proposal its upper cost even on rejection, so timing decisions reveal no hidden index. Conditions involving unknown centers, Hessians or residual norms are used only in the analysis. All implemented checks pass on the simultaneous event.
\section{Running time of the oracle}
\label{sec:oracle_running_time}
We count the arithmetic cost of Algorithm~\ref{alg:derivative_oracle}, that is, of the procedures in Table~\ref{tab:oracle_procedures}. This proves the cost bounds in Theorems~\ref{thm:ref_interface}--\ref{thm:est_interface} and the cost bound of Theorem~\ref{thm:oracle_guarantee}. The three products in Table~\ref{tab:right_child_products} require combining many sampled coefficient rows with two matrix factors. We first prove a bound for one such product. We then sum it over the segment tree and count the remaining operations.

In this section $f\costle g$ means that for every fixed $\delta'>0$ one has $f=O_{\delta'}(N^{\delta'}g\log^{O(1)}(2Nk/\beta))$ in epoch $k$. The exponents in the algorithms can be chosen with arbitrarily small positive slack. Up to absolute factors $K=\sqrt N$ and $H=\sqrt K$. The only multiplication bounds we need here are the following consequences of Fact~\ref{fact:rectangular_thresholds}, including permutations.
\begin{equation}\label{eq:multiplication_costs}
 \begin{aligned}
 \Tmat(t,t,\lceil\sqrt t\rceil)&\costle t^2,& \Tmat(N,N,N)&\costle N^{9/4},\\
 \Tmat(N^2,N,\lceil N^{2/3}\rceil)&\costle N^3,& \Tmat(N^2,N,N)&\costle N^{25/8}.
 \end{aligned}
\end{equation}

\subsection{Multiplying one batch of sampled rows}
\label{sec:sampled_row_batches}
As in Figure~\ref{fig:overview_batch}, we group the sampled pairs $(a,b)$ by their second index $b$ and divide each group into batches. At a right child of length $\ell$, the maximum batch size is
\begin{equation}\label{eq:batch_size}
 R_g=K\ell^2,\qquad K\le R_g\le O(N).
\end{equation}
The first bound in~\eqref{eq:multiplication_costs} implies
\begin{equation}\label{eq:batch_multiplication_cost}
 \Tmat(d,R_g,N)\costle NR_g\max\{1,d/\sqrt{R_g}\}.
\end{equation}
Indeed, we split the dimension $d$ into pieces of size $\lceil\sqrt{R_g}\rceil$ and the dimension $N$ into pieces of size $R_g$. Each resulting product costs at most $R_g^2$ up to the suppressed factors. The same multiplication bound applies to every batch size. For the product with $Q_{\rm h}$, we have $d_{\rm h}=O(\sqrt{R_g})$ by~\eqref{eq:high_subspace_dimension}, so the product costs only the size of the $R_g\times N$ array up to the same factors. For $d=\widetilde O(K)$ the additional factor is at most $\widetilde O(\sqrt K/\ell)$. The choice of threshold in Section~\ref{sec:discarded_directions} ensures that only the thinner product needs the largest sample count.

\subsection{Computing a sampled two-sided product}
\label{sec:sampled_product_cost}
The next lemma includes the sampled correction terms in \eqref{eq:sampled_product_estimator}. Computing a complete corrected coefficient row independently for each draw would be too expensive.

\begin{lemma}[Cost of one sampled product]\label{lem:sampled_product_cost}
Consider one of the three products of Table~\ref{tab:right_child_products}. We write its left map as $\mathcal W(X)=E_1^\top X E_2$, including any weights in the factors. Both widths are $\widetilde O(K)$. Let $d$ be the smaller width and let $s$ be the number of draws. The cost of forming the estimate, including the correction, is at most, in the notation of~\eqref{eq:batch_multiplication_cost},
\begin{equation}\label{eq:sampled_product_cost}
 (N+\frac{s}{R_g})NR_g\max\{1,d/\sqrt{R_g}\} + N^2 K^{3/2}
\end{equation}
up to the suppressed factors.
\end{lemma}
\begin{proof}
We describe separately the raw rows of $\A$, the two sampled terms of $\D$, and the exact correction mean. For a useful draw $(a,b)$, let $\lambda_{ab}$ denote its importance weight, including the averaging factor $1/s$. We keep repetitions, and a null draw contributes zero. Before the right multiplication by $D_0$ in~\eqref{eq:sampled_product_estimator}, the sampled part of column $j$ is a sum of matrices
\begin{equation}\label{eq:sampled_row_term}
 \lambda_{ab}(E_1^\top e_a)(e_b^\top E_2) (\A(e_j)_{ab}-\D(e_j)_{ab}).
\end{equation}
We may place the smaller width $d$ on the left by transposing the output, interchanging $E_1,E_2$ and reversing the ordered pair. Symmetry preserves the coefficient and correction entries. Each draw keeps its \emph{original} weight $\lambda_{ab}$. This rearrangement of the sum does not require $\pi_{ab}=\pi_{ba}$.

\paragraph{Raw coefficient rows.}
We group the samples by their second index $b$. For each $b$ we compute the $d\times p$ matrix
\[
 C_b=\sum_{(a,b)\ {\rm drawn}}\lambda_{ab} (E_1^\top e_a)\A_{(a,b),:}.
\]
Each group contains at most one partially filled batch, and there are at most $s/R_g$ full batches. Thus there are at most $N+s/R_g$ batches in total. Each batch requires one product of shape $(d,R_g,p)$ after padding, giving the first term of~\eqref{eq:sampled_product_cost} by~\eqref{eq:batch_multiplication_cost}. This includes the access to $O(Ns)$ tensor entries and the additions of the products in each group. We stack the columns $\ve(C_b)$ into a $(dp)\times N$ matrix. Right multiplication by $E_2$ and rearrangement of the entries finishes this part of~\eqref{eq:sampled_row_term}. We split the $dp$ rows into $\widetilde O(K)$ blocks of size $N$ and the right width into logarithmically many pieces of size $K$. The first bound in~\eqref{eq:multiplication_costs} gives total cost $\costle N^2K$.

\paragraph{The two sampled correction terms.}
We write $\D(e_j)=W Z_j^\top+Z_j W^\top$ as in~\eqref{eq:correction_factorization}. For the first term the matrix to subtract in group $b$ is
\begin{equation}\label{eq:correction_decomposition}
 [\sum_{(a,b)\ {\rm drawn}}\lambda_{ab} (E_1^\top e_a)(e_a^\top W)]
       \begin{bmatrix}Z_1^\top e_b&\cdots&Z_p^\top e_b\end{bmatrix}.
\end{equation}
We compute the bracketed sum in batches of at most $R_g$ draws. We sum the contributions of all batches in a group before multiplying by the array of $Z_j$ rows, so we perform this multiplication only once per group. For the term $Z_j W^\top$, we group instead by $a$ and transpose the calculation, interchanging $E_1$ and $E_2$. This may place the wider factor on the left even for the product with $Q_{\rm h}$. We count it separately from the raw coefficient rows.

For either orientation the cost per batch of the bracketed sum is bounded, up to logarithmic width factors, by
\[
 \Tmat(K,R_g,K)\costle (R_g/K)K^{9/4}\costle NR_g,
\]
by splitting $R_g$ into blocks of size $K$. There are at most $2(N+s/R_g)$ batches. The final group products in~\eqref{eq:correction_decomposition} have total cost at most
\[
 2N\Tmat(K,K,N)\costle N^2 K^{3/2}
\]
by~\eqref{eq:batch_multiplication_cost} with $R_g=K$. Assembly with the other factor again costs $\costle N^2 K$. Thus, even when we transpose the correction term, we can still use the smaller width $d$ for the raw coefficient rows.

\paragraph{Exact mean, probabilities, and coefficient transformation.}
For the exact term $E_1^\top\D(e_j)E_2$, we first concatenate the $Z_j$ and compute the products with $E_1^\top,E_2^\top$ in $\widetilde O(K)$ column blocks of width $N$. Including the products with $W$, the cost is $\costle N^2K$. Ordinary multiplication of the remaining small blocks costs $\costle pK^3$. The completed array has at most $\widetilde O(K^2)=\widetilde O(N)$ rows. Thus the coefficient transformation $D_0$ on the right of~\eqref{eq:sampled_product_estimator} costs $\costle N^{9/4}$, by square multiplication and blocking. This also bounds the cost of applying the projection $T_{uv}$ to the stored parent map. Undoing weights, assembling the old block and contracting a leaf each cost $\costle pK^3$.

Finally, computing one probe offset~\eqref{eq:correction_factorization} amounts to a linear combination of $p$ matrices of dimensions $N\times O(K)$ and two products of shape $(N,O(K),N)$. Ordinary multiplication costs $O(N^2K)$. The remaining probe preparation and the arrays of squared row norms fit this bound. By Lemma~\ref{lem:gaussian_row_probes} the draw and mass costs are $\widetilde O(Ns)$, absorbed by the first term of~\eqref{eq:sampled_product_cost}. This proves the lemma.
\end{proof}

\subsection{Summing over the levels of the segment tree}
\label{sec:segment_tree_cost}
Since the comparison intervals at each level of the segment tree are disjoint, we can use~\eqref{eq:total_discarded_rank} to sum the costs in Lemma~\ref{lem:sampled_product_cost} over that level.

\begin{lemma}\label{lem:segment_tree_cost}
The products of Table~\ref{tab:right_child_products}, including their assembly, cost at most $N^3$ per epoch in the notation $\costle$, even when the epoch ends early.
\end{lemma}
\begin{proof}
Fix a level of the segment tree at which the children have length $\ell$. There are at most $H/\ell$ right children of this length. Their comparison intervals $(u,v]$ are disjoint. On the event of Proposition~\ref{prop:oracle_correctness},~\eqref{eq:residual_metric_bounds} holds at all endpoints, so~\eqref{eq:total_discarded_rank} gives $\sum r_{uv}=\widetilde O(N)$. On all histories we enforce this bound before the products as in Proposition~\ref{prop:oracle_prefix_cost}. This holds also for the subset of children reached in a partial epoch. Let $s_{\rm h},s_{\rm l},s_{\rm new}$ denote the total number of draws of each type at length $\ell$. By Table~\ref{tab:right_child_products},
\begin{align}
 s_{\rm h}/H &\costle NK^2/H+K^{7/2}\costle N^{7/4},\label{eq:high_sample_count}\\
 (s_{\rm l}+s_{\rm new})/H &\costle NK^{3/2}\ell/H+K^3\ell+NK\ell \costle N^{3/2}\ell.\label{eq:low_sample_count}
\end{align}
We divide by the \emph{full} epoch length $H$ for this calculation.

By Lemma~\ref{lem:sampled_product_cost}, the cost proportional to $s$ is $\costle N$ per draw for the product with $Q_{\rm h}$ and $\costle N\sqrt K/\ell$ per draw for the other two products. Multiplying by~\eqref{eq:high_sample_count} and~\eqref{eq:low_sample_count} gives $\costle N^{11/4}$ for each contribution after division by $H$. The part of the first term independent of $s$ is bounded after the same division by
\[
 \frac{N^2 R_g}{\ell}\frac{\sqrt K}{\ell} =N^2 K^{3/2}\costle N^{11/4}.
\]
The last term $N^2K^{3/2}$ in~\eqref{eq:sampled_product_cost} is charged once per product. Each right child requires at most three products, so this term contributes at most $3N^2K^{3/2}/\ell$ after division by $H$. There are at most $1+\log_2 H$ lengths. Multiplying back by $H$ gives the result.
\end{proof}

\subsection{Costs outside the segment tree}
\label{sec:costs_outside_tree}
\paragraph{One-sided products.}
The estimates of $W^\top\A$ in Algorithm~\ref{alg:metric_refinement} and $V^\top\A$ in~\eqref{eq:estimated_feature} each use $\widetilde O(NK)$ draws. In both cases $E_2=I_N$, so we compute the sampled rows of the residual first. For the term $W Z_j^\top$, we group by the second index $b$ and multiply the rows of $W$ indexed by the first indices by the array $[Z_1^\top e_b\ \cdots\ Z_p^\top e_b]$. For $Z_j W^\top$, we do the same in groups of the first index. In either case we split each group into batches of at most $K$ draws. There are $\widetilde O(N)$ batches. We place the rows back in their sample order, subtract from the raw rows, and form the one-sided product in groups of the second index. All three operations use products bounded by $(K,K,N)$ up to permutations and constant factors. Their total cost is
\[
 \widetilde O(N)\Tmat(K,K,N)\costle N^2K^{3/2}.
\]
The exact correction term for a factor $E_1$ is computed column by column as
\[
 E_1^\top\D(e_j)=(E_1^\top W)Z_j^\top+(E_1^\top Z_j)W^\top .
\]
All products, including the construction of the new factors in~\eqref{eq:lifted_correction} and~\eqref{eq:feature_correction}, have the same shape bound per coefficient. The number of refinement rounds is logarithmic.

\paragraph{Grams, adjoints and slack updates.}
A Gram estimate uses $\widetilde O(N)$ rows. We can afford $O(NK)$ operations per row to evaluate the stored corrections directly and $\costle N^{9/4}$ to multiply the sampled array by its transpose. A probe offset, the correction $\D(h)$ of an update, or a correction adjoint costs $O(N^2K)$. For the adjoint, we first multiply the test matrix and its transpose by the common basis, and then take $p$ Frobenius inner products with the $Z_j$. To estimate $\A^*Y$, we accumulate the weighted test entries in one $N\times N$ matrix and apply the correction adjoint once. The $\widetilde O(NK)$ raw rows cost $\widetilde O(N^2K)$. Once $\widehat{\J}$ has been formed, evaluating $\widehat{\J}^{\,*}(U^\top Z_{\rm c}U)$ takes $p$ inner products and costs $\widetilde O(pK^2)$. The slack update in~\eqref{eq:slack_update} uses $\widetilde O(NKH)$ draws, hence $\widetilde O(N^2KH)$ operations, including the useful mass evaluations. All cumulative probability arrays are computed in time linear in the size of their explicit factors, which is $O(N^2)$ up to logarithms.

\paragraph{Square operations.}
Inversions of sampled slacks, the construction of orthonormal bases and their complements, and all spectral comparisons use $\widetilde O(N^{\omega+o(1)})$ operations each by Section~\ref{sec:mathematical_preliminaries}. The inputs to the diagonalizations have polynomial norm by~\eqref{eq:epoch_energy_bound}, \eqref{eq:exact_metric_bounds}, the normalization in Lemma~\ref{lem:reused_discarded_directions}, and~\eqref{eq:local_factor_bounds}. In particular a possibly ill-conditioned coefficient metric is factored exactly before the normalized comparison is diagonalized. No dependence on its absolute condition number enters these spectral computations.

\begin{table}[!htb]
\centering\small
\renewcommand{\arraystretch}{1.12}
\begin{tabularx}{\linewidth}{@{}>{\raggedright\arraybackslash}Xlll@{}}
\toprule
Operation & Procedure & Frequency & Cost for one occurrence\\
\midrule
Exact recomputation of $T$, $T^{-1}$, $\A^*T^{-1}$ & $\Dref.\proc{StartEpoch}$ & Once per epoch & $N^3$\\
Sketches of the tensor & $\Dsamp.\proc{Prepare}$ & Once per epoch & $N^3$\\
Head block updates on the segment tree & $\Dhead.\proc{Advance}$ & Sum over an epoch & $N^3$\\
Sampled slack update & $\Dinv.\proc{Update}$ & Per noninitial iteration & $N^2KH$\\
One-sided products, including correction terms & $\Dmet.\proc{Update}$, $\Dest.\proc{Query}$ & Per iteration & $N^2K^{3/2}$\\
Probe offsets, Gram estimates, trace correction & $\Dmet.\proc{Update}$, $\Dest.\proc{Query}$ & Per iteration & $N^2K+N^{9/4}$\\
Inversion and spectral computations & $\Dinv.\proc{Inverse}$, $\Dmet$, $\Dhead$ & Per iteration & $N^{9/4}$\\
\midrule
Change of rank $r$ at the start of an epoch & $\Dref.\proc{StartEpoch}$ & Case (ii) & $N^3(1+r/N^{2/3})$\\
Full change at the start of an epoch & $\Dref.\proc{StartEpoch}$ & Case (i) & $N^{25/8}$\\
\bottomrule
\end{tabularx}
\caption{Arithmetic costs of the oracle by operation, up to the factors in $\costle$. We charge draws and mass evaluations to the operations that use them.}
\label{tab:oracle_operation_costs}
\end{table}

\subsection{The prefix bound}
We now combine the costs in Table~\ref{tab:oracle_operation_costs} with the bounds on the number and ranks of the changes of coordinates, allowing the last epoch to end early.

\begin{proposition}\label{prop:oracle_prefix_cost}
For every prefix of $q$ iterations the work of the oracle is at most
\[
 (N^{3+o(1)}+q N^{11/4+o(1)})\log^{O(1)}(2N(q+1)/\beta).
\]
\end{proposition}
\begin{proof}
There are at most $1+q/H$ epochs, including an unfinished one. We charge the full $N^3$ for the exact recomputation, for the sketches of the sampler, and for all the head-block products of each epoch, by Theorem~\ref{thm:ref_interface}(d) and Lemmas~\ref{lem:adaptive_entry_sampling} and~\ref{lem:segment_tree_cost}. The individual iteration costs in Table~\ref{tab:oracle_operation_costs} are at most $N^{11/4}$ up to the suppressed factors, since $H\asymp N^{1/4}$ and $K\asymp\sqrt N$.

By Lemmas~\ref{lem:epoch_restart_rank} and~\ref{lem:tensor_products}, the total additional cost of the changes of coordinates at the starts of the epochs is at most
\begin{equation}\label{eq:coordinate_change_cost}
 q(\frac{N^{25/8}}{D_\Psi}+\frac{N^3}{H} +N^{3-2/3}D_\Psi)\costle q N^{11/4}.
\end{equation}
Indeed, for $D_\Psi=N^{3/8}$ the three exponents are $11/4$, $11/4$, and $65/24$, respectively. The initial diagonal scaling and the first tensor cost $O(N^3)$. Since $k\le q+1$, the logarithms in $\costle$ are bounded by the displayed logarithmic factor.

For a bound on all histories, we impose the individual width and draw bounds proved above. At each level of the segment tree we keep a running sum of the ranks $r_{uv}$ and enforce~\eqref{eq:total_discarded_rank} over the current epoch. For the changes of coordinates we keep the two cumulative counts in~\eqref{eq:epoch_restart_rank}. We use sufficiently large constants in these bounds and check the counts before the associated products. They can be implemented by dimension and integer-power comparisons. A failed check terminates the run. No check fails on the event of Proposition~\ref{prop:oracle_correctness}, and the upper costs apply to every prefix up to termination.
\end{proof}

\paragraph{The cost bounds of the six data structures.}
The cost statements of Theorems~\ref{thm:ref_interface}--\ref{thm:est_interface} are the rows of Table~\ref{tab:oracle_operation_costs}: the first and the last two rows give Theorem~\ref{thm:ref_interface}(d), the second row gives Theorem~\ref{thm:samp_interface}(d), the third row is Lemma~\ref{lem:segment_tree_cost} and gives the cost in Theorem~\ref{thm:head_interface}, and the remaining rows, which Section~\ref{sec:costs_outside_tree} proves, give Theorems~\ref{thm:inv_interface}(d), \ref{thm:met_interface}(e), and~\ref{thm:est_interface}.

\subsection{Proof of \texorpdfstring{Theorem~\ref{thm:oracle_guarantee}}{the guarantee of the oracle}}
\label{sec:oracle_proof}
\begin{proof}
Proposition~\ref{prop:oracle_correctness} supplies both estimates on the same event. Proposition~\ref{prop:oracle_prefix_cost} gives the work bound for every prefix of $q$ iterations. Together they prove the theorem.
\end{proof}
\FloatBarrier
\phantomsection
\addcontentsline{toc}{section}{AI disclosure}
\section*{Acknowledgments}
The authors would like to thank Josh Alman and Eleanor M. Song for very helpful discussions.

\section*{AI Disclosure}
In preparing this paper, the authors used GPT-5.6, GPT-6 Astra, Claude Fable 5.1, Claude Opus 5.5, and Gemini 4 Carbon. After obtaining the main results of~\cite{sz26} around July 2026, the authors continued interacting with GPT-5.6 and GPT-6 Astra to further improve the complexity of SDP solvers. Around late September 2026, after the first author figured out how to improve the running time for linear programming~\cite{s26_lp_1,s26_lp_2} and resolved KLS~\cite{sz26_kls}, the authors found a way (by generalizing the ideas from those papers) to reduce the running time from $n^{3.5}$ to $n^{3.4999999}$ without using AI. The authors then asked the AI models to help push the running time lower and lower. After spending three weeks, guided by the authors’ expertise in numerical linear algebra and fast rectangular matrix multiplication~\cite{u26,s26_fmm}, the authors obtained the $n^{3.25}$-time algorithm for the $m=n$ case (Theorem~\ref{thm:intro_square}) in collaboration with GPT-6.0 Astra on October 23, 2026. Extending from $m=n$ to $m\neq n$ is very straightforward, which was obtained by an AI tool in less than a day. Subsequently, the authors used GPT-6 Astra and Claude to assist with understanding and simplifying the proofs, verifying their correctness, and extending the results to more general settings. The authors also used multiple AI tools to improve the presentation of the paper and for Lean verification. All proofs have been carefully verified by the authors and by other AI models as well. The authors take full responsibility for all the content of this paper.
\space 
\phantomsection
\addcontentsline{toc}{section}{References}
\bibliographystyle{alpha}
\bibliography{ref}
\clearpage
\appendix

\section{Extending the main algorithm to \texorpdfstring{$1\le m\le n^2$}{1 <= m <= n squared}}
\label{sec:rectangular_sdp}

We extend Theorem~\ref{thm:dense_square_sdp} to $1\le m\le n^2$ using the same six data structures as in Section~\ref{sec:hub_structures}. We keep the order $N$ of the augmented pencil at $O(n)$ and adjust the algorithm according to the number $p$ of variables. When $p<N$, we sample groups of entries in $\Dhead$. When $p>N$, we shorten the epochs.

We use two ingredients that also arise in the solver of Appendix~\ref{sec:large_m}. For $m>n$, we use a basis of the constraint matrices and an augmented pencil of order $n+2$ (Lemma~\ref{lem:large_m_constraint_basis} and Definition~\ref{def:large_m_instance}). For all $m$, we use the potential of Lemma~\ref{lem:large_m_band_restoration} to bound the ranks of the changes of coordinates at the starts of epochs.

\begin{theorem}[Dense SDP with $1\le m\le n^2$]\label{thm:rectangular_sdp}
Let $1\le m\le n^2$. Suppose we are given $B\ge1$ and $\rho>0$ for which~\eqref{eq:intro_bounds} holds on the original instance. For every $0<\epsilon\le1$ and $0<\beta<1/2$, there is a randomized algorithm that returns a pair $(y,X)$ satisfying~\eqref{eq:intro_outputs} with probability at least $1-\beta$. It uses $O(\sqrt n\log\kappa)$ iterations. Including initialization and primal recovery, its total arithmetic cost is
\begin{equation}\label{eq:rectangular_running_time}
 (n^{11/4}+mn^{9/4}+n^2m^{5/4}+\sqrt n\,m^{9/4}) n^{o(1)}\log^{O(1)}(\kappa/\beta).
\end{equation}
\end{theorem}

For $m=n^b$ the exponent in~\eqref{eq:rectangular_running_time} is
\[
 \begin{cases}
  11/4 & 0\le b\le 1/2,\\
  9/4+b & 1/2\le b\le 1,\\
  2+5b/4 & 1\le b\le 3/2,\\
  1/2+9b/4 & 3/2\le b\le 2 .
 \end{cases}
\]
In particular, the two middle expressions give $13/4$ at $b=1$, as in Figure~\ref{fig:sdp_runtime_exponents}.

\subsection{The algorithm and the cost of the oracle}
\label{sec:rectangular_oracle}
We use Algorithm~\ref{alg:dense_sdp_solver} with the following choice of the augmented SDP. As in Section~\ref{sec:path_following_oracle}, $N$ denotes the order of the pencil and $p$ its number of variables.
\begin{itemize}
\item For $m\le n$ we use~\eqref{eq:augmented_pencil} and $P_{\rm init}$ of Lemma~\ref{lem:exact_initialization}. Thus $N=n+2m+2$ and $p=m+1$.
\item For $m>n$, we replace the $2m$ box constraints and the upper bound on $z$ by $2-z/Z+d^\top y\ge0$, where $d$ is defined in~\eqref{eq:initial_box_widths}. Let $\mathcal I$ index a basis of the constraint matrices selected by the first case of Lemma~\ref{lem:large_m_constraint_basis}. Restricting $y$ to the coordinates in $\mathcal I$ gives the pencil of Definition~\ref{def:large_m_instance} with $N=n+2$ and $p=|\mathcal I|+1$. We write $u=(v,z)$ and $y=E_{\mathcal I}v$, where $E_{\mathcal I}$ inserts zeros outside $\mathcal I$. We let $P_{\rm init}=Q(u_0)$, the exact Hessian denoted by $H(u_0)$ in Appendix~\ref{sec:large_m}. We use the initial congruence with factors $(Z-\xi)^{-1/2}I_n,Z^{-1/2},1$ on the three blocks of~\eqref{eq:large_m_augmented_slack}.
\end{itemize}
In both cases we use the update $u-\frac25P^{-1}\widehat g$ and the exact final solve in Algorithm~\ref{alg:dense_sdp_solver}.

\paragraph{Existence of the exact centers.}
The domain of the second pencil need not be bounded. We show that the initial stationarity equation suffices for the existence assertion in Section~\ref{sec:path_following_oracle}. By Lemmas~\ref{lem:exact_initialization} and \ref{lem:large_m_initialization}(a), $\A$ is injective, $S_0=\mathcal S(u_0)\succ0$ and $\A^*S_0^{-1}=t_0c$. Thus for $S=\A(u)-C_0\succ0$ we have
\[
 tc^\top u=(t/t_0)\langle S_0^{-1},S+C_0\rangle,\qquad \log\det S\le N\log(\tr[S]/N).
\]
For every fixed $t>0$, the first expression is bounded below by a positive multiple of $\tr[S]$ minus a constant. By injectivity, $\tr[S]\ge\|S\|_F$ tends to infinity with $\|u\|_2$. Thus the sublevel sets of $f_t$ are bounded. The barrier tends to infinity at every finite boundary point. This proves existence, and strict convexity gives uniqueness. Lemmas~\ref{lem:short_step} and~\ref{lem:endpoint_comparison} therefore apply to both pencils.

\Needspace{14\baselineskip}
We first derive Theorem~\ref{thm:rectangular_sdp} from a common oracle bound for the two pencils and then prove this bound in the remaining subsections.

\begin{lemma}[Cost of a prefix of the oracle]\label{lem:rectangular_prefix_cost}
Let
\begin{equation}\label{eq:rectangular_parameters}
 p_0=\max\{p,\lceil\sqrt N\rceil\},\qquad w=\max\{N,p_0\},\qquad H=\max\{2^j:j\in\mathbb Z_{\ge0},\ w\,2^{4j}\le N^2\}.
\end{equation}
Given the scaled pencil and $P_{\rm init}$, the oracle of Algorithm~\ref{alg:derivative_oracle} can be implemented so that, with probability at least $1-\beta$, every iteration satisfies~\eqref{eq:oracle_guarantee}. Its cost through any $q$ iterations, including all preparations made in this prefix, is at most
\begin{equation}\label{eq:rectangular_prefix_cost}
 (p_0N^2+q(p_0N^2/H+p_0^{9/4})) N^{o(1)}\log^{O(1)}(2N(q+1)/\beta).
\end{equation}
The cost bound holds also on histories on which the algorithm reports failure.
\end{lemma}

\begin{proof}[Proof of Theorem~\ref{thm:rectangular_sdp} assuming Lemma~\ref{lem:rectangular_prefix_cost}]
The initial decrement is zero and $\kappa^{-O(1)}\le t_0\le1$. As in Section~\ref{sec:main_theorem_proof}, the number of iterations is $O(\sqrt N\log\kappa)$. On the event of the lemma the decrement is at most $1/100$ after every update by Lemma~\ref{lem:short_step}. Lemmas~\ref{lem:primal_dual_recovery} and~\ref{lem:large_m_recovery} give the output guarantees for the first and second pencils, respectively.

\emph{Iterations.} We have $N=\Theta(n)$, $p\le m+1$ and $H\asymp(N^2/w)^{1/4}$. The solve outside the oracle costs $p^{9/4+o(1)}$ per iteration. Suppressing logarithms and exponent slack, the sum of~\eqref{eq:rectangular_prefix_cost} and the cost of the solves is at most a constant times
\[
 \sqrt N(p_0N^2/H+p_0^{9/4}) \asymp p_0N^2w^{1/4}+\sqrt N\,p_0^{9/4}.
\]
Here $H\le\sqrt N$ also covers the first term in~\eqref{eq:rectangular_prefix_cost}. Substituting $p_0=O(\max\{m,\sqrt n\})$ gives~\eqref{eq:rectangular_running_time}.

\emph{Initialization and primal recovery.} For $m\le n$, computing $R_{\rm top}$ in~\eqref{eq:initial_box_widths} by fast inversion and then taking the $m$ inner products gives initialization cost $O(n^{9/4+o(1)}+mn^2)$, including the scaling. At recovery we form $R\A(e_j)R$ for all $j\in[p]$ in $pN^{9/4+o(1)}$ operations. The remaining product for the Hessian has shape $(p,N^2,p)$. Splitting its middle dimension into $\lceil N^2/p\rceil$ pieces of width at most $p$ costs $N^2p^{5/4+o(1)}$ in total. These costs also cover the solve and~\eqref{eq:terminal_primal_matrix}. For $m>n$, Lemmas~\ref{lem:large_m_constraint_basis} and~\ref{lem:large_m_initialization}(b) with $M=\max\{N,m+1\}$ give cost $n^2m^{5/4+o(1)}$ for the choice of a basis and the two exact Hessians, including their inverses. All these terms are covered by~\eqref{eq:rectangular_running_time}. Since $q_{\rm end}\ge\sqrt N$ as in Section~\ref{sec:main_theorem_proof}, this also gives the amortized cost in Table~\ref{tab:sdp_runtime_history}.
\end{proof}

For $m\le c_+n$ with fixed $c_+\ge1$, we can use~\eqref{eq:augmented_pencil} throughout this range. Then $H\asymp n^{1/4}$, and the bound of Corollary~\ref{cor:dense_prefix_cost} becomes
\[
 \max\{m,\sqrt n\}(n^2+qn^{7/4}) n^{o(1)}\log^{O(1)}(2n(q+1)/\beta).
\]
Indeed, initialization fits the first term and the final solve is incurred only after at least $\sqrt N$ iterations.

\subsection{The reference, the sampled inverse and the metric}
\label{sec:rectangular_reference}
We now prove Lemma~\ref{lem:rectangular_prefix_cost}. For both pencils, $1\le p\le N^2$. With $p_0,w,H$ as in~\eqref{eq:rectangular_parameters}, let
\[
 K=H^2,\qquad G=\lceil w/p_0\rceil .
\]
We sample at most $G$ entries together in $\Dhead$. The parameter $p_0$ determines the group size and the sample counts. The pencil still has $p$ variables. By the choice of the power of two $H$,
\begin{equation}\label{eq:rectangular_scales}
 wK^2\le N^2<16wK^2,\qquad K\le\sqrt N,\qquad w\le p_0G<2w,\qquad G=O(K),\qquad K^2/G\le p_0.
\end{equation}
Indeed, for $p_0\le N$ we have $K\asymp\sqrt N$ and $G=\lceil N/p_0\rceil$, and for $p_0\ge N$ we have $G=1$. We use $\widetilde O$ as in Section~\ref{sec:reference_maintenance} and $\costle$ as in Section~\ref{sec:oracle_running_time}.

\paragraph{Reference maintenance $\Dref$.}
In the first epoch the deviation of the scaled slack from $I$ is at most $2/c_0$ in Frobenius norm. For the second pencil this follows because the only nonzero block of the deviation is $-C/(Z-\xi)$. Given~\eqref{eq:starting_band}, the proofs of~\eqref{eq:previous_proxy_bound} and~\eqref{eq:epoch_energy_bound} apply with $H^2=K$. The same holds for the local factor in~\eqref{eq:local_factor_bounds}.

We change the choice of directions in $\Dref.\proc{StartEpoch}$. The reason is that we can apply a change of rank $r$ to one coefficient matrix in time
\begin{equation}\label{eq:rectangular_change_cost}
 (N^2+N^{7/4}\sqrt r)N^{o(1)} .
\end{equation}
Indeed, for $r>0$ we use the two thin factors of the change as in Lemma~\ref{lem:tensor_products}, now on one matrix at a time. Each product has shape $(N,N,r)$ up to permutation. We use~\eqref{eq:multiplication_costs} for $r\le\sqrt N$ and Lemma~\ref{lem:large_m_products}(a) for $r\ge\sqrt N$. Thus we would like to bound the sum of the square roots of the ranks.

At the start of each new epoch we use Lemma~\ref{lem:large_m_band_restoration} with $\lambda=b$ and $h=H$. Indeed, if $T$ and $S$ are the starting and ending slacks of the preceding epoch in its coordinates, then~\eqref{eq:starting_band} gives $I/2\preceq T\preceq2I$ and Lemma~\ref{lem:endpoint_comparison} gives $E_T(S)\le4(1+H^2)\le8H^2$. We apply the change $J$ to the pencil, so the next starting slack is $T'=JSJ$ and satisfies~\eqref{eq:starting_band}. The first potential is at most $2L_N/c_0$ by the initial Frobenius bound. On any valid prefix of $q\ge1$ iterations there are at most $q/H$ such changes. Summing~\eqref{eq:large_m_band_charge} gives
\begin{equation}\label{eq:rectangular_ranks}
 \sum\sqrt r\le \frac{16D}{b}(2L_N/c_0+5L_NH\cdot q/H)=\widetilde O(q).
\end{equation}
The cost of computing $J$ is $\widetilde O(N^{\omega+o(1)})$ per change, covered by the cost of the exact recomputation with $p_0\ge\sqrt N$.

\paragraph{Adaptive entry sampling $\Dsamp$.}
In Lemma~\ref{lem:adaptive_entry_sampling} the array $A$ has $p$ columns, where $p$ can now exceed $N$. At each depth the node sizes still sum to at most $N^2$. Thus $\proc{Prepare}$ costs $\widetilde O(pN^2)$, $\proc{Query}$ costs $\widetilde O(N^2)$ beyond providing the offset, and $\proc{Draw}$ and $\proc{Mass}$ cost $\widetilde O(p)$ each. The coupling proof is unchanged. In Lemma~\ref{lem:gaussian_row_probes} each draw and each useful mass evaluation likewise cost $\widetilde O(p)$. In Corollary~\ref{cor:sampled_gram_matrix}, keeping $\sigma=\max\{1,cp\}$ gives $\widetilde O(p/\eta^2)$ draws.

\paragraph{Inverse maintenance $\Dinv$.}
We replace the number of draws in~\eqref{eq:slack_sample_count} by
\begin{equation}\label{eq:rectangular_slack_samples}
 s=\lceil C_{\nu,a_g}(N^2/H)\log(2N/\alpha)\rceil .
\end{equation}
We need the squared Frobenius error of the relative inverse to be $O(K)$. When $K$ is smaller than $\sqrt N$, the bound $O(N/K)$ in~\eqref{eq:projected_inverse_error} would no longer suffice.

\begin{lemma}\label{lem:rectangular_inverse_error}
With~\eqref{eq:rectangular_slack_samples}, Lemma~\ref{lem:sampled_slack_inverse} holds with $O(K)$ in place of $O(N/K)$ in~\eqref{eq:projected_inverse_error}.
\end{lemma}
\begin{proof}
We use the same stopped increments~\eqref{eq:sample_increment_bounds} and the same decomposition~\eqref{eq:noise_decomposition} at each fixed center. The projection $\Phi$ has $p$ orthonormal rows, so the squared Hilbert--Schmidt norm of the map for $\Phi(Z_*)$ is $O(p)$. The three rows in the proof of Lemma~\ref{lem:sampled_slack_inverse} become
\begin{center}
\begin{tabular}{@{}lccc@{}}
\toprule
Process & Total predictable variance & Maximum jump & Required bound\\
\midrule
$\Xi$ & $NH/s$ & $N/s$ & $\gamma\sqrt{K/N}$\\
$\ve(J_*)$ & $(NK+K^2)H/s$ & $KN/s$ & $\gamma$\\
$\Phi(Z_*)$ & $pH/s$ & $N/s$ & $\gamma$\\
\bottomrule
\end{tabular}
\end{center}
After multiplication by $\log(2N/\alpha)$, the three variance bounds are at most, respectively, up to absolute factors,
\[
 \frac K{C_{\nu,a_g} N},\qquad \frac{2K^2}{C_{\nu,a_g}N},\qquad \frac{pK}{C_{\nu,a_g} N^2}.
\]
The last two bounds are $O(1/C_{\nu,a_g})$ by~\eqref{eq:rectangular_scales}. For the jumps we use $H/N\le\sqrt{K/N}$ and $KH/N\le1$. Fact~\ref{fact:matrix_freedman} and a union bound over the at most $H$ centers give the last column for sufficiently large $C_{\nu,a_g}$.

Here $z=\|Z_*\|_{\op}=O(\gamma\sqrt{K/N})$. Since $K\le\sqrt N$, we again have $z=O(\gamma N^{-1/4})$. Thus~\eqref{eq:nonlinear_inverse_error} and the same projection argument give the gradient bound. Moreover, $\|\Gamma\|_F\le\sqrt N\,z+O(\gamma)=O(\gamma\sqrt K)$. As $S\asymp S_*$, this gives the required $O(K)$ bound on the squared Frobenius norm. The relative slack bound follows as in Lemma~\ref{lem:sampled_slack_inverse}.
\end{proof}

\paragraph{Metric maintenance $\Dmet$.}
Lemma~\ref{lem:selected_directions} gives $\rank W_i=O(H^2)=O(K)$. We keep $\rho_0=K^{-2}$ in~\eqref{eq:compressed_gram_matrix}. The proof of~\eqref{eq:exact_metric_bounds} uses $S_i\preceq CK T$, so $\rho_0P_0\preceq C'Q_i$ still holds. In Lemma~\ref{lem:residual_refinement} we use $\sigma=O(p)$ and $V_{\mathcal W}=N\rank W_i=O(NK)$ for the product $W_i^\top\A$. Each round of Algorithm~\ref{alg:metric_refinement} therefore uses $\widetilde O(p+NK)$ draws for this product and $\widetilde O(p)$ fresh draws for the Gram estimate. Equations~\eqref{eq:gram_refinement_step} and~\eqref{eq:metric_refinement_step} give~\eqref{eq:residual_metric_bounds} in the same $O(\log N)$ rounds. In $\proc{Compare}$ we keep the dependence on $p$ in~\eqref{eq:total_discarded_rank}. For any family of disjoint comparison intervals in one epoch with~\eqref{eq:residual_metric_bounds} at all endpoints,
\begin{equation}\label{eq:rectangular_discarded_rank}
 \sum_{(u,v]} r_{uv}\le(4\delta)^{-1}p\log(C/\rho_0)=\widetilde O(p).
\end{equation}

\subsection{Sampling groups of entries}
\label{sec:rectangular_group_sampling}
Consider the product $\mathcal W(X)=E_1^\top X E_2$, where $E_2$ has orthonormal columns and both widths are $\widetilde O(K)$. If both factors have $K$ orthonormal columns, the sum of squared column norms of $\mathcal W$ in~\eqref{eq:two_factor_norms} is $K^2$. When $p<N$, this sum can be much larger than $p$. We group the columns of $\mathcal W$ and use the sum of upper bounds on the squared operator norms of the groups in place of the sum of squared column norms.

\begin{lemma}[Sampling a two-sided product]\label{lem:rectangular_group_sampling}
Let $0<\alpha<1/2$ and $0<\eta\le1$, and suppose~\eqref{eq:normalized_source_bounds} holds. For the above $\mathcal W$, the sample bound~\eqref{eq:product_sample_count} of Lemma~\ref{lem:sampled_product} holds with $V_{\rm grp}$ in place of $V_{\mathcal W}$, where
\begin{equation}\label{eq:rectangular_group_mass}
 b_{\mathcal W}=\max\{1,\|E_1\|_{\op}^2\},\qquad V_{\rm grp}=\widetilde O((K/G)\|E_1\|_F^2).
\end{equation}
We may use any known upper bound on $b_{\mathcal W}$ in the sample count. The failure probability is at most $\alpha$, including the choice of the partition. A useful draw gives a row index $a$ and a set $I$ of at most $G$ column indices. The sets form a common partition of $[N]$ into $\widetilde O(N/G)$ parts. In addition to preparing the probes, we use $\widetilde O(NK)$ operations for preprocessing. A draw and the evaluation of its useful mass cost $\widetilde O(pG)$.
\end{lemma}
\begin{proof}
We first give the condition on a partition that lets us replace the sum in~\eqref{eq:two_factor_norms}. We then construct such a partition. We omit a known zero product.

\emph{The two sampling laws.} For a part $I$ let $E_{2,I}$ consist of the rows of $E_2$ in $I$. Suppose we have numbers $\zeta_I$ such that
\begin{equation}\label{eq:rectangular_partition}
 \|E_{2,I}\|_{\op}^2\le\zeta_I,\qquad \sum_I\zeta_I=\widetilde O(K/G).
\end{equation}
For a pair $(a,I)$ let $W_{aI}$ consist of the columns $w'_{ab}$ of $\mathcal W$ with $b\in I$, and let $C_{aI}$ consist of the corresponding rows of $C_*$. Since
\[
 W_{aI}x=\ve((E_1^\top e_a)x^\top E_{2,I}),
\]
we have $\|W_{aI}\|_{\op}^2\le v_{aI}:=\|E_1^\top e_a\|_2^2\zeta_I$. Thus $V_{\rm grp}:=\sum_{a,I}v_{aI}=\|E_1\|_F^2\sum_I\zeta_I$ satisfies~\eqref{eq:rectangular_group_mass}. The first bound there follows from~\eqref{eq:two_factor_norms}. To sample proportionally to $v_{aI}$, we draw $a$ proportionally to $\|E_1^\top e_a\|_2^2$ and independently draw $I$ proportionally to $\zeta_I$.

For the probe law of Lemma~\ref{lem:gaussian_row_probes}, we keep the null symbol and replace $(a,b)$ by $(a,I)$ for the part containing $b$. By \eqref{eq:row_probability_bound}, the resulting useful masses satisfy
\[
 \pi^{(1)}_{aI}=\sum_{b\in I}\pi^{(1)}_{ab},\qquad \|C_{aI}\|_F^2\le\Lambda\pi^{(1)}_{aI}.
\]
We mix the two laws equally. Thus $\pi_{aI}=\pi^{(1)}_{aI}/2+v_{aI}/(2V_{\rm grp})$ and $\pi_\varnothing=\pi^{(1)}_\varnothing/2$. The uniform term in~\eqref{eq:entry_sampling_weights} gives $\pi_{aI}>0$ for every pair. To evaluate $\pi_{aI}$ we need at most $G$ useful mass evaluations of the probe law.

\emph{First and second moments.} A fresh draw gives $X=W_{aI}C_{aI}/\pi_{aI}$, or zero for the null outcome. Conditional on the partition and the probes, $\E[X]=\mathcal W C_*$. Since $C_{aI}C_{aI}^\top\preceq\Lambda\pi^{(1)}_{aI}I_{|I|}$ and $W_{aI}^\top W_{aI}\preceq v_{aI}I_{|I|}$, we obtain
\begin{align*}
 \E[XX^\top]&\preceq2\Lambda\sum_{a,I}W_{aI}W_{aI}^\top =2\Lambda\mathcal W\mathcal W^\top,\\
 \E[X^\top X]&\preceq2V_{\rm grp}\sum_{a,I}C_{aI}^\top C_{aI} =2V_{\rm grp}C_*^\top C_* .
\end{align*}
Also $\pi_{aI}\ge\sqrt{\pi^{(1)}_{aI}v_{aI}/V_{\rm grp}}$, giving $\|X\|_{\op}\le\sqrt{\Lambda V_{\rm grp}}$. The proof of Lemma~\ref{lem:sampled_product} now gives~\eqref{eq:product_sample_count} with $V_{\rm grp}$ in place of $V_{\mathcal W}$. In~\eqref{eq:sampled_product_estimator} we replace $w'_e\B_{e,:}/\pi_e$ by $W_{aI}\B_{aI,:}/\pi_{aI}$, where $\B_{aI,:}$ consists of the same rows of $\B$.

\emph{Construction of the partition.} Let $f_b=E_2^\top e_b$. We put all indices with $\|f_b\|_2^2\le K/N$ in one class. For each $j\ge1$ we put the indices with $\tau/2<\|f_b\|_2^2\le\tau$ in one class, where $\tau=2^jK/N$. For the first class we let $\tau=K/N$. There are $O(1+\log N)$ nonempty classes since $\|f_b\|_2^2\le1$.

In a class of size $t>0$, assign each index independently and uniformly to one of $J=\lceil t/G\rceil$ sets. For a fixed set, its Gram matrix is $\sum_b\delta_b f_bf_b^\top$, where the sum is over the class and $\E[\delta_b]=1/J$. Its expectation is at most $I/J$ in the space of the $f_b$, since $\sum_b f_bf_b^\top\preceq I$. Each centered summand has norm at most $\tau$, and the variance bound is
\[
 \|\sum_b\E[(\delta_b-1/J)^2](f_bf_b^\top)^2\|_{\op} \le\frac{\tau}{J}\|\sum_b f_bf_b^\top\|_{\op} \le\frac{\tau}{J}.
\]
By Fact~\ref{fact:matrix_freedman} and a union bound over at most $N$ sets, with probability at least $1-\alpha/2$ each Gram matrix has norm at most
\[
 \zeta_I=C(1/J+\tau)\log(2N/\alpha).
\]
Here we used $2\sqrt{\tau/J}\le 1/J+\tau$. We discard empty sets and split each remaining set into parts of size at most $G$, keeping the same bound for each part. This can only decrease the Gram matrix in the positive semidefinite order. The class gives at most $J+t/G\le2J$ parts. The number of parts over all classes is therefore $\widetilde O(N/G)$, and
\[
 \sum_I\zeta_I =\widetilde O(\sum_{\rm classes}(1+t\tau/G)) =\widetilde O(K/G).
\]
Here $J\tau\le t\tau/G+2$ since $\tau<2$ in every nonempty class. The first class contributes at most $K$ to $\sum t\tau$, and all other classes together contribute at most $2\|E_2\|_F^2=\widetilde O(K)$. We used $G=O(K)$ for the constant term. This proves~\eqref{eq:rectangular_partition}.

Computing the squared row norms, forming the partition and preparing the two cumulative probability arrays cost $\widetilde O(NK)$. The common factor $C\log(2N/\alpha)$ in the $\zeta_I$ cancels in the sampling probabilities. Conditional on a good partition, we give the remaining $\alpha/2$ to the probes and draws as in Lemma~\ref{lem:sampled_product}.
\end{proof}

\subsection{Head-block maintenance and the two derivatives}
\label{sec:rectangular_head_block}
\paragraph{Head-block maintenance $\Dhead$.}
We keep the segment tree of Section~\ref{sec:segment_tree} and the three accuracies in Table~\ref{tab:right_child_products}. We change how $\Dhead.\proc{Advance}$ calls $\Dsamp.\proc{Product}$. For each of the three products we transpose the target \emph{before} sampling. By symmetry of $\A(h)$ we can then write the target as $E_1^\top\A(D_0h)E_2$ with $E_2$ having orthonormal columns. We apply Lemma~\ref{lem:rectangular_group_sampling} and transpose the estimate back. This preserves the Frobenius error for every $h$.

For a right child of length $\ell$ starting at $v$, let $u=v-\ell$ and $r=r_{uv}$. The following table gives the factors after transposition and the number of draws, up to logarithmic factors. All three estimates use $\B_v$ and $M_v$.
\begin{center}
\small
\renewcommand{\arraystretch}{1.25}
\begin{tabular*}{0.96\linewidth}{@{\extracolsep{\fill}}lccccc@{}}
\toprule
Part & $E_1$ & $E_2$ & $D_0$ & Error in $M_v$ & Draws\\
\midrule
New & $E'$ & $E_+$ & $I$ & $\eta/(\sqrt K\,\ell)$ & $p_0K\ell^2$\\
Old, large eigenvalues & $EQ_{\rm h}$ & $E$ & $D_{uv}$ & $\eta/K$ & $rK^2+p_0K^{3/2}\ell$\\
Old, small eigenvalues & $EQ_{\rm l}\Lambda_{\rm l}$ & $E$ & $D_{uv}$ & $\eta/\sqrt K$ & $rK^{3/2}\ell+p_0K\ell^2$\\
\bottomrule
\end{tabular*}
\end{center}
Indeed, for the new block we have $\sigma=O(p)$ and $V_{\rm grp}=\widetilde O(K^2/G)=\widetilde O(p_0)$. For the old block we omit the estimate if $r=0$ and otherwise use $\sigma=2r$ by~\eqref{eq:low_rank_source}. By~\eqref{eq:high_subspace_dimension} and~\eqref{eq:low_subspace_scaling}, the two values of $V_{\rm grp}$ are bounded by
\[
 \widetilde O(Kd_{\rm h}/G)=\widetilde O(p_0\ell/\sqrt K), \qquad \widetilde O((K/G)\|\Lambda_{\rm l}\|_F^2)=\widetilde O(p_0\ell^2).
\]
The three bounds for $b_{\mathcal W}$ are $1,1,O(\sqrt K\,\ell)$, respectively. Substituting these bounds in Lemma~\ref{lem:rectangular_group_sampling} gives the table. The estimates enter~\eqref{eq:old_block_estimate} and the new block column with exactly the errors used in Lemma~\ref{lem:weighted_block_error}. Since $H=\sqrt K$, the bounds~\eqref{eq:new_column_norm} and~\eqref{eq:projected_weight_bounds} for all later iterations of the child still hold. Thus the induction in~\eqref{eq:block_error_induction} gives both~\eqref{eq:head_nuclear_error} and~\eqref{eq:head_adjoint_error}.

\paragraph{Gradient/Hessian estimation $\Dest$.}
In Algorithm~\ref{alg:derivative_query} the one-sided product $\mathcal V=V^\top\A$ has $b_{\mathcal W}=O(K)$ and $V_{\mathcal W}=O(NK)$. With $\sigma=O(p)$ this gives $\widetilde O(wK)$ draws. The Gram estimate uses $\widetilde O(p)$ draws. For the gradient, the middle factor in the proof of Lemma~\ref{lem:bounded_test_matrix} now has squared Frobenius norm $O(K)$ by Lemma~\ref{lem:rectangular_inverse_error}. The exact displacement contributes $O(K)$ as before. Hence $\|Z_{\rm c}\|_F^2=O(K)$. The operator norm bound $\|Z_{\rm c}\|_{\op}=O(1)$ follows as in Lemma~\ref{lem:bounded_test_matrix} from~\eqref{eq:relative_slack_error} and~\eqref{eq:local_factor_bounds}. It follows from~\eqref{eq:gradient_decomposition} that $\|Y\|_F^2=O(K)$, so $\widetilde O(pK)$ draws suffice for $\A^*Y$. The proof of Theorem~\ref{thm:est_interface} now gives~\eqref{eq:oracle_guarantee}.

\paragraph{Simultaneous success.}
We use the order of calls in Algorithm~\ref{alg:derivative_oracle} and the failure allowances of Proposition~\ref{prop:oracle_correctness}. For each of the three products of $\proc{Advance}$ we fix the source, the metric and the two factors before constructing a fresh partition. Thus $A_j$ in Step 2 of that proof is determined before the partition. For these calls we use the hypotheses of Lemma~\ref{lem:rectangular_group_sampling} in $A_j$ and include a failure of~\eqref{eq:rectangular_partition} in $F_j$. We give $\alpha_j/2$ to the partition and split the remaining $\alpha_j/2$ between probes and draws. Lemma~\ref{lem:rectangular_group_sampling} gives $\Pr[A_j\cap F_j]\le\alpha_j$ by conditioning first on the partition and then on the probes. The partition requires no affine queries. For the slack noise we use the stopped process of Lemma~\ref{lem:rectangular_inverse_error}. The same first failure argument and the coupling of Lemma~\ref{lem:adaptive_entry_sampling} therefore give total failure probability at most $\beta$.

\subsection{Running time of the oracle}
\label{sec:rectangular_oracle_cost}
We prove the cost bound in Lemma~\ref{lem:rectangular_prefix_cost}. The two expressions for the amortized cost of one pass over the coefficient tensor that we will use are
\begin{equation}\label{eq:rectangular_budget}
 p_0N^2/H\asymp p_0wK^{3/2}.
\end{equation}
We charge the square products in coefficient space separately. We extend the batching argument of Lemma~\ref{lem:sampled_product_cost} by using one matrix product per batch to process the raw coefficient rows for all columns in a group.

\begin{lemma}[Cost of one sampled product]\label{lem:rectangular_batch_cost}
For one row of the table in Section~\ref{sec:rectangular_head_block}, let $d$ be the width of $E_1$ and let $s$ be the number of draws. With $R_g=K\ell^2$ as in~\eqref{eq:batch_size}, the cost of the estimate, including the correction and assembly, is at most
\begin{equation}\label{eq:rectangular_batch_cost}
 (\frac NG+\frac{s}{R_g}) wR_g\max\{1,d/\sqrt{R_g}\}+p_0wK^{3/2}+p_0^{9/4}
\end{equation}
up to the factors suppressed by $\costle$.
\end{lemma}
\begin{proof}
We follow the proof of Lemma~\ref{lem:sampled_product_cost}. Let $x_a=E_1^\top e_a$, $f_b=E_2^\top e_b$ and $\lambda_{aI}=1/(s \pi_{aI})$ for each useful draw $(a,I)$. Before the right multiplication by $D_0$, the contribution of this draw to column $j$ in~\eqref{eq:sampled_product_estimator} is now
\[
 \lambda_{aI}x_a\sum_{b\in I} (\A(e_j)_{ab}-\D(e_j)_{ab}) f_b^\top .
\]
We keep repetitions and omit null draws.

\emph{Raw coefficient rows.} For each $I$ we compute simultaneously for all $b\in I$ the arrays
\[
 C_b=\sum_{a:\,(a,I)\ {\rm drawn}}\lambda_{aI}x_a\A_{(a,b),:}.
\]
We concatenate the arrays horizontally. For each $I$, we divide the draws $(a,I)$ into batches of at most $R_g$ draws. Each batch requires one product of shape $(d,R_g,|I|p)$ after padding. Since $|I|p\le Gp_0\le2w$ and $R_g\le K^2\le N\le w$, the blocking rule of~\eqref{eq:batch_multiplication_cost} gives cost $\costle wR_g\max\{1,d/\sqrt{R_g}\}$ per batch. There are $\widetilde O(N/G+s/R_g)$ batches. This gives the first term of~\eqref{eq:rectangular_batch_cost}, including access to the rows and the $\widetilde O(pG)$ cost per draw and useful mass evaluation.

As in Lemma~\ref{lem:sampled_product_cost}, we stack the columns $\ve(C_b)$ and multiply on the right by $E_2$. The shape is bounded by $(dp_0,N,K)$ up to logarithmic factors. Splitting the first dimension into pieces of size $N$ and using $K\le\sqrt N$ gives cost $\costle N^2+Np_0K$. The same bound holds for assembly with $E_1$.

\emph{The two sampled correction terms.} We write $\D(e_j)=WZ_j^\top+Z_jW^\top$. For the first term, the bracket in~\eqref{eq:correction_decomposition} is common to all $b\in I$. Thus, before assembly, we subtract from $C_b$ the matrix
\[
 (\sum_{a:\,(a,I)\ {\rm drawn}}\lambda_{aI}x_a(e_a^\top W))
 \begin{bmatrix}Z_1^\top e_b&\cdots&Z_p^\top e_b\end{bmatrix}.
\]
For the second term we first sum over $b$ and then group by $a$. We form
\[
 F_I=\sum_{b\in I}(W^\top e_b)f_b^\top,\qquad D'_a=\sum_{I:\,(a,I)\ {\rm drawn}}\lambda_{aI}F_I .
\]
The term to subtract for coefficient $j$ is $\sum_a x_a(e_a^\top Z_j)D'_a$. This order of summation is important because it costs only $\costle K^2$ per draw for either sum over draws, and $K^2\le w$. Forming all $F_I$ costs $\costle NK^2$. The products involving the $Z_j$ use one product per $b$ for the first term and one per $a$ for the second. Their total cost is bounded by
\[
 2N\Tmat(K,K,p_0)\costle Np_0K^{5/4}
\]
by Lemma~\ref{lem:large_m_products}(a), since $p_0\ge K$. For the second term we stack the results for all $a$ and multiply by $E_1^\top$ as in the assembly above.

\emph{Exact mean and coefficient transformation.} For the exact mean we multiply $E_1^\top,E_2^\top$ by $W,Z_j$ and multiply the resulting small matrices. By the same lemma the total cost is $\costle p_0(NK^{5/4}+K^3)$. Undoing the weights, assembling the old block and contracting at a leaf cost $\costle p_0K^3$. To apply $D_0$ or the projection $T_{uv}$ we have $\widetilde O(K^2)$ rows. By square blocking,
\[
 \Tmat(K^2,p_0,p_0)\costle p_0^{9/4}+K^2p_0^{5/4}.
\]
The second term is at most $p_0wK^{3/2}$ since $p_0^{1/4}\sqrt K\le w$.

For a probe offset we first form a linear combination of $p$ matrices of size $N\times O(K)$ and then use two products of shape $(N,O(K),N)$. This costs $\costle p_0NK+N^2$ by~\eqref{eq:multiplication_costs}. The metric factorization and the formation of the probe vectors cost $\costle p_0^{9/4}$, and the remaining preparations cost $\costle N^2$. Since $N^2\le p_0wK^{3/2}$ up to an absolute factor by~\eqref{eq:rectangular_budget}, and $K^{3/2}\le w$, all the fixed costs fit the last two terms of~\eqref{eq:rectangular_batch_cost}.
\end{proof}

\paragraph{Summing over the segment tree.}
Suppose that the epoch has $h\le H$ actual iterations. Each noninitial iteration starts one right child, so the last term of~\eqref{eq:rectangular_batch_cost} costs $\costle h p_0^{9/4}$. For the remaining terms we divide by the \emph{full} epoch length $H$ as in Section~\ref{sec:segment_tree_cost}.

Fix $\ell$. There are at most $H/\ell$ right children of this length. Their comparison intervals are disjoint. On the simultaneous success event,~\eqref{eq:residual_metric_bounds} holds at every endpoint. Thus~\eqref{eq:rectangular_discarded_rank} and the table in Section~\ref{sec:rectangular_head_block} give
\begin{align*}
 s_{\rm h}/H&\costle p_0K^2/H+p_0K^{3/2}\costle p_0K^{3/2},\\
 (s_{\rm l}+s_{\rm new})/H &\costle p_0K^{3/2}\ell/H+p_0K\ell\costle p_0K\ell .
\end{align*}
Here we use the notation of~\eqref{eq:high_sample_count} and~\eqref{eq:low_sample_count}. For the product with $Q_{\rm h}$ we have $d=O(\sqrt K\,\ell)=O(\sqrt{R_g})$ by~\eqref{eq:high_subspace_dimension}. The costs proportional to $s$ are therefore $\costle w$ per draw for this product and $\costle w\sqrt K/\ell$ per draw for the other two products. Multiplying gives $\costle p_0wK^{3/2}$ in both cases. The part proportional to $N/G$ contributes at most
\[
 \frac{N}{G\ell}\,wR_g\,\frac{\sqrt K}{\ell} =\frac{Nw}{G}K^{3/2}\le p_0wK^{3/2}
\]
up to the suppressed factors, since $N\le p_0G$. The fixed cost $p_0wK^{3/2}$ per product also fits this bound, since each right child requires at most three products. Summing over the $O(1+\log H)$ lengths and multiplying back by $H$ gives total cost $\costle p_0N^2+h p_0^{9/4}$ by~\eqref{eq:rectangular_budget}.

\paragraph{Costs outside the segment tree.}
We first account for the fresh probes used in each product and Gram estimate. As in the proof of Lemma~\ref{lem:rectangular_batch_cost}, factoring the metric, forming the probe vectors and their offsets, and preparing the queries cost at most $N^2+p_0NK+p_0^{9/4}$ up to the factors suppressed by $\costle$. We give the remaining costs in the order of Section~\ref{sec:costs_outside_tree}.
\begin{itemize}
\item Each one-sided product estimate uses $\widetilde O(wK)$ draws. Grouping by one index and splitting into batches of at most $K$ draws gives $\widetilde O(N+wK/K)=\widetilde O(w)$ batches. The sampled corrections and one-sided products cost $\costle w p_0K^{5/4}$ by the bound on $\Tmat(K,K,p_0)$. The exact means and the constructions in~\eqref{eq:lifted_correction} and~\eqref{eq:feature_correction} use products of shape $(N,K,K)$ per coefficient and cost $\costle p_0 NK^{5/4}$.
\item A Gram estimate uses $\widetilde O(p)$ rows and costs $\costle p_0^2K+p_0^{9/4}$, including evaluation of the corrected rows. The $\widetilde O(pK)$ raw rows for the gradient cost $\costle p_0^2K$. We apply the correction adjoint once, at cost $\costle N^2+p_0NK$ by the same thin products as for a probe offset. The sampled slack update costs $\costle p_0N^2/H$ by~\eqref{eq:rectangular_slack_samples}.
\item Inversion, the construction of orthonormal bases and their complements, and the spectral comparisons cost $\costle N^{9/4}+p_0^{9/4}$ per iteration. The normalized matrices have polynomial norm as in Section~\ref{sec:costs_outside_tree}, since $K\le\sqrt N$ and $p\le N^2$.
\end{itemize}
Since $H\le p_0$ and $HK=H^3\le N$, both $N^2$ and $p_0NK$ are at most $p_0N^2/H$. Thus all the costs, including probe preparation, are $\costle p_0N^2/H+p_0^{9/4}$ by~\eqref{eq:rectangular_budget}, $p_0\le w$ and $N^{9/4}\le p_0N^2/H$.

\begin{proof}[Proof of Lemma~\ref{lem:rectangular_prefix_cost}]
Section~\ref{sec:rectangular_head_block} proves the probability assertion. There are at most $1+q/H$ epochs. The exact recomputation of $T,T^{-1},\A^*T^{-1}$ and $\Dsamp.\proc{Prepare}$ cost $\costle p_0N^2$ per epoch. The same charge covers the first term of the segment tree cost, even in an unfinished epoch. The terms $h p_0^{9/4}$ sum to $q p_0^{9/4}$. By~\eqref{eq:rectangular_change_cost} and~\eqref{eq:rectangular_ranks}, the additional cost of all changes of coordinates is at most
\[
 \frac{qpN^2}{H}+pN^{7/4}\sum\sqrt r\costle qp_0N^2/H,
\]
since $H\le N^{1/4}$. This proves~\eqref{eq:rectangular_prefix_cost} using $k\le q+1$ for the epoch index in $\costle$.

We impose the same stopping rules as in Proposition~\ref{prop:oracle_prefix_cost}, using~\eqref{eq:rectangular_discarded_rank} at each length and the bound on $\sum\sqrt r$ in~\eqref{eq:rectangular_ranks} in place of~\eqref{eq:epoch_restart_rank}. We check the counts before the corresponding products. Thus the cost bound holds on every history.
\end{proof}

\FloatBarrier
\section{SDPs with many constraints}
\label{sec:large_m}

For $m\ge n$, we give a second algorithm that evaluates the gradient exactly at each iteration and maintains the Hessian and its inverse under low-rank changes to the approximate slack. This proves Theorem~\ref{thm:intro_large_m}. We use the same bounds $B,\rho$ as in Theorem~\ref{thm:dense_square_sdp}, even when the constraint matrices are linearly dependent.

\begin{theorem}[SDPs with many constraints]\label{thm:large_m_sdp}
Let $m\ge n$. Suppose we are given $B\ge1$ and $\rho>0$ for which~\eqref{eq:intro_bounds} holds on the original instance. For every $0<\epsilon\le1$ and $0<\beta<1/2$, Algorithm~\ref{alg:large_m_sdp} returns a pair $(y,X)$ satisfying~\eqref{eq:intro_outputs} with probability at least $1-\beta$. It uses $O(\sqrt n\log\kappa)$ interior-point iterations. Including the choice of a basis, initialization and primal recovery, its total arithmetic cost is
\begin{equation}\label{eq:large_m_running_time}
 \widetilde O(mn^2+\min\{m,n^2\}n^{5/2+o(1)}).
\end{equation}
Here $\widetilde O$ suppresses logarithmic factors in $\kappa/\beta$. The factor multiplying $mn^2$ can be taken to be $\operatorname{polylog}(2mn)\log(2/\beta)$.
\end{theorem}

\paragraph{Proof overview.}
Write $\bar m=\min\{m,n^2\}$. We select a basis of at most $\bar m$ constraint matrices and use only the corresponding variables in the Newton system. The cases $m\le n^2$ and $m>n^2$ differ only in how we select the basis. Two issues arise.

First, a bound on a dual witness in the original coordinates need not hold in the selected coordinates. Also, a small residual on the selected equations need not give a small residual on all $m$ equations. We compute the starting data on the full system and replace the $2m$ coordinate bounds and the upper bound on $z$ in~\eqref{eq:augmented_pencil} by one affine inequality. Its coefficients cancel all $m$ components of the initial gradient in $y$. At recovery its multiplier controls the residual on all $m$ equations together.

Second, we can afford to evaluate the gradient exactly in $O(\bar m n^2)$ operations per iteration. To attain the same amortized bound for the Hessian up to logarithms and exponent slack, we maintain the Hessian of an approximate slack and its inverse. A rank-$r$ change in the slack gives a Hessian increment that factors through $(n+2)r$ columns. For $r>0$ the update costs $\bar m n^{2+o(1)}\sqrt r$, and the average of $\sqrt r$ is $O(\log^{3/2}(2n))$.

\subsection{Choosing a basis of the constraint matrices}
\label{sec:constraint_reduction}

Let $A$ be the $m\times n^2$ matrix with rows $\ve(A_i)^\top$. We keep the indices of the selected rows so that a vector in the new coordinates lifts to an original dual vector by inserting zeros. We select a basis of the rows of $A$ using $AA^\top$ when $m\le n^2$ and random compression when $m>n^2$.

\begin{lemma}[Choice of a basis]\label{lem:large_m_constraint_basis}
Let $0<\beta<1/2$. The following procedure always returns linearly independent rows of $A$. They span its row space with probability at least $1-\beta$. The cost on every outcome is
\[
 \begin{cases}
 n^2m^{5/4+o(1)} & n\le m\le n^2,\\
 (mn^2+n^{2\omega+o(1)})\operatorname{polylog}(2mn)\log(2/\beta) & m>n^2.
 \end{cases}
\]
In the first case the selected rows always span the row space.
\end{lemma}
\begin{proof}
\emph{The case $m\le n^2$.} We select a basis of the rows of $AA^\top$ by the recursive construction of Section~\ref{sec:mathematical_preliminaries}, keeping the indices of the nonzero singletons. The same indices give a basis of the rows of $A$ since $\ker(AA^\top)=\ker A^\top$. Blocking the inner dimension into pieces of width $m$ gives cost
\[
 O(\lceil n^2/m\rceil)m^{9/4+o(1)}=n^2m^{5/4+o(1)}
\]
for forming the Gram matrix. Basis selection costs $m^{9/4+o(1)}$ operations (see also~\cite{dps13}).

\emph{The case $m>n^2$.} We use the compression of Cheung, Kwok, and Lau~\cite[Theorem~2.7]{ckl13} on an $a\times q$ matrix with $a\ge q$, here $a=m$ and $q=n^2$. We first give one trial with success probability at least $3/4$.

\emph{Compression.} We let $L=1+\lceil\log_2(2a)\rceil$ and $b_0=1024qL$. While the number $a'$ of current rows exceeds $8b_0$, we form two independent uniformly random permutations of them, for example by sorting independent Gaussian keys. We divide each permutation into $b_0$ groups, of sizes differing by at most one. For each of the $2b_0$ groups form one linear combination of its rows with independent standard Gaussian coefficients, using separate coefficients for the two permutations. We select a basis of these $2b_0$ combined rows. We keep all current \emph{original} rows that occur in the selected groups. At most
\[
 q\lceil a'/b_0\rceil\le 2qa'/b_0\le a'/2
\]
rows remain. Once $a'\le8b_0$, extract a basis directly. An empty row set is allowed.

\emph{Why the rank is preserved.} Fix a basis of $r\le q$ current rows before drawing the two permutations. We match these rows to distinct groups containing them. For fixed sets of $s$ basis rows and $s$ groups among the $2b_0$ groups, the probability that all neighbors of the rows lie in the chosen groups is at most $(2s/b_0)^{2s}$. Indeed, on either side the groups occupy at most $s\lceil a'/b_0\rceil$ of the $a'$ positions. We sample positions without replacement on each side, and the two sides are independent. By Hall's theorem and a union bound, the probability of no matching is at most
\[
 \sum_{s=1}^r \binom{r}{s}\binom{2b_0}{s}(2s/b_0)^{2s} \le\sum_{s=1}^r(8e^2q/b_0)^s\le\frac1{4L}.
\]
On a matching, some $r\times r$ minor of the combined rows is a nonzero polynomial in the Gaussian coefficients. To see this, give the matched incidences weight one and all other incidences weight zero. The matched rows then reproduce the original basis. Hence the compressed matrix has rank $r$ almost surely. Its selected groups contain original rows spanning the full space. Conditioning anew at each of at most $L$ levels proves the stated probability.

\emph{Cost and success probability.} At each level sorting and forming the combinations cost $O(a'\log(2a')+a'q)$. The basis calculations use Section~\ref{sec:mathematical_preliminaries} on matrices of order $O(qL)$ after padding. Thus one trial costs $(aq+q^{\omega+o(1)})\operatorname{polylog}(2a)$ operations. Even if some compression loses rank, the final rows are independent. We run $\lceil\log_4(1/\beta)\rceil$ independent trials and keep a largest set returned. It is a basis whenever one trial succeeds, so the failure probability is at most $\beta$.
\end{proof}

Appending the right-hand sides gives a reduction even without~\eqref{eq:intro_bounds}.

\begin{corollary}[Exact constraint reduction]\label{cor:equality_constraint_reduction}
Let $m\ge n^2$, $D_{\rm sym}=n(n+1)/2$ and $0<\beta<1/2$. With probability at least $1-\beta$ we can either reduce the equalities in~\eqref{eq:primal_sdp} to an equivalent independent subset or find $\lambda\in\R^m$ supported on at most $D_{\rm sym}+1$ indices such that
\[
 \sum_i\lambda_iA_i=0,\qquad \sum_i\lambda_i b_i\ne0 .
\]
The cost is $(mn^2+n^{2\omega+o(1)})\operatorname{polylog}(2mn)\log(2/\beta)$.
\end{corollary}
\begin{proof}
Apply the second construction in Lemma~\ref{lem:large_m_constraint_basis} to $[A\mid b]$, padding with a zero row if necessary. On success we have a row basis indexed by $I$ with $|I|\le D_{\rm sym}+1$. Choose a row basis $J$ of $A_I$ and write $A_I=PA_J$, where
\[
 P=A_I A_J^\top(A_JA_J^\top)^{-1}.
\]
For $J=\varnothing$ take $P$ to have zero columns. A nonzero entry of $b_I-Pb_J$ gives the required relation by subtracting the corresponding combination of rows of $J$ from that row of $I$. Otherwise the rows of $[A_J\mid b_J]$ span all the augmented rows, proving equivalence. The additional work is $O(m)+n^{2\omega+o(1)}$, including writing $\lambda$.

In the consistent case the primal feasible set and common kernel are unchanged. The row relations preserve dual slacks and objectives in the selected coordinates. Zero-padding gives the reverse map in $O(m)$ operations.
\end{proof}

\paragraph{Why we use the original bounds.}
Take $n=1$, $m=2$ and $0<\alpha<1$. We let
\[
 A_1=\alpha,\qquad A_2=1,\qquad b=(\alpha,1)^\top,\qquad C=1 .
\]
The dual optimum $y_*=(0,1)$ and the point $y_{\rm f}=(0,2)$ of slack one satisfy~\eqref{eq:intro_bounds} with $B=2,\rho=1$. For fixed $\epsilon$, $\kappa$ stays bounded as $\alpha$ tends to zero. Yet if we select the first equation, the reduced dual constraint is $\alpha y_1\ge1$, and the omitted residual $x-1$ is $1/\alpha$ times the selected residual $\alpha(x-1)$.

\subsection{An exact starting point with two scalar constraints}
\label{sec:large_m_normalization_initialization}

We form the pencil on the full system before restricting the variables to the selected indices.

\begin{definition}[Augmented instance]
\label{def:large_m_instance}
Let $\mathcal M(X):=(\langle A_i,X\rangle)_{i\in[m]}$. We compute $\xi,\mu,Z,R_{\rm top},t_0,d$ by~\eqref{eq:penalty_parameters} and~\eqref{eq:initial_box_widths} on the original instance. In particular,
\begin{equation}\label{eq:large_m_starting_point}
 R_{\rm top}=((Z-\xi)I-C)^{-1},\qquad t_0=\tr[R_{\rm top}]/\mu,\qquad d=t_0 b-\mathcal M(R_{\rm top}).
\end{equation}
With objective $f=b^\top y+\mu z$, we use the pencil of order $N=n+2$
\begin{equation}\label{eq:large_m_augmented_slack}
 S_{\rm c}(y,z)=\diag(S(y)+(z-\xi)I,\ z,\ 2-z/Z+d^\top y).
\end{equation}
Let $\mathcal I$ index the independent set returned by Lemma~\ref{lem:large_m_constraint_basis}. We keep the corresponding variables and $z$, so the reduced pencil has $p=|\mathcal I|+1$ variables. Write $\mathcal I=\{i_1,\ldots,i_{p-1}\}$. For $v\in\R^{p-1}$, let $E_{\mathcal I}v\in\R^m$ have entry $v_j$ at $i_j$ and zero elsewhere. For $u=(v,z)$ let
\[
 \mathcal S(u)=S_{\rm c}(E_{\mathcal I}v,z),\qquad c=(b_{i_1},\ldots,b_{i_{p-1}},\mu)^\top,\qquad u_0=(0,Z).
\]
The linear coefficients and the constant term are
\begin{align*}
 B_j&=\diag(A_{i_j},0,d_{i_j})\quad(j<p),& B_p&=\diag(I_n,1,-1/Z),\\
 \overline C&=\diag(C+\xi I_n,0,-2),& \mathcal S(u)&=\sum_{j=1}^p u_jB_j-\overline C .
\end{align*}
We write $\A(u)=\sum_j u_j B_j$ for the linear part of the pencil, so that $\A^*(X)=(\tr[B_jX])_{j\in[p]}$. Let $\mathsf B$ have rows $\ve(B_j)^\top$. We define
\[
 \mathcal H(Q)=\mathsf B(Q\otimes Q)\mathsf B^\top,\qquad H(u)=\mathcal H(\mathcal S(u)^{-1}),\qquad g_t(u)=t c-\A^*(\mathcal S(u)^{-1}).
\]
The decrement is $\|g_t(u)\|_{H(u)^{-1}}$. We let $\epsilon_N=\epsilon_S=1/100$. For the running time we use
\[
 M=\max\{N,\bar m+1\},\qquad p\le M,\qquad N\le M\le N^2,\qquad M=\Theta(\bar m).
\]
The Hessian has order $p$ even when $p<N$.
\end{definition}

At $(0,Z)$ the last scalar in~\eqref{eq:large_m_augmented_slack} equals one. Its logarithmic derivative in $y$ is $d$, exactly the contribution of the $2m$ coordinate bounds in~\eqref{eq:augmented_pencil}. The following lemma shows that restricting the pencil to a basis preserves the starting center and that the selected augmented equations imply all the omitted ones.

\begin{lemma}[Initialization and exact Hessian]\label{lem:large_m_initialization}
Under~\eqref{eq:intro_bounds} the following statements hold for every independent set $\mathcal I$, including the empty set.
\begin{enumerate}[label=(\alph*)]
\item We have $B\|d\|_1\le1/2$, $\kappa^{-O(1)}\le t_0\le1$, $\mathcal S(u_0)\succ0$, and $g_{t_0}(u_0)=0$. The $B_j$ are independent. If the selected matrices span all $A_i$, every omitted augmented equation follows from the selected augmented equations.
\item The starting data cost $O(mn^2)$ operations. Given $\mathcal I$, forming $\mathcal H(Q)$ and its inverse for $Q\succ0$ costs $N^2M^{5/4+o(1)}$.
\end{enumerate}
\end{lemma}
\begin{proof}
\emph{Part (a). The full system.} By Lemma~\ref{lem:exact_initialization}, $B\|d\|_1\le1/2$ and $\kappa^{-O(1)}\le t_0\le1$. The inverse at $(0,Z)$ is $\diag(R_{\rm top},1/Z,1)$. By~\eqref{eq:large_m_starting_point} its trace inner products with the full set of coefficients are
\[
 \mathcal M(R_{\rm top})+d=t_0 b,\qquad \tr[R_{\rm top}]+1/Z-1/Z=t_0\mu .
\]
Thus the gradient vanishes at $u_0$ for any choice of rows.

\emph{Why original rows suffice.} If $\sum_i w_iA_i=0$, then $y_*+sw$ is feasible for every real $s$. Finiteness of the dual optimum gives $b^\top w=0$, and~\eqref{eq:large_m_starting_point} gives $d^\top w=0$. Thus every relation among the $A_i$ holds among both the $\diag(A_i,0,d_i)$ and the right-hand sides $b_i$. This proves the assertion about omitted equations when the selected rows span. Independence follows from the first block of the selected matrices and the fact that only $B_p$ has a nonzero entry in position $(n+1,n+1)$.

\emph{Part (b).} Forming~\eqref{eq:large_m_starting_point} costs $O(mn^2+n^3)=O(mn^2)$. Since $\mathcal H(Q)_{jk}=\langle B_j,QB_kQ\rangle$, we form all $QB_kQ$ and multiply the matrix with rows $\ve(QB_kQ)^\top$ by $\mathsf B^\top$. Blocking the middle dimension into pieces of width $M$ and including the inversion gives
\[
 MN^{9/4+o(1)}+N^2M^{5/4+o(1)}+M^{9/4+o(1)}
 \le N^2 M^{5/4+o(1)}\le MN^{5/2+o(1)},
\]
where we used $N\le M\le N^2$.
\end{proof}

\subsection{Path following and slack maintenance}
\label{sec:large_m_path_maintenance}

The same change of coordinates maintains an approximate slack after each Newton step here and restores the starting band once per epoch in Appendix~\ref{sec:rectangular_sdp}. The following lemma bounds the square root of the update rank in terms of the movement of the slack and the change in a potential.

\begin{lemma}[Restoring the starting band]\label{lem:large_m_band_restoration}
Fix $0<\lambda\le1/10$. Let $T,S\succ0$ have order $N$, with $I/2\preceq T\preceq2I$ and $E_T(S)\le8h^2$ for $1\le h\le\sqrt N$. Define
\[
 \Phi(S)=\sum_{i=1}^N\frac{\sigma_i(S^{1/2}-I)}{\sqrt i},\qquad L_N=(\sum_{i=1}^N1/i)^{1/2},\qquad D=1+\lceil\log_2 N\rceil ,
\]
where the singular values are in decreasing order. Given $S$ and $h$, we can compute a symmetric $J\succ0$ in $\widetilde O(N^{\omega+o(1)})$ time such that, for $T'=JSJ$ and $r=\rank(J-I)$,
\begin{equation}\label{eq:large_m_band_charge}
 \|T'-I\|_{\op}\le\lambda,\qquad
 \Phi(T')+\frac{\lambda\sqrt r}{16D}\le\Phi(T)+5L_Nh .
\end{equation}
\end{lemma}
\begin{proof}
\emph{Movement.} The weighted sum of singular values is $L_N$-Lipschitz in Frobenius norm. Indeed, by von Neumann's trace inequality,
\[
 \sum_i(\sigma_i(X)-\sigma_i(Y))^2\le\|X-Y\|_F^2 ,
\]
and we apply Cauchy--Schwarz with weights $1/\sqrt i$. Thus~\eqref{eq:square_root_change} gives
\[
 \Phi(S)-\Phi(T)\le L_N\|S^{1/2}-T^{1/2}\|_F\le4L_Nh .
\]

\emph{Choice of the directions.} We use a finite-accuracy version of the slack update in~\cite[Section~6]{jklps20} and~\cite{hjstrz22}. Let $B_0=20h^2$. By~\eqref{eq:slack_energy}, $B_0^{-1}I\preceq S\preceq B_0 I$. Apply Lemma~\ref{lem:approximate_diagonalization} to obtain $\widehat S=U\diag(d_i)U^\top$ with $\|S-\widehat S\|_F\le\lambda/(100B_0)$. Here $d_i=u_i^\top S u_i\ge1/B_0$. We sort the values $a_i=|\sqrt{d_i}-1|$ in decreasing order, permuting the columns of $U$ accordingly. Let
\[
 \theta=\lambda/4,\qquad \theta_j=\theta(1-j/(2D)),\qquad s_j=|\{i:a_i>\theta_j\}|\quad(0\le j\le D).
\]
If $s_0=0$, take $r=0$. Otherwise choose the first $j<D$ with $s_{j+1}\le2s_j$ and take $r=s_{j+1}$. Such a $j$ exists since $D$ successive doublings would give $s_D>N$. In the basis $U$ use the multiplier $d_i^{-1/2}$ for $i\le r$ and one elsewhere. This gives $J$ with $\rank(J-I)=r$.

\emph{Decrease.} For $\widehat S$ the change sets the first $r$ deviations to zero. Each remaining deviation is at most $\theta$, and $\|J\|_{\op}^2\le B_0$. Hence
\[
 \|JSJ-I\|_{\op}\le B_0\|S-\widehat S\|_F+2\theta+\theta^2<\lambda .
\]
Extend the list $a_i$ by zeros. For $r>0$ and $i\le s_j$ we have $a_i>\theta_j$ and $a_{i+r}\le\theta_{j+1}$. Thus
\[
 \Phi(\widehat S)-\Phi(J\widehat S J)=\sum_{i=1}^N\frac{a_i-a_{i+r}}{\sqrt i}
 \ge\frac{s_j\theta}{2D\sqrt r}\ge\frac{\lambda\sqrt r}{16D}.
\]
The last bound also holds for $r=0$.

To pass to the true slacks we use $\|X^{1/2}-Y^{1/2}\|_F\le\|X-Y\|_F/(2\sqrt a)$ for $X,Y\succeq aI$, obtained by writing the difference in the two eigenvector bases as in Lemma~\ref{lem:square_root_comparison}. Before the change we can take $a=1/B_0$. After the change we can take $a=1/2$ and use $\|JSJ-J\widehat S J\|_F\le\lambda/100$. Thus the two errors in $\Phi$ sum to at most $L_N(\lambda/(200\sqrt{B_0})+\lambda/(100\sqrt2))\le L_N$. Together with the movement bound this proves~\eqref{eq:large_m_band_charge}. The cost follows from Lemma~\ref{lem:approximate_diagonalization} and $B_0\le20N$.
\end{proof}

We next show that the approximate slack suffices to maintain centrality and use Lemma~\ref{lem:large_m_band_restoration} to bound the sum of the square roots of the update ranks.

\begin{lemma}[Centrality and update ranks]
\label{lem:large_m_path}
We use Definition~\ref{def:large_m_instance}. Suppose the slack $S=\mathcal S(u)$ is positive definite, the decrement at $(u,t)$ is at most $\epsilon_N$, and the maintained slack $\widetilde S$ is a relative-$\epsilon_S$ approximation to $S$. We let
\[
 G=\mathcal H(\widetilde S^{-1})^{-1},\qquad t^+=t(1+1/(2000\sqrt N)),\qquad u^+=u-Gg_{t^+}(u).
\]
\begin{enumerate}[label=(\alph*)]
\item The new slack $S^+=\mathcal S(u^+)$ is positive definite, the new decrement is at most $\epsilon_N$, and $\|S^{-1/2}S^+S^{-1/2}-I\|_F<0.012$.
\item Starting with $\widetilde S_0=S_0$, the procedure $\proc{RobustSlackUpdate}$ below maintains the relative-$\epsilon_S$ approximation in $O(N^3)$ operations per call. Over the first $q$ iterations the ranks $r_j=\rank(\widetilde S_j-\widetilde S_{j-1})$ satisfy $\sum_{j=1}^{q}\sqrt{r_j}=O(q\log^{3/2}N)$.
\end{enumerate}
\end{lemma}
\begin{proof}
\emph{Part (a). One Newton step.} With $H=H(u)$ the relative comparison gives
\[
 (1+\epsilon_S)^{-2}H\preceq\mathcal H(\widetilde S^{-1}) \preceq(1-\epsilon_S)^{-2}H.
\]
Indeed, we apply the inverse comparison to both factors in the Kronecker square. Hence $\|I-H^{1/2}GH^{1/2}\|_{\op}\le 2\epsilon_S+\epsilon_S^2<1/10$. For $g^+=g_{t^+}(u)$ this gives
\[
 \|g^++H\,(u^+-u)\|_{H^{-1}}\le\tfrac1{10}\|g^+\|_{H^{-1}} .
\]
Lemma~\ref{lem:short_step}(b) gives all three assertions, since the relative Frobenius change of the slack equals $\|u^+-u\|_H$. The short-step proof uses only the local pencil and applies here without any assumption on boundedness of the dual domain.

\emph{Part (b). Updating the approximate slack.} Factor $\widetilde S=LL^\top$ by Cholesky. In the coordinates given by $L$, the old and new true slacks are
\[
 T=L^{-1}SL^{-\top},\qquad X=L^{-1}S^+L^{-\top}.
\]
The relative approximation gives $I/2\preceq T\preceq2I$. By congruence invariance and part (a),
\[
 E_T(X)=E_S(S^+)\le0.012^2/(1-0.012).
\]
Apply Lemma~\ref{lem:large_m_band_restoration} to $X$ with $h=1$ and $\lambda=\epsilon_S/2$. The procedure $\proc{RobustSlackUpdate}(S^+,\widetilde S,\epsilon_S)$ returns
\begin{equation}\label{eq:large_m_robust_slack_update}
 \widetilde S^+=LJ^{-2}L^\top .
\end{equation}
Indeed, $\widetilde S^+=(LJ^{-1})(LJ^{-1})^\top$. In these coordinates the new true slack is $T'=JXJ$. Thus $(1+\lambda)^{-1}S^+\preceq\widetilde S^+\preceq(1-\lambda)^{-1}S^+$, giving the required approximation. The rank of the update is $\rank(J^{-2}-I)=\rank(J-I)$ since $J\succ0$. The factorization, change and products cost $O(N^3)$ operations.

Any two factors of $\widetilde S^+$ differ on the right by an orthogonal matrix. Thus using a new Cholesky factor in the next step leaves $\Phi(T')$ unchanged. The initial potential is $\Phi(I)=0$. Summing~\eqref{eq:large_m_band_charge} over the steps gives $\sum_j\sqrt{r_j}\le(80D/\lambda)L_N q$, as claimed.
\end{proof}

\subsection{Structured Hessian updates}
\label{sec:large_m_structured_updates}

A rank-$r$ change in the inverse slack may change the Hessian in every coefficient direction. The useful fact is that the change factors through a space of dimension $Nr$. As in~\cite[proof of Lemma~7.2]{jklps20} and~\cite[Section~4.1]{hjstrz22}, we apply the factors through products with the coefficient matrices. Here symmetry allows us to combine the two terms of the difference before doing any multiplication.

The $\sqrt r$ dependence in part (b) of the next lemma matches the rank bound of Lemma~\ref{lem:large_m_path}.

\begin{lemma}[Multiplication bounds]
\label{lem:large_m_products}
The following arithmetic bounds hold over the real numbers.
\begin{itemize}
\item[(a)] If $\sqrt M\le k\le M$, then $\Tmat(M,M,k)\le M^{7/4+o(1)}\sqrt k$. If $k\ge M$, then $\Tmat(M,M,k)\le kM^{5/4+o(1)}$.
\item[(b)] If $N\le M\le N^2$ and $1\le r\le N$, then each of $\Tmat(MN,N,r)$, $\Tmat(N,N,Mr)$, and $\Tmat(M,M,Nr)$ is at most $MN^{2+o(1)}\sqrt r$.
\end{itemize}
\end{lemma}
\begin{proof}
\emph{Part (a).} We use $\omega=9/4$ and $\omega(1,1,1/2)=2$ from Fact~\ref{fact:rectangular_thresholds}. For $\sqrt M\le k\le M$ let
\[
 u=\lceil k^2/M\rceil,\qquad v=\lceil M/u\rceil.
\]
Then $uv\ge M$, $u\sqrt v\ge\sqrt{uM}\ge k$, and $u=O(k^2/M)$, $v=O(M^2/k^2)$. We take the tensor product of a square product of side $u$ with one of shape $(v,v,\lceil\sqrt v\rceil)$. The resulting shape $(uv,uv,u\lceil\sqrt v\rceil)$ contains $(M,M,k)$, giving
\[
 \Tmat(M,M,k) \le u^{9/4+o(1)}v^{2+o(1)} \le (k^2/M)^{9/4}(M^2/k^2)^2 M^{o(1)} = M^{7/4+o(1)}\sqrt k.
\]
For the first inequality one can apply the bilinear algorithm on $u\times u$ blocks, using the algorithm of dimensions $(v,v,\lceil\sqrt v\rceil)$ for each block product. The additions and scalar multiplications on blocks cost $O(v^2)$ each. Since $u,v\le M$ the exponent slack is uniform in $k$. For $k\ge M$, we split into $\lceil k/M\rceil$ square products of side $M$, at cost $kM^{5/4+o(1)}$.

\emph{Part (b).} For the first product, we use $O(MN^2/r^2)$ square products of side $r$. For the second, we use $O(Mr/N)$ square products of side $N$. Thus
\[
 \Tmat(MN,N,r)\le MN^{2+o(1)}r^{1/4},\qquad
 \Tmat(N,N,Mr)\le MN^{5/4+o(1)}r .
\]
Both bounds are at most $MN^{2+o(1)}\sqrt r$ since $1\le r\le N$. For the third product, $Nr\ge N\ge\sqrt M$. Part (a) gives
\[
 \Tmat(M,M,Nr)\le
 \begin{cases}
 M^{7/4+o(1)}\sqrt{Nr} & Nr\le M,\\
 NrM^{5/4+o(1)} & Nr>M .
 \end{cases}
\]
We use $M^{3/4}\le N^{3/2}$ in the first case and $M^{1/4}\sqrt r\le N$ in the second.
\end{proof}

\paragraph{Factoring the Hessian increment.}
A rank-one change can already give an increment of rank $N$. For example, take $Q=I$, $Q'=I+e_1e_1^\top$ and $N$ matrices $B_1=e_1e_1^\top$, $B_i=e_1e_i^\top+e_ie_1^\top$ for $2\le i\le N$. The Hessian increment is $\diag(3,2,\ldots,2)$.

Let $Q,Q'\succ0$, and write $\Delta=Q'-Q=VW^\top$ with $V,W\in\R^{N\times r}$. By symmetry of $\Delta$ we also have $\Delta=WV^\top$. Then
\begin{align}
 \mathcal H(Q')_{ik}-\mathcal H(Q)_{ik} &=\tr[\Delta B_iQ'B_k]+\tr[Q B_i\Delta B_k]\notag\\
 &=\tr[\Delta B_i(Q'+Q)B_k]\notag\\
 &=\langle (Q'+Q)B_iV,B_kW\rangle_F . \label{eq:hessian_increment}
\end{align}
The second equality follows by transposing the second trace and cycling the factors. The last uses $\Delta=WV^\top$. When $\Delta\succeq0$ we may take $W=V$. In that case the increment is the Gram of the matrices $(Q'+Q)^{1/2}B_iV$. We use this special case in Appendix~\ref{sec:input_sparsity}.

\begin{algorithm}[!ht]
\small
\caption{Structured Hessian and inverse update}
\label{alg:large_m_hessian}
\begin{algorithmic}[1]
\Procedure{StructuredHessianUpdate}{$Q,Q',\{B_j\}_{j\in[p]},\widetilde H,G$}\Comment{Lemma~\ref{lem:large_m_hessian}}
 \State Compute a rank factorization $Q'-Q=VW^\top$ with $r$ columns.
 \If{$r=0$}
  \State \Return $(\widetilde H,G)$.
 \EndIf
 \State $q\gets Nr$. Compute $B_jV$ and $B_jW$ for all $j$ by stacked products.
 \State Form $(U_1)_{j,:}=\ve((Q'+Q)B_jV)^\top$ and $(U_2)_{j,:}=\ve(B_jW)^\top$.
 \State $\widetilde H'\gets\widetilde H+U_1U_2^\top$.
 \If{$q\le p$}
  \State $K\gets I_q+U_2^\top G U_1$.
  \State $G'\gets G-GU_1K^{-1}U_2^\top G$.
 \Else
  \State $G'\gets(\widetilde H')^{-1}$.
 \EndIf
 \State \Return $(\widetilde H',G')$.
\EndProcedure
\end{algorithmic}
\end{algorithm}

\Needspace{11\baselineskip}
We use the Woodbury identity when $Nr\le p$ and invert directly otherwise. In either case, the cost bound for updating the Hessian and its inverse has the $\sqrt r$ dependence needed to apply Lemma~\ref{lem:large_m_path}.

\begin{lemma}[Cost of a Hessian update]
\label{lem:large_m_hessian}
We use the notation of Definition~\ref{def:large_m_instance}. Let $Q,Q'\succ0$ and $r=\rank(Q'-Q)$. Suppose we are given $\widetilde H=\mathcal H(Q)$ and $G=\widetilde H^{-1}$.
\begin{itemize}
\item[(a)] For $r\ge1$, \proc{StructuredHessianUpdate} in Algorithm~\ref{alg:large_m_hessian} constructs $U_1,U_2\in\mathbb R^{p\times Nr}$ in $MN^{2+o(1)}\sqrt r$ arithmetic operations. These factors satisfy $\mathcal H(Q')=\widetilde H+U_1U_2^\top$.
\item[(b)] The algorithm returns $\mathcal H(Q')$ and its inverse in a total of $MN^{2+o(1)}\sqrt r$ operations when $r\ge1$. For $r=0$, both matrices remain unchanged.
\end{itemize}
\end{lemma}
\FloatBarrier
\begin{proof}
\emph{Part (a).} Equation~\eqref{eq:hessian_increment} gives the asserted factorization. We compute $V,W$ by elimination in $O(N^3)$ operations. Forming all $B_jV$ and $B_jW$ uses two products of shape $(MN,N,r)$ after padding. Applying $Q'+Q$ to the concatenated $N\times pr$ block uses one product of shape $(N,N,Mr)$. Writing the rows costs $O(MNr)$. Hence the construction costs
\[
 O(N^3+\Tmat(MN,N,r)+\Tmat(N,N,Mr)+MNr) \le MN^{2+o(1)}\sqrt r,
\]
where the inequality uses Lemma~\ref{lem:large_m_products}(b), $M\ge N$, and $1\le r\le N$.

\emph{Part (b).} For $r=0$ there is nothing to update. Otherwise let $q=Nr$. By part (a), $\widetilde H'=\widetilde H+U_1U_2^\top=\mathcal H(Q')$ is positive definite since $Q'\succ0$ and the $B_j$ are independent. If $q>p$, we invert $\widetilde H'$ directly. If $q\le p$, the matrix $K=I_q+U_2^\top G U_1$ is nonsingular since $\det K=\det\widetilde H'/\det\widetilde H>0$. The Woodbury identity gives
\[
 (\widetilde H')^{-1}=G-GU_1K^{-1}U_2^\top G .
\]
In both cases forming $\widetilde H'$ costs $\Tmat(M,M,q)+O(M^2)$ operations up to constant factors. All products in the Woodbury formula have dimensions at most $(M,M,q)$ up to permutation. Thus Lemma~\ref{lem:large_m_products}(b) bounds their cost by $MN^{2+o(1)}\sqrt r$. In either case the matrix to invert has order $s=\min\{q,p\}$. For the possibly nonsymmetric $K$ we use $K^{-1}=(K^\top K)^{-1}K^\top$. Since $s\le M$ and $s\le Nr$, the inversion costs
\[
 s^{9/4+o(1)}\le M^{7/4+o(1)}\sqrt{Nr}\le MN^{2+o(1)}\sqrt r . \qedhere
\]
\end{proof}

\subsection{Recovery in the original coordinates}
\label{sec:large_m_primal_recovery}

At the end of the path we form the exact Hessian once. Solving the resulting system exactly ensures that the residual of the original equations is a multiple of the single vector $d$. This property is important even if the selected equations form a poorly conditioned basis.

\begin{lemma}[Primal and dual recovery]
\label{lem:large_m_recovery}
Suppose~\eqref{eq:intro_bounds} holds and the matrices selected in Definition~\ref{def:large_m_instance} span all $A_i$. Let $u=(v,z)$, $y=E_{\mathcal I}v$ and $S_u=\mathcal S(u)\succ0$. Suppose $t\ge200N/\epsilon$ and $\|g_t(u)\|_{H(u)^{-1}}\le\epsilon_N$. With $R=S_u^{-1}$ let
\[
 h=H(u)^{-1}g_t(u),\qquad \overline X=t^{-1}(R+R\A(h)R).
\]
Then $y$ and $X=\overline X_{[n]\times[n]}$ satisfy~\eqref{eq:intro_outputs}.
\end{lemma}
\begin{proof}
\emph{Exact augmented equations.} We write $U=R^{1/2}\A(h)R^{1/2}$. Since $\|U\|_F=\|h\|_{H(u)}\le\epsilon_N$, we have $\overline X=t^{-1}R^{1/2}(I_N+U)R^{1/2}\succ0$ and
\[
 q:=\langle S_u,\overline X\rangle =t^{-1}(N+\tr[U])\le(N+\sqrt N\epsilon_N)/t\le\epsilon/100 .
\]
The sign of the correction gives $\A^*(\overline X)=t^{-1}(\A^*(R)+H(u)h)=c$. By Lemma~\ref{lem:large_m_initialization}(a), all omitted augmented equations hold as well. Writing $x_z=\overline X_{n+1,n+1}$ and $w=\overline X_{N,N}$, we have
\begin{equation}\label{eq:large_m_recovery_residual}
 \mathcal M(X)+w d=b,\qquad \tr[X]+x_z-w/Z=\mu .
\end{equation}

\emph{One comparison for all the errors.} At the point $\bar y$ of~\eqref{eq:comparison_point} we have $S(\bar y)-\xi I\succeq\xi I$ and $2+d^\top\bar y\ge2-B\|d\|_1\ge3/2$ by Lemma~\ref{lem:large_m_initialization}(a). With $f=b^\top y+\mu z$,
\begin{align*}
 \xi\tr[X]+\tfrac32 w &\le \langle S_{\rm c}(\bar y,0),\overline X\rangle\\
 &=q+b^\top\bar y-f \le\OPT+3\epsilon/100-f .
\end{align*}
The equality uses~\eqref{eq:large_m_recovery_residual} on the full system. In particular $\bar y$ need not be supported on $\mathcal I$. Since $S(y)\succeq-zI$, we can apply~\eqref{eq:penalty_lower_bound} to obtain
\begin{equation}\label{eq:large_m_recovery_budget}
 \frac{\epsilon}{\xi}z+\xi\tr[X]+\tfrac32 w\le3\epsilon/100 .
\end{equation}

Since $z<\xi$, the original slack satisfies $S(y)\succ0$. Hence $\OPT\le b^\top y\le f\le\OPT+3\epsilon/100$. By~\eqref{eq:large_m_recovery_residual} and~\eqref{eq:large_m_recovery_budget},
\[
 \|\mathcal M(X)-b\|_1=w\|d\|_1 \le w/(2B)\le\epsilon/(100B).
\]
Finally, expanding the constant term in~\eqref{eq:large_m_augmented_slack} gives $q=f-\langle C,X\rangle-\xi\tr[X]+2w$. Consequently
\[
 \langle C,X\rangle\ge f-q-\xi\tr[X]\ge\OPT-4\epsilon/100.
\]
The first block $X$ is positive definite. This proves all the claims.
\end{proof}

\subsection{Algorithm and total running time}
\label{sec:large_m_total_time}

The first two steps of Algorithm~\ref{alg:large_m_sdp} use all $m$ constraint matrices. The Newton iterations use only the selected matrices.

\begin{algorithm}[!htb]
\small
\caption{SDPs with many constraints ($m\ge n$)}
\label{alg:large_m_sdp}
\begin{algorithmic}[1]
\Procedure{LargeConstraintSDP}{$A_1,\ldots,A_m,C,b,B,\rho,\epsilon,\beta$}
 \State Compute $\xi,\mu,Z,t_0,d$ on all $m$ rows by~\eqref{eq:penalty_parameters} and~\eqref{eq:large_m_starting_point}.
 \State Choose $\mathcal I$ by Lemma~\ref{lem:large_m_constraint_basis} with failure probability at most $\beta$.
 \State Form $\mathcal S,c,u_0$ as in Definition~\ref{def:large_m_instance}, with $N=n+2$ and $p=|\mathcal I|+1$.
 \State $u\gets u_0$, \quad $t\gets t_0$, \quad $S\gets\mathcal S(u)$, \quad $\widetilde S\gets S$.
 \State $Q\gets\widetilde S^{-1}$, \quad $\widetilde H\gets\mathcal H(Q)$, \quad $G\gets\widetilde H^{-1}$.
 \While{$t<200N/\epsilon$}
  \State $t\gets t(1+1/(2000\sqrt N))$, \quad $g\gets t c-\A^*(S^{-1})$.
  \State $u\gets u-Gg$, \quad $S\gets\mathcal S(u)$.
  \State $\widetilde S\gets\Call{RobustSlackUpdate}{S,\widetilde S,\epsilon_S}$. \Comment{Lemma~\ref{lem:large_m_path}(b)}
  \State $Q'\gets\widetilde S^{-1}$.
  \State $(\widetilde H,G)\gets\Call{StructuredHessianUpdate}{Q,Q',\{B_j\},\widetilde H,G}$. \Comment{Algorithm~\ref{alg:large_m_hessian}}
  \State $Q\gets Q'$.
 \EndWhile
 \State $H\gets\mathcal H(S^{-1})$, \quad $g\gets t c-\A^*(S^{-1})$, \quad $h\gets H^{-1}g$.
 \State $\overline X\gets t^{-1}(S^{-1}+S^{-1}\A(h)S^{-1})$. Write $u=(v,z)$.
 \State \Return $(E_{\mathcal I}v,\overline X_{[n]\times[n]})$.
\EndProcedure
\end{algorithmic}
\end{algorithm}

\FloatBarrier
\begin{proof}[Proof of Theorem~\ref{thm:large_m_sdp}]
\emph{Iterations.} The selected rows are independent on every outcome. Initially $g_{t_0}(u_0)=0$ by Lemma~\ref{lem:large_m_initialization}(a) and $\widetilde S=S$. By Lemmas~\ref{lem:large_m_path} and~\ref{lem:large_m_hessian}, at the start of each iteration and at termination,
\[
 S=\mathcal S(u)\succ0,\quad \|g_t(u)\|_{H(u)^{-1}}\le\epsilon_N,\quad
 (1-\epsilon_S)S\preceq\widetilde S\preceq(1+\epsilon_S)S,\quad G=\mathcal H(\widetilde S^{-1})^{-1}.
\]
Since $\kappa^{-O(1)}\le t_0\le1$ and $N=n+2$, the number of iterations is
\[
 T=\lceil \frac{\log(200N/(\epsilon t_0))}{\log(1+1/(2000\sqrt N))} \rceil=O(\sqrt n\log\kappa).
\]

\emph{Output guarantees.} By Lemma~\ref{lem:large_m_constraint_basis}, the selected rows span all $m$ rows with probability at least $1-\beta$. On this event the exact solve at $t\ge200N/\epsilon$ gives~\eqref{eq:large_m_recovery_residual} on the original equations. Lemma~\ref{lem:large_m_recovery} proves~\eqref{eq:intro_outputs}.

\emph{Cost after selection.} By Lemma~\ref{lem:large_m_initialization}(b), the two exact Hessian computations cost $N^2M^{5/4+o(1)}\le MN^{5/2+o(1)}$ in total. The final correction and the zero-padding of the dual vector cost $O(MN^2+m)$.

Each step costs $O(N^3+MN^2+M^2)=O(MN^2)$ apart from updating the Hessian and its inverse. This includes the slack update, the exact gradient and a rank factorization of $Q^+-Q$. Since $Q^+-Q=-Q^+(\widetilde S^+-\widetilde S)Q$, its rank is $r_j$ at step $j$. By Lemmas~\ref{lem:large_m_hessian} and~\ref{lem:large_m_path}(b), the cost of all iterations is at most
\[
 MN^{2+o(1)}(T+\sum_{j=1}^T\sqrt{r_j})
 \le TMN^{2+o(1)}\log^{3/2}N
 \le \bar m n^{5/2+o(1)}\log^{5/2}\kappa .
\]

\emph{Total cost.} Computing the starting data costs $O(mn^2)$. For $m\le n^2$, the cost of selecting a basis is $n^2m^{5/4+o(1)}\le mn^{5/2+o(1)}$. For $m>n^2$, the second term in the cost of Lemma~\ref{lem:large_m_constraint_basis} is covered by $\bar m n^{5/2+o(1)}$ up to logarithms, since $2\omega=9/2$ and $\bar m=n^2$. This proves~\eqref{eq:large_m_running_time}. The cost bound holds even when the selected rows fail to span. Since $T=\Omega(\sqrt n)$, the amortized cost including preprocessing and recovery is $\widetilde O(mn^{3/2}+\bar m n^{2+o(1)})$ per iteration.
\end{proof}

\subsection{Comparison of the dense SDP solvers}
We now combine Theorems~\ref{thm:rectangular_sdp} and~\ref{thm:large_m_sdp} with~\cite{sz26} to obtain a running time bound for every $m\ge1$. For $m=n^b$ with fixed $0\le b<1/2$, the bound of~\cite{sz26} gives a smaller exponent. We first show how to use that algorithm under~\eqref{eq:intro_bounds}, even when the constraint matrices are linearly dependent or have a nontrivial common kernel.

\begin{corollary}\label{cor:dense_runtime_regimes}
Let $n\ge2$, $m\ge1$, $0<\epsilon\le1$ and $0<\beta<1/2$. Under~\eqref{eq:intro_bounds}, there is a randomized algorithm that achieves~\eqref{eq:intro_outputs} with probability at least $1-\beta$. Up to a factor $n^{o(1)}\log^{O(1)}(\kappa/\beta)$, its total arithmetic cost is at most
\[
 \begin{cases}
 n^{9/4}+n^2m^{3/2} & 1\le m<\sqrt n,\\
 mn^{9/4} & \sqrt n\le m\le n,\\
 n^2m^{5/4} & n<m\le n^{3/2},\\
 \sqrt n\,m^{9/4} & n^{3/2}<m\le n^{8/5},\\
 mn^{5/2} & n^{8/5}<m<n^2,\\
 mn^2+n^{9/2} & m\ge n^2 .
 \end{cases}
\]
For $n=1$ the last bound applies to every $m\ge1$.
\end{corollary}
\begin{proof}
\emph{The case $m<\sqrt n$.} We apply~\cite[Theorem~17.1]{sz26} to the augmented pencil~\eqref{eq:augmented_pencil}. In fact this reduction works for all $m\le n$. There are $p=m+1$ variables and the order is $N=n+2m+2$. The coefficients are independent by Lemma~\ref{lem:exact_initialization}. The coefficient of $z$ acts as the identity on the first block and is nonzero on the two scalar entries for $z$. The coefficients of the $y_i$ cover the remaining coordinates. Thus the common kernel is trivial. The closed feasible set is bounded by $B'=4B+2Z$ in $\ell_\infty$ norm, so an optimum exists within this bound. Also $\Sp(u_0)\succeq I$.

We use failure probability $\beta/10$ and accuracy $\epsilon'=\epsilon/(1000(5B+2Z+1))$. Writing $\Sp(u)=\A(u)-C_0$, on success we obtain $\Sp(u)\succ0$, $X_{\rm p}\succeq0$, $\|e\|_1\le\epsilon'$ for $e=\A^*X_{\rm p}-c$, and $c^\top u-\langle C_0,X_{\rm p}\rangle\le2\epsilon'$. Consequently
\[
 q=\langle\Sp(u),X_{\rm p}\rangle =c^\top u-\langle C_0,X_{\rm p}\rangle+u^\top e \le (2+B')\epsilon'\le\epsilon/100 .
\]
The proof of Lemma~\ref{lem:primal_dual_recovery} starting at~\eqref{eq:comparison_gap_bound} uses only these bounds and positive semidefiniteness of $X_{\rm p}$. It therefore gives~\eqref{eq:intro_outputs} for $y$ and the first $n\times n$ block of $X_{\rm p}$.

The input scale of~\cite[Eq.~(15.2)]{sz26} is polynomial in $\kappa$, since $Z,\mu,B'$ and $1/\epsilon'$ are polynomial in $\kappa$. Using Fact~\ref{fact:rectangular_thresholds}, $N=O(n)$ and $p=m+1=O(m)$ in~\cite[Theorem~17.1]{sz26} gives the first bound. It also covers forming~\eqref{eq:augmented_pencil} by the initialization cost in the proof of Theorem~\ref{thm:rectangular_sdp}.

\emph{The remaining cases.} We use Theorem~\ref{thm:rectangular_sdp} for $\sqrt n\le m\le n^{8/5}$. At $m=n^{8/5}$ the terms $\sqrt n\,m^{9/4}$ and $mn^{5/2}$ agree. For $m>n^{8/5}$ we use Theorem~\ref{thm:large_m_sdp}. Substituting $\min\{m,n^2\}=m$ below $n^2$ and $\min\{m,n^2\}=n^2$ above it gives the last two bounds.
\end{proof}
\section{Even faster SDP solver for sparse constraint matrices}
\label{sec:input_sparsity}

We prove Theorem~\ref{thm:intro_sparse} for $c_*n\le m\le n$, where $c_*>0$ is a fixed constant. The constraint matrices are given as lists of nonzero entries. Our algorithm uses the logarithmic barrier. To construct a sampled reference Hessian, we apply each constraint matrix to $\widetilde O(\sqrt n)$ vectors.

The solver follows the logarithmic-barrier path for $O(\sqrt n\log\kappa)$ short steps. It solves the Newton systems by preconditioned conjugate gradients. Each Hessian application uses $O(\sigma+n)$ coefficient operations and a constant number of dense matrix products of order $O(n)$. A reference Hessian is available at the start of each epoch of $r$ iterations. The initial reference is diagonal. We obtain each subsequent one by sampling. In the reference coordinates the current inverse slack $K$ has divergence $\Phi(K)=\tr[K+K^{-1}-2I]=O(r^2)$. We make a positive low-rank change to the reference inverse slack and form the resulting positive Hessian increment exactly. This increment may have full rank. Small eigenvalues are handled by a reciprocal preconditioner. With square blocking, the rank of the change to the inverse slack and the number of conjugate-gradient iterations are both $\widetilde O(1+r^{8/5})$. A rectangular product allows a larger rank and fewer iterations. Balancing these costs against the cost of renewing the reference gives the two bounds of Theorem~\ref{thm:sparse_sdp_solver}.

Section~\ref{sec:sparse_hessian_sampling} builds a reference Hessian by sampling, Section~\ref{sec:sparse_reference_energy} compares the reference with the current Hessian along approximate centers, and Section~\ref{sec:sparse_reciprocal} solves each Newton system by conjugate gradients with a reciprocal preconditioner that stays fixed throughout the solve. Section~\ref{sec:sparse_steps} controls the short steps and gives initialization and primal recovery, and Section~\ref{sec:sparse_solver_time} proves the total running time.

\subsection{Input model and output guarantees}
The sparsity parameter counts the original coefficients before any change of coordinates.

\begin{definition}[Sparse input]
\label{def:sparse_parameters}
Let $A_1,\ldots,A_m,C\in\mathbb S^n$, $b\in\mathbb R^m$, and $1\leq m\leq n$. We define
\[
 S(y):=\sum_{i=1}^m y_iA_i-C,\qquad \mathcal M(X):=(\tr[A_iX])_{i=1}^m,\qquad \operatorname{OPT}:=\inf_{S(y)\succeq0}b^\top y.
\]
The matrices $A_1,\ldots,A_m$ are given as lists of nonzero entries. The matrix $C$ may be dense. We write $\sigma:=\sum_i\operatorname{nnz}(A_i)$. Running times count exact real arithmetic, comparisons, positive scalar square roots, and independent standard Gaussian samples, each at unit cost. In running-time bounds, square matrix costs such as $n^\omega$ and $k^\omega$ suppress arbitrarily small positive exponent slack. For every fixed $\delta>0$, we choose fixed algorithms with costs $O_\delta(n^{\omega+\delta})$ and $O_\delta(k^{\omega+\delta})$, respectively. The rectangular costs $\Tmat$ keep the chosen implementations. The notation $\widetilde O$ suppresses polynomial factors in logarithms of the dimensions, reciprocal failure probability, total call count, and reciprocal local accuracy.
\end{definition}

\begin{definition}[Promises and required outputs]
\label{def:sparse_guarantees}
For the data in Definition~\ref{def:sparse_parameters}, suppose that $B\ge1$ and $\rho>0$ are given and satisfy~\eqref{eq:intro_bounds} for the original instance. Let $0<\epsilon\le1$ and $0<\beta<1/2$, and define $\kappa$ as in Theorem~\ref{thm:dense_square_sdp}. An algorithm \emph{solves the instance} if it returns a pair $(y,X)$ satisfying~\eqref{eq:intro_outputs} with probability at least $1-\beta$.
\end{definition}

In particular the original constraint matrices may be dependent or have a nontrivial common kernel. The independence needed below holds for the coefficients of the augmented pencil~\eqref{eq:augmented_pencil}.

\subsection{Sparse Hessian sampling for the logarithmic barrier}
\label{sec:sparse_hessian_sampling}
We first show how to sample the Hessian of the logarithmic barrier using products of the constraint matrices with thin matrices.

\begin{definition}[Logarithmic-barrier data]
\label{def:sparse_logdet}
In this appendix $Q$ denotes the inverse slack and $\mathsf H(Q)$ the Hessian. In Sections~\ref{sec:main_algorithm}--\ref{sec:oracle_running_time} the corresponding symbols are $R$ and $Q(u)$. An epoch has $r$ iterations here, and the numbers $H$ and $K$ of Section~\ref{sec:reference_maintenance} are not used: below, $K$ is an inverse slack in reference coordinates. Let $B_1,\ldots,B_p\in\mathbb S^N$ be linearly independent, and let $S(u):=\sum_i u_iB_i-C_0\succ0$. Let $c\in\mathbb R^p$ be the objective and $t>0$ the barrier parameter. We define
\[
 \A(v):=\sum_i v_iB_i,\qquad \A^*(X):=(\tr[B_iX])_{i=1}^p,\qquad Q:=S(u)^{-1},
\]
\[
 F(u):=-\log\det S(u),\qquad \mathsf H(Q)_{ij}:=\tr[QB_iQB_j],\qquad g_t(u):=tc-\A^*(Q).
\]
Write $\sigma_0:=\sum_i\operatorname{nnz}(B_i)$. In the cost bounds below we assume $p=\Theta(N)$. Let
\[
 \mathsf W_N:=\sigma_0\sqrt N+ \sqrt N \Tmat(N,N,\lceil\sqrt N\rceil), \qquad \mathsf G_N:=\sigma_0+\Tmat(N,N,N).
\]
We use fixed square multiplication routines and allow column blocking by the thin product in $\mathsf W_N$. In particular $\mathsf G_N=O(\mathsf W_N)$. The same square cost, up to logarithms, covers the operations of Section~\ref{sec:mathematical_preliminaries}, including diagonalization at inverse-polynomial accuracy. The multiplication costs include fixed positive exponent slack when specialized numerically. Arithmetic, square roots, comparisons, and independent standard Gaussian samples have unit cost, as in Definition~\ref{def:sparse_parameters}.
\end{definition}

We will use the following estimate for independent positive semidefinite samples. The blocks may have very different traces. By bounding the variance of their \emph{sum}, we avoid dividing the accuracy by the number of blocks.

\begin{lemma}[Sampling with different block sizes]\label{lem:sparse_block_sampling}
Let $Y_{js}\in\mathbb S^\ell$ be independent positive semidefinite matrices with $\E Y_{js}=R_j$ and $\sum_jR_j\preceq3I$. Suppose that for $a_j\ge0$ and $H\ge 2+\ell+\sum_j(1+a_j)$,
\[
 \Pr[\|Y_{js}\|_{\op}>a_j t^2]\le H e^{-t}\qquad(t\ge1).
\]
For $0<\alpha,\zeta<1/2$ let
\[
 \tau=C\log(H/(\alpha\zeta)),\qquad k_j=\lceil C_0(1+a_j)\tau^3/\alpha^2\rceil .
\]
For sufficiently large absolute constants $C_0,C$, with probability at least $1-\zeta$,
\[
 \|\sum_j\frac1{k_j}\sum_{s=1}^{k_j}Y_{js}-\sum_jR_j\|_{\op} \le\alpha .
\]
\end{lemma}
\begin{proof}
In the analysis let $X_{js}=Y_{js}/k_j$ if $\|Y_{js}\|_{\op}\le a_j\tau^2$ and zero otherwise. Thus $0\preceq X_{js}\preceq L I$ for $L=\alpha^2/(C_0\tau)$. The centered summands have norm at most $L$, and
\[
 \sum_{j,s}\E[(X_{js}-\E X_{js})^2] \preceq\sum_{j,s}\E[X_{js}^2] \preceq L\sum_{j,s}\E X_{js}\preceq3LI .
\]
By Fact~\ref{fact:matrix_freedman}, the centered sum has norm at most $\alpha/2$ except with probability $\zeta/2$. Integrating the tail above $a_j\tau^2$ bounds the bias in block $j$ by $H a_j(\tau^2+2\tau+2)e^{-\tau}$. The probability of any truncation is at most $H e^{-\tau}\sum_j k_j$. We choose $C_0$ first, then $C$. Since $\sum_j k_j=O(C_0H\tau^3/\alpha^2)$, the total bias is at most $\alpha/2$ and the truncation probability is at most $\zeta/2$.
\end{proof}

\paragraph{A Gaussian Gram estimate.}
For matrices $F_i\in\R^{a\times b}$, $i\in[p]$, we write $\operatorname{Gram}(F_i)=(\langle F_i,F_j\rangle_F)_{ij}$. Suppose $\operatorname{Gram}(F_i)\preceq3I$. If $z$ is a standard Gaussian vector in $\R^b$, the matrix $X(z)=[F_1z\ \cdots\ F_pz]$ satisfies
\[
 \E[X(z)^\top X(z)]=\operatorname{Gram}(F_i),\qquad \E[X(z)X(z)^\top]=\sum_iF_iF_i^\top.
\]
Let $v$ bound the operator norms of both expectations. By the matrix Gaussian series bound~\cite[Theorem~4.1.1]{tropp15}, $\Pr[\|X(z)\|_{\op}^2>2vt]\le(a+p)e^{-t}$. We apply Lemma~\ref{lem:sparse_block_sampling} with one block, $Y=X(z)^\top X(z)$ and $a_1=2v$. It follows that for a standard Gaussian matrix $Z$ with $k=\widetilde O((1+v)/\alpha^2)$ columns,
\begin{equation}\label{eq:sparse_gram_error}
 \|\operatorname{Gram}(F_iZ/\sqrt k)-\operatorname{Gram}(F_i)\|_{\op} \le\alpha
\end{equation}
with the prescribed failure probability. This is the estimate of~\cite[Lemma~7.9]{sz26} up to logarithmic factors. In all applications we use known upper bounds on $v$ and $H$, including when conditioning on previous samples.

The sampler normalizes in the coefficient space. We analyze the Gram of the whitened matrices through products with thin matrices. We first show how to refine an approximation to a regularized Hessian and then use the same procedure with decreasing regularization to approximate the Hessian itself.

\begin{lemma}[Warm Hessian and ridge construction]
\label{lem:sparse_warm_hessian}
Let the data be as in Definition~\ref{def:sparse_logdet}. Both statements hold for any $0<\zeta<1/10$.
\begin{itemize}
\item[(a)] Given $P\succ0$, $\Gamma\succeq0$ with $P/2\preceq\mathsf H(Q)+\Gamma\preceq2P$, one can construct $\widehat H$ satisfying
\[
 (15/16)(\mathsf H(Q)+\Gamma)\preceq\widehat H\preceq(17/16)(\mathsf H(Q)+\Gamma)
\]
with probability at least $1-\zeta$, in $\widetilde O(\mathsf W_N)$ arithmetic operations. Logarithmic factors include $\log(1/\zeta)$. The run has a fixed work cap.
\item[(b)] Given $T\succ0$ and known $0<a\leq b$ with $aT\preceq\mathsf H(Q)\preceq bT$, one can construct $P_*$ satisfying
\[
 (3/4)\mathsf H(Q)\preceq P_*\preceq(5/4)\mathsf H(Q)
\]
in $\widetilde O(\mathsf W_N\log(2b/a))$ operations, with probability at least $1-\zeta$ and a fixed work cap.
\end{itemize}
\end{lemma}
\begin{proof}
We first prove (a). After normalizing by $P$, it suffices to estimate a Gram matrix to a small constant additive error. The obstacle is that its second moment on the matrix side can be concentrated on a few directions. We identify a subspace of dimension $\widetilde O(\sqrt p)$ containing these directions up to a bounded compression. The resulting three blocks admit different sampling rates, and their feature rows together number only $\widetilde O(p)$. For (b) we apply (a) successively with decreasing ridges.

\paragraph{Part (a). The normalized target.}
We compute $J$ and $L$ with $JS(u)J^\top=I$ and $P^{-1}=LL^\top$. For the analysis, we define
\[
 V_i:=\sum_jL_{ji}JB_jJ^\top,\qquad R_{ij}:=\tr[V_iV_j],\qquad D:=\sum_iV_i^2.
\]
Since $Q=J^\top J$, we have $R=L^\top\mathsf H(Q)L$. The assumption $\mathsf H(Q)+\Gamma\preceq2P$ and $L^\top PL=I$ give
\[
 0\preceq R\preceq L^\top(\mathsf H(Q)+\Gamma)L\preceq2I, \qquad \tr[D]=\tr[R]\leq2p.
\]
We do not form the matrices $V_i$. We construct a feature matrix whose Gram matrix approximates $R$ to a constant additive error. Finally we add $\Gamma$ exactly in the original coefficient coordinates.

\emph{A deflating subspace.} To apply~\eqref{eq:sparse_gram_error} directly to the $V_i$ we would have to allow $v$ as large as $\|D\|_{\op}$, which can be of order $p$. We first find a subspace on whose orthogonal complement this quantity drops to $O(\sqrt p)$. Let $r=\lceil\sqrt p\rceil$ and $\mu=p/r$. We draw $q=\widetilde O(r)$ independent pairs $g\sim\mathcal N(0,I_p)$, $z\sim\mathcal N(0,I_N)$ and form
\[
 w:=V_gz,\qquad V_g:=\sum_ig_iV_i.
\]
Let $\widehat D$ be the average of $ww^\top$. Since $\E[ww^\top\mid g]=V_g^2$ and $\E[V_g^2]=\sum_iV_i^2$, we have $\E[\widehat D]=D$. To control the error, observe that $\|V_g\|_F^2=g^\top Rg\le2\|g\|_2^2$. We apply Fact~\ref{fact:gaussian_norms} first to $g$ and then, conditional on $g$, to $V_gz$. For an absolute constant $C_1$,
\[
 \Pr[\|w\|_2^2>C_1pt^2]\le 4e^{-t}\qquad(t\ge1).
\]
Let $T=(D+\mu I)^{-1/2}$ for the analysis only. The positive semidefinite matrix $Tww^\top T$ has mean $TDT\preceq I$ and norm at most $\|w\|_2^2/\mu$. Lemma~\ref{lem:sparse_block_sampling} with one block, $a_1=C_1p/\mu=C_1r$ and accuracy $1/4$ gives
\[
 \|T(\widehat D-D)T\|_{\op}\le1/4,\qquad \tr[\widehat D]\le C_1p\tau^2
\]
with the prescribed probability. For the trace bound we use a union bound over the $q$ events $\|w\|_2^2>C_1p\tau^2$ and give it its own share of the failure probability. The algorithm checks this bound and stops on failure. Undoing the normalization gives $D-\widehat D\preceq(D+\mu I)/4$, hence
\[
 D\preceq\tfrac43\widehat D+\tfrac13\mu I\preceq2\widehat D+\mu I.
\]

We compute an exact orthonormal basis $U=[u_1\ \cdots\ u_h]$ of the sample span and let $\Pi:=I-UU^\top$. This uses rank determination and Cholesky on a nonsingular Gram submatrix with square roots only. Ordinary elimination on the $N$ by $q$ sample matrix also costs $\widetilde O(N^2)$. Since $\widehat D$ is supported on the sample span, $\Pi\widehat D\Pi=0$, and the last display gives
\[
 h\leq q=\widetilde O(\sqrt p),\qquad \Pi D\Pi\preceq\mu I,
\]
and, for $a_j:=2u_j^\top\widehat D u_j+\mu$,
\[
 a_j\ge u_j^\top D u_j,\qquad \sum_j a_j=2\tr[\widehat D]+h\mu=\widetilde O(p).
\]

\emph{Three blocks.} We fix a sufficiently small absolute constant $\alpha>0$, for example $\alpha=1/1024$. Splitting each $V_i$ by $UU^\top+\Pi=I$, we have
\[
 R=\operatorname{Gram}(U^\top V_iU) +2\operatorname{Gram}(\Pi V_iU) +\operatorname{Gram}(\Pi V_i\Pi),
\]
because the two mixed terms $\tr[U^\top V_i\Pi V_kU]$ and $\tr[\Pi V_iUU^\top V_k\Pi]$ are equal. We compute the first term exactly.

\emph{The mixed block.} We write $\operatorname{Gram}(\Pi V_iU)=\sum_jR_j$, where $(R_j)_{ik}=(\Pi V_iu_j)^\top(\Pi V_ku_j)$. For each $j$ sample independent standard Gaussian vectors $y$ and use the feature vector $f=(y^\top\Pi V_iu_j)_{i\in[p]}$. Its covariance is $R_j$ and
\[
 \tr[R_j]=\sum_i\|\Pi V_iu_j\|_2^2\le u_j^\top Du_j\le a_j, \qquad \sum_jR_j\preceq R/2\preceq I .
\]
By Fact~\ref{fact:gaussian_norms}, $\Pr[\|ff^\top\|_{\op}>8a_j t]\le e^{-t}$ for $t\ge1$. Thus Lemma~\ref{lem:sparse_block_sampling}, with bounds $8a_j$, gives error at most $\alpha$ for the mixed Gram matrix, using $k_j=\widetilde O(1+a_j)$ samples for each $j$, or $\widetilde O(p)$ in total.

\emph{The tail block.} We let $C_i:=\Pi V_i\Pi$ and $D_C:=\sum_iC_i^2$. Then
\[
 D_C\preceq\Pi D\Pi\preceq\mu I,\qquad \tr[D_C]\leq2p.
\]
Choose a standard Gaussian matrix $Z$ with $k=\widetilde O(\mu+1)$ columns. By~\eqref{eq:sparse_gram_error} with $v=\max\{2,\mu\}$, $F_i:=C_iZ/\sqrt k$ preserve the Gram matrix to error $\alpha$. For this same $Z$, the Gaussian series bound of~\cite[Theorem~4.1.1]{tropp15} applied to $D_C^{1/2}Z/\sqrt k$ gives
\begin{align*}
 \|\sum_iF_i^\top F_i\|_{\rm op} &=\|Z^\top D_CZ/k\|_{\rm op}\leq\widetilde O(\mu+p/k)=\widetilde O(\mu+1),
\end{align*}
where the second step uses $\|D_C\|_{\rm op}\le\mu$ and $\tr[D_C]\le2p$, and the third step uses the choice $k\ge\mu+1$ and $p/\mu=r=O(\mu+1)$. We take a union bound for the two events in $Z$. Conditional on a realization satisfying both bounds, we take a fresh left Gaussian matrix $\Omega$ with $s=\widetilde O(\mu+1)$ columns. Since $\operatorname{Gram}(F_i^\top)=\operatorname{Gram}(F_i) \preceq(2+\alpha)I$, we may now apply~\eqref{eq:sparse_gram_error} to the $F_i^\top$. The features $\Omega^\top C_iZ/\sqrt{sk}$ add error at most $\alpha$ and there are $sk=\widetilde O(p)$ of them.

The mixed block enters $R$ with weight two, so the three blocks together have Gram error at most $2\alpha+2\alpha=4\alpha$.

\emph{Cost from the sparse input.} To find the subspace, we use $q=\widetilde O(\sqrt N)$ right vectors $J^\top z$ and coefficient vectors $Lg$. For each pair, we form all $B_iJ^\top z$ by sparse matrix--vector products and combine them with that sample's coefficient vector. This costs $\widetilde O(\sigma_0\sqrt N+Np\sqrt N)$, besides batched whitening. In particular, we never apply every coefficient combination to every right vector.

For the head and mixed blocks, we compute all $B_iJ^\top U$ in one batch of sparse matrix products. The head uses left vectors $J^\top U$. For mixed column $u_j$ the left vectors are $J^\top\Pi y$. We multiply the $k_j$ by $N$ matrix of their transposes by the $N$ by $p$ matrix with columns $B_iJ^\top u_j$. Partitioning the left factor into blocks of $\lceil\sqrt N\rceil$ rows gives a cost of
\[
 O(1+k_j/\sqrt N)\,\Tmat(N,N,\lceil\sqrt N\rceil).
\]
Summing over $j$ and using $h+\sum_jk_j/\sqrt N=\widetilde O(\sqrt N)$, we get $\widetilde O(\sqrt N\,\Tmat(N,N,\lceil\sqrt N\rceil))$. We compute the exact head in the same way. For the tail, we apply the coefficients to $J^\top\Pi Z$ and use a thin product with $(J^\top\Pi\Omega)^\top$ for each right vector. All projections and changes of coordinates act on arrays of total width $\widetilde O(N)$. These operations cost $\widetilde O(\mathsf W_N)$.

\emph{Output and failure probability.} We form the feature array in the original coefficient coordinates. The exact block is stacked with the mixed and tail features, scaling the mixed rows from block $j$ by $\sqrt{2/k_j}$ and the tail by $1/\sqrt{sk}$. Right multiplication by $L$ would give the normalized features analyzed above. We can omit this multiplication. The Gram matrix $\widetilde H$ of the unnormalized $\widetilde O(p)$ by $p$ array costs $\widetilde O(\Tmat(N,N,N))$, absorbed by $\mathsf W_N$ by column blocking. We return $\widehat H=\widetilde H+\Gamma$. We have
\[
 \|L^\top(\widetilde H-\mathsf H(Q))L\|_{\rm op}\leq4\alpha, \qquad L^\top(\mathsf H(Q)+\Gamma)L\succeq\tfrac12I.
\]
Since $\widehat H-(\mathsf H(Q)+\Gamma)=\widetilde H-\mathsf H(Q)$, these two bounds give
\[
 (1-8\alpha)(\mathsf H(Q)+\Gamma)\preceq\widehat H \preceq(1+8\alpha)(\mathsf H(Q)+\Gamma),
\]
and $8\alpha\le1/16$ gives the claimed relative bound. Each sample count has a worst-case cap from the trace bounds above. The algorithm terminates if a cap or a required positive factorization fails, and we allocate the failure budget among the finitely many sampling stages. This proves part (a), including the cost on unsuccessful histories.

\paragraph{Part (b). Decreasing the ridge.}
We start with the ridge $\lambda_0:=b$ and $P_0:=bT$. Since $\mathsf H(Q)\preceq bT$, we have
\[
 P_0\preceq\mathsf H(Q)+\lambda_0T\preceq2P_0,
\]
so $P_0$ is a valid input of Part~(a) with $\Gamma=\lambda_0T$.

At stage $s$, we apply Part~(a) with $P=P_s$ and $\Gamma=\lambda_sT$, let $P_{s+1}$ be its output, and let $\lambda_{s+1}:=\frac34\lambda_s$. Since $\frac34(\mathsf H(Q)+\lambda_sT)\preceq\mathsf H(Q)+\lambda_{s+1}T \preceq\mathsf H(Q)+\lambda_sT$, Part~(a) gives
\[
 \tfrac{15}{16}(\mathsf H(Q)+\lambda_{s+1}T)\preceq P_{s+1} \preceq\tfrac{17}{12}(\mathsf H(Q)+\lambda_{s+1}T).
\]
Hence $P_{s+1}$ is a valid factor-two input for the next stage.

We stop after the first stage with $\lambda_s\leq a/16$. Then $\lambda_sT\preceq\frac1{16}\mathsf H(Q)$, and the output satisfies
\[
 \tfrac{15}{16}\mathsf H(Q)\preceq P_{s+1} \preceq\tfrac{17}{16}(1+\tfrac1{16})\mathsf H(Q) =(\tfrac{17}{16})^2\mathsf H(Q),
\]
which lies in the stated interval. The ridge decreases from $b$ to $a/16$ by factors $3/4$, so there are $O(\log(2b/a))$ stages. We divide $\zeta$ among their predetermined number of calls. This proves Part~(b).
\end{proof}

\Needspace{12\baselineskip}
\subsection{Reference Hessians along approximate centers}
\label{sec:sparse_reference_energy}
We fix a reference point $u_b$ at the start of an epoch, with $Q_b=S(u_b)^{-1}=J_b^\top J_b$. Thus $J_bS(u_b)J_b^\top=I$. Both $J_b$ and our Hessian approximation $P_b$ stay fixed throughout the epoch. The following lemma compares the current Hessian with $P_b$ throughout the epoch, so that we can use $P_b$ to construct the next reference.

\begin{lemma}[Reference comparison]\label{lem:sparse_center_energy}
Let $u_b,u$ have Newton decrements at most $1/100$ for the same objective and parameters $t_b,t$, separated by at most $r\le\sqrt N$ increases of the factor $1+1/(2000\sqrt N)$. Suppose the pencil has bounded open domain. We let
\[
 K=(J_b S(u)J_b^\top)^{-1}.
\]
Then $Q=J_b^\top KJ_b$ and
\begin{equation}\label{eq:sparse_reference_energy}
 \Phi(K):=\tr[K+K^{-1}-2I]\le\Lambda:=4(1+r^2).
\end{equation}
If $P_b$ is a relative-$1/4$ approximation to $\mathsf H(Q_b)$, then
\begin{equation}\label{eq:sparse_hessian_comparison}
 \frac{4}{5(\Lambda+2)^2}P_b\preceq\mathsf H(Q) \preceq\frac43(\Lambda+2)^2P_b .
\end{equation}
\end{lemma}
\begin{proof}
The identity for $Q$ follows by inversion. The left side of~\eqref{eq:sparse_reference_energy} is $E_{S(u_b)}(S(u))$ by congruence invariance and the identity $\Phi(K)=\Phi(K^{-1})$. We apply Lemma~\ref{lem:endpoint_comparison} with order $N$. Every eigenvalue of $K$ lies in $[(\Lambda+2)^{-1},\Lambda+2]$. Thus $(\Lambda+2)^{-1}Q_b\preceq Q\preceq(\Lambda+2)Q_b$. Applying this comparison to both factors in the Hessian quadratic form gives~\eqref{eq:sparse_hessian_comparison} using $\tfrac45P_b\preceq\mathsf H(Q_b)\preceq\tfrac43P_b$.
\end{proof}

The next identity is used to add positive corrections for the large eigenvalues of $K$. The change of \emph{inverse slack} has low rank. The positive Hessian increment may have full rank, but its factorization gives two rectangular products.

\begin{lemma}[Positive Hessian increments]
\label{lem:sparse_positive_hessian}
Let $B_i$ and $\mathsf H$ be as in Definition~\ref{def:sparse_logdet}. Let $Q_b\succ0$, $V=[v_1\ \cdots\ v_h]$, and $Q_0:=Q_b+VV^\top$. For $Z_j:=[B_1v_j\ \cdots\ B_pv_j]$,
\[
 \mathsf H(Q_0)-\mathsf H(Q_b) =\sum_{j=1}^h Z_j^\top(Q_b+Q_0)Z_j\succeq0.
\]
For $h\ge1$ this increment can be formed in
\[
 O(\sigma_0h+Nph+\Tmat(N,N,ph)+\Tmat(p,p,Nh))
\]
operations. For $h=0$ it is zero. If $P_b$ is a relative-$1/4$ approximation to $\mathsf H(Q_b)$, then $M_0:=P_b+\mathsf H(Q_0)-\mathsf H(Q_b)$ satisfies
\[
 (3/4)\mathsf H(Q_0)\preceq M_0\preceq(5/4)\mathsf H(Q_0).
\]
\end{lemma}
\begin{proof}
\emph{The identity.} We apply~\eqref{eq:hessian_increment} with $Q'=Q_0$, $Q=Q_b$ and $W=V$. The $(i,k)$ entry is
\[
 \langle(Q_b+Q_0)B_iV,B_kV\rangle_F =\sum_{j=1}^h (B_iv_j)^\top(Q_b+Q_0)(B_kv_j).
\]
This gives the formula and proves positivity since $Q_b+Q_0\succ0$.

\emph{The cost.} For $h=0$ the increment is zero and we return $P_b$. Otherwise forming $Q_0$ costs $O(N^2h)=O(Nph)$ since $p=\Theta(N)$. We compute all $B_iv_j$ by sparse matrix--vector products at cost $O(\sigma_0h)$ and write the matrices $Z_j$ at cost $O(Nph)$. We multiply the concatenation of the $Z_j$ once by $Q_b+Q_0$, which is a product of shape $(N,N,ph)$. The final contraction is a $p$ by $Nh$ times $Nh$ by $p$ product. These operations give the asserted cost.

\emph{The comparison.} Let $\Delta:=\mathsf H(Q_0)-\mathsf H(Q_b)\succeq0$. Adding $\Delta$ to $\frac34\mathsf H(Q_b)\preceq P_b\preceq\frac54\mathsf H(Q_b)$ gives
\[
 \tfrac34\mathsf H(Q_0)\preceq\tfrac34\mathsf H(Q_b)+\Delta\preceq M_0 \preceq\tfrac54\mathsf H(Q_b)+\Delta\preceq\tfrac54\mathsf H(Q_0),
\]
where the outer steps use $\Delta\succeq0$. This proves the lemma.
\end{proof}

\subsection{A reciprocal preconditioner}
\label{sec:sparse_reciprocal}
After correcting the large eigenvalues of $K$, we use a second Hessian to control the effect of the small eigenvalues on the number of conjugate-gradient iterations. Applying the resulting preconditioner requires only exact coefficient actions and a fixed polynomial approximation to an inverse.

\begin{lemma}[Reciprocal preconditioning]
\label{lem:sparse_reciprocal}
Let the data be as in Definition~\ref{def:sparse_logdet}, with $J_b$ invertible and $K\succ0$. Let $Q=J_b^\top KJ_b$, $Q_b=J_b^\top J_b$, and $\Phi(K)\leq\Lambda$ with $\Lambda\geq1$. Suppose $P_b$ is a relative-$1/4$ approximation to $\mathsf H(Q_b)$. For every $\tau\geq2$ and $\ell\geq8(\Lambda+2)$, the following statements hold.
\begin{itemize}
\item[(a)] A deterministic finite-accuracy spectral computation produces $Q_0=Q_b+VV^\top$ with $h:=\operatorname{rank}(V)\leq4(\Lambda+1)/\tau$ such that, for $T:=Q_0^{-1/2}QQ_0^{-1/2}$,
\[
 [2(\Lambda+2)]^{-1}I\preceq T\preceq2\tau I, \qquad \sum_{\lambda_i(T^{-1})>4}\lambda_i(T^{-1}) \leq8(\Lambda+1).
\]
The spectral computation costs $\widetilde O(\Tmat(N,N,N))$, with logarithmic dependence on $\Lambda$. The positive increment in Lemma~\ref{lem:sparse_positive_hessian} produces a matrix $M_0$ approximating $H_0:=\mathsf H(Q_0)$ within relative error $1/4$.
\item[(b)] Let $Q_d:=Q_0Q^{-1}Q_0$ and $H_d:=\mathsf H(Q_d)$. There is an explicitly specified, fixed, symmetric positive definite operator $B$ such that the eigenvalues of $B^{1/2}\mathsf H(Q)B^{1/2}$ are at least $1/2$, and all but at most $64(\Lambda+1)^2/\ell$ are at most $8\tau^2\ell$. Each application of $B$ costs $\widetilde O(\mathsf G_N)$, with logarithmic dependence on $\Lambda\tau$.
\item[(c)] The conjugate-gradient method with this fixed preconditioner $B$ solves $\mathsf H(Q)x=f$ to any fixed relative error in the energy norm in
\[
 \widetilde O(1+(\Lambda+1)^2/\ell+\tau\sqrt\ell)
\]
applications of exact Hessian and preconditioner operators. The number can be capped at $p$. Neither the exceptional eigenvalues nor their eigenvectors are needed by the algorithm.
\end{itemize}
\end{lemma}
\begin{proof}
We first absorb the large reported eigenvalues of $K$ into the reference $Q_0$. The resulting comparison matrix $T=Q_0^{-1/2}QQ_0^{-1/2}$ has largest eigenvalue at most $2\tau$, but it may still have small eigenvalues. For part (b), we handle these directions with the reciprocal operator $H_0^{-1}H_dH_0^{-1}$, which dominates $\mathsf H(Q)^{-1}$ by a Schur-complement argument. We count the eigenvalues of the preconditioned Hessian that remain large. For part~(c), we apply the conjugate-gradient bound for spectra with outliers.

\paragraph{Part (a). Correcting the large eigenvalues.}
For every eigenvalue $x$ of $K$, we have $x+x^{-1}-2\leq\Phi(K)\le\Lambda$, so
\[
 (\Lambda+2)^{-1}I\preceq K\preceq(\Lambda+2)I.
\]
Apply Lemma~\ref{lem:approximate_diagonalization} with $\delta_0=1/[100(\Lambda+2)]$ as the error. This gives an exactly orthogonal matrix $U$ in $\widetilde O(N^\omega)$ operations, with logarithmic dependence on $\Lambda$. We let $\widehat\lambda_i=u_i^\top K u_i$ and $\widehat K=U\diag(\widehat\lambda_i)U^\top$. Every Rayleigh quotient lies in $[(\Lambda+2)^{-1},\Lambda+2]$ and $\|K-\widehat K\|_{\op}\le\delta_0$, so
\[
 0.99\widehat K\preceq K\preceq1.01\widehat K,\qquad \Phi(\widehat K)\le\Phi(K)\le\Lambda .
\]
For the divergence inequality, we sum $(u_i^\top Ku_i)^{-1}\le u_i^\top K^{-1}u_i$ and use equality of the traces. This argument uses the computed diagonal in the orthogonal basis, regardless of eigenvalue gaps.

\emph{Selecting the large eigenvalues.} We let $I_+:=\{i:\widehat\lambda_i>\tau\}$ and define
\[
 K_0:=I+\sum_{i\in I_+}(\widehat\lambda_i-1)u_iu_i^\top, \qquad Q_0:=J_b^\top K_0J_b.
\]
For $x\geq2$, we have $x+x^{-1}-2=(x-1)^2/x\geq x/4$. Since $\tau\ge2$, each selected index contributes more than $\tau/4$ to $\Phi(\widehat K)$, and therefore
\[
 h=|I_+|\le\frac{4\Phi(\widehat K)}\tau\le\frac{4(\Lambda+1)}\tau.
\]
The columns of $V$ are $\sqrt{\widehat\lambda_i-1}\,J_b^\top u_i$ for $i\in I_+$, so that $Q_0=Q_b+VV^\top$.

\emph{Bounds on $T$.} The matrix $T=Q_0^{-1/2}QQ_0^{-1/2}$ has the eigenvalues of $K_0^{-1/2}KK_0^{-1/2}$. In the basis $U$, the matrix $K_0^{-1/2}\widehat KK_0^{-1/2}$ is diagonal, with entries $1$ on $I_+$ and $\widehat\lambda_i\in[(\Lambda+2)^{-1},\tau]$ elsewhere. The comparison $0.99\widehat K\preceq K\preceq1.01\widehat K$ therefore gives
\[
 [2(\Lambda+2)]^{-1}I\preceq T\preceq2\tau I.
\]
For the large eigenvalues of $T^{-1}$, the comparison $K\succeq0.99\widehat K$ and the min--max principle show that the $j$th largest eigenvalue of $T^{-1}$ is at most $1/0.99$ times the $j$th largest of the values $1$ (on $I_+$) and $\widehat\lambda_i^{-1}$ (off $I_+$). Hence each eigenvalue of $T^{-1}$ exceeding $4$ is matched with a distinct unselected $\widehat\lambda_i<1/2$ and is at most $2\widehat\lambda_i^{-1}$. Since $x^{-1}\leq4(x+x^{-1}-2)$ for $x<1/2$, we get
\[
 \sum_{\lambda_i(T^{-1})>4}\lambda_i(T^{-1}) \le2\sum_{\widehat\lambda_i<1/2}\widehat\lambda_i^{-1} \le8\Phi(\widehat K)\le8(\Lambda+1).
\]
The assertion about $M_0$ now follows from Lemma~\ref{lem:sparse_positive_hessian}. This proves part~(a).

\paragraph{Part (b). The reciprocal operator.}
For the analysis, we whiten the coefficients at $Q_0$. Let $G$ have columns $\operatorname{vec}(Q_0^{1/2}B_iQ_0^{1/2})$, so that $H_0=G^\top G$, and let $\mathcal F:=GH_0^{-1/2}$, which has orthonormal columns. Since $Q_0^{-1/2}QQ_0^{-1/2}=T$ and $Q_0^{-1/2}Q_dQ_0^{-1/2}=T^{-1}$, we have
\[
 C:=H_0^{-1/2}\mathsf H(Q)H_0^{-1/2} =\mathcal F^\top(T\otimes T)\mathcal F, \qquad D:=H_0^{-1/2}H_dH_0^{-1/2} =\mathcal F^\top(T^{-1}\otimes T^{-1})\mathcal F.
\]
These identities also hold after an orthogonal change between any two square-root whitenings. Since $(T\otimes T)^{-1}=T^{-1}\otimes T^{-1}$, the Schur complement of a positive matrix in a basis extending $\mathcal F$ gives $D\succeq C^{-1}$. Consequently, the ideal operator $B_*:=H_0^{-1}H_dH_0^{-1}$ satisfies
\[
 B_*=H_0^{-1/2}DH_0^{-1/2}\succeq H_0^{-1/2}C^{-1}H_0^{-1/2} =\mathsf H(Q)^{-1}.
\]

\emph{Counting the large eigenvalues.} Let $\theta_i$ be the eigenvalues of $T^{-1}$. By part~(a), $\max_i\theta_i\leq2(\Lambda+2)$. If $\theta_i\theta_j>\ell$, then $\theta_i>\ell/(2(\Lambda+2))\ge4$, and likewise $\theta_j>4$. Therefore
\begin{align*}
 |\{(i,j):\theta_i\theta_j>\ell\}| &\leq\ell^{-1}(\sum_{\theta_i>4}\theta_i)^2\\
 &\leq64(\Lambda+1)^2/\ell,
\end{align*}
where the first step uses $\theta_i\theta_j/\ell>1$ for each counted pair, and the second step uses part~(a). The eigenvalues of $T^{-1}\otimes T^{-1}$ are the products $\theta_i\theta_j$, and compression by $\mathcal F$ cannot increase the number of eigenvalues above $\ell$. Hence $D$ has at most $64(\Lambda+1)^2/\ell$ eigenvalues above $\ell$.

The ideal preconditioned Hessian $B_*^{1/2}\mathsf H(Q)B_*^{1/2}$ has the eigenvalues of $D^{1/2}CD^{1/2}$. Since $D\succeq C^{-1}$, these eigenvalues are at least one. Since $T\preceq2\tau I$, we have $C\preceq4\tau^2I$, and hence $D^{1/2}CD^{1/2}\preceq4\tau^2D$. By the min--max principle, at most $64(\Lambda+1)^2/\ell$ of these eigenvalues exceed $4\tau^2\ell$.

\emph{A fixed polynomial implementation.} We implement a sufficiently accurate fixed inverse of $H_0$. We factor $M_0=L_0L_0^\top$, let $\widetilde H_0:=L_0^{-1}H_0L_0^{-\top}$, and let
\[
 Z:=L_0^{-\top}(\frac12\sum_{i=0}^j(I-\widetilde H_0/2)^i)L_0^{-1}, \qquad B:=ZH_dZ.
\]
Since $\frac34H_0\preceq M_0\preceq\frac54H_0$, the eigenvalues of $\widetilde H_0$ lie in $[4/5,4/3]$, so those of $I-\widetilde H_0/2$ lie in $[1/3,3/5]$. We choose the smallest nonnegative integer $j$ such that $(3/5)^{j+1}\leq\delta_{\rm inv}:=1/[100\tau(\Lambda+2)]$. By the geometric-series identity
\[
 \frac12\sum_{i=0}^j(I-\widetilde H_0/2)^i=\widetilde H_0^{-1}(I-(I-\widetilde H_0/2)^{j+1}),
\]
we have $Z\succ0$, and $H_0^{1/2}ZH_0^{1/2}$ has the eigenvalues of $I-(I-\widetilde H_0/2)^{j+1}$. Hence
\[
 \|I-H_0^{1/2}ZH_0^{1/2}\|_{\rm op}\leq\delta_{\rm inv}.
\]
On the other hand, Part~(a) gives $[2\tau]^{-1}I\preceq T^{-1}\preceq2(\Lambda+2)I$, and therefore
\[
 (4\tau^2)^{-1}I\preceq D\preceq4(\Lambda+2)^2I.
\]
We write $E:=I-H_0^{1/2}ZH_0^{1/2}$. Then
\[
 \|D^{1/2}ED^{-1/2}\|_{\rm op} \le2(\Lambda+2)\cdot\delta_{\rm inv}\cdot2\tau=1/25.
\]
Since $(I-E)D(I-E)=D^{1/2}X^\top XD^{1/2}$ with $X:=I-D^{1/2}ED^{-1/2}$, and the singular values of $X$ lie in $[24/25,26/25]$, we obtain
\[
 \tfrac12 D\preceq(I-E)D(I-E)\preceq2D, \qquad \tfrac12 B_*\preceq B\preceq2B_*,
\]
where the second pair follows from the first because $B=H_0^{-1/2}(I-E)D(I-E)H_0^{-1/2}$ and $B_*=H_0^{-1/2}DH_0^{-1/2}$. This step does not assume that $E$ and $D$ commute. By congruence and the min--max principle, the eigenvalues of $B^{1/2}\mathsf H(Q)B^{1/2}$ are at least $1/2$, and all but at most $64(\Lambda+1)^2/\ell$ of them are at most $8\tau^2\ell$.

\emph{Cost.} An exact Hessian action is
\[
 \mathsf H(Q')v=\A^*(Q'\A(v)Q')
\]
for any fixed positive definite $Q'$. It uses $O(\sigma_0)$ coefficient operations and square dense products. Forming $Q_d$ itself costs square operations. Together with the triangular solves and the fixed polynomial length $O(\log(\Lambda\tau))$, this gives the cost in part~(b). The polynomial is fixed before the outer solve, so no adaptively terminated inner iteration replaces a linear preconditioner. This proves part~(b).

\paragraph{Part (c). Conjugate gradients.}
Let $k\le64(\Lambda+1)^2/\ell$ be the number of exceptional eigenvalues, and let $[a,b]:=[1/2,8\tau^2\ell]$ contain the other eigenvalues. The exceptional eigenvalues exceed $b$. By the conjugate-gradient bound for spectra with $k$ outlying eigenvalues~\cite{al86}, after $k+q$ iterations the relative error in the energy norm is at most
\[
 2\exp(-cq/\sqrt{b/a})=2\exp(-cq/(4\tau\sqrt\ell)),
\]
for an absolute constant $c>0$. The iteration uses neither the outliers nor their eigenvectors. To see the bound, we multiply the degree-$q$ Chebyshev residual polynomial on $[a,b]$, normalized to one at zero, by $\prod_{\lambda_i>b}(1-x/\lambda_i)$. This kills all outliers and does not increase its modulus on $[a,b]$. The energy optimality of conjugate gradients bounds the relative energy error by the maximum of this polynomial on the spectrum, which is at most $2((\sqrt{b/a}-1)/(\sqrt{b/a}+1))^q$. For target relative error $\gamma\in(0,1)$, one can therefore run
\[
 \lceil64(\Lambda+1)^2/\ell\rceil+ \lceil 2\tau\sqrt\ell\log(2/\gamma)\rceil
\]
iterations, stopping earlier on zero residual. Indeed $\log((x+1)/(x-1))\ge2/x$ for $x>1$, here with $x=4\tau\sqrt\ell$. To implement the iteration count, let
$L:=\min\{j\in\mathbb Z_{\ge 0}:2^j\gamma\ge 2\}$.
We compute $L$ by repeatedly doubling $\gamma$ until
the resulting value is at least two.
Since $\log(2/\gamma)\le L\le 1+\log_2(2/\gamma)$,
we may replace $\log(2/\gamma)$ by $L$ in the above
iteration count without changing the asymptotic running time. For fixed $\gamma$ this is $O(1+(\Lambda+1)^2/\ell+\tau\sqrt\ell)$ iterations. In exact arithmetic, $p$ iterations suffice in all cases. This proves part~(c).
\end{proof}

\subsection{Short steps, initialization, and recovery}
\label{sec:sparse_steps}
We apply the path of Section~\ref{sec:path_following} to the sparse data in their original matrix coordinates. The following lemma shows that one approximate Newton solve per iteration suffices and bounds the costs of initialization, reference updates, and primal recovery.

\begin{lemma}[Sparse implementation of the path]
\label{lem:sparse_path_implementation}
Suppose $c_*n\le m\le n$ and the assumptions of Definition~\ref{def:sparse_guarantees} hold. The pencil~\eqref{eq:augmented_pencil} has order $N=n+2m+2$ in $p=m+1$ variables, with $\sigma_0=\sigma+N$. It has an explicit exact center and an initial relative-$1/4$ Hessian approximation. For any integer $1\le r\le\sqrt N$, we take $O(\sqrt N\log\kappa)$ steps in epochs of at most $r$ iterations. With accurate references it suffices to solve one Newton equation per iteration to relative error $1/10$ in the energy norm. Initialization, each renewal of the reference, and the final recovery each cost $\widetilde O(\mathsf W_N\log^{O(1)}\kappa)$ in addition to the step costs. The reference at each epoch is valid for Lemmas~\ref{lem:sparse_center_energy} and~\ref{lem:sparse_reciprocal}.
\end{lemma}
\begin{proof}
\emph{Starting point.} We use Lemma~\ref{lem:exact_initialization} in the original coordinates. The $z$ coefficient adds $n+2$ diagonal entries. Each other coefficient gets two new entries. They make the augmented coefficients linearly independent, whatever the original dependencies. Thus $\sigma_0=\sigma+N$. The $N$ additional entries contribute $N^{3/2}$ to $\mathsf W_N$ and $N$ to $\mathsf G_N$, absorbed by their matrix multiplication terms.

Computing $R_{\rm top}$ and $\tr[R_{\rm top}^2]$ costs at most square matrix time. All $\langle A_i,R_{\rm top}\rangle$ together cost $O(\sigma+m)$ operations, including writing the output. This gives $u_0,t_0$ and $P_{\rm init}$ within the claimed bound.

\emph{Steps and reference changes.} At a current point $u$ use the exact inverse $Q=S(u)^{-1}$ to compute the gradient $g_{t_+}(u)$ after the parameter increase. This costs $O(\mathsf G_N)$. Starting from zero, we solve $\mathsf H(Q)x=g_{t_+}(u)$ to relative energy error $1/10$ by Lemma~\ref{lem:sparse_reciprocal}, and update $u\gets u-x$. For zero right-hand side use $x=0$. In the nonzero case the relative energy error is exactly
\[
 \frac{\|\mathsf H(Q)x-g_{t_+}(u)\|_{\mathsf H(Q)^{-1}}} {\|g_{t_+}(u)\|_{\mathsf H(Q)^{-1}}}.
\]
Thus Lemma~\ref{lem:short_step}(b) preserves centrality. The new point is within the range of Lemma~\ref{lem:sparse_center_energy} through the end of the epoch, including the point after the last step. To obtain a fresh relative-$1/4$ approximation there, we apply Lemma~\ref{lem:sparse_warm_hessian}(b) with $T=P_b$ and the explicit bounds in~\eqref{eq:sparse_hessian_comparison}. The ratio of these bounds is polynomial in $N$ since $r\le\sqrt N$.

\emph{Accuracy of the final solve.} We stop at the first $t\ge200N/\epsilon$. We obtain a fresh reference $P$ at this point by the same procedure. We write $H=\mathsf H(Q)$, $g=g_t(u)$, and $\lambda=\|g\|_{H^{-1}}\le1/100$. We compute $h$ for~\eqref{eq:terminal_linear_solve} by
\begin{equation}\label{eq:sparse_final_solve}
 h_0=0,\qquad h_{j+1}=h_j+P^{-1}(g-Hh_j).
\end{equation}
The eigenvalues of $H^{1/2}P^{-1}H^{1/2}$ lie in $[4/5,4/3]$. Thus $\|g-Hh_j\|_{H^{-1}}\le3^{-j}\lambda$, giving the first bound in~\eqref{eq:terminal_linear_solve} for every $j$.

For the second bound we need an upper estimate of the Hessian in Euclidean coordinates. Let $S_I=\Sp(u_0)\succeq I$, $v=u_0-u$ and $U=\tr[Q S_I]$. Then $\|v\|_H=\|Q^{1/2}S_I Q^{1/2}-I\|_F\le U+\sqrt N$ and
\begin{align*}
 U&=N+t c^\top v-g^\top v\\
  &\le N+t\|c\|_1(4B+2Z)+\lambda(U+\sqrt N).
\end{align*}
Since the last parameter is at most $400N/\epsilon$, we have $\|Q\|_F\le\tr[Q]\le U\le\kappa^{O(1)}$. The computable quantity
\[
 K_H=\|Q\|_F(\sum_i\|B_i\|_F^2)^{1/2}
\]
is polynomially bounded and satisfies $\sqrt{\lambda_{\max}(H)}\le K_H$. Consequently
\[
 \|(Hh_j-g)/t\|_1\le \sqrt p\,K_H 3^{-j}/(100t).
\]
Use~\eqref{eq:sparse_final_solve} until the \emph{computed} residual $\|(Hh_j-g)/t\|_1$ is at most $\epsilon/[1000(5B+2Z+1)]$. Every iterate already meets the energy requirement. A deterministic cap follows from the same inequality by replacing $\|Q\|_F$ in $K_H$ by
\[
 U_{\max}=\frac{N+t\|c\|_1(4B+2Z)+\sqrt N/100}{1-1/100}.
\]
The first $j$ at which this upper bound on the residual is below the tolerance is $O(\log\kappa)$. Each iteration costs $O(\mathsf G_N)$, including the exact residual test. We form the first block in~\eqref{eq:terminal_primal_matrix} by sparse products with the constraint matrices and square products. Lemma~\ref{lem:primal_dual_recovery} gives all the outputs.
\end{proof}

\subsection{A faster solver with a comparable number of constraints}
\label{sec:sparse_solver_time}
We now combine the reference construction with the reciprocal preconditioner. The resulting bound includes initialization, every coefficient action, and recovery of the explicit primal matrix.

\begin{theorem}[Sparse SDP with a comparable number of constraints]
\label{thm:sparse_sdp_solver}
Let the data, $\sigma$, $\epsilon$, $\beta$, and $\kappa$ satisfy the promises of Definition~\ref{def:sparse_guarantees}. Suppose $c_*n\leq m\leq n$ for a fixed $c_*>0$. For every fixed $\delta>0$, there is a randomized algorithm that solves the instance in the sense of Definition~\ref{def:sparse_guarantees}, whose total arithmetic cost is bounded by the smaller of
\[
 \widetilde O_\delta (n^\delta[n^{151/52}+n^{87/52}\sigma^{8/13} +n^{21/26}\sigma]\log^{O(1)}\kappa)
\]
and
\[
 \widetilde O_\delta (n^\delta[n^{313/108}+n^{97/108}\sigma]\log^{O(1)}\kappa).
\]
Here the arithmetic model is that of Definition~\ref{def:sparse_logdet}. Logarithmic factors also include $\log(1/\beta)$. In particular, if $\sigma\leq n^2$, the total cost is $\widetilde O_\delta(n^{313/108+\delta}\log^{O(1)}\kappa)$. These bounds use the characteristic-zero matrix-multiplication theorem of \cite{u26}.
\end{theorem}
\begin{proof}
We use the path of Lemma~\ref{lem:sparse_path_implementation} as in Algorithm~\ref{alg:sparse_sdp_solver}. There are three costs per iteration. We pay for a fraction $1/r$ of a reference construction, for forming the Hessian increment, and for the conjugate-gradient iterations. In the last two costs the thresholds $\tau,\ell$ enter through Lemma~\ref{lem:sparse_reciprocal}. To see the tradeoff, we write $\tau\asymp r^{a_\tau}$ and $\ell\asymp r^{a_\ell}$ with $a_\tau\ge0$ and $a_\ell\ge2$. Since $\Lambda\asymp r^2$, the rank $h$ of the change to the reference inverse slack and the iteration count satisfy
\begin{equation}\label{eq:sparse_epoch_balance}
 h=O(r^{2-a_\tau}),\qquad \text{iterations}=\widetilde O(1+r^{4-a_\ell}+r^{a_\tau+a_\ell/2}).
\end{equation}
For fixed $a_\tau$ we balance the two iteration terms. The cost of forming the increment will determine the choice of $a_\tau$.

\begin{algorithm}[!htb]
\caption{Sparse solver with epoch length $r$ and thresholds $\tau,\ell$}
\label{alg:sparse_sdp_solver}
\begin{algorithmic}[1]
\Procedure{SparseSDP}{$A_1,\ldots,A_m,C,b,B,\rho,\epsilon,\beta$}
 \State Form the pencil of order $N=n+2m+2$ by Lemma~\ref{lem:exact_initialization}. $(u,t,P)\gets(u_0,t_0,P_{\rm init})$.
 \While{$t<200N/\epsilon$}
  \State Factor $Q_b\gets\Sp(u)^{-1}=J_b^\top J_b$ and store $P_b\gets P$.
  \For{at most $r$ iterations, stopping when $t\ge200N/\epsilon$}
   \State Form $Q=\Sp(u)^{-1}$ and $K$ as in Lemma~\ref{lem:sparse_center_energy}.
   \State Form the positive increment and fixed operator of Lemma~\ref{lem:sparse_reciprocal}.
   \State $t\gets(1+1/(2000\sqrt N))t$.
   \State Solve $\mathsf H(Q)x=g_t(u)$ by Lemma~\ref{lem:sparse_reciprocal}(c) with $\gamma=1/10$; $u\gets u-x$.
  \EndFor
  \State Renew $P$ at the endpoint by Lemma~\ref{lem:sparse_warm_hessian}(b) with $P_b$ and~\eqref{eq:sparse_hessian_comparison}.
 \EndWhile
 \State Use $P$ in~\eqref{eq:sparse_final_solve} and return the pair of Lemma~\ref{lem:primal_dual_recovery}.
\EndProcedure
\end{algorithmic}
\end{algorithm}

\emph{First bound by square blocking.} Each column of $V$ in Lemma~\ref{lem:sparse_positive_hessian} costs at most a constant number of square products and one sparse product with each constraint matrix. Thus we equate the three exponents $2-a_\tau=4-a_\ell=a_\tau+a_\ell/2$ in~\eqref{eq:sparse_epoch_balance}. This gives $a_\tau=2/5$, $a_\ell=12/5$. We take $\tau=2\Lambda^{1/5}$ and $\ell=16\Lambda^{6/5}$ up to dyadic rounding. Then Lemma~\ref{lem:sparse_reciprocal} gives
\[
 h\le\frac{4(\Lambda+1)}\tau=O(r^{8/5}),\qquad \widetilde O(1+\frac{(\Lambda+1)^2}\ell+\tau\sqrt\ell) =\widetilde O(1+r^{8/5})
\]
for the rank and the number of conjugate-gradient iterations. Partitioning the rectangular products of Lemma~\ref{lem:sparse_positive_hessian} into square blocks, we bound the increment cost by $\widetilde O(r^{8/5}\mathsf G_N)$. Including the initial reference, the total cost is
\[
 \widetilde O((\mathsf W_N+ \sqrt N[\mathsf W_N/r+r^{8/5}\mathsf G_N]) \log^{O(1)}\kappa).
\]
The first term covers initialization and the final reference. The second counts all short steps and their amortized reference costs.

Since $N=\Theta(n)$ and $\sigma_0=\sigma+N$, we balance the two contributions using the bounds
\[
 W:=n^{5/2}+\sigma\sqrt n,\qquad G:=n^{9/4}+\sigma.
\]
Fact~\ref{fact:rectangular_thresholds} gives $\mathsf W_N\leq\widetilde O_\delta(n^\delta W)$ and $\mathsf G_N\leq\widetilde O_\delta(n^\delta G)$. We choose $r=\Theta((W/G)^{5/13})$. Since $n^{1/4}G\le W\le n^{1/2}G$, the chosen $r$ is at most $O(n^{5/26})$, and it meets the epoch restriction $r\le\sqrt N$. Substitution gives
\[
 \widetilde O_\delta(n^\delta[W+\sqrt nW^{8/13}G^{5/13}] \log^{O(1)}\kappa).
\]
We bound $\sqrt nW^{8/13}G^{5/13}$ by splitting into three ranges. We use
\begin{align*}
 \sigma\le n^2:&\quad \sqrt n\,(n^{5/2})^{8/13}(n^{9/4})^{5/13}=n^{151/52},\\
 n^2\le\sigma\le n^{9/4}:&\quad \sqrt n\,(\sigma\sqrt n)^{8/13}(n^{9/4})^{5/13}=n^{87/52}\sigma^{8/13},\\
 \sigma\ge n^{9/4}:&\quad \sqrt n\,(\sigma\sqrt n)^{8/13}\sigma^{5/13}=n^{21/26}\sigma,
\end{align*}
up to constant factors, since $W=O(n^{5/2})$ or $W=O(\sigma\sqrt n)$ and $G=O(n^{9/4})$ or $G=O(\sigma)$ in the respective ranges. These bounds also absorb $W$, and they prove the first displayed running time.

\emph{Second bound by a single rectangular shape.} Rectangular multiplication makes it possible to form the Hessian increment with a larger $h$ than the number of iterations. We take $a_\tau=2/11$, $a_\ell=28/11$, which keeps the two iteration exponents equal at $16/11$ while allowing rank $O(r^{20/11})$. Equating the reference cost $n^{5/2}/r$ and the solve cost $n^{9/4}r^{16/11}$ for the dense products gives $r=n^{11/108}$. It remains to check that the increment fits this cost. More precisely, we choose
\[
 r=\Theta(n^{11/108}),\qquad \tau=2\Lambda^{1/11},\qquad \ell=16\Lambda^{14/11}, \qquad \Lambda=4(1+r^2).
\]
By Lemma~\ref{lem:sparse_reciprocal} we have $h=O(r^{20/11})=O(n^{5/27})$ and the number of conjugate-gradient iterations is $\widetilde O(r^{16/11})=\widetilde O(n^{4/27})$. Each rectangular product of Lemma~\ref{lem:sparse_positive_hessian} can be padded and permuted to the fixed shape $(n^{32/27},n,n)$ up to constant factors. For $a\ge1$, Fact~\ref{fact:rectangular_thresholds} gives $\omega(a,1,1)\le1+a+1/(4a)$. In particular,
\[
 \omega(32/27,1,1) \le1+\frac{32}{27}+\frac{27}{128} =\frac{8281}{3456} <\frac94+\frac4{27} .
\]
This covers the $O(n^2h)$ output term as well. Thus the increment costs $\widetilde O_\delta(\sigma n^{5/27}+n^{9/4+4/27+\delta})$. The solve costs $\widetilde O_\delta(n^{4/27}(\sigma+n^{9/4+\delta}))$. Including the references and the short steps, the dense exponent is
\begin{align*}
 \frac12+\frac52-\frac{11}{108} =\frac12+\frac94+\frac4{27}=\frac{313}{108}.
\end{align*}
The first expression counts reference renewals. The second counts increments and solves over the entire path. The exponents in the coefficients of $\sigma$ are
\[
 \underbrace{1-11/108}_{\text{references}}=97/108,\quad \underbrace{1/2+5/27}_{\text{increments}}=37/54,\quad \underbrace{1/2+4/27}_{\text{solves}}=35/54.
\]
The first is the largest, which proves the second bound. When $\sigma\leq n^2$, its sparse term is at most $n^{313/108}$.

\emph{Rounding and branch selection.} We round $r$ down to a power of two in $[1,\sqrt N]$ and round $\tau,\ell$ upward to powers of two. The choices above obey $\tau\ge2$ and $\ell\ge8(\Lambda+2)$ because $\Lambda\ge8$. Integer-power comparisons suffice for all the roundings. For a fixed final $\delta>0$ take multiplication algorithms with sufficiently small positive exponent slack. Before running, we compare dyadic upper bounds for the two costs using $n,\sigma$ and use the smaller one. This loses at most a constant factor.

\emph{Failure probability and work caps.} A prescribed upper bound for the number of iterations follows from the known $t_0$. We divide $\min\{\beta,1/20\}$ among the reference renewals. Within a renewal divide its allowance among the predetermined ridge stages. Each sampling assertion holds conditionally on the valid previous history. On success, Lemma~\ref{lem:sparse_center_energy} gives each next comparison and Lemma~\ref{lem:short_step}(b) preserves centrality. Thus a union bound on first failures gives the claimed probability. We enforce the trace and sample caps of Lemma~\ref{lem:sparse_warm_hessian}, the rank bound of Lemma~\ref{lem:sparse_reciprocal}, the stated iteration caps, and the required positive factorizations. We report failure on a violated cap, a failed factorization or a nonpositive denominator in a conjugate-gradient step with nonzero residual. Before diagonalizing $K$, we check that $\|K\|_F\le\sqrt N(\Lambda+2)$ and supply this bound to Lemma~\ref{lem:approximate_diagonalization}. The check always passes under~\eqref{eq:sparse_reference_energy}. The bounds include the explicit primal recovery and all unsuccessful histories. This proves the theorem.
\end{proof}

\paragraph{The case $n<m=O(n)$.}
Under~\eqref{eq:intro_bounds}, the same bounds hold for $n<m=O(n)$. We increase the matrix order to $m$ by setting $A_i':=A_i\oplus 0_{m-n}$ for all $i\in[m]$ and $C':=C\oplus(-\rho I_{m-n})$. Since $S'(y)=S(y)\oplus\rho I_{m-n}$, the dual problem is unchanged and the same $B,\rho$ satisfy~\eqref{eq:intro_bounds}. We apply Theorem~\ref{thm:sparse_sdp_solver} to the padded instance. Given the output $y,X'$, let $X$ and $X_0$ be the diagonal blocks of $X'$ of orders $n$ and $m-n$, respectively. Then $X\succeq0$, $\langle A_i,X\rangle=\langle A_i',X'\rangle$ for every $i$, and $\langle C,X\rangle=\langle C',X'\rangle+\rho\tr[X_0]\ge\langle C',X'\rangle$. Thus $y,X$ satisfy~\eqref{eq:intro_outputs}. The matrix order increases by at most a constant factor, $\sigma$ is unchanged, and the new value of $\kappa$ is polynomially bounded in the original one.
\FloatBarrier

\end{document}